\documentclass[10pt,a4paper]{article}
\usepackage[utf8]{inputenc}
\usepackage[american]{babel}
\usepackage{amsmath,amssymb,amsthm,mathtools}
\usepackage{enumitem}
\usepackage[dvipsnames]{xcolor}
\usepackage{graphicx}
\usepackage[left=2cm,right=2cm,top=2cm,bottom=2cm]{geometry}
\usepackage{pgfplots}
\pgfplotsset{compat=1.12}
\usetikzlibrary{calc,arrows.meta,positioning}
\usepgfplotslibrary{fillbetween}
\definecolor{lancol}{HTML}{257DE0}
\definecolor{bolcol}{HTML}{F47230}
\pgfplotsset{mechaxis/.style={width=7.2cm,height=4.4cm,xmin=-3.2,xmax=3.2,ymin=0,ymax=0.6,
 axis lines=left,ytick=\empty,xtick={-2,0,2},tick label style={font=\small},xlabel={$z$},
 xlabel style={font=\small,at={(axis description cs:1.0,-0.02)},anchor=north}}}
\usepackage{hyperref}
\hypersetup{pdftitle={Leafwise thermalization for the cut-off Boltzmann equation
and convergence to equilibrium for large homogeneous data}}

\numberwithin{equation}{section}
\setlist[enumerate]{itemsep=3pt}
\setlist[itemize]{itemsep=3pt,leftmargin=3.2em}

\newtheorem{theo}{Theorem}[section]
\newtheorem{defin}{Definition}[section]
\newtheorem{lem}{Lemma}[section]
\newtheorem{prop}{Proposition}[section]
\newtheorem{remark}{Remark}[section]
\newtheorem{cor}{Corollary}[section]

\newcommand{\R}{\mathbb{R}}
\newcommand{\rd}{\,\mathrm{d}}
\newcommand{\br}[1]{\langle #1\rangle}
\newcommand{\Nn}{\mathsf{N}}
\newcommand{\Qa}{Q^{\mathrm{abs}}}
\newcommand{\ind}{\mathbf{1}}

\title{Leafwise thermalization for the cut-off Boltzmann equation\\
and convergence to equilibrium for large homogeneous data}
\author{Xingyu Li}
\date{}
\begin{document}

\maketitle

\begin{abstract}
We study the Boltzmann equation in $\R^3$ with angular cut-off and soft potentials near vacuum.
At fixed $\xi=x/t$, the profile in $z=x-tv$ forms a leaf with its own collision clock.
For small data with leaves close to Maxwellians, we prove that every leaf thermalizes for
$-3<\gamma\le-2$. This fails in general for $-2<\gamma\le0$, even for finite mass.

In the thermalizing regime, we obtain the optimal $L^1$ rate of convergence to a family of
Maxwellians in $x-tv$ for finite-mass data with polynomial velocity decay. A thermalization front
determines the exact asymptotics for data approaching a fixed profile. For $\gamma<-2$ we
identify the first-order correction on each leaf. Suppose the homogeneous solutions satisfy
a common pointwise Gaussian bound. They relax uniformly over the initial profiles if and only
if the leaves thermalize uniformly in their collision clocks in the small-amplitude limit.

For $-3<\gamma\le-2$ we construct global conservative solutions for large smooth
homogeneous data with Gaussian decay. A great-circle inequality yields convergence in
Gaussian-weighted
$L^1$ and $L^3$ and in relative Fisher information at the uniform rate
$\exp(-cs^{2/(2+|\gamma|)})$. Near $\gamma=-2$, a pointwise Gaussian bound also yields
leafwise thermalization for small data with general smooth profiles. For homogeneous dilatations
we prove convergence after rescaling throughout $-3<\gamma\le-2$, including the behavior
conjectured by James, Nota and Vel\'azquez.
\end{abstract}

\noindent{\small\textit{2020 Mathematics Subject Classification.} 35Q20, 82C40, 35B40.}

\setcounter{tocdepth}{2}
\tableofcontents

\section{Introduction}\label{sec:intro}

\subsection{A gas which expands into vacuum}

We consider the Boltzmann equation \cite{Max67,Bol64}
\begin{equation}\label{eq:Boltz}
\partial_tf+v\cdot\nabla_xf=Q(f,f),\qquad
Q(f,g)(v)=\iint_{\R^3\times S^2}|v-v_*|^{\gamma}b(\cos\theta)\big(f'_*g'-f_*g\big)
\rd\sigma\rd v_* ,
\end{equation}
where $f(t,x,v)\ge0$ is the density of the molecules of a dilute gas at the position $x\in\R^3$ with
the velocity $v\in\R^3$. Here $\cos\theta=\sigma\cdot(v-v_*)/|v-v_*|$,
$v'=\frac{v+v_*}2+\frac{|v-v_*|}2\sigma$, $v'_*=\frac{v+v_*}2-\frac{|v-v_*|}2\sigma$ are the
velocities after a collision, and $f'_*=f(v'_*)$, $g'=g(v')$, $f_*=f(v_*)$. We assume that the
angular kernel $b$ is bounded (angular cut-off \cite{Gra63}). So a molecule has a finite collision
frequency. The potentials are soft, $\gamma<0$, and we are mainly interested in the very soft ones,
$-3<\gamma\le-2$. We refer to \cite{CC70,Cer88,CIP94,Glas96,Vil02} for the general theory.

Collisions drive the velocity distribution towards a Maxwellian. If the gas cannot escape, this
effect determines the behavior for large times. It has been studied for the spatially homogeneous
equation \cite{Car33,Ark72,MW99,TV99,Vil98,Mou06a,DM09}, for which Imbert, Silvestre and Villani
\cite{ISV26} recently proved that the Fisher information decreases for a large class of collision
kernels, see \cite{Imb25} and the survey of Villani \cite{Vil25}. It has also been studied for
perturbations of a global
Maxwellian, starting with \cite{Ukai74}, for soft potentials with cut-off
\cite{Caf80a,Caf80b,UA82,Guo03,SG08,LY17,DHWY17} and for kernels without cut-off
\cite{GS11,AMUXY12,AMSY21,CG24}. If the total mass is finite and the gas occupies the whole space, a
second effect acts against the first one. The gas expands, its density tends to zero, and the
collisions become rare. The question is which of the two effects prevails, that is, whether an
expanding gas has enough time to reach a local equilibrium.

If the collisions are few, the answer is negative. Small data which are localized in $x$ lead to
global solutions \cite{IS84,BT85,Ham85,Tos86,Pol88}, and in the results on their asymptotic behavior
the collisions have a finite total effect: for large times the molecules move freely, and the limit
remembers the data. In particular, Toscani \cite{Tos87} showed for $\gamma>-1$ that the $H$-theorem
does not imply the convergence to a Maxwellian. More references are in
Subsection~\ref{ssec:related}. For general large data depending on $x$ and $v$ the renormalized
solutions of DiPerna and Lions \cite{DL89} exist. Here we consider an expanding gas near vacuum.
For $-3<\gamma\le-2$ we show, under the conditions described below, that the gas reaches a local
equilibrium at every place $x/t$, although not at the same time.

Even where the gas is very dilute, its velocity distribution, after division by the density,
may be far from a Maxwellian. For the spatially homogeneous equation we construct global
conservative solutions for large smooth data with Gaussian decay. Throughout $-3<\gamma\le-2$
these solutions converge to equilibrium at the rate $e^{-cs^{2/(2+|\gamma|)}}$.
The exponent is optimal for this class of data (Theorem~\ref{h:thm:fixed}).

\subsection{Expanding variables and the number of collisions}\label{ssec:critical}

We label a molecule by the position $z=x-tv$ which it would have had at the time $0$ if it had
always moved with its present velocity, and a place in the expanding gas by $\xi=x/t$. Since
$v=\xi-z/t$, for large $t$ the velocities at the place $\xi$ are close to $\xi$, and we call $\xi$
the asymptotic velocity. Between two collisions $z$ is constant, and a collision changes $z$ but
not $\xi$. Let
\begin{equation}\label{eq:leafdef}
f(t,x,v)=F\Big(-\frac1t,\frac xt,x-tv\Big),\qquad\text{that is}\qquad
F(\sigma,\xi,z)=f(t,t\xi,\xi-z/t),\quad\sigma=-\frac1t .
\end{equation}
Two molecules at the same place with the velocities $v$, $v_*$ have the relative velocity
$v-v_*=-(z-z_*)/t$. Hence the kernel is multiplied by $t^{-\gamma}$ and the measure
$\rd v_*=t^{-3}\rd z_*$ by $t^{-3}$, while the geometry of a collision is the same in the
variable $z$. On the other hand $(\partial_t+v\cdot\nabla_x)f=t^{-2}(\partial_\sigma
F-z\cdot\nabla_\xi F)$. So \eqref{eq:Boltz} is equivalent to
\begin{equation}\label{eq:leaf0}
\partial_\sigma F=z\cdot\nabla_\xi F+t^{|\gamma|-1}Q(F,F) ,
\end{equation}
where $Q$ acts in $z$. In collision integrals, as in \eqref{eq:Boltz}, the letter $\sigma$ also
denotes the angular variable. We omit the time $\sigma$ in the notation if no confusion is possible.

\begin{figure}[ht]
\centering
\begin{tikzpicture}
\begin{axis}[width=0.62\textwidth,height=0.33\textwidth,xmode=log,xmin=1,xmax=1000,ymin=0,ymax=1.02,
 axis lines=left,clip=false,xlabel={$t$},ylabel={$e^{-\tau(t)}$},ytick={0,0.5,1},
 tick label style={font=\small},label style={font=\small},every axis plot/.append style={thick}]
\addplot[domain=1:1000,samples=80,bolcol!45] {exp(-(1-x^(-0.5))/0.5)};
\addplot[domain=1:1000,samples=80,bolcol] {1/x};
\addplot[domain=1:1000,samples=80,bolcol!55!black] {exp(-(x^(0.5)-1)/0.5)};
\addplot[domain=1:1000,samples=2,gray,dotted] {0.1353};
\node[font=\small,anchor=west] at (axis cs:60,0.24) {$\gamma=-\frac32$: a positive fraction
remains};
\draw[gray,thin] (axis cs:7.5,0.1333)--(axis cs:13,0.47);
\node[font=\small,anchor=west] at (axis cs:12,0.52) {$\gamma=-2$: $t^{-1}$};
\draw[gray,thin] (axis cs:2,0.4367)--(axis cs:3.2,0.78);
\node[font=\small,anchor=west] at (axis cs:3,0.83) {$\gamma=-\frac52$: $e^{-2(\sqrt t-1)}$};
\end{axis}
\end{tikzpicture}
\caption{The fraction of the molecules which have not collided between the times $1$ and $t$, if the
collision frequency is $t^{-(3+\gamma)}$. It has a positive limit (dotted) for $\gamma>-2$, and it
tends to $0$ for $\gamma\le-2$. For the Landau equation there is no such fraction, since every
molecule is deflected at once.}\label{fig:survive}
\end{figure}
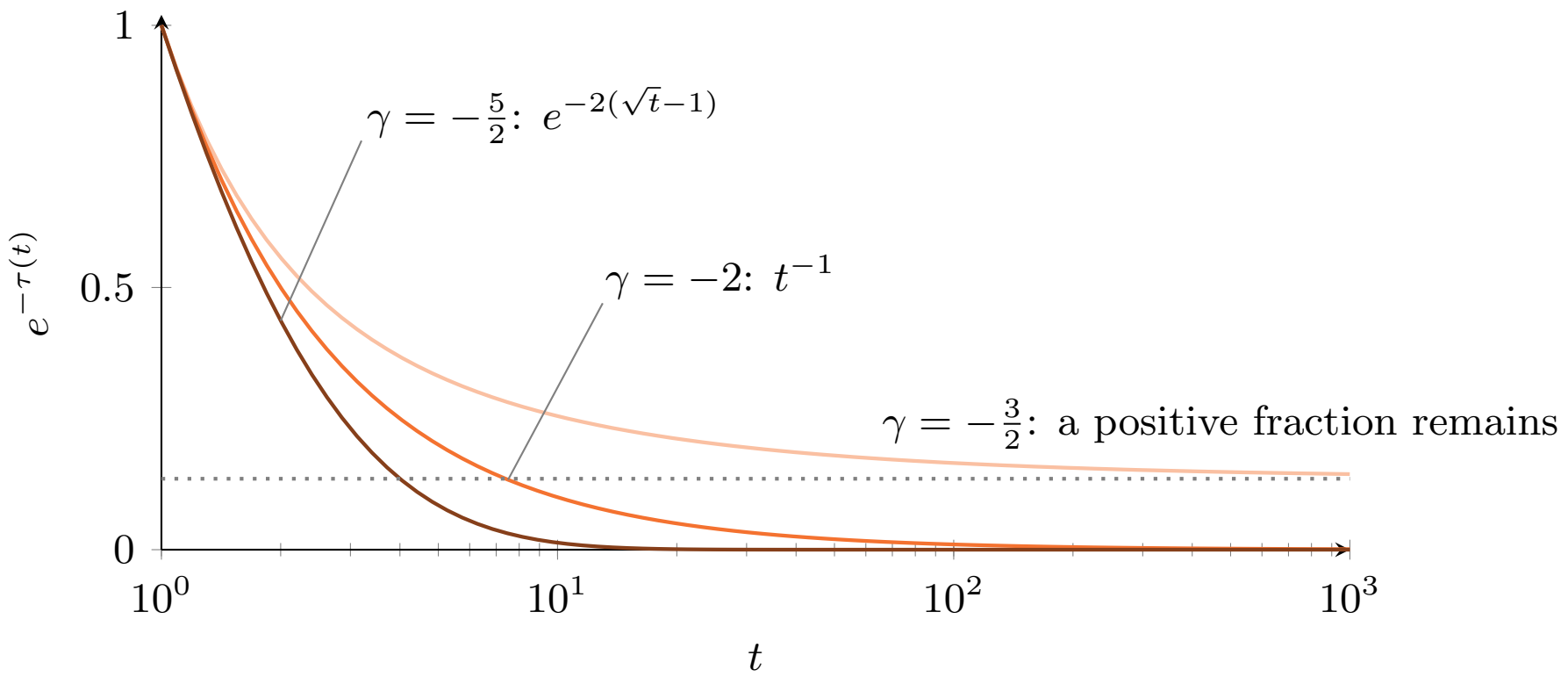

The two terms on the right play very different roles. As $t\to\infty$ the variable $\sigma=-1/t$
runs over a bounded interval, so the transport between different $\xi$ has only a finite effect. For
fixed $\xi$ the collision term is the one of a spatially homogeneous gas in which $z$ takes the
place of the velocity. Its strength is measured by the number of collisions. In \eqref{eq:Boltz} a
molecule with the label $z$ at the place $\xi$ collides at the time $t$ with the frequency
\[
b_1\,t^{-(3+\gamma)}\int_{\R^3}|z-z_*|^\gamma F(\xi,z_*)\rd z_* ,
\]
where $b_1$ is the integral of $b$ over the sphere. If the integral in $z_*$ stays between two
positive constants, the number of collisions between the times $1$ and $t$ is therefore measured by
\begin{equation}\label{eq:tau}
\tau(t)=\int_1^t\tau_1^{-(3+\gamma)}\rd\tau_1=
\begin{cases}\big(1-t^{-(2+\gamma)}\big)/(2+\gamma),&\gamma>-2,\\
\log t,&\gamma=-2,\\
\big(t^{|\gamma|-2}-1\big)/(|\gamma|-2),&\gamma<-2.\end{cases}
\end{equation}
A molecule avoids all these collisions with a probability of the size $e^{-c\tau(t)}$, where $c>0$
depends on its label and on its place (Figure~\ref{fig:survive}). For $\gamma>-2$ this probability
has a positive limit. A fixed fraction of the gas never collides again, and it keeps the memory of
the data. For $\gamma\le-2$ the probability tends to $0$, and we expect that every
molecule collides infinitely often, although the density tends to zero. The softer
the potential is, the more effective are the collisions of molecules with almost equal
velocities, and these are the only ones which meet in an expanding gas.

\subsection{Leaves}\label{ssec:leaves}

For fixed $\sigma$ and $\xi$ we call the function $z\mapsto F(\sigma,\xi,z)$ a \emph{leaf}, as in
\cite{Li26}, where leaves were introduced for the Landau equation. A leaf is the local velocity
distribution of the gas at the place $\xi$, seen in the labels $z$. By \eqref{eq:leaf0} it has its
own \emph{clock}
\begin{equation}\label{eq:clock0}
s=\int t^{|\gamma|-1}\varrho\rd\sigma=\int t^{|\gamma|-3}\varrho\rd t ,\qquad
\varrho=\varrho(\sigma,\xi)=\int F(\sigma,\xi,z)\rd z ,
\end{equation}
which is faster where the gas is denser.

What does a leaf look like before its molecules have collided? The molecules which meet
at the place $\xi$ at a large time have almost the same velocity $\xi$, and they differ in the
points
from which they started. For the data $f_0(x,v)=\varepsilon m(v)G_0(x,v)$ the leaf is close to
$\varepsilon m(\xi)G_0(\cdot,\xi)$. So the \emph{shape} of the initial cloud plays the role of a
velocity distribution. If, for instance, the profiles $G_0(\cdot,v)$ consist of
two separate clouds, then the leaves have two bumps. Making $\varepsilon$ smaller leaves the
two bumps of the normalized profile unchanged. It only slows down the collisions which merge
them. Indeed, if $\partial_sG=Q(G,G)$, then $mG(ms)$ solves the same equation with the data
multiplied by $m>0$. This is how the homogeneous equation with large data enters the problem
near vacuum.

For $\gamma\le-2$ the clocks of all leaves tend to infinity. So we expect that every leaf converges
to a Maxwellian in $z$, whose mass, mean and temperature depend on $\xi$ and have limits as
$t\to\infty$. This is called \emph{leafwise thermalization}. It is an equilibrium for every
$\xi$, and in general not a global one, since the exchange between the leaves stops before their
parameters become equal. The limits $\varrho_\infty(v)M_{p_\infty(v)}(x-tv)$ of $f$ are in general
not solutions of
\eqref{eq:Boltz}. Such a function solves \eqref{eq:Boltz} only if it is a Maxwellian in $v$ for
all $t$ and $x$, as the global Maxwellians considered in \cite{BGGL16} are.

If $F$ does not depend on $\xi$, then \eqref{eq:leaf0} is the homogeneous Boltzmann equation, and
$f$ is a homoenergetic solution in the sense of Truesdell and Galkin \cite{Tru56,Gal58} with a
homogeneous dilatation. For these solutions the exponent $\gamma=-2$ is known, see
\cite{JNV19,JNV20,Lee16} and Subsection~\ref{ssec:related}. In our setting each leaf resembles such
a flow, with its own parameters and its own clock.

\subsection{Jumps instead of diffusion}\label{ssec:jumps}

\begin{figure}[ht]
\centering
\begin{tikzpicture}
\begin{scope}
\node[font=\bfseries\small] at (0,2.3) {Landau: diffusion};
\draw[->,gray] (-2.4,0)--(2.4,0);
\draw[->,gray] (0,-1.9)--(0,1.9);
\node[gray,font=\small] at (2.15,-1.65) {$z$-space};
\draw[lancol,line width=0.7pt,line join=round]
(-1.70,1.00)--(-1.86,0.73)--(-1.75,0.86)--(-1.62,0.82)--(-1.61,0.79)--(-1.48,0.86)--(-1.47,0.92)
--(-1.34,0.94)--(-1.43,0.93)--(-1.46,0.78)--(-1.63,0.79)--(-1.71,0.82)--(-1.77,0.89)
--(-1.68,0.92)--(-1.78,0.73)--(-1.58,0.72)--(-1.39,0.70)--(-1.48,0.69)--(-1.58,0.69)
--(-1.43,0.77)--(-1.14,0.80)--(-1.10,0.71)--(-1.18,0.73)--(-1.25,0.70)--(-1.27,0.59)
--(-1.06,0.42)--(-1.04,0.50)--(-0.93,0.46)--(-1.01,0.68)--(-0.81,0.69)--(-0.80,0.70)
--(-0.89,0.69)--(-0.79,0.76)--(-0.87,0.83)--(-0.93,0.68)--(-0.89,0.73)--(-0.75,0.65)
--(-0.65,0.70)--(-0.62,0.66)--(-0.64,0.70)--(-0.60,0.59)--(-0.65,0.58)--(-0.55,0.62)
--(-0.55,0.60)--(-0.41,0.55)--(-0.47,0.51)--(-0.44,0.50)--(-0.48,0.46)--(-0.43,0.50)
--(-0.40,0.41)--(-0.40,0.52)--(-0.46,0.67)--(-0.43,0.76)--(-0.52,0.88)--(-0.51,0.91)
--(-0.44,1.06)--(-0.45,1.11)--(-0.42,0.98)--(-0.51,0.85)--(-0.52,0.87)--(-0.46,0.97)
--(-0.42,0.86)--(-0.26,0.87)--(-0.30,0.73)--(-0.24,0.59)--(-0.12,0.62)--(-0.28,0.58)
--(-0.11,0.41)--(-0.15,0.21)--(-0.14,0.38)--(-0.14,0.36)--(-0.18,0.33)--(-0.21,0.39)
--(-0.11,0.17)--(-0.36,0.26)--(-0.27,0.12)--(-0.30,0.14)--(-0.23,0.15)--(-0.21,0.12)
--(-0.14,0.12)--(-0.17,0.08)--(-0.24,0.13)--(-0.21,0.15)--(-0.25,0.21)--(-0.22,0.10)
--(-0.45,0.05)--(-0.46,0.23)--(-0.34,0.30)--(-0.12,0.25)--(-0.11,0.32)--(-0.11,0.29)
--(-0.08,0.28)--(0.03,0.10)--(0.07,0.25)--(0.01,0.17)--(0.04,0.16)--(0.08,0.12)--(0.10,0.18)
--(-0.11,0.17)--(-0.06,0.06)--(-0.18,0.14)--(-0.25,0.16)--(-0.17,0.23)--(-0.32,0.24)
--(-0.38,0.05)--(-0.35,0.12)--(-0.39,0.17)--(-0.36,0.19)--(-0.52,0.24)--(-0.64,0.09)
--(-0.70,0.20)--(-0.65,0.32)--(-0.67,0.37)--(-0.71,0.32)--(-0.66,0.31)--(-0.82,0.35)
--(-0.87,0.52)--(-0.87,0.54)--(-1.00,0.63)--(-0.93,0.54)--(-0.96,0.42)--(-0.79,0.30)
--(-0.68,0.21)--(-0.47,0.35)--(-0.38,0.34)--(-0.43,0.39)--(-0.39,0.29)--(-0.29,0.33)
--(-0.33,0.32)--(-0.28,0.37)--(-0.27,0.39)--(-0.42,0.55)--(-0.42,0.45)--(-0.36,0.32)
--(-0.37,0.07)--(-0.39,-0.02)--(-0.40,0.08)--(-0.28,0.04)--(-0.15,0.20)--(-0.05,0.10)
--(-0.10,0.20)--(-0.24,0.28)--(-0.23,0.49)--(-0.23,0.55)--(-0.26,0.44)--(-0.25,0.36)
--(-0.17,0.44)--(-0.15,0.42)--(-0.14,0.37)--(-0.15,0.39)--(-0.11,0.36)--(-0.09,0.26)
--(-0.07,0.43)--(-0.05,0.41)--(-0.08,0.30)--(-0.06,0.35)--(-0.04,0.30)--(-0.03,0.26)
--(0.07,0.22)--(0.15,0.16)--(0.07,0.16)--(0.08,0.12)--(0.16,-0.01)--(0.14,-0.01)--(0.07,0.01)
--(-0.05,-0.12)--(-0.04,-0.10)--(0.06,-0.07)--(0.07,-0.05)--(0.11,-0.16)--(0.16,-0.17)
--(0.21,-0.30)--(0.29,-0.18)--(0.33,0.02)--(0.20,-0.03)--(0.19,0.03)--(0.20,0.06)--(0.25,0.01)
--(0.36,0.12)--(0.32,0.05)--(0.27,-0.04)--(0.28,-0.04)--(0.32,-0.15)--(0.32,-0.15)--(0.34,-0.12)
--(0.38,-0.11)--(0.27,-0.13)--(0.41,-0.05)--(0.47,-0.19)--(0.52,-0.11)--(0.51,-0.25)
--(0.62,-0.31)--(0.63,-0.24)--(0.71,-0.17)--(0.50,-0.19)--(0.40,-0.20)--(0.33,-0.04)
--(0.19,0.06)--(0.17,0.10)--(0.14,0.07)--(0.07,0.19)--(0.09,0.16)--(0.12,0.18)--(0.09,0.21)
--(0.14,0.37)--(0.04,0.18)--(0.00,0.35)--(0.06,0.34)--(0.03,0.21)--(0.15,0.31)--(0.30,0.22)
--(0.43,0.30)--(0.49,0.21)--(0.49,0.16)--(0.50,0.00)--(0.40,-0.03)--(0.22,-0.01)--(0.29,-0.05)
--(0.27,-0.05)--(0.36,0.01)--(0.45,0.07)--(0.47,0.13)--(0.58,0.35)--(0.67,0.31)--(0.62,0.24)
--(0.65,0.29)--(0.57,0.25)--(0.61,0.35)--(0.60,0.54)--(0.66,0.58)--(0.57,0.67)--(0.54,0.65)
--(0.38,0.76)--(0.56,0.77)--(0.53,0.77)--(0.49,0.83)--(0.54,0.81)--(0.43,0.76)--(0.42,0.69)
--(0.59,0.56)--(0.49,0.53)--(0.57,0.49)--(0.51,0.56)--(0.67,0.52)--(0.75,0.62)--(0.74,0.54)
--(0.73,0.53)--(0.80,0.48)--(1.01,0.59)--(1.02,0.61)--(1.00,0.49)--(1.01,0.53)--(0.99,0.62)
--(1.00,0.62)--(0.92,0.68)--(0.79,0.65)--(0.75,0.79)--(0.64,0.79)--(0.72,0.76)--(0.82,0.75)
--(0.84,0.83);
\fill[black] (-1.70,1.00) circle (2pt) node[above left,font=\small]{start};
\fill[lancol] (0.84,0.83) circle (2.2pt);
\end{scope}
\begin{scope}[xshift=7.2cm]
\node[font=\bfseries\small] at (0,2.3) {Boltzmann with cut-off: waiting and jumps};
\draw[->,gray] (-2.4,0)--(2.4,0);
\draw[->,gray] (0,-1.9)--(0,1.9);
\node[gray,font=\small] at (2.15,-1.65) {$z$-space};
\draw[gray!70,dashed] (-1.41,0.02) circle (1.02);
\draw[gray!70,dotted,thick] (-1.70,1.00)--(-1.12,-0.96);
\draw[gray,fill=white] (-1.12,-0.96) circle (2pt) node[below,font=\small]{$z_*$};
\foreach \a/\b in {{(-1.70,1.00)}/{(-0.54,0.56)},{(-0.54,0.56)}/{(1.05,-1.37)},%
 {(1.05,-1.37)}/{(-0.22,-1.45)},{(-0.22,-1.45)}/{(1.05,1.06)}}
 \draw[bolcol,line width=0.8pt,-{Latex[length=2.2mm]},shorten <=2.5pt,shorten >=2.5pt] \a--\b;
\fill[black] (-1.70,1.00) circle (2pt) node[above left,font=\small]{start $z$};
\node[font=\small,right] at (-0.54,0.76) {$z'$};
\foreach \p in {{(-0.54,0.56)},{(1.05,-1.37)},{(-0.22,-1.45)},{(1.05,1.06)}} \fill[bolcol] \p
circle (2.2pt);
\end{scope}
\begin{scope}[yshift=-6.1cm,xshift=-2.9cm]
\begin{axis}[mechaxis]
\addplot[draw=gray!60,fill=gray!18] coordinates {(-3.2,0) (-1.427,0) (-1.427,0.539) (-0.5,0.539)
(-0.5,0) (0.5,0) (0.5,0.539) (1.427,0.539) (1.427,0) (3.2,0)} \closedcycle;
\addplot[lancol!55,line width=1pt] coordinates {
(-3.20,0.000) (-3.12,0.000) (-3.04,0.000) (-2.96,0.000) (-2.88,0.000) (-2.80,0.000) 
(-2.72,0.000) (-2.64,0.000) (-2.56,0.001) (-2.48,0.002) (-2.40,0.003) (-2.32,0.005) 
(-2.24,0.008) (-2.16,0.012) (-2.08,0.019) (-2.00,0.029) (-1.92,0.041) (-1.84,0.059) 
(-1.76,0.080) (-1.68,0.106) (-1.60,0.137) (-1.52,0.173) (-1.44,0.211) (-1.36,0.250) 
(-1.28,0.289) (-1.20,0.325) (-1.12,0.356) (-1.04,0.381) (-0.96,0.397) (-0.88,0.403) 
(-0.80,0.399) (-0.72,0.386) (-0.64,0.365) (-0.56,0.337) (-0.48,0.305) (-0.40,0.271) 
(-0.32,0.239) (-0.24,0.211) (-0.16,0.189) (-0.08,0.175) (0.00,0.170) (0.08,0.175) (0.16,0.189) 
(0.24,0.211) (0.32,0.239) (0.40,0.271) (0.48,0.305) (0.56,0.337) (0.64,0.365) (0.72,0.386) 
(0.80,0.399) (0.88,0.403) (0.96,0.397) (1.04,0.381) (1.12,0.356) (1.20,0.325) (1.28,0.289) 
(1.36,0.250) (1.44,0.211) (1.52,0.173) (1.60,0.137) (1.68,0.106) (1.76,0.080) (1.84,0.059) 
(1.92,0.041) (2.00,0.029) (2.08,0.019) (2.16,0.012) (2.24,0.008) (2.32,0.005) (2.40,0.003) 
(2.48,0.002) (2.56,0.001) (2.64,0.000) (2.72,0.000) (2.80,0.000) (2.88,0.000) (2.96,0.000) 
(3.04,0.000) (3.12,0.000) (3.20,0.000) };
\addplot[lancol!85!black,line width=1.2pt] coordinates {
(-3.20,0.002) (-3.12,0.003) (-3.04,0.004) (-2.96,0.005) (-2.88,0.006) (-2.80,0.008) 
(-2.72,0.010) (-2.64,0.012) (-2.56,0.015) (-2.48,0.018) (-2.40,0.022) (-2.32,0.027) 
(-2.24,0.032) (-2.16,0.039) (-2.08,0.046) (-2.00,0.054) (-1.92,0.064) (-1.84,0.074) 
(-1.76,0.085) (-1.68,0.098) (-1.60,0.112) (-1.52,0.127) (-1.44,0.143) (-1.36,0.159) 
(-1.28,0.177) (-1.20,0.195) (-1.12,0.214) (-1.04,0.233) (-0.96,0.252) (-0.88,0.271) 
(-0.80,0.290) (-0.72,0.308) (-0.64,0.325) (-0.56,0.340) (-0.48,0.355) (-0.40,0.367) 
(-0.32,0.378) (-0.24,0.386) (-0.16,0.392) (-0.08,0.396) (0.00,0.397) (0.08,0.396) (0.16,0.392) 
(0.24,0.386) (0.32,0.378) (0.40,0.367) (0.48,0.355) (0.56,0.340) (0.64,0.325) (0.72,0.308) 
(0.80,0.290) (0.88,0.271) (0.96,0.252) (1.04,0.233) (1.12,0.214) (1.20,0.195) (1.28,0.177) 
(1.36,0.159) (1.44,0.143) (1.52,0.127) (1.60,0.112) (1.68,0.098) (1.76,0.085) (1.84,0.074) 
(1.92,0.064) (2.00,0.054) (2.08,0.046) (2.16,0.039) (2.24,0.032) (2.32,0.027) (2.40,0.022) 
(2.48,0.018) (2.56,0.015) (2.64,0.012) (2.72,0.010) (2.80,0.008) (2.88,0.006) (2.96,0.005) 
(3.04,0.004) (3.12,0.003) (3.20,0.002) };
\addplot[black,dashed,domain=-3.2:3.2,samples=60] {0.3989*exp(-x^2/2)};
\end{axis}
\end{scope}
\begin{scope}[yshift=-6.1cm,xshift=4.3cm]
\begin{axis}[mechaxis]
\addplot[draw=gray!60,fill=gray!18] coordinates {(-3.2,0) (-1.427,0) (-1.427,0.539) (-0.5,0.539)
(-0.5,0) (0.5,0) (0.5,0.539) (1.427,0.539) (1.427,0) (3.2,0)} \closedcycle;
\addplot[bolcol!60,line width=1pt] coordinates {
(-3.200,0.000) (-3.073,0.000) (-2.947,0.000) (-2.820,0.001) (-2.693,0.001) (-2.567,0.001) 
(-2.440,0.002) (-2.314,0.003) (-2.187,0.003) (-2.060,0.005) (-1.934,0.006) (-1.807,0.007) 
(-1.680,0.009) (-1.554,0.011) (-1.427,0.014) (-1.427,0.502) (-1.295,0.504) (-1.162,0.507) 
(-1.030,0.510) (-0.897,0.513) (-0.765,0.516) (-0.632,0.519) (-0.500,0.522) (-0.500,0.034) 
(-0.375,0.035) (-0.250,0.037) (-0.125,0.038) (0.000,0.038) (0.125,0.038) (0.250,0.037) 
(0.375,0.035) (0.500,0.034) (0.500,0.522) (0.632,0.519) (0.765,0.516) (0.897,0.513) 
(1.030,0.510) (1.162,0.507) (1.295,0.504) (1.427,0.502) (1.427,0.014) (1.554,0.011) 
(1.680,0.009) (1.807,0.007) (1.934,0.006) (2.060,0.005) (2.187,0.003) (2.314,0.003) 
(2.440,0.002) (2.567,0.001) (2.693,0.001) (2.820,0.001) (2.947,0.000) (3.073,0.000) 
(3.200,0.000) };
\addplot[bolcol!80!black,line width=1.2pt] coordinates {
(-3.200,0.002) (-3.073,0.002) (-2.947,0.003) (-2.820,0.005) (-2.693,0.007) (-2.567,0.009) 
(-2.440,0.013) (-2.314,0.017) (-2.187,0.023) (-2.060,0.030) (-1.934,0.039) (-1.807,0.049) 
(-1.680,0.061) (-1.554,0.075) (-1.427,0.091) (-1.427,0.290) (-1.295,0.307) (-1.162,0.327) 
(-1.030,0.347) (-0.897,0.367) (-0.765,0.387) (-0.632,0.405) (-0.500,0.421) (-0.500,0.223) 
(-0.375,0.235) (-0.250,0.244) (-0.125,0.250) (0.000,0.252) (0.125,0.250) (0.250,0.244) 
(0.375,0.235) (0.500,0.223) (0.500,0.421) (0.632,0.405) (0.765,0.387) (0.897,0.367) 
(1.030,0.347) (1.162,0.327) (1.295,0.307) (1.427,0.290) (1.427,0.091) (1.554,0.075) 
(1.680,0.061) (1.807,0.049) (1.934,0.039) (2.060,0.030) (2.187,0.023) (2.314,0.017) 
(2.440,0.013) (2.567,0.009) (2.693,0.007) (2.820,0.005) (2.947,0.003) (3.073,0.002) 
(3.200,0.002) };
\addplot[black,dashed,domain=-3.2:3.2,samples=60] {0.3989*exp(-x^2/2)};
\end{axis}
\end{scope}
\begin{scope}[yshift=-7.35cm,xshift=-2.0cm,font=\small]
\draw[draw=gray!60,fill=gray!18] (0,-0.1) rectangle (0.5,0.12);
\node[right] at (0.5,0) {data, $s=0$};
\draw[lancol!55,line width=1pt] (2.9,0.05)--(3.4,0.05);
\draw[bolcol!60,line width=1pt] (2.9,-0.05)--(3.4,-0.05);
\node[right] at (3.4,0) {$s=0.1$};
\draw[lancol!85!black,line width=1.2pt] (5.3,0.05)--(5.8,0.05);
\draw[bolcol!80!black,line width=1.2pt] (5.3,-0.05)--(5.8,-0.05);
\node[right] at (5.8,0) {$s=1$};
\draw[black,dashed] (7.5,0)--(8.0,0);
\node[right] at (8.0,0) {Maxwellian};
\end{scope}
\end{tikzpicture}
\caption{Two ways to a Maxwellian. Top: the label $z$ of one molecule in a leaf (two-dimensional
sketch). For the Landau equation $z$ moves continuously, by the accumulation of many small
deflections. With cut-off $z$ does not move until a collision with a molecule $z_*$ sends it to
a point $z'$ of the sphere with the diameter $[z,z_*]$. Bottom: the density of a leaf at the clocks
$s=0$, $0.1$, $1$ in one-dimensional linear models, a Fokker--Planck equation (left) and
$\partial_sg=M-g$ (right),
whose clocks are not comparable. On the left the curve for $s=1$ almost coincides with the
Maxwellian. The diffusion smooths the data at once. With cut-off the part of the
data which has not collided keeps its jumps, and only its mass decays.}\label{fig:mech}
\end{figure}
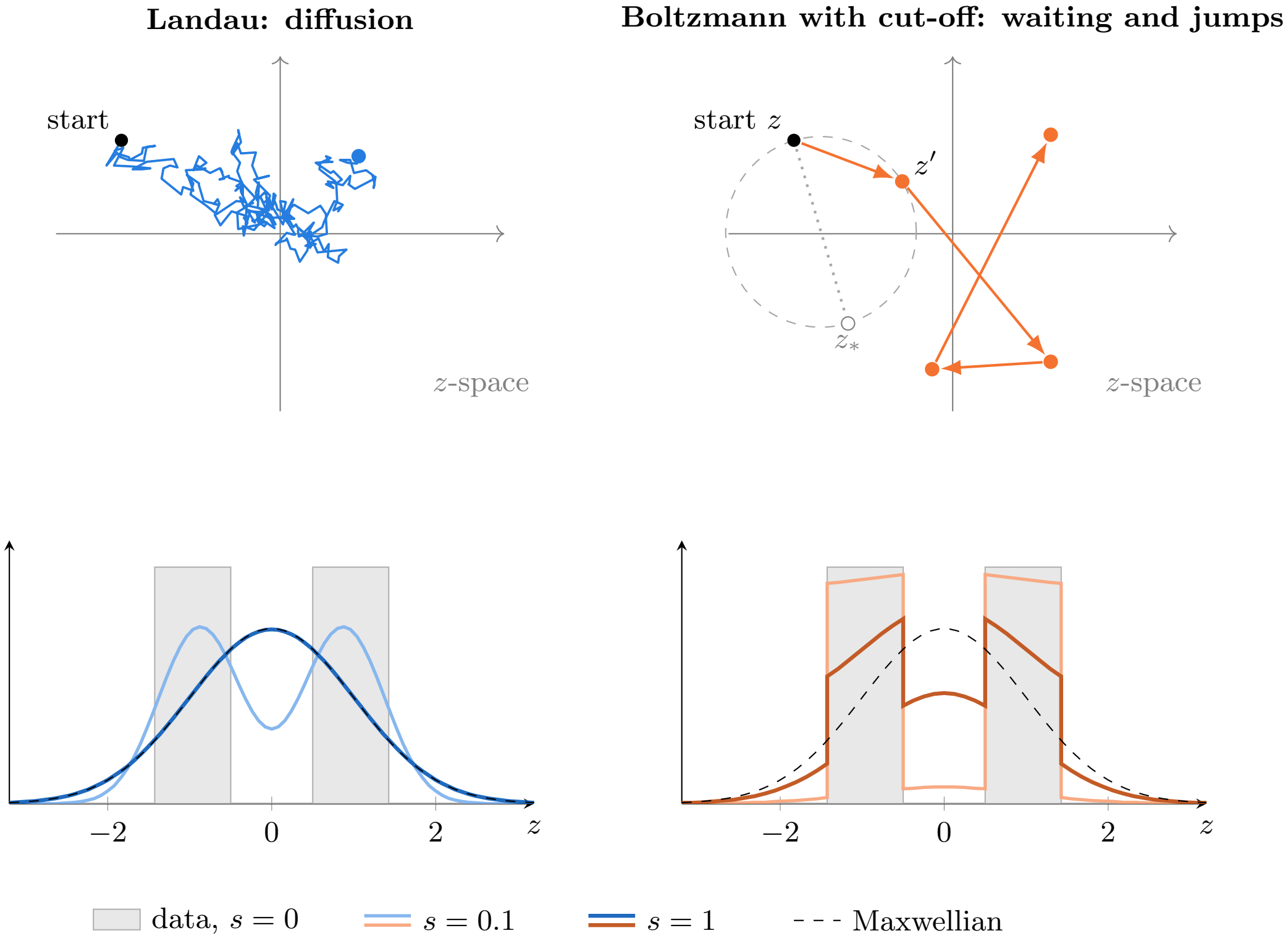

For the Landau equation with $-3\le\gamma\le-2$ leafwise thermalization was proved in \cite{Li26}.
By
homogeneity the clock is the same for both equations. The way in which a leaf approaches its
Maxwellian is different, and so are the proofs. Figure~\ref{fig:mech} illustrates this.

The Landau operator is a diffusion in $z$ with a drift. Every molecule is deflected all the time by
small amounts, and a leaf becomes smooth in $z$ as soon as its clock has started. In \cite{Li26} the
data are smooth from the beginning, and the diffusion is used mainly through the dissipation, which
controls a derivative in $z$.

With cut-off the label $z$ of a molecule is constant for a random time. Then
a collision with a molecule $z_*$ changes it at once to a point $z'$ of the sphere with the diameter
$[z,z_*]$, which in general is not close to $z$. Consequently a leaf consists of two parts. If we
neglect the transport in $\xi$, then
\begin{equation}\label{eq:twoparts}
F(z)=e^{-n(z)}F_0(z)+(\text{density of the molecules which have collided}),
\end{equation}
where $n(z)$ is the integral in time of the collision frequency at the label $z$. So $e^{-n(z)}$ is
the probability that a molecule with the label $z$ has not collided. The formula has three
consequences, which determine the structure of the present paper.

\begin{itemize}
\item[(1)] \emph{There is no smoothing.} The first part of \eqref{eq:twoparts} has all
irregularities of the data in $z$. They are damped, but they are not smoothed. In the estimates near
the Maxwellians we therefore use no derivative in $z$, and the dissipation comes from the loss term
alone. It is a zero-order term, and its competitor, the gain term, has to be controlled by its
compactness and by weights. Derivatives in $z$ are used only for the homogeneous equation and for
homogeneous dilatations with large data, and there the data are smooth.
\item[(2)] \emph{Molecules with large $|z|$ are the last ones to collide.} For large $|z|$ we have
$n(z)\simeq s\,|z|^\gamma$. If the data decay like $e^{-q|z|^2}$, the first part of
\eqref{eq:twoparts} has the size $\exp(-q|z|^2-cs|z|^{\gamma})$, which is maximal for
$|z|\simeq s^{1/(2+|\gamma|)}$. This leads to the rate $e^{-c's^{\beta_\gamma}}$ with
$\beta_\gamma=2/(2+|\gamma|)$, and we show that the exponent $\beta_\gamma$ is attained if the data
have heavier tails than the Maxwellian. The transport in $\xi$, which we have neglected here, adds a
second term to the rate (Theorem~\ref{thm:informal}(iii)).
\item[(3)] \emph{The threshold is sharp.} For $\gamma>-2$ the number $n(z)$ is bounded in time, and
it is of the order $\varepsilon$ for data of the size $\varepsilon$. So for small data most of the
molecules never collide. If the initial profile of a leaf is not a multiple of a Maxwellian and
$\varepsilon$ is small, then the limit of the leaf is not one either.
\end{itemize}

\subsection{Main results}\label{ssec:mainresults}

We describe the results without technical details. The precise statements are in
Section~\ref{sec:set}. Let $M_{u,\theta}(z)=(2\pi\theta)^{-3/2}e^{-|z-u|^2/(2\theta)}$,
and $M_p=M_{u,\theta}$ for $p=(u,\theta)$.

\emph{The homogeneous equation with large data.} We first leave out the transport between the
leaves. Let $0\le G_0\in C^2(\R^3)$ have mass $1$, mean $0$ and temperature $1$, and let $G_0$ and
its first
two derivatives be bounded by $Ke^{-q|v|^2}$, $q>0$. We put $M=M_{0,1}$. For every
$-3<\gamma\le-2$ and every bounded nonnegative angular kernel of positive integral,
Theorem~\ref{h:thm:fixed} gives a solution $G\in C^1([0,\infty);L^1)$ of
$\partial_sG=Q(G,G)$ with these data, which conserves mass, momentum and energy and satisfies
\[
 \big\|e^{\lambda|v|^2}(G(s)-M)\big\|_{L^1\cap L^3}
 \le C e^{-cs^{\beta_\gamma}},\qquad \beta_\gamma=\frac2{2+|\gamma|}.
\]
The same bound holds for the relative Fisher information with a Gaussian weight and for
$\partial_sG$ in weighted $L^1$. The constants $\lambda,c,C>0$ can be chosen independently of
$\gamma$ and we need no a priori bound on the maximum of $G$.

For data with sufficiently fast decay at large velocities, Villani \cite[Guess~24.1]{Vil25}
predicts the rate $e^{-cs^\alpha}$ with $\alpha=2/(2+(\gamma+\nu)_-)$, where $\nu$ is the
exponent of the angular singularity and $x_-=\max\{-x,0\}$. In the notation of
\cite[(4.13) and the convention following it]{Vil25} the cut-off case corresponds to $\nu=0^-$.
Putting $\nu=0$ in the formula for $\alpha$ gives precisely the power $\beta_\gamma$ of
Theorem~\ref{h:thm:fixed} throughout $-3<\gamma\le-2$. For certain near-equilibrium data
with Gaussian decay, Villani attributes this rate to Strain and Guo \cite{SG08}.
The contribution of the molecules which have not collided in \eqref{eq:twoparts}
explains why this power cannot be increased. A mixture of two Maxwellians of different
temperatures already gives the lower bound (Subsection~\ref{sec:dillarge}).

\emph{The expanding gas.} We return to \eqref{eq:Boltz} and consider data
\[
f_0(x,v)=\varepsilon\,m(v)\,G_0(x,v) ,
\]
where $m$ is comparable to $\br v^{-P}$, $P>1$, and $\log m$ and $G_0$ have a finite number of
derivatives in $v$, which are bounded, in the case of $G_0$ in a weight $\br x^4e^{q|x|^2}$ with an
arbitrary $q>0$. We say that the profiles are \emph{close to Maxwellians} if
$G_0(\cdot,v)=M_{p_0(v)}+g_0(\cdot,v)$, where $g_0$ is small in this weight together with its
derivatives except those of the highest order. The temperatures of the
profiles are bounded from above and from below, and we assume nothing on the quotient of their
supremum and infimum. Let $\Theta(t)=\int_0^t\min\{1,\tau^{|\gamma|-3}\}
\rd\tau$, which is $1+\tau(t)$ for $t\ge1$, with $\tau(t)$ from \eqref{eq:tau}. For large $t$ it is
of the order $t^{|\gamma|-2}$ if $\gamma<-2$, and $\log t$ if $\gamma=-2$.

\begin{theo}[Informal version of Theorems~\ref{thm:t0}, \ref{thm:threshold}, \ref{thm:relax2},
\ref{thm:profile}, \ref{thm:L1rate}, \ref{thm:front}, \ref{thm:lower}, \ref{thm:basin},
\ref{h:thm:B2}, \ref{h:thm:fixed}, \ref{h:thm:single} and of Corollary~\ref{cor:basin}]
\label{thm:informal}
Let $b$ be bounded and not identically zero, and let $\varepsilon$ be small, depending on the bounds
of the data. In (i) and (iii)--(v) let $g_0$ be small, also depending on these bounds.
\begin{enumerate}[label=(\roman*)]
\item Let $-3<\gamma\le-2$ and let the profiles be close to Maxwellians. There is a global mild
solution, and for every $\xi$ the leaf $F(\xi,\cdot)$ converges in $L^1$ to a positive multiple
$\varrho_\infty(\xi)M_{p_\infty(\xi)}$ of a Maxwellian. If $P>3$, then
\[
\mathcal R(t):=\big\|f(t,x,v)-\varrho_\infty(v)M_{p_\infty(v)}(x-tv)\big\|_{L^1_{x,v}}\to0\qquad
(t\to\infty).
\]
\item The condition $\gamma\le-2$ is sharp. If $-2<\gamma\le0$ and $P>3$, the leaf $\xi$ converges
to a limit which is not a multiple of a Maxwellian, if its initial profile is not one and
$\varepsilon$ is small, depending on this profile.
\item In (i), let $\beta_\gamma=\frac2{2+|\gamma|}$, let $s$ be the clock of the leaf $\xi$, and
let $t_*$ be the time at which the clock is equal to $s/2$. For large $t$ the distance of the
normalized leaf to its Maxwellian in a weighted $L^2_z$ norm is at most
\[
C\bar\eta\,e^{-cs^{\beta_\gamma}}+\frac C{\varrho_0(\xi)\,t_*^{|\gamma|-1}} ,
\]
where $\varrho_0(\xi)$ is the mass of the leaf and $\bar\eta$ is small. The exponent
$\beta_\gamma$ is optimal for data with heavier Gaussian tails than the Maxwellian. For
$\gamma<-2$ the second term is optimal in general, and
the leaf, multiplied by $t^{|\gamma|-1}$ after the
subtraction of its Maxwellian, converges to an explicit profile, the first correction in the
Chapman--Enskog expansion.
\item In (i) with $P>3$ we have
\[
\mathcal R(t)\le C\varepsilon\,\big(1+\varepsilon\Theta(t)\big)^{-\frac{P-3}P} ,
\]
and there is a lower bound of the same form, if the initial profiles for large $|v|$ keep a fixed
distance from the multiples of Maxwellians and $\varepsilon$ is small, depending also on this
distance.
\item If moreover the profiles have a limit $G_*$ as $|v|\to\infty$ and $|v|^Pm(v)\to c_0>0$, there
is a thermalization front at $|\xi|\sim(\varepsilon\Theta(t))^{1/P}$. Across the front the leaf
$\xi$ is asymptotically $\varepsilon m(\xi)G(s)$, where $G$ is the solution of the homogeneous
Boltzmann equation with $G(0)=G_*$, at the clock $s=c_0\varepsilon|\xi|^{-P}\Theta(t)$. The
quotient of the two sides in (iv), without the constant $C$, has a limit, which is an explicit
functional of $G$ and $c_0$ and is positive if and only if $G_*$ is not a multiple of a Maxwellian.
\item Let $-3<\gamma\le-2$, and let $m$ and the profiles $G_0(\cdot,v)$ be smooth in $v$, with
masses of the profiles bounded from below. The profiles need not be close to Maxwellians. Suppose
that the solutions $G_v(s)$ of the homogeneous Boltzmann equation with the initial values
$G_0(\cdot,v)$ are bounded in a
Gaussian weight for all $s\ge0$, uniformly in $v$. If they converge to Maxwellians, uniformly in
$v$, then for $\varepsilon$ small, depending also on these solutions, all leaves converge to
Maxwellians. Conversely, the
thermalization of the leaves in the limit $\varepsilon\to0$, uniformly in their clocks, implies
this convergence.
\item Let the profiles in (vi) also be smooth in $x$, with Gaussian bounds through order two.
For $-3<\gamma\le-2$ there are global conservative homogeneous solutions with these data which
converge to Maxwellians in $L^1$ and $L^3$ with a Gaussian weight, uniformly in $v$. There is
$\gamma_0<-2$, depending on $b$ and the bounds of the profiles, such that for
$\gamma_0<\gamma\le-2$ they are also bounded pointwise in a Gaussian weight. Then all the
assumptions of (vi) hold and for small $\varepsilon$ all leaves converge to Maxwellians.
\item Let $-3<\gamma\le-2$, let $b>0$ almost everywhere, and let the profiles be as in (vi). The
solutions $G_v$ are bounded in a Gaussian weight for all $s\ge0$ and converge to Maxwellians, both
uniformly in $v$, if and only if for every initial value in the weak closure of the set of profiles
the solution exists for all $s\ge0$ and is bounded, uniformly in $s$, in $L^p$ for some
$p>\frac3{3-|\gamma|}$ and in $L^1(e^{q_0|x|^2}\rd x)$ for some $q_0>0$. Here $p$, $q_0$ and the
bounds may depend on the initial value.
\end{enumerate}
\end{theo}

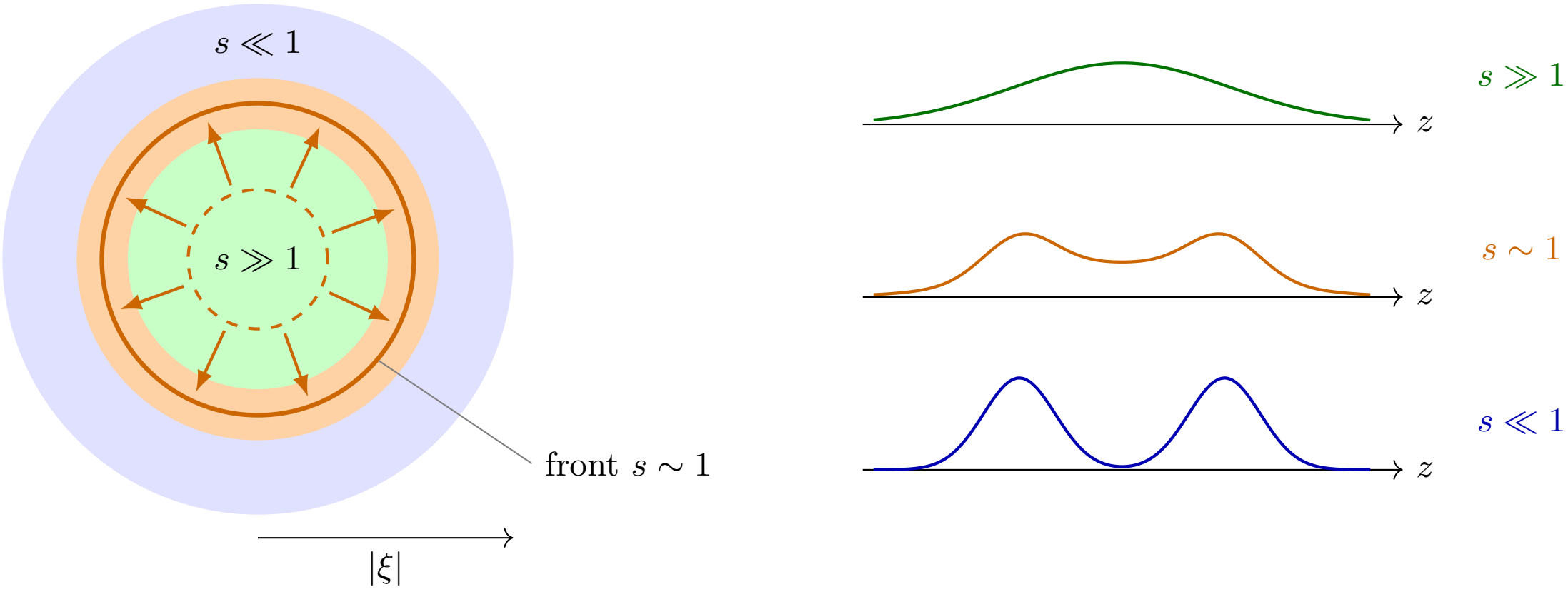
\begin{figure}[ht]
\centering
\begin{tikzpicture}
\begin{scope}[scale=0.86]
\fill[blue!12] (0,0) circle (2.75);
\fill[orange!35] (0,0) circle (1.95);
\fill[green!22] (0,0) circle (1.4);
\draw[very thick,orange!80!black] (0,0) circle (1.68);
\draw[thick,dashed,orange!80!black] (0,0) circle (0.75);
\foreach \a in {20,65,110,155,200,245,290,335}
 \draw[-{Latex[length=2mm]},orange!80!black,thick] (\a:0.85)--(\a:1.58);
\node[font=\small,align=center] at (0,0) {$s\gg1$};
\node[font=\small] at (0,2.33) {$s\ll1$};
\node[font=\small,align=left,anchor=west] (l) at (2.95,-2.2) {front $s\sim1$};
\draw[gray] (l.west)--(-40:1.7);
\draw[->] (0,-3)--(2.75,-3) node[midway,below,font=\small]{$|\xi|$};
\end{scope}
\begin{scope}[xshift=8.0cm,yshift=-0.35cm]
\foreach \k/\w/\lab/\col in {0/0/{$s\gg1$}/green!45!black,1/0.45/{$s\sim1$}/orange!80!black,
 2/1/{$s\ll1$}/blue!70!black}{
\begin{scope}[yshift={1.6cm-1.6*\k cm}]
\draw[->] (-2.4,0)--(2.6,0) node[right,font=\small]{$z$};
\draw[thick,\col,domain=-2.3:2.3,samples=80,smooth] plot
 (\x,{\w*0.85*(exp(-4.5*(\x-0.95)^2)+exp(-4.5*(\x+0.95)^2))+(1-\w)*0.567*exp(-\x*\x/2.0)});
\node[font=\small,\col] at (3.7,0.45) {\lab};
\end{scope}}
\end{scope}
\end{tikzpicture}
\caption{Schematic picture of the thermalization front. Left: the space of the asymptotic velocities
$\xi=x/t$. The front, on which $\varepsilon m(\xi)\Theta(t)$ is of order one, moves outward from an
earlier time (dashed) to a later one. Right: the normalized leaves behind, on and ahead of the
front. For better visibility the profile of the data is drawn far from a Maxwellian.}
\label{fig:front}
\end{figure}

The rate in (iv) is $(1+\varepsilon t^{|\gamma|-2})^{-(P-3)/P}$ for $\gamma<-2$ and
$(1+\varepsilon\log t)^{-(P-3)/P}$ for $\gamma=-2$, up to constants and for large $t$. It is
determined by the leaves whose clock is still of order one, and Figure~\ref{fig:front} shows their
position. The front runs through the gas from the inside to the outside, and at every time the
leaves
with large $|\xi|$ still have the profile of the data. So in
general the thermalization is not uniform in $\xi$.

In (ii) the parameters of the leaves depend on $\xi$. For solutions whose leaves are all equal the
threshold $\gamma=-2$ was found before, for isotropic dilatations and inverse power potentials by
Nikol'skii \cite{Nik63} through an exact reduction to the homogeneous equation, and in general by a
formal analysis \cite{JNV19,JNV20}. For an isotropic
expansion driven by gravity, kernels with cut-off and solutions near a Maxwellian, the convergence
for $-3<\gamma\le-2$ was proved by Lee \cite{Lee16}. For $\gamma<-2$ and
general homogeneous dilatations the existence of a solution which converges to a Maxwellian after
rescaling was stated as a conjecture by James,
Nota and Vel\'azquez \cite[Conjecture~4.5]{JNV19}. In Theorem~\ref{thm:dilat} and
Corollary~\ref{cor:JNV} we prove it for kernels with cut-off and $-3<\gamma<-2$, and also the
corresponding statement for $\gamma=-2$. In Theorem~\ref{h:thm:dil} we construct such solutions
for every homogeneous dilatation and all smooth data with Gaussian decay and zero mean. For data
with nonzero mean we identify the mean of the limiting Maxwellian. The other main results are
the following.

\emph{Data at a large time.} Theorem~\ref{thm:main} treats data posed at a large time $T_0$ on the
leaves. There the leaves have to be close to Maxwellians, but no smallness of the mass is assumed.
The time $T_0$ is large, and the distance to Maxwellians is small, both depending on an upper bound
of the masses of the leaves, and the mass of a leaf may tend to $0$ as $|\xi|\to\infty$. The
parameters of the leaves converge with the rate $1/t$.

\emph{Large $L^\infty$ norm.} In Theorems~\ref{thm:mainA} and \ref{thm:t0A} we assume that the
distance of the leaves to Maxwellians is small in weighted $L^2$, and only bounded by a constant
$A$ in weighted $L^\infty$. So the profile of a leaf may be much larger than its Maxwellian on a
small set. In Theorem~\ref{thm:mainA} the conditions on the $L^2$ norm and on $1/T_0$ depend on
$A$ as a power.

\emph{General profiles.} Theorem~\ref{thm:reduction} describes the leaves for profiles which are
not close to Maxwellians, as long as the clocks are bounded by a fixed number and the solutions
$G_v$ in (vi) are bounded in a Gaussian weight up to this clock. The leaf $\xi$ is then
equal to $\varepsilon m(\xi)G_\xi(s)$ up to an error of relative size $\varepsilon+1/t$, where
$s=\varepsilon m(\xi)\Theta(t)$. Under the assumptions of (vi) the leafwise thermalization for
small data is reduced to the relaxation of the homogeneous equation. By (viii) this is a question on
single solutions, with initial values in the weak closure of the set of profiles, and it is
sufficient to bound them.

The solution constructed in Theorem~\ref{h:thm:fixed} agrees with the maximal bounded solution
as long as the latter exists. For the comparison with the leaves we need both the convergence
in \eqref{h:eq:mainL1} and the pointwise bound \eqref{h:eq:mainG}. For smooth profiles the
first estimate holds for the solutions we construct throughout $-3<\gamma\le-2$. We obtain the
second for $\gamma=-2$ and for $\gamma<-2$ close to $-2$, depending on the data. This is the
restriction on $\gamma$ in Theorem~\ref{h:thm:B2}. The pointwise bound remains open in general.

The exponent $q>0$ of the Gaussian weight of the data may be arbitrarily small. So the leaves
may have tails much heavier than those of their Maxwellians. Also their temperatures may be very
different. In the proof we need a second weight which dominates the inverse square root of the
Maxwellian and is controlled by the collision operator. A common Gaussian weight with these
properties exists only if $\sup\theta<2\inf\theta$. We therefore use a weight which depends on
the leaf, and this changes the decomposition of the solution (Subsection~\ref{sssec:st3}).

\subsection{Strategy of the proof}\label{ssec:strategy}

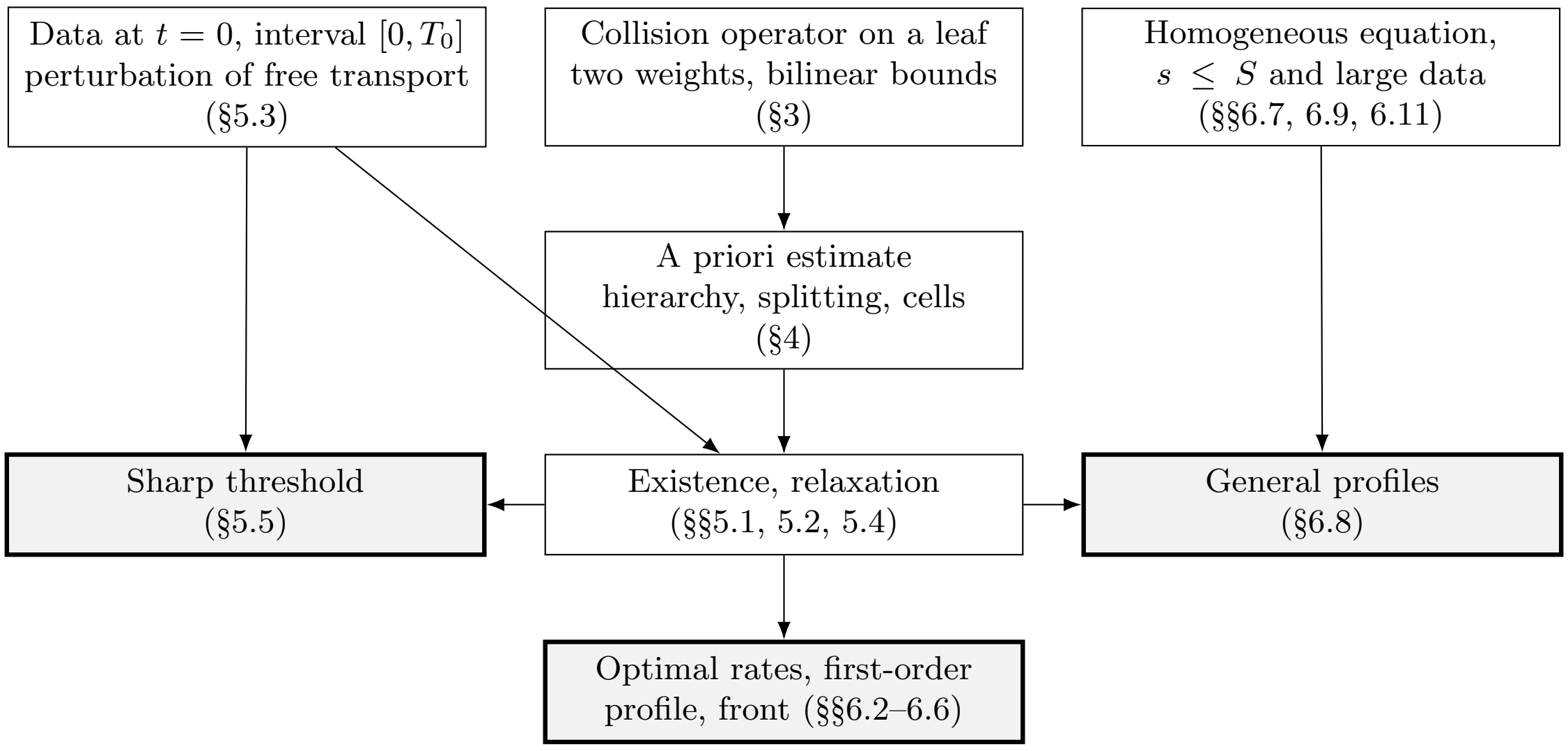
\begin{figure}[ht]
\centering
\begin{tikzpicture}[node distance=0.5cm and 0.55cm,
 box/.style={draw,align=center,font=\small,minimum height=0.95cm,text
width=4.3cm},res/.style={box,line width=1.2pt,fill=gray!10}]
\node[box] (early) {Data at $t=0$, interval $[0,T_0]$\\ perturbation of free transport\\
(\S\ref{sec:t0})};
\node[box,right=of early] (coll) {Collision operator on a leaf\\ two weights, bilinear
bounds\\ (\S\ref{sec:opleaf})};
\node[box,right=of coll] (homog) {Homogeneous equation,\\
$s\le S$ and large data\\ (\S\S\ref{sec:reduction}, \ref{sec:gamma2}, \ref{sec:single})};
\node[box,below=0.8cm of coll] (apriori) {A priori estimate\\ hierarchy, splitting, cells\\
(\S\ref{sec:apr})};
\node[box,below=0.8cm of apriori] (exist) {Existence, relaxation\\ (\S\S\ref{sec:relax},
\ref{sec:exist}, \ref{sec:large})};
\node[res,left=of exist] (thr) {Sharp threshold\\ (\S\ref{sec:threshold})};
\node[res,right=of exist] (basin) {General profiles\\ (\S\ref{sec:basin})};
\node[res,below=0.8cm of exist] (rates) {Optimal rates, first-order\\ profile, front
(\S\S\ref{ssec:relrate}--\ref{ssec:lower})};
\draw[-{Latex}] (coll)--(apriori);
\draw[-{Latex}] (apriori)--(exist);
\draw[-{Latex}] (early)--(thr);
\draw[-{Latex}] (early)--(exist);
\draw[-{Latex}] (exist)--(thr);
\draw[-{Latex}] (exist)--(basin);
\draw[-{Latex}] (homog)--(basin);
\draw[-{Latex}] (exist)--(rates);
\end{tikzpicture}
\caption{The parts of the proof and their connections. The
shaded boxes contain the main results beyond existence and relaxation.}\label{fig:flow}
\end{figure}

Figure~\ref{fig:flow} shows how the parts of the proof depend on each other. We first consider data
at a large time $T_0$, for which the leaves are close to Maxwellians. The data at $t=0$ are reduced
to this case in Subsection~\ref{sssec:st6}, and the general profiles in Subsection~\ref{sssec:st8}.

\subsubsection{Relative variables}\label{sssec:st1}
In the time $\sigma$ the transport $z\cdot\nabla_\xi$ acts on a bounded interval, and the
collision rate $r=t^{|\gamma|-1}\varrho$ is not integrable. So every term with the factor $r$ has
to be absorbed by the dissipation, or its coefficient has to be integrable with respect to
$r\rd\sigma$. We write $F=\varrho(M_p+g)$, where the parameters $p=(u,\theta)$ and $\varrho$ are
the moments of the leaf. The rate depends on $\xi$ and vanishes at infinity. We therefore divide by
$\varrho$ and work with $\varrho^{-1}\partial^\alpha_\xi(\varrho g)$. In these relative variables
no negative power of $\varrho$ occurs, and all estimates are uniform in the clock. The transport
produces powers of $|z|$ without the factor $r$. In the weak weight below they are absorbed by
letting its exponent decrease slowly in $\sigma$, which is possible since the interval has length
$1/T_0$. The strong weight is described in Subsection~\ref{sssec:st3}.

\subsubsection{The weak weight and the splitting}\label{sssec:st2}
In the weight $e^{q|z|^2}$ with small $q$ the linearized operator $L_p$ is not symmetric, and the
coercivity estimate, which holds in $L^2(M_p^{-1})$, is not available. We split
$\varrho^{-1}\partial^\alpha(\varrho g)$ into $h_{\alpha,1}+h_{\alpha,2}$, up to the part of the
Maxwellian with large $|z|$, which is small (Subsection~\ref{sssec:st3}). The first part contains
all data and solves an equation with the operator
\begin{equation}\label{eq:Bintro}
B=-\nu_p+\ind_{\{|z|>R_A\}}K_p ,
\end{equation}
where $L_p=-\nu_p+K_p$. For large $R_A$ this operator is dissipative in $L^2$ and in $L^\infty$
with the weak weight. This uses kernel estimates of Grad's type in the full range $-3<\gamma<0$,
and the part of $K_p$ with small relative velocities is treated by a truncation. The second part
has zero data. Its forcing contains $\ind_{\{|z|\le R_A\}}K_ph_{\alpha,1}$, which has compact
support, and terms with Gaussian decay, which we restrict to a ball $|z|\le L(\sigma)$ (see
below). So it can be estimated in weights which are stronger than
$M_p^{-1/2}$. Such a decomposition goes back to Caflisch \cite{Caf80c}. Duan, Li and Liu
\cite{DLL25} used it, with the same truncation of $K_p$ and with all data in the first part, for
the cut-off equation with $-3<\gamma\le1$ near a global Maxwellian and perturbations with
polynomial tails, and Gualdani, Mischler and Mouhot \cite{GMM17} developed an abstract theory for
operators which are the sum of a regularizing and a dissipative part. The new points here are that
the rate depends on $(\sigma,\xi)$ and is not integrable, that one derivative is lost in the
equations of the parameters, and that the Maxwellian changes from leaf to leaf.

\subsubsection{Coercivity with a weight stronger than the Maxwellian}\label{sssec:st3}
For $h_{\alpha,2}$ we use a weight which is close to $M_p^{-1}$ for $|z|\le cR$ with a small number
$c>0$, and equal to a Gaussian $e^{2\varsigma_A|z|^2/\theta}$ for $|z|\ge4R$, where
$\frac14<\varsigma_A<\frac12$ is a constant and $\theta$ is the temperature of the leaf.
In the first zone the operator is symmetric and coercive, and in the second one the gain is small
relative to the loss. The errors from the transition are of size $e^{-cR^2}$. We let $R$ grow like
$(\log t)^{1/2}$, and then the factor $e^{-cR^2}$ compensates the growth of the rate.

The tail of this weight depends on $\xi$, and the transport $z\cdot\nabla_\xi$ acts on it with a
factor $|z|^3$, which the decrease of an exponent in $\sigma$ does not absorb. We use that $z$ is
constant along the transport. The second part of the solution is kept in a ball
$|z|\le L(\sigma)$, where $L$ increases slowly and $\int L^3\rd\sigma$ is small. The part of its
source outside the ball belongs to the first part, where only the weak weight is used. The gain
terms with $|z|\ge L$ are smaller than the loss term by a factor which tends to $0$ as
$L\to\infty$, and we subtract from the solution only the part of the
Maxwellian with $|z|\le L$, so that no derivative of the parameters is lost.

\subsubsection{The highest order}\label{sssec:st4}
The equation of the parameters contains the divergence of the stress and of the heat flux of $g$.
After $N$ derivatives this divergence contains $N+1$ derivatives of $g$, which we do not control.
We therefore estimate $\partial^\alpha$ of the parameters together with the micro part, in one
unknown $\varphi_\alpha$, whose equation does not contain this term. In the energy of
$\varphi_\alpha$ terms appear which are linear in $r|h_{\alpha,1}|$. The dissipation controls only
the integral of the square of $h_{\alpha,1}$ in the clock, and this is not sufficient. We estimate
these terms by a norm of $h_{\alpha,1}$ of the type $L^1_z(L^2_\xi)$, which is propagated by the
transport between cells, and which is integrable with respect to $r\rd\sigma$
(Subsection~\ref{sec:f1}).

\subsubsection{Large \texorpdfstring{$L^\infty$}{L-infinity} norm}\label{sssec:st5}
The quadratic terms are bounded by a convolution with $|\cdot|^\gamma$. This convolution is small
if the $L^2$ norm is small and the $L^\infty$ norm is bounded, with a loss which we control by
interpolation (Lemma~\ref{lem:interp}). In this way the $L^\infty$ norm enters only through a
product which is small.

\subsubsection{Data at \texorpdfstring{$t=0$}{t=0} and the threshold}\label{sssec:st6}
On $[0,T_0]$ the collisions are a perturbation of free transport, if the amplitude $\varepsilon$ is
small depending on $T_0$. In a norm which is invariant under free transport the collision operator
is bounded with the factor $\min\{1,t^{|\gamma|-3}\}$ (Lemma~\ref{lem:early}). This provides
well-prepared data at the time $T_0$. For $\gamma>-2$ the factor is integrable on $(0,\infty)$, the
solution scatters to a profile which differs from the data by $O(\varepsilon)$ in relative size,
and the leaves keep their distance to the Maxwellians (Proposition~\ref{prop:linscat}).

\subsubsection{Rates and the front}\label{sssec:st7}
In the clock $s$ of a leaf the equation of $g$ is a linear equation in the variable $z$ with a
forcing of size $1/r$, which comes from the
transport. The Duhamel formula and the decay of the linear flow
imply the rate of relaxation and the first-order profile. For the lower bound we use that the
solution is at least the free evolution of the data, damped by the loss term. For
$|z|\sim s^{1/(2+|\gamma|)}$ the damping is comparable to the Gaussian, which leads to
$e^{-Cs^{\beta_\gamma}}$. The $L^1$ distance is an integral over the leaves, and its size is
$\varepsilon m$ integrated over the set of leaves with $s\lesssim1$. Near this set we compare the
leaves with the homogeneous equation, and the change of variables from $\xi$ to $s$ yields the exact
asymptotics.

\subsubsection{General profiles}\label{sssec:st8}
For general profiles we compare the leaf $\xi$ with the solution $G_\xi$ of the homogeneous
equation as long as $s\le S$, where $S$ is a large number.
For small $\varepsilon$ the leaves decouple during this time, since
a clock of order one requires a large time $t$, at which only molecules with almost equal velocities
collide. After the clock $S$ the leaf is close to a Maxwellian. The leaves reach this state at
different times, and there is no time at which the solution is well-prepared. We replace the leaves
whose clock is less than $S$ by Maxwellians. The new function solves \eqref{eq:leaf0} with a source
which is small in $L^1_\sigma$, and the estimates for data with a large $L^\infty$ norm apply to it.
While the clock of a leaf passes from $S$ to $S+1$, the parameters of the new function change by a
small amount, but with a rate which is not bounded. The strong weights depend on these parameters.
In the weights we therefore use, up to the clock $S+1$, the parameters which the leaf has when its
clock is equal to $S+1$.

\subsubsection{The homogeneous equation with large data}\label{sssec:st9}
How can we estimate the rate of relaxation before we have a bound on the maximum of $G$?
We first replace $r^\gamma$, $r=|v-v_*|$, by $(r^2+n^{-2})^{\gamma/2}$. The estimates which
we describe next are independent of $n$.

We follow the approach to convergence to equilibrium by the dissipation of the Fisher
information described by Villani \cite[Section~24.4]{Vil25}, in which this dissipation is
bounded from below by a Landau entropy production. We use the calculation of Imbert,
Silvestre and Villani \cite{ISV26}. At fixed $r$ the two-particle density is even on the sphere
of relative directions.
Its restriction to a great circle has period $\pi$. We use this period and the component of the
angular derivative transverse to the circle to prove an inequality at each scattering angle
(Lemma~\ref{h:lem:sphere}). Its constant $28/3$ is larger than $9$, whereas for the radial factor
$\alpha_n$ we have
$|r\alpha_n'(r)/\alpha_n(r)|^2\le\gamma^2\le9$.
So a fixed part of the dissipation is left for all $-3<\gamma\le-2$.

This part controls the relative Fisher information with a weak polynomial weight. We use the
angular inequality a second time to estimate the error of a stronger weight at small relative
speeds. Estimating gain and loss separately here would give a constant which diverges as
$\gamma\to-3$. We first obtain decay of every polynomial order, then propagate a Gaussian moment
and estimate the relative Fisher information with a Gaussian weight. We split at the same
velocity $s^{1/(2+|\gamma|)}$ as in Subsection~\ref{ssec:jumps}. Inside the ball the factor
$\br v^{\gamma}$ in the dissipation is at least $c s^{\beta_\gamma-1}$ for $s\ge1$. Outside
we gain $e^{-cs^{\beta_\gamma}}$ by using a stronger Gaussian weight. Integration in $s$ gives
the same rate on the whole space. We can now let $n\to\infty$ in the equation. For a homogeneous
dilatation there
is also a linear drift, for which we allow the Gaussian exponent to decrease by a bounded factor.

For the maximum $Y=1+\|G-M\|_{L^\infty}$ the translated Hardy inequality gives, on the interval
of the bounded solution,
\[
\frac{\rd^+Y}{\rd s}\le C e^{-cs^{\beta_\gamma}}Y^{|\gamma|-1}.
\]
This gives a bound for $\gamma=-2$ and for $\gamma$ close to $-2$ depending on the data. For
larger $|\gamma|$ the integral of the coefficient may exceed
$\int_{Y(0)}^\infty y^{1-|\gamma|}\rd y$.

For single solutions with a bound in $L^p$ and of an exponential moment we use the compactness of
the gain term and the entropy.
The uniformity in Theorem~\ref{h:thm:single}(ii) follows from the compactness of the set of
profiles for the weak convergence. The difference of two solutions with weakly close initial
values consists of a small part and of an oscillating part, which is bounded in $L^\infty$ and
small in $L^2$ after a long
time. So the estimates for data with a large $L^\infty$ norm apply here again.

\subsection{Related work}\label{ssec:related}

\emph{Solutions near vacuum.} The global existence for a rare gas in vacuum was proved by Illner
and Shinbrot \cite{IS84}, by the iteration of Kaniel and Shinbrot \cite{KS78}. Further results on
global solutions for small data are in \cite{BT85,Ham85,Tos86,Pol88,Gou97,MP97}, on the stability in
$L^1$ and $L^p$ in \cite{Ha05,HYY08}, and on singularities in \cite{BoDe00}. The inelastic and the
relativistic equation are treated in \cite{Alo09,Gla06}, and equations with forces in
\cite{Guo01,DYZ05,DYZ06}. The stability of vacuum for the relativistic
Vlasov--Maxwell--Boltzmann system was proved in \cite{CaLi26}. For $\gamma>-1$ with cut-off and
small data Toscani \cite{Tos87} proved
that $f(t,x+tv,v)$ converges uniformly, and that the $H$-theorem does not imply the convergence to a
Maxwellian. Bardos, Gamba, Golse and Levermore \cite{BGGL16} studied solutions near global
Maxwellians with small mass, and they showed for $\gamma>-2$ in dimension $3$ that the large time
limit is described by free transport. Alonso and Gamba \cite{AG09} obtained existence and uniqueness
for soft potentials with cut-off and $\gamma>-2$ in dimension $3$, including large data near local
Maxwellians.

Another line of research concerns small data in spaces of low regularity. Ars\'enio \cite{Ars11}
constructed mild solutions for small data in $L^D$ and for kernels with an integrable kinetic part,
using Strichartz estimates for the kinetic transport equation \cite{CP96,Ovc11,BBGL14}. He and
Jiang \cite{HJ17,HJ23} proved scattering for $-1\le\gamma<0$ and data which are small in a weighted
$L^3_{x,v}$ space. The paper \cite{HJ23} also completes the estimate of the loss term in
\cite{HJ17}. The range $0\le\gamma\le1$ is due to He, Jiang, Kuo
and Liang \cite{HJKL24}, and the range $-2<\gamma<-1$, with data small in a norm of Bessel potential
type, to Chou, He, Jiang and Spector \cite{CHJS26}. The authors of \cite{CHJS26} note that their
global argument breaks down at $\gamma=-2$. Chen, Denlinger and Pavlovi\'c \cite{CDP21} proved
global well-posedness and a version of scattering for a constant collision kernel in dimension $2$
by bilinear estimates, and Chen, Shen and Zhang \cite{CSZ23} proved sharp global well-posedness in
dimension $3$ for $-\frac12\le\gamma\le0$ with cut-off. Hu, Liu, Peng and Zhou \cite{HLPZ26a}
treated the range $-2<\gamma\le1$ in Besov spaces, and they describe the range $-3<\gamma\le-2$ as
an open problem. See also \cite{Nie26} for hard spheres in critical spaces, \cite{HLPZ26b} for the
relativistic equation and \cite{PY26} for a BGK model. In the results on the asymptotic behavior
quoted here $\gamma>-2$, and the integral in time of the collision rate is finite. Apart from the
homogeneous dilatation, which we discuss below, we are not aware of a previous result on the
asymptotic behavior near vacuum of the cut-off equation for $-3<\gamma\le-2$.

Without cut-off, Chaturvedi \cite{Cha21} proved the stability of vacuum for $\gamma+2s\in(0,2)$,
where $s\in(0,1)$ is the order of the angular singularity. He and Li \cite{HL23} proved the
stability of traveling Maxwellians and scattering for $-2<\gamma<0$. They call the range
$-3<\gamma\le-2$ the strong collision regime, for the same reason as above, and refer to work in
progress on it. For the Landau equation the stability of vacuum is due to Luk \cite{Luk19} for
$-2<\gamma<0$ and to Chaturvedi \cite{Cha22} for hard potentials, and Chaturvedi and Luk \cite{CL26}
proved the linear stability of traveling Maxwellians for the Coulomb potential $\gamma=-3$.

\emph{Collisionless equations.} The large time behavior of solutions with small data is well
understood for the Vlasov--Poisson system \cite{BD85,HRV11,Smu16,IPWW22,FOPW23}, see also
\cite{FJS17,Big20} for the Vlasov--Nordstr\"om and the Vlasov--Maxwell system. For the
Vlasov--Poisson system it is also described by the asymptotic velocity $\xi=x/t$ and a profile in
$z=x-tv$. There the limit profile is determined by free transport with a correction of the
characteristics by the field. In our case the collisions replace the profile on every leaf by a
Maxwellian.

\emph{Homogeneous dilatation.} As we said in Subsection~\ref{ssec:leaves}, the solutions for which
$F$ does not depend on $\xi$ are homoenergetic solutions with a homogeneous dilatation, and they
solve the homogeneous Boltzmann equation in the time $\int t^{|\gamma|-1}\rd\sigma$.
Homoenergetic solutions were introduced by Truesdell \cite{Tru56} and Galkin \cite{Gal58}. Their
existence was proved by Cercignani \cite{Cer89} for hard spheres and for kernels with cut-off. We
refer to \cite{BCS96,JNV19a,Kep23,DuLi21,NV23} for further results on them, to \cite{MNV25} for the
Rayleigh--Boltzmann equation and to \cite{CGN26} for the Landau equation. James, Nota and
Vel\'azquez \cite{JNV19,JNV20} studied their long time behavior by a formal analysis. For the
homogeneous dilatation they find the critical exponent $\gamma=-2$: solutions converge to a
Maxwellian with changing temperature for $\gamma\le-2$, where for $\gamma<-2$ the existence of such
a solution is stated as a conjecture, and
for $\gamma>-2$ the collisions are frozen and the limit depends on the data. We
prove the conjecture for the kernels of this paper in Subsection~\ref{ssec:dilat}. For isotropic
dilatations the convergence near a Maxwellian was known. Lee \cite[Theorem~1]{Lee16} considered the
Vlasov--Poisson--Boltzmann system in Newtonian cosmology. His solutions are perturbations of
$\pi^{-3/2}e^{-a^2|v-\dot aa^{-1}x|^2}$ which depend on $t$ and $av-\dot ax$ only, where $a(t)$ is
the scale factor. If $a(t)$ grows linearly, he proved for kernels with cut-off that they converge to
the Maxwellian, with the rate $(1+\log(1+t))^{-k}$ for $\gamma=-2$ and $(1+t)^{(2+\gamma)k}$ for
$-3<\gamma<-2$, by the methods of \cite{Guo03,SG06}. For
other deformations and hard potentials Kepka \cite{Kep24} proved the convergence to a Maxwellian for
solutions with a high initial temperature. For small constant deformations with a negative trace,
that is for a compression, for $0<\gamma\le1$ and data close to a Maxwellian, Liu, Wang, Yang and
Zhang \cite[Theorem~1.1]{LiuWYZ25} proved that the solution converges to a Maxwellian after a
rescaling of the velocity.
The threshold $\gamma=-2$ appears already in the work of
Nikol'skii \cite{Nik63}. He considered the isotropic expansion with the velocity
field $x/t$ for gases with the
force $r^{-n}$, $n>2$, for which $\gamma=\frac{n-5}{n-1}$. He observed that a change of the time
variable reduces the equation to the homogeneous one, that the new time is bounded for $n>\frac73$,
and that it is unbounded for $n\le\frac73$, that is for $\gamma\le-2$. He concluded that the
distribution tends to a Maxwellian in the second case. The convergence for the homogeneous equation
is quoted there from the literature and not proved. See also
\cite{Nik65}, which we know only from \cite{JNV19}. Liu, Peng and Zou \cite{LPZ26}
constructed small homoenergetic solutions with a diagonal dilatation for $-2<\gamma\le0$ and proved
their stability under spatially inhomogeneous perturbations. These solutions have infinite mass and
one collision clock. For the simple shear, large data and $-2\le\gamma\le0$ they proved the global
existence of homoenergetic solutions with finite mass and Fisher information
\cite[Theorem~1.2(i)]{LPZ26}. They combine the monotonicity of the Fisher information with
Gronwall's inequality for the shear, and they do not consider the convergence to an equilibrium.
For the Landau equation, large data and homoenergetic solutions Caja-L\'opez, Gualdani and Nota
\cite[Proposition~3.1]{CGN26} estimate the Fisher information in the same way, and for an isotropic
implosion and $\gamma\ge-2$ they prove that the solution approaches a Maxwellian
\cite[Theorem~1.2]{CGN26}. In the proof of Theorem~\ref{h:thm:dil} the Fisher information is also
estimated in this way. For convergence we use in addition the lower bound of the dissipation
and the weighted bounds in Subsection~\ref{sec:gamma2}. The calculation gives a rate for large
data also when the dilatation is anisotropic. In the present paper transport in $\xi$ couples
the leaves. Their clocks depend on $\xi$ and, for finite mass, have no positive lower bound
uniform in $\xi$ at any fixed time.
The rates in Section~\ref{sec:rates} for the scattering in $L^1$ and the lack of uniformity in $\xi$
come from the dependence of the clock on the leaf.

\emph{Expansion into vacuum and fluid equations.} The expansion of a gas into vacuum is a classical
problem of rarefied gas dynamics. For Maxwell molecules and an expansion with cylindrical symmetry
Freeman and Grundy \cite{FG68} constructed, by a formal expansion for a small Knudsen number, a
solution for large times which matches the inviscid expansion, except near the front where the
density vanishes. In our setting the parameters
$(\varrho,u,\theta)$ of the thermalized leaves satisfy, up to the micro fluxes, a system which is
the compressible Euler system in the variables $(\sigma,\xi)$, up to the sign of the velocity. The
time $\sigma$ is bounded, so the parameters converge. Expanding global solutions of the Euler
equations are studied in \cite{Ser97,Gra98,Sid17}. The first-order profile in
Theorem~\ref{thm:profile} is the correction of Navier--Stokes type in the expansions of Hilbert,
Chapman and Enskog \cite{CC70,Caf80c,BGL91,SR09}.

\emph{Leafwise thermalization.} For the Landau equation with $-3\le\gamma\le-2$ leafwise
thermalization near vacuum was proved in \cite{Li26}, for data which are analytic in the velocity
and which need not be close to local Maxwellians. The difference between the two mechanisms is
described in Subsection~\ref{ssec:jumps}. In this paper the data have only a finite number of
derivatives in $\xi$, and none in $z$ except where we use the results on the homogeneous equation
with large data. The comparison
of the leaves with a family of homogeneous flows during a bounded clock, before they enter a
neighborhood of the Maxwellians, is also taken from \cite{Li26}. In
Subsection~\ref{sec:reduction} we prove a version of it for the cut-off equation, which holds from
$t=0$ on with an explicit profile and a relative error of order $\varepsilon$. For the Landau
equation the relaxation of the homogeneous flow is proved for all data considered in \cite{Li26}.
For the cut-off equation we prove the integral convergence for smooth profiles throughout
$-3<\gamma\le-2$. To compare the leaves with the homogeneous flow we also need the pointwise bound
in (B2), which we obtain for $\gamma$ close to $-2$. Under this bound Corollary~\ref{cor:basin}
gives the converse implication.

\emph{Weakly inhomogeneous data.} Arkeryd, Esposito and Pulvirenti \cite{AEP87} considered the
equation on the torus with cut-off and hard potentials for data close to a homogeneous function.
They compare the solution with the homogeneous one up to a large time, at which the latter is
close to a Maxwellian, and then use the stability of the Maxwellian. Guo and Liu \cite{GL17}
treated hard spheres in bounded domains with specular reflection in the same way, for data close
to a radial homogeneous function. The proof of Theorem~\ref{thm:basin} has the same general
structure. The difference is that we have a family of homogeneous solutions with clocks which are
not comparable, so that there is no common time at which all leaves are close to Maxwellians.

\emph{The linearized operator and soft potentials near equilibrium.} For the linearized homogeneous
equation with soft potentials and $-1<\gamma<0$ Caflisch \cite{Caf80a} obtained the decay
$e^{-\lambda t^\beta}$ with the exponent $\beta_\gamma$, and the nonlinear equation near equilibrium
on the torus is treated in \cite{Caf80b}. The coercivity estimate in the range $-3<\gamma<0$ is due
to Guo \cite{Guo03}, see also \cite{Mou06b} for explicit constants. Decay for soft potentials near
Maxwellians is studied in \cite{UA82,SG06,SG08,LY17,LLWW21}, and in the whole space in
\cite{Str12,CG24,LWYZ26}. Ko, Lee and Park \cite{KLP22} constructed solutions on the torus for
$-3<\gamma<0$ with cut-off, whose data are of the form $\mu+\sqrt\mu f_0$ with a global Maxwellian
$\mu$, a large weighted $L^\infty$ norm of $f_0$ and small relative entropy, and proved their
convergence to equilibrium, see also \cite{DHWY17,Li22}. The assumptions in
Subsection~\ref{sec:large} are of the same type, with a small exponent of the Gaussian weight and
smallness in $L^2$. He and Ji \cite{HJ26} proved the nonlinear stability of time-periodic
Maxwellians for the cut-off equation with a harmonic potential.

\emph{The homogeneous equation.} For the homogeneous equation with soft potentials and large data
the convergence to equilibrium is less understood than for hard potentials \cite{TV99,Mou06a}. We
refer to \cite{TV00,DeMo07} for regularized soft potentials and to \cite{AGL25} for very soft
potentials without cut-off. For the homogeneous equation without cut-off and large data,
Villani \cite[Theorem~24.2]{Vil25} proves convergence to the Maxwellian in the Schwartz class
at the rate $O(t^{-\infty})$, that is, faster than every inverse power of $t$. Here
$\gamma\ge-d$, $0<\nu<2$, $-2<\gamma+\nu<0$ and the kernel satisfies the angular lower bound and the
criterion for monotonicity of the Fisher information in that theorem. The normalized data
have moments of every order and belong to $L^m(\R^d)$ for some $m>d/(d+\gamma+\nu)$.
The argument in \cite[Section~24.3]{Vil25} uses the entropy production. In
\cite[Section~24.4]{Vil25} the rate $O(t^{-\infty})$ is also derived from the dissipation of the
Fisher information, if the solution has suitable moment and smoothness bounds.

For a class of non-cut-off kernels given by mixtures of heat kernels on $S^2$,
Liu \cite[Proposition~1.5 and Lemma~7.4]{Liu26Kac} obtains a uniform Gaussian moment
bound and proves that $H(f(t)\mid M)\le C\exp(-ct^{2/(4-\gamma)})$ for $-3<\gamma<0$.
He uses these estimates to prove propagation of chaos uniformly in time for Kac's
particle system.

Carlen, Carvalho and Lu \cite{CCL09} proved that the time average of
the $L^1$ distance to the equilibrium converges to zero, and they obtained an algebraic rate for
$-1\le\gamma<0$ with cut-off. For the smooth data of Theorem~\ref{h:thm:fixed} we estimate
the distance at each time, with a Gaussian weight, for $-3<\gamma\le-2$. The power
$\beta_\gamma$ is the same as in the upper bound $e^{-ct^{2/(2+|\gamma|)}}$ for the relative
entropy proved by Ca\~nizo, Einav and Lods \cite{CEL18} for the linear homogeneous equation
with a Maxwellian background and data with Gaussian decay. For isotropic solutions, and for
kernels which are bounded near zero
relative velocity, lower bounds of the rate in terms of the tails of the data were derived in
\cite[Theorem~5]{CCL09}. The authors bound the solution from below by the data and the loss term.
The proof of Theorem~\ref{thm:lower} uses the same mechanism. We choose the radius differently for
Gaussian tails, which leads to the exponent $\beta_\gamma$, and we treat the transport between
leaves.

For soft potentials with cut-off and large data Cho \cite{Cho15} proved the local existence and
uniqueness of solutions in $L^1\cap\dot H^\alpha$ with a continuation criterion, and the global
existence is left open there. Golding, Henderson and Silvestre \cite{GHS26} proved for the Landau
equation and for the Boltzmann equation with and without cut-off that a polynomial pointwise decay
in $v$ is propagated as long as the norm of $\br v^{3+\gamma}f$ in $L^\infty$ is integrable in time.
This estimate does not bound the latter norm. For $\gamma=-2$ a uniform bound of the Fisher
information, and hence of the norm in $L^3$, follows from \cite{ISV26}. We combine the lifted
calculation of \cite{ISV26} with the angular estimate of Lemma~\ref{h:lem:sphere}.
The lower bound of the dissipation in Proposition~\ref{h:prop:coer}
is of the same type as the lower bound of the entropy production of the Landau equation by
Carrapatoso, Desvillettes and He \cite{CDH17}. The $L^3$ bound in Theorem~\ref{h:thm:fixed}
is below the range of the following sufficient condition. For $\gamma\in(-3,-2)$
and $b>0$ almost everywhere, a bound in $L^p$, $p>\frac3{3-|\gamma|}$, and of an exponential moment
of order two, for every solution with an initial value in the weak closure of the set of profiles,
would imply the thermalization of the leaves for small $\varepsilon$ by Theorems~\ref{thm:basin} and
\ref{h:thm:single}.

\subsection{Structure of the paper}

Section~\ref{sec:set} fixes the setting and the data classes and states the main theorems. In
Section~\ref{sec:opleaf} we derive the equations in relative variables, and we prove the estimates
of the linearized collision operator in weights which are weaker and stronger than the inverse
square root of the Maxwellian, and those of the quadratic terms.
Section~\ref{sec:apr} contains the a priori estimate: the hierarchy of derivatives in $\xi$, the
splitting and the norms, and the estimates of the two parts. In Section~\ref{sec:thm} we prove the
relaxation of the leaves and the existence for data at a large time, treat data at $t=0$ and data
which are large in $L^\infty$, and prove that the threshold $\gamma=-2$ is sharp. We also treat
homogeneous dilatations.
Section~\ref{sec:rates} contains the optimal rates, the first-order profile, the thermalization
front, the lower bounds for the relaxation of a leaf and the results for general profiles.
The proof of convergence for the homogeneous equation with large data is in
Subsection~\ref{sec:gamma2}. It can be read independently of the estimates on the leaves.
In Subsection~\ref{sec:dillarge} we apply it to homogeneous dilatations.

\subsection*{Acknowledgements}
The author is supported by Universit\'e de Toulouse III Paul Sabatier and PRIN 2022 ``Turbulent
effects vs Stability in Equations from Oceanography'' (TESEO), project number 2022HSSYPN.

\subsection*{Use of AI tools}
In preparing this work the author used the AI assistant Claude (Anthropic) to develop and write out
proofs, to check computations, to search for errors in the proofs and for literature, and to edit
the text. OpenAI Codex was also used in revising the results on the homogeneous equation and
homogeneous dilatations, in developing and checking the proofs, and in editing the manuscript.
The author takes full responsibility for the content of the paper.

\section{Setting, data classes and main results}\label{sec:set}

\subsection{The equation and the leaf variables}\label{ssec:setting}

We consider \eqref{eq:Boltz} with $0\le b\le\|b\|_\infty$ and $b$ not identically zero. We assume
$-3<\gamma\le-2$, unless another range is stated. We write $B=|v-v_*|^\gamma b(\cos\theta)$ and
$b_1=\int_{S^2}b(k\cdot\sigma)\rd\sigma\le4\pi\|b\|_\infty$, which does not depend on the
unit vector $k$. That $b$ is not identically zero means $b_1>0$.
The conservation laws are $\int Q(f,f)\psi\rd v=0$ for $\psi\in\{1,v_i,|v|^2\}$.

For $t\ge T_0\ge1$ let $\sigma=-1/t$ and $F(\sigma,\xi,z)=f(t,t\xi,\xi-z/t)$. Then
\begin{equation}\label{eq:leaf}
\partial_\sigma F=z\cdot\nabla_\xi F+\hat\nu(\sigma)\,Q(F,F),\qquad\hat\nu=t^{|\gamma|-1},
\end{equation}
where $Q$ acts in the variable $z$. The clock of a leaf of mass $\varrho$ is
$\int\hat\nu\varrho\rd\sigma$, and $\int_{-1/T_0}^0\hat\nu\rd\sigma=\int_{T_0}^\infty
t^{|\gamma|-3}\rd t=\infty$ since $\gamma\le-2$. We put $\sigma_0=-1/T_0$. (Inside collision
integrals $\sigma$ also denotes the angular variable in $S^2$, and $\theta$ the deviation angle.)

For $p=(u,\theta)\in\R^3\times(0,\infty)$ let $M_p(z)=(2\pi\theta)^{-3/2}e^{-|z-u|^2/(2\theta)}$.
For a function $F\ge0$ of $(\xi,z)$ with $\int F\rd z>0$ and sufficient decay in $z$
we use the \emph{relative variables}
\begin{equation}\label{eq:reldef}
\varrho=\int F\rd z,\quad\ell=\log\varrho,\quad G=F/\varrho,\quad u=\int zG\rd z,\quad
\theta=\tfrac13\int|z-u|^2G\rd z,\quad g=G-M_p,
\end{equation}
so that $g$ has vanishing moments against $1,z,|z|^2$. We write $\bar p=(\ell,u,\theta)$ and
$h_\alpha=\varrho^{-1}\partial^\alpha_\xi(\varrho g)$. We call $p$ the parameters of the leaf and
$g$ its micro part.

\subsection{Data at a large time}\label{ssec:largetime}

\begin{defin}\label{def:wp}
Let $N\ge11$ be an integer, $N_1=\lceil N/2\rceil+1$, let $\theta_\pm$, $U$, $\varrho_+$, $K$,
$\eta$ be positive constants with $\theta_-<\theta_+$, and let $0<q<\frac1{4\theta_+}$. A
function $F_0(\xi,z)>0$ is \emph{well-prepared} with the exponent $q$ if $F_0=\varrho_0G_0$ with
$\int G_0(\xi,z)\rd z=1$ for every $\xi$, and
\begin{itemize}
\item[(W1)] the moments $u_0=\int zG_0\rd z$, $\theta_0=\frac13\int|z-u_0|^2G_0\rd z$ satisfy
$|u_0|\le U$, $\theta_-\le\theta_0\le\theta_+$, and $\varrho_0\le\varrho_+$,
\item[(W2)] $\ell_0=\log\varrho_0$, $u_0$, $\theta_0$ are of class $C^{N}$ with
$|\nabla^k_\xi(\ell_0,u_0,\theta_0)|\le K$ for $1\le k\le N$,
\item[(W3)] with $p_0=(u_0,\theta_0)$, $g_0=G_0-M_{p_0}$ and
$h_{0,\alpha}=\varrho_0^{-1}\partial^\alpha_\xi(\varrho_0g_0)$,
\[
\sup_\xi\|e^{q|z|^2}h_{0,\alpha}\|_{L^2_z}\le\eta\ (|\alpha|\le N-1),\qquad
\sup_{\xi,z}\br z^4e^{q|z|^2}|h_{0,\alpha}|\le\eta\ (|\alpha|\le N_1),
\]
and $\sup_\xi\|e^{q|z|^2}h_{0,\alpha}\|_{L^2_z}\le K$ for $|\alpha|=N$.
\end{itemize}
Here $\partial^\alpha_\xi(\varrho_0g_0)$ is the weak derivative of the function
$\xi\mapsto\varrho_0g_0(\xi,\cdot)$ with values in $L^2_z$, and the suprema are essential suprema.
\end{defin}

The equation \eqref{eq:leaf} is solved for $\sigma\ge\sigma_0$ with $F(\sigma_0)=F_0$.
No smallness of the mass $\int\varrho_0$ is assumed, and $\varrho_0$ may vanish at infinity. The
condition $q<\frac1{4\theta_+}$ is no restriction, since (W3) becomes weaker if $q$ decreases. We
do not assume that the leaves $F_0(\xi,\cdot)$ have the tails of a Maxwellian: $q$ may be
arbitrarily small, and the smallness of $\eta$ depends on $q$. In the original variables the data
are $f(T_0,x,v)=F_0(x/T_0,x-T_0v)$. No derivative in $z$ of the data or of the solution is used.

In the following theorem $\chi_c(\xi)=\exp(-\br{(\xi-\xi_c)/r_0})$ is the weight of a cell $c$
with the center $\xi_c\in\R^3$ and the side
$r_0$, and $|f|_w=\|wf\|_{L^2_z}$. The hypotheses (H1), (H2) in
Subsection~\ref{ssec:norms} are bounds of the parameters $\bar p$ and of their derivatives in $\xi$
of order at most $N$. For fixed $\xi$ the clock of a leaf is
\[
s(\sigma,\xi)=\int_{T_0}^t\tau^{|\gamma|-3}\varrho(-1/\tau,\xi)\rd\tau ,
\]
and $t_*=t_*(\sigma,\xi)\in[T_0,t]$ denotes the time at which it is equal to $s/2$. Let
$\beta_\gamma=2/(2+|\gamma|)$. Mild solutions of \eqref{eq:leaf} are defined in
Subsection~\ref{sec:exist}. They satisfy the equation in the integrated form, and
$\varrho_0^{-1}\br z^4w|F|$ is bounded on every interval $[\sigma_0,\sigma_1]$, $\sigma_1<0$.

\begin{theo}\label{thm:main}
Let $-3<\gamma\le-2$, let $b$ be bounded and not identically zero, and let $N\ge11$. For given
$0<\theta_-<\theta_+$, $U$, $\varrho_+$, $K$ and $0<q<\frac1{4\theta_+}$ there
are $T_*$, $\eta_*>0$, $C_\kappa$ and $C$ such that for $T_0\ge T_*$ and
every well-prepared $F_0$ (Definition~\ref{def:wp}) with these constants and $\eta\le\eta_*$ the
following holds, with $\bar\eta=\eta+1/T_0$.

(i) There is a unique mild solution $F>0$ of \eqref{eq:leaf} on $[-1/T_0,0)$ with
$F(-1/T_0)=F_0$, where the weight is
$w=e^{q(\sigma)|z|^2}$, $q(\sigma)=q-C_\kappa(\sigma+\frac1{T_0})$. The hypotheses (H1), (H2)
hold with constants, among them the side $r_0$ of the cells, which depend
only on the given ones, on $N$, $\gamma$ and $b$. The micro part satisfies, uniformly in $\sigma$
and $c$,
\[
\Big(\int\chi_c^2|h_\alpha|_w^2\rd\xi\Big)^{1/2}\le C\bar\eta\ (|\alpha|\le N-1),\qquad
\sup_{\xi,z}\br z^4w|h_\alpha|\le C\bar\eta\ (|\alpha|\le N_1).
\]

(ii) The parameters converge: there is $\bar p_\infty=(\ell_\infty,u_\infty,\theta_\infty)$ with
$|\nabla^k(\bar p-\bar p_\infty)|\le C/t$ for
$0\le k\le N_1$, uniformly in $\xi$.

(iii) Every leaf thermalizes: for every $\xi$ and $0<q'<q-C_\kappa/T_0$ the bound
\eqref{eq:relax} holds, with constants which depend also on the gap
$q-C_\kappa/T_0-q'$. If $\int\varrho_0<\infty$, the solution $f$ of \eqref{eq:Boltz} on
$[T_0,\infty)$ satisfies, with
$\varrho_\infty=e^{\ell_\infty}$ and $p_\infty=(u_\infty,\theta_\infty)$,
\[
\big\|f(t,x,v)-\varrho_\infty(v)M_{p_\infty(v)}(x-tv)\big\|_{L^1_{x,v}}\to0\qquad(t\to\infty).
\]
There is no smallness condition on the mass, but $T_*$ and $\eta_*$ depend on $\varrho_+$.
\end{theo}

The bound \eqref{eq:relax} is an estimate of the norm of $e^{q'|z|^2}g(\sigma,\xi,\cdot)$ in
$L^2_z$, which is proved in Theorem~\ref{thm:relax} and which implies that this norm tends to $0$ on
every leaf. It has the form of \eqref{eq:relax2} below, with the additional factor
$(1+s)^{|\gamma|\beta_\gamma/2}$ in the last term. Theorem~\ref{thm:relax2} removes this factor.

In (W3) the micro part is small in a weighted $L^\infty$ norm. In the next result we only assume
that this norm is bounded by a constant $A$ of any size, and that the weighted $L^2_z$ norms are
small, depending on $A$.

\begin{defin}\label{def:wpA}
Let $A\ge1$. We say that $F_0$ is \emph{well-prepared in $L^2$ with the bound $A$} if it
satisfies Definition~\ref{def:wp} with (W3) replaced by
\begin{itemize}
\item[(W3$_A$)] $\sup_\xi\|e^{q|z|^2}h_{0,\alpha}\|_{L^2_z}\le\eta$ for $|\alpha|\le N-1$,
$\sup_\xi\|e^{q|z|^2}h_{0,\alpha}\|_{L^2_z}\le K$ for $|\alpha|=N$, and
$\sup_{\xi,z}\br z^4e^{q|z|^2}|h_{0,\alpha}|\le A$ for $|\alpha|\le N_1$.
\end{itemize}
\end{defin}

\begin{remark}\label{rem:classA}
Let $p_1$ be fixed parameters which satisfy (W1) with strict inequalities, let $B_\delta$ be a
ball of radius $\delta\le1$ in $\{|z|\le2\}$, let $A'\ge1$ and
\[
G_0=\frac{M_{p_1}+A'\ind_{B_\delta}}{1+A'|B_\delta|}>0 ,\qquad g_0=G_0-M_{p_0},
\]
where $p_0$ are the parameters of $G_0$. For given $A'$ and $\delta\to0$ we have
$\|e^{q|z|^2}g_0\|_{L^2_z}\le CA'\delta^{3/2}\to0$, while $g_0$ does not
become small in $L^\infty$. If $G_0$ does not depend on $\xi$ and $\varrho_0$ satisfies (W1),
(W2), then (W1), (W2) and (W3$_A$) hold for $\delta$ small, depending on $A'$, with $A=CA'$ and
$\eta=CA'\delta^{3/2}$. So the profile of a leaf may be much larger than its Maxwellian on a
small set.
\end{remark}

Let
\begin{equation}\label{eq:mgam}
m_\gamma=4+\frac{|\gamma|-3/2}{3+\gamma},\qquad\mathsf m=2m_\gamma+1 .
\end{equation}

\begin{theo}\label{thm:mainA}
Let $-3<\gamma\le-2$, let $b$ be bounded and not identically zero, $N\ge11$, and let
$0<\theta_-<\theta_+$, $U$, $\varrho_+$, $K$ and $0<q<\frac1{4\theta_+}$ be given. There are
$c_0,C>0$, which depend only on these constants, $N$, $\gamma$ and $b$, such that for every
$A\ge1$, every $T_0$ and $\eta$ with
\[
\eta+\frac1{T_0}\le c_0A^{-\mathsf m}
\]
and every $F_0$ which is well-prepared in $L^2$ with the bound $A$, the conclusions of
Theorem~\ref{thm:main} hold, where the pointwise bound of $h_\alpha$ in (i) is replaced by
$\sup_{\xi,z}\br z^4w|h_\alpha|\le CA$. In particular every leaf thermalizes, and
\eqref{eq:relax} holds with constants independent of $A$. The constant $C_\kappa$ depends only on
the given constants, $N$, $\gamma$ and $b$, and not on $A$.
\end{theo}

\subsection{\texorpdfstring{Data of small amplitude at $t=0$}{Data of small amplitude at t=0}}
\label{ssec:datat0}

Let $N\ge11$ and
\begin{equation}\label{eq:data0}
f_0(x,v)=\varepsilon\,m(v)\big(M_{p_0(v)}(x)+g_0(x,v)\big)>0,\qquad p_0=(u_0,\theta_0).
\end{equation}
For every velocity $v$ the $x$-profile of the data is close to a Maxwellian. We assume that
$\partial_v^\alpha f_0$, $|\alpha|\le N$, are continuous on $\R^6$, and that there are constants
$P>1$, $c_m,C_m,\theta_\pm,U,K,q>0$ and $\eta_0\in(0,1]$ with $\theta_-<\theta_+$,
$0<q<\frac1{2\theta_+}$ and
\begin{itemize}
\item[(E1)] $c_m\br v^{-P}\le m(v)\le C_m\br v^{-P}$, $|u_0|\le U$,
$\theta_-\le\theta_0\le\theta_+$,
and $|\nabla^k(\log m,u_0,\theta_0)|\le K$ for $1\le k\le N$;
\item[(E2)] $|\partial_v^\alpha(mg_0)|\le\eta_0\,m(v)\br x^{-4}e^{-q|x|^2}$ for
$|\alpha|\le N-1$, and
$|\partial_v^\alpha(mg_0)|\le K\,m(v)\br x^{-4}e^{-q|x|^2}$ for $|\alpha|=N$.
\end{itemize}
No derivative in $x$ is assumed. For $t\ge0$ let
\begin{equation}\label{eq:Theta}
\Theta(t)=\int_0^t\min\{1,\tau^{|\gamma|-3}\}\rd\tau .
\end{equation}
For $t\ge1$ the function $\Theta(t)$ is comparable to $t^{|\gamma|-2}$ if $\gamma<-2$, and to
$1+\log t$ if $\gamma=-2$. In the following theorem the leaves are
well-prepared at a time $T_0$. The bound $\varepsilon_0$ of the amplitude is chosen after $T_0$, so
that the collisions on $[0,T_0]$ are a perturbation of free transport, while the clock on
$[T_0,\infty)$ is infinite for every $\varepsilon\in(0,\varepsilon_0]$.
A mild solution is defined in Subsection~\ref{sec:t0}.

\begin{theo}\label{thm:t0}
Let $-3<\gamma\le-2$, let $b$ be bounded and not identically zero, $N\ge11$. For given constants
$P>1$, $c_m$, $C_m$, $0<\theta_-<\theta_+$, $U$, $K$ and $0<q<\frac1{2\theta_+}$ there are
$\eta_{\rm d}\in(0,1]$ and
$\varepsilon_0>0$ such that for
$0<\varepsilon\le\varepsilon_0$ and every $f_0$ of the form \eqref{eq:data0} with (E1), (E2) and
$\eta_0\le\eta_{\rm d}$ the following holds.

(i) \eqref{eq:Boltz} has a global mild solution $f>0$ on $[0,\infty)$ with $f(0)=f_0$. It is
unique among the mild solutions which satisfy, for every $T$
and some $q'=q'(T)>0$, $|f(t,x,v)|\le C_Tm(v)\br{x-tv}^{-4}e^{-q'|x-tv|^2}$ on $[0,T]$.

(ii) Every leaf thermalizes: for every $\xi$, with $F(\sigma,\xi,z)=f(t,t\xi,\xi-z/t)$, there is
$(\varrho_\infty,p_\infty)(\xi)$ with
$\|F(\sigma,\xi,\cdot)-\varrho_\infty(\xi)M_{p_\infty(\xi)}\|_{L^1_z}\to0$ as $t\to\infty$, and
\eqref{eq:relax} holds for $t\ge T_0$ with some $q'>0$, where
$\varrho_0(\xi)$ is the mass of the leaf at the time $T_0$ and
$\bar\eta=C(\eta_0+1/T_0+\varepsilon\Theta(T_0))$. The number $q'$ and the time
$T_0$ depend only on the given constants, on $N$, $\gamma$ and $b$.

(iii) If $P>3$, then $\|f(t,x,v)-\varrho_\infty(v)M_{p_\infty(v)}(x-tv)\|_{L^1_{x,v}}\to0$.
Moreover $|\varrho_\infty/(\varepsilon m)-1|+|p_\infty-p_0|\le
C(\eta_0+1/T_0+\varepsilon\Theta(T_0))$.
\end{theo}

\begin{remark}\label{rem:t0}
(1) The leaves thermalize for every $\varepsilon\in(0,\varepsilon_0]$, however small, but late:
the clock of the leaf $\xi$ is of order one when
$\varepsilon m(\xi)t^{|\gamma|-2}\sim1$ if $\gamma<-2$, and when $\varepsilon m(\xi)\log t\sim1$
if $\gamma=-2$.

(2) The closeness of the $x$-profiles to Maxwellians in (E2) is not a consequence of small
amplitude. For general small data the leaves reach $T_0$ with
the profile $f_0(\cdot,\xi)$, and the relaxation from such a profile requires a result for the
homogeneous equation in a weighted norm, see Theorem~\ref{thm:basin}.

(3) For amplitudes which are not small the collisions on $[0,T_0]$ are not a perturbation of free
transport, and $T_0$ cannot be taken small. We do not treat this case.
\end{remark}

The following theorem is the analogue of Theorem~\ref{thm:mainA} for data at $t=0$.

\begin{theo}[Data at $t=0$ with a large $L^\infty$ norm]\label{thm:t0A}
Let $f_0$ be of the form \eqref{eq:data0} with (E1), where the constants are as
above and $0<q<\frac1{2\theta_+}$, and let $\partial_v^\alpha f_0$,
$|\alpha|\le N$, be continuous. Let $A\ge1$, and
replace (E2) by
\begin{itemize}
\item[(E2$_A$)] $|\partial^\alpha_v(mg_0)|\le A\,m(v)\br x^{-4}e^{-q|x|^2}$ for $|\alpha|\le N$,
and
$\sup_vm(v)^{-1}\|e^{q|x|^2}\partial_v^\alpha(mg_0)(\cdot,v)\|_{L^2_x}\le\eta_0$ for
$|\alpha|\le N-1$.
\end{itemize}
There are $\eta_{\rm d}>0$ and $\varepsilon_0>0$, which depend only on $A$, on the given
constants, on $N$, $\gamma$ and $b$, such that for $\eta_0\le\eta_{\rm d}$ and
$0<\varepsilon\le\varepsilon_0$ the conclusions
(i)--(iii) of Theorem~\ref{thm:t0} hold, where all constants, $q'$ and $T_0$ may depend on $A$.
\end{theo}

The condition $\gamma\le-2$ is necessary. For an integrable function $G\ge0$ of $x$ let
\begin{equation}\label{eq:dG}
\mathsf d(G)=\inf\big\{\|G-\lambda M_p\|_{L^1}:\ \lambda\ge0,\ p\in\R^3\times(0,\infty)\big\} .
\end{equation}
We have $\mathsf d(G)=0$ only if $G=\lambda M_p$ for some $\lambda$, $p$. Indeed, if
$G\ne0$ and $\lambda_jM_{p_j}\to G$ in $L^1$, then
$\lambda_j\to\int G$, and $p_j$ stays in a compact subset of $\R^3\times(0,\infty)$, since $G$ is
an integrable function which is not $0$.
We use \eqref{eq:data0} and (E1), (E2) also for $\gamma>-2$. In this case the solution is the one
of Proposition~\ref{prop:linscat}.

\begin{theo}[Sharp threshold]\label{thm:threshold}
Let $-3<\gamma\le0$, let $b$ be bounded and not identically zero, $N\ge11$, and let the constants
in (E1), (E2) be given, with $P>3$, $\theta_-<\theta_+$ and $0<q<\frac1{2\theta_+}$, such that the
conditions on $m$ in (E1) hold for at least one function of class $C^N$. We
consider data $f_0=\varepsilon m(M_{p_0}+g_0)$ as in \eqref{eq:data0} with (E1), (E2).

(i) If $\gamma\le-2$, there are $\eta_{\rm d},\varepsilon_0>0$ such that for all these data with
$\eta_0\le\eta_{\rm d}$ and $\varepsilon\le\varepsilon_0$ every leaf converges in $L^1$ to a
positive multiple of a Maxwellian.

(ii) If $\gamma>-2$, then for every $\eta_0\in(0,1]$ there are $m$, $p_0$, $g_0$ with (E1), (E2) and
$\varepsilon'>0$ such that for all $\varepsilon\in(0,\varepsilon']$ the solution is global and no
leaf converges to a multiple of a Maxwellian. The same holds for all $m$, $p_0$, $g_0$ with (E1),
(E2), $\eta_0\le1$ and $\mathsf d_0:=\inf_v\mathsf d(M_{p_0(v)}+g_0(\cdot,v))>0$, where
$\varepsilon'$ depends on the given constants and on $\mathsf d_0$.

So there are thresholds $\eta_{\rm d}$, $\varepsilon_0$ as in (i) if and only if $\gamma\le-2$.
\end{theo}

\subsection{Optimal rates}\label{ssec:resrates}

Let $-3<\gamma\le-2$, and let $F$ be a solution of Theorem~\ref{thm:main}. We decrease $\eta_*$ and
increase $T_*$ if necessary, depending on the same constants. We put
$q_\infty=q-C_\kappa/T_0$ and $\bar\eta=\eta+1/T_0$. The constants in this subsection do not depend
on $\xi$, unless we say so. They depend on the gaps between the exponents.

\begin{theo}\label{thm:relax2}
Let $0<q'<q_\infty$. For every $\xi$ and $\sigma\in[-1/T_0,0)$, with $s$ and $t_*$ as in
Subsection~\ref{ssec:largetime},
\begin{equation}\label{eq:relax2}
\big\|e^{q'|z|^2}g(\sigma,\xi,\cdot)\big\|_{L^2_z}\le C\bar\eta\,e^{-cs^{\beta_\gamma}}
+\frac C{\varrho_0(\xi)\,t_*^{|\gamma|-1}} .
\end{equation}
\end{theo}

Let $L_pf=Q(M_p,f)+Q(f,M_p)$ be the linearized operator. Let $\gamma<-2$ and let
$(\varrho_\infty,p_\infty)$, $p_\infty=(u_\infty,\theta_\infty)$, be the
limits of the parameters. With $y=z-u_\infty(\xi)$ let
\begin{equation}\label{eq:Sinf}
S_\infty(\xi,z)=M_{p_\infty}\Big(\frac1{\theta_\infty}\big(y\otimes y-\tfrac13|y|^2I\big):\nabla
u_\infty+\Big(\frac{|y|^2}{2\theta_\infty}-\frac52\Big)\frac{y\cdot\nabla\theta_\infty}
{\theta_\infty}\Big) .
\end{equation}

\begin{theo}[First-order profile]\label{thm:profile}
Let $-3<\gamma<-2$.

(i) For every $\xi$ there is a unique function $\mathcal A_\infty(\xi,\cdot)$ which belongs to
$L^2(e^{2q'|z|^2}\rd z)$ for every $q'<q_\infty$, has vanishing moments against $1,z,|z|^2$ and
satisfies $L_{p_\infty}\mathcal A_\infty=-S_\infty$. For every $q'<q_\infty$
\begin{equation}\label{eq:profile}
t^{|\gamma|-1}g(\sigma,\xi,\cdot)\to\varrho_\infty(\xi)^{-1}\mathcal A_\infty(\xi,\cdot)
\quad\text{in }L^2(e^{2q'|z|^2}\rd z),\qquad t\to\infty .
\end{equation}

(ii) $\|\varrho^{-1}F-M_p\|_{L^1_z}$ is of the exact order $t^{-(|\gamma|-1)}$ if $\nabla
u_\infty+(\nabla u_\infty)^T-\frac23(\nabla\cdot u_\infty)I$ and $\nabla\theta_\infty$ do not both
vanish at $\xi$. If both vanish, it is $o(t^{-(|\gamma|-1)})$.

(iii) If $(u_\infty,\theta_\infty)$ is not constant, the first case in (ii) holds on a nonempty
open set of $\xi$.
\end{theo}

For the rate of the scattering we return to the data at $t=0$. In the proof of
Theorem~\ref{thm:t0} we apply Theorem~\ref{thm:main} at the time $T_0$. We take there the constants
$T_*$, $\eta_*$ changed as at the beginning of this subsection, so that the previous results hold
for $t\ge T_0$. Let $f$ be a solution of Theorem~\ref{thm:t0} with $P>3$, and let
\begin{equation}\label{eq:Rt}
\mathcal R(t)=\big\|f(t,x,v)-\varrho_\infty(v)M_{p_\infty(v)}(x-tv)\big\|_{L^1_{x,v}} .
\end{equation}

\begin{theo}[Optimal rate in $L^1$]\label{thm:L1rate}
Let $P>3$, and let $T_0$ be the time fixed in Theorem~\ref{thm:t0}. The constants below depend on
the constants in this theorem and not on $\varepsilon$.

(i) For all $t\ge0$
\begin{equation}\label{eq:L1up}
\mathcal R(t)\le C\varepsilon\,\big(1+\varepsilon\Theta(t)\big)^{-\frac{P-3}P} .
\end{equation}

(ii) Suppose that there are $d_1>0$, $R_1\ge0$ with $\mathsf d(M_{p_0(v)}+g_0(\cdot,v))\ge d_1$ for
$|v|\ge R_1$. There are $c>0$, $\varepsilon_2\in(0,\varepsilon_0]$ and $t_1\ge T_0$, which depend
also on $d_1$ and $R_1$, such that for $\varepsilon\le\varepsilon_2$
\[
\mathcal R(t)\ge c\,\varepsilon\big(1+\varepsilon\Theta(t)\big)^{-\frac{P-3}P}\quad(t\ge0),\qquad
\sup_\xi\big\|\varrho^{-1}F(\sigma,\xi,\cdot)-M_{p(\sigma,\xi)}\big\|_{L^1_z}\ge c
\quad(t\ge t_1).
\]
So the rate in \eqref{eq:L1up} is optimal, and in general the thermalization is not uniform in
$\xi$.
\end{theo}

By (E2) the hypothesis in (ii) can hold only if $d_1\le C\eta_0$. It is compatible with
$\eta_0\le\eta_{\rm d}$: the data in the proof of Theorem~\ref{thm:threshold} satisfy it with
$R_1=0$ and some $d_1>0$ for every $\eta_0>0$.

The leaves with $\varepsilon m(\xi)\Theta(t)\ll1$ still have the profile of the data at the time
$t$, and the leaves with $\varepsilon m(\xi)\Theta(t)\gg1$ are close to Maxwellians. We determine
the profile in the transition region $|\xi|\sim(\varepsilon\Theta(t))^{1/P}$, and from it the exact
asymptotics of $\mathcal R(t)$, under the following assumption.
\begin{itemize}
\item[(E3)] As $|v|\to\infty$ we have $|v|^Pm(v)\to c_0>0$,
$p_0(v)\to p_*=(u_*,\theta_*)$, and $g_0(\cdot,v)$ converges locally uniformly to a function $g_*$.
\end{itemize}
Let $G_*=M_{p_*}+g_*$, and let $\varrho_*$, $\hat p$ be the mass and the mean velocity and
temperature of $G_*$, so that $\varrho_*M_{\hat p}$ is the Maxwellian with the moments of $G_*$. By
(E2), $|g_*|\le\eta_0\br x^{-4}e^{-q|x|^2}$, so $\varrho_*\ge1-C\eta_0>0$, where we decrease
$\eta_{\rm d}$ if necessary, and $\hat p\in\R^3\times(0,\infty)$ since $G_*\ge0$ is a function.
We consider the homogeneous equation
\begin{equation}\label{eq:homG}
\partial_sG=Q(G,G),\qquad G(0)=G_* .
\end{equation}

\begin{theo}[Thermalization front]\label{thm:front}
Let $f$ be a solution as in Theorem~\ref{thm:L1rate}(i), let (E3) hold, and let
$0<\varepsilon\le\varepsilon_0$ be fixed.

(i) \eqref{eq:homG} has a unique solution $G\in C^1([0,\infty);X)$ with $\sup_s\|G(s)\|_X<\infty$,
where $X$ is the space of continuous functions with the norm
$\|\psi\|_X=\sup_x\br x^4e^{2\bar q|x|^2}|\psi(x)|$ for some $\bar q>0$. For every $S>0$
\begin{equation}\label{eq:front}
\lim_{\rho\to\infty}\ \sup\Big\{\Big\|\frac{F(\sigma,\xi,\cdot)}{\varepsilon m(\xi)}-
G\big(\varepsilon m(\xi)\Theta(t)\big)\Big\|_{L^1_z}:\ |\xi|\ge\rho,\ t\ge T_0,\
\varepsilon m(\xi)\Theta(t)\le S\Big\}=0 .
\end{equation}

(ii) Let $\Phi_*(s)=\|G(s)-\varrho_*M_{\hat p}\|_{L^1}$. Then
$\Phi_*(s)\le Ce^{-cs^{\beta_\gamma}}$, and
\begin{equation}\label{eq:frontlim}
\lim_{t\to\infty}\varepsilon^{-1}\big(\varepsilon\Theta(t)\big)^{\frac{P-3}P}\mathcal R(t)
=\Lambda_*,\qquad
\Lambda_*=\frac{4\pi}P\,c_0^{3/P}\int_0^\infty s^{-3/P}\Phi_*(s)\rd s<\infty .
\end{equation}
The number $\Lambda_*$ does not depend on $\varepsilon$. It is positive if and only if $G_*$ is not
a multiple of a Maxwellian.
\end{theo}

The first term in \eqref{eq:relax2} describes the relaxation of the data. We show that its exponent
$\beta_\gamma=\frac2{2+|\gamma|}$ is optimal if the tail of the data is heavier than that of the
Maxwellian of the leaf. For $\gamma=-2$ this term determines the rate. In the
weights $e^{q|z|^2}$ with $q<\frac1{4\theta_+}$ such tails are admissible.

\begin{theo}[Lower bound]\label{thm:lower}
Let $-3<\gamma\le-2$, and let $F$ be a solution as at the beginning of this subsection. Fix $\xi$,
and suppose that there are $q_1>0$, $\epsilon,c_1\in(0,1)$, $R_1\ge1$ and an open cone
$\Gamma\ne\emptyset$ in $\R^3$ with vertex $0$ such that
\begin{equation}\label{eq:heavy}
F_0(\xi',z)\ge c_1\varrho_0(\xi')e^{-q_1|z|^2}\quad(\xi'\in\R^3,\ z\in\Gamma,\ |z|\ge R_1),\qquad
\sup_\sigma2q_1\theta(\sigma,\xi)\le1-\epsilon .
\end{equation}
Then for all $\sigma\in[-1/T_0,0)$, with the clock $s=s(\sigma,\xi)$,
\begin{equation}\label{eq:lower}
\big\|\varrho^{-1}F(\sigma,\xi,\cdot)-M_{p(\sigma,\xi)}\big\|_{L^1_z}\ge
c\,e^{-Cs^{\beta_\gamma}} ,
\end{equation}
where $c,C>0$ depend on $q_1$, $\epsilon$, $c_1$, $R_1$, $\Gamma$ and the constants of the data, but
not on $\xi$ and $\sigma$. In particular, if $\gamma=-2$, there are $c,C>0$, independent of $\xi$,
and $c_\xi,C_\xi>0$ with
\begin{equation}\label{eq:twosided}
c_\xi\,e^{-C(\varrho_0(\xi)\log t)^{1/2}}\le
\big\|\varrho^{-1}F(\sigma,\xi,\cdot)-M_{p(\sigma,\xi)}\big\|_{L^1_z}\le
C_\xi\,e^{-c(\varrho_0(\xi)\log t)^{1/2}}\qquad(t\ge2T_0).
\end{equation}
\end{theo}

Since $|\theta(\sigma,\xi)-\theta(\sigma_0,\xi)|\le C/T_0$, the second condition in
\eqref{eq:heavy} is a condition on the data if $T_0$ is large. The hypotheses hold for instance for
$F_0=\varrho_0((1-\delta)M_{0,\theta_1}+\delta M_{0,\theta_2})$ with constants $\theta_1<\theta_2$,
small $\delta>0$, $q<\frac1{4\theta_2}$ and $T_0$ large, if $\varrho_0$ satisfies (W1) and (W2). The
temperature of these leaves is $\theta_0=(1-\delta)\theta_1+\delta\theta_2<\theta_2$. So (W1) holds
with $\theta_-=\theta_1$ and $\theta_+=\theta_2$, and (W3) holds with
$\eta\le C\delta$, since $q<\frac1{2\theta_2}$. We have \eqref{eq:heavy} with
$q_1=\frac1{2\theta_2}$, every cone $\Gamma$ and
$c_1=\delta(2\pi\theta_2)^{-3/2}$. The lower bound of the solution by the data and the loss term is
used in \cite[Theorem~5]{CCL09} for the homogeneous equation.

The first condition in \eqref{eq:heavy} also holds for the solutions of Theorem~\ref{thm:t0}, if the
data have such tails. Suppose that $M_{p_0(v)}(x)+g_0(x,v)\ge c_2e^{-q_2|x|^2}$ for all $v$ and all
$x\in\Gamma$ with $|x|\ge R_1$. By Lemma~\ref{lem:early} the collision frequency is at most
$C\varepsilon$ on $[0,T_0]$, so the loss term damps the solution on $[0,T_0]$ by a factor which is
bounded from below. Hence for $z\in\Gamma$, $|z|\ge R_1$,
\[
F_0(\xi',z)\ge c\,\varepsilon\,m(\xi'-z/T_0)\,e^{-q_2|z|^2}
\ge c'\varrho_0(\xi')\br z^{-P}e^{-q_2|z|^2} ,
\]
where we used (E1) and $\varrho_0\le C\varepsilon m$. So Theorem~\ref{thm:lower} applies with some
$q_1>q_2$ to every leaf $\xi$ with $\sup_\sigma2q_2\theta(\sigma,\xi)<1$.

\subsection{General profiles}\label{ssec:resgeneral}

In this subsection the initial profiles need not be close to Maxwellians. For small amplitude every
leaf follows the homogeneous Boltzmann equation in its own clock, as long as the clocks are
bounded.

Let $-3<\gamma\le-2$, $b$ bounded, $P>1$, $q>0$ and
\begin{equation}\label{eq:gendata}
f_0(x,v)=\varepsilon\,m(v)G_0(x,v) ,
\end{equation}
where $m\in C^1$, $G_0\ge0$ is continuous and, with constants $c_m,C_m,K>0$,
\begin{gather*}
c_m\br v^{-P}\le m(v)\le C_m\br v^{-P},\qquad|\nabla\log m|\le K,\\
G_0(x,v)\le K\br x^{-4}e^{-q|x|^2},\qquad
|G_0(x,v)-G_0(x,v')|\le K|v-v'|\br x^{-4}e^{-q|x|^2} .
\end{gather*}
For $a>0$ let $X_a$ be the space of continuous functions with the norm $\|\psi\|_a=\sup_x\br
x^4e^{a|x|^2}|\psi(x)|$. By Lemma~\ref{lem:ptw}, $Q$ is a bounded bilinear map in $X_a$. For every
$v$ let $G_v$ be the maximal solution of
\begin{equation}\label{eq:Gv}
\partial_sG_v=Q(G_v,G_v),\qquad G_v(0)=G_0(\cdot,v),
\end{equation}
in $X_{q_*}$, where $0<q_*\le q$ is fixed. We write $f^\#(t,x,v)=f(t,x+tv,v)$ and use $\Theta$
from \eqref{eq:Theta}. Let $\bar m=\sup m$, and for $S>0$ let
$t_\varepsilon(S)$ be the time with $\varepsilon\bar m\,\Theta(t_\varepsilon(S))=S$. It exists,
since $\Theta$ is increasing and unbounded for $\gamma\le-2$. For fixed $S$ and $\varepsilon\to0$
it is of the order $(S/\varepsilon)^{1/(|\gamma|-2)}$ if $\gamma<-2$, and $\log t_\varepsilon(S)$
is of the order $S/\varepsilon$ if $\gamma=-2$.

\begin{theo}[Reduction to the homogeneous equation]\label{thm:reduction}
Let $S>0$, and suppose that for every $v$ the solution $G_v$ exists on $[0,S]$ and that
$\|G_v(s)\|_{q_*}\le A$ for $s\le S$. Let $0<q'<q_*$. There are $\varepsilon_S>0$ and $C$,
depending only on $S$, $A$, $q_*$, $q'$ and the constants of the data, on $\gamma$ and $b$, such
that for $0<\varepsilon\le\varepsilon_S$ the equation \eqref{eq:Boltz} has a mild solution on
$[0,t_\varepsilon(S)]$ with the data \eqref{eq:gendata}, and
\begin{equation}\label{eq:reduction}
\sup_{v\in\R^3}\ \sup_{0\le t\le t_\varepsilon(S)}\Big\|\frac{f^\#(t,\cdot,v)}{\varepsilon m(v)}
-G_v\big(\varepsilon m(v)\Theta(t)\big)\Big\|_{q'}\le C\varepsilon .
\end{equation}
The solution is unique among the mild solutions for which
$\sup_{t,v}\|f^\#(t,\cdot,v)/m(v)\|_{q''}<\infty$ for some $q''>0$.
\end{theo}

Theorem~\ref{thm:reduction} describes the leaves up to a fixed value of the clock. It implies that
the thermalization of a leaf for small amplitude, in the sense of Corollary~\ref{cor:reduction}(ii),
is a property of the homogeneous equation with the profile of the leaf as initial value. We continue
the solution to $t=\infty$ under the assumption that the homogeneous solutions $G_v$ converge to
Maxwellians, uniformly in $v$. Let $b$ be not identically zero and $N\ge11$, and let $f_0$ be of the
form \eqref{eq:gendata}. We assume:
\begin{itemize}
\item[(B1)] $m$ is smooth, $c_m\br v^{-P}\le m\le C_m\br v^{-P}$ and $|\nabla^k\log m|\le K_k$ for
$k\ge1$. The function $G_0\ge0$ is smooth in $v$, with $|\partial_v^\alpha G_0(x,v)|\le
K_{|\alpha|}\br x^{-4}e^{-q|x|^2}$ for all $\alpha$, where these derivatives are continuous, and
$\varrho_v:=\int G_0(x,v)\rd x\ge c_m$. It follows that the mean velocity and the temperature
$p_v=(u_v,\theta_v)$
of $G_0(\cdot,v)$ satisfy $|u_v|\le U$ and $\theta_-\le\theta_v\le\theta_+$ with constants
$U>0$, $0<\theta_-<\theta_+$ which depend on $c_m$, $K_0$ and $q$.
\item[(B2)] For every $v$ the solution $G_v$ of \eqref{eq:Gv} exists for all $s\ge0$, and there
are $q_*\in(0,q]$, $A_0$ and a function $\varpi(s)\to0$ ($s\to\infty$) with
\[
\sup_v\|G_v(s)\|_{q_*}\le A_0,\qquad
\sup_v\|G_v(s)-\varrho_vM_{p_v}\|_{L^1}\le\varpi(s)\qquad(s\ge0).
\]
\end{itemize}
The constants $K_k$ with $k>N+2$ are used only qualitatively. In the variable $\xi$ we write
$\varrho_\xi$, $p_\xi$ for $\varrho_v$, $p_v$ at $v=\xi$.

\begin{theo}[Thermalization in the basin]\label{thm:basin}
Let (B1), (B2) hold. There is $\varepsilon_0>0$ such that for $0<\varepsilon\le\varepsilon_0$ the
equation \eqref{eq:Boltz} has a global mild solution $f\ge0$ with the data \eqref{eq:gendata},
unique in the class of Theorem~\ref{thm:t0}(i). For every $\xi$ there are $\varrho_\infty(\xi)>0$
and $p_\infty(\xi)$ with
\[
\|F(\sigma,\xi,\cdot)-\varrho_\infty(\xi)M_{p_\infty(\xi)}\|_{L^1_z}\to0\qquad(t\to\infty),
\]
and $\sup_\xi\big(|\varrho_\infty/(\varepsilon m)-\varrho_\xi|+|p_\infty-p_\xi|\big)\to0$ as
$\varepsilon\to0$. If $P>3$, then
$\|f(t,x,v)-\varrho_\infty(v)M_{p_\infty(v)}(x-tv)\|_{L^1_{x,v}}\to0$ as $t\to\infty$.
\end{theo}

\begin{cor}[Criterion]\label{cor:basin}
Let (B1) hold, and suppose that $G_v$ exists for all $s\ge0$ and satisfies the first bound in
(B2). The following statements are equivalent.
\begin{itemize}
\item[(a)] $G_v(s)\to\varrho_vM_{p_v}$ in $L^1$ as $s\to\infty$, uniformly in $v$.
\item[(b)] For $\varepsilon$ small the solution, which is unique in the class of
Theorem~\ref{thm:t0}(i), is global, and the leaves thermalize uniformly in their clocks:
\[
\lim_{s\to\infty}\ \limsup_{\varepsilon\to0}\ \sup\big\{\|\varrho^{-1}F(\sigma,\xi,\cdot)-
M_{p(\sigma,\xi)}\|_{L^1_z}:\ \varepsilon m(\xi)\Theta(t)\ge s\big\}=0 .
\]
\end{itemize}
\end{cor}

For $\eta_0$ small, depending on $A$ in the second case, (B2) holds for the profiles of
Theorems~\ref{thm:t0} and \ref{thm:t0A}. For the first ones this is
Remark~\ref{rem:reduction}(2), and for the second ones the same argument applies with
Theorem~\ref{thm:mainA}. These profiles have only $N$ derivatives in $v$, while (B1) requires smooth
ones. Theorem~\ref{thm:basin} applies to all profiles with (B1) for which (B2) is known, whatever
their initial distance to the Maxwellians is.

We turn to the two estimates in (B2) for large homogeneous data. For smooth profiles we
obtain the integral estimate throughout $-3<\gamma\le-2$ for the conservative solutions
we construct in $C^1([0,\infty);L^1)$. Near $\gamma=-2$ we prove both estimates
for the maximal solutions in $X_{q_*}$.
We call data of mass $1$, mean $0$ and temperature $1$ \emph{normalized} and write
$M=M_{0,1}$. Throughout these results let
\[
0\le b\le b_+,\qquad b_1>0,\qquad
b_2=\int_{S^2}b(\cos\theta)\sin^2\theta\rd\sigma>0,\qquad
\beta_\gamma=\frac{2}{2+|\gamma|}.
\]
We require no strictly positive pointwise lower bound on $b$.

\begin{theo}[Large data, $\gamma$ close to $-2$]\label{h:thm:main}
Let $K,q>0$. There are $\gamma_0\in(-3,-2)$ and $q_*,A_0,C,c>0$ depending only on
$b_+,b_2,K,q$, with the following property. Let
$\gamma_0<\gamma\le-2$, and let $G_0\in C^2(\R^3)$, $G_0\ge0$, be normalized with
\begin{equation}\label{h:eq:data}
|\nabla^kG_0(v)|\le Ke^{-q|v|^2},\qquad k=0,1,2 .
\end{equation}
The equation $\partial_sG=Q(G,G)$ with $G(0)=G_0$ has a unique global solution $G\ge0$ with
$\sup_{s\le S,v}\br v^{8}G<\infty$ for all $S$, and for all $s\ge0$
\begin{gather}
\sup_v\br v^4e^{q_*|v|^2}G(s,v)\le A_0,\label{h:eq:mainG}\\
\int e^{q_*|v|^2}|G(s)-M|\rd v\le C e^{-cs^{\beta_\gamma}}.\label{h:eq:mainL1}
\end{gather}
\end{theo}

\begin{theo}[General profiles, $\gamma$ close to $-2$]\label{h:thm:B2}
Let (B1) hold and suppose that $G_0(\cdot,v)\in C^2$ and
$|\partial_x^kG_0(x,v)|\le Ke^{-q|x|^2}$ for $k=1,2$, uniformly in $v$. There is $\gamma_0<-2$,
depending only on $b_+,b_2$ and the constants in these assumptions, such that (B2) holds for
$\gamma_0<\gamma\le-2$. So for these $\gamma$ and for
$\varepsilon$ small the solution with the data
\eqref{eq:gendata} is global, every leaf converges to a multiple of a Maxwellian as in
Theorem~\ref{thm:basin}, and the leaves thermalize uniformly in their clocks in the sense of
Corollary~\ref{cor:basin}\textup{(b)}. If $P>3$, then
$\|f(t,x,v)-\varrho_\infty(v)M_{p_\infty(v)}(x-tv)\|_{L^1_{x,v}}\to0$ as $t\to\infty$.
\end{theo}

In Theorem~\ref{h:thm:B2} there is no assumption on the distance of the profiles to Maxwellians and
no restriction on the variation of their temperatures.
The theorem contains the critical exponent $\gamma=-2$ for all profiles, and $\gamma_0$ is not
explicit.

The same method applies to homogeneous dilatations. Let $A$ be an invertible real $3\times3$ matrix
with $\det(I+tA)>0$ for $t\ge0$, and let $L(t)=A(I+tA)^{-1}$. The function
$f(t,x,v)=\mathsf g(t,v-L(t)x)$ is a solution of \eqref{eq:Boltz} if
\[
\partial_t\mathsf g-L(t)w\cdot\nabla_w\mathsf g=Q(\mathsf g,\mathsf g) .
\]
This is the equation \eqref{eq:homo} of Subsection~\ref{ssec:dilat}. For $-3<\gamma\le-2$ we prove
there that solutions which are close to a Maxwellian at a large time converge to a Maxwellian in the
variable $tw$ (Theorem~\ref{thm:dilat}), and that the behavior \eqref{eq:JNV}, which was conjectured
in \cite{JNV19}, occurs (Corollary~\ref{cor:JNV}). For large data we use that in the
variable $(1+t)w$ the dilatation becomes a linear drift which is integrable in time. This reduction
is contained in \cite[Section~4.2.4]{JNV19}. Mild solutions of
\eqref{eq:homo} are integrated along the characteristics $\dot w=-L(t)w$.

\begin{theo}[Homogeneous dilatations, large data]\label{h:thm:dil}
Let $-3<\gamma\le-2$, $K,q>0$, and let $A$ be invertible with $\det(I+tA)>0$ for $t\ge0$.
Let $\mathsf g_0\in C^2(\R^3)$, $\mathsf g_0\ge0$, with
$\varrho_0=\int\mathsf g_0\in(0,K]$ and
\begin{equation}\label{h:eq:dildata}
|\nabla^k\mathsf g_0(w)|\le K\varrho_0\,e^{-q|w|^2},\qquad k=0,1,2 .
\end{equation}
(i) There is a nonnegative global solution of \eqref{eq:homo} with $\mathsf g(0)=\mathsf g_0$,
with $t\mapsto\mathsf g(t,(I+tA)^{-1}\cdot)$ of class $C^1$ in $L^1$. It agrees with the
maximal $L^1\cap L^\infty$ solution on its interval of existence. There are
$\varrho_\infty,\theta_\infty>0$, $u_\infty\in\R^3$ and $q'>0$ with
\begin{equation}\label{h:eq:dillim}
\mathsf g(t,z/t)\to\varrho_\infty M_{u_\infty,\theta_\infty}(z)\quad
\text{in }L^2(e^{2q'|z|^2}\rd z)\qquad(t\to\infty),
\end{equation}
where $\varrho_\infty=\varrho_0/\det A$ and
$u_\infty=A^{-1}\int w\mathsf g_0(w)\rd w/\varrho_0$. For zero initial mean
\eqref{eq:JNV} holds.

More precisely, let $H_t(z)=\mathsf g(t,z/t)$ for $t\ge1$, let
$\varrho_t,u_t,\theta_t$ be its mass, mean and temperature, and put
\[
\mathcal T(t)=\int_0^t(1+\tau)^{|\gamma|-3}\rd\tau,\qquad
\mathcal T(t_h)=\tfrac12\mathcal T(t).
\]
The three parameters converge to their limits at the rate $C/t$, and
\[
\frac1{\varrho_0}\big\|e^{q'|z|^2}(H_t-\varrho_t M_{u_t,\theta_t})\big\|_{L^1\cap L^3}
\le C e^{-c(\varrho_0\mathcal T(t))^{\beta_\gamma}}
+C\min\left\{1,\frac{1}{\varrho_0(1+t_h)^{|\gamma|-1}}\right\}.
\]
Here $C,c,q'>0$ depend only on $b_+,b_2,K,q,A$.

(ii) For some $\gamma_0\in(-3,-2)$ depending only on the same quantities, if
$\gamma_0<\gamma\le-2$ this is the unique nonnegative solution along characteristics with
$\sup_{t\le T,w}\br w^8\mathsf g<\infty$ for all $T$.
\end{theo}

In particular the behavior in \cite[Conjecture~4.5]{JNV19} occurs for all the centered data
in the theorem. Adding $C/t$ to the estimate in (i) bounds the distance to the limiting
Maxwellian. It gives in particular the rate \eqref{eq:dilrate} with $1$ in place of $\bar\eta$
for fixed $T_0\ge1$, as we check in Subsection~\ref{sec:dillarge}. For $\gamma<-2$ we also
determine the leading correction to the instantaneous Maxwellian when $A$ is not scalar
(Corollary~\ref{h:cor:micro}).

We return to the equation without drift. Let $G_{\rm b}$ be the maximal solution in
$L^1\cap L^\infty$ and $[0,T_*)$ its interval of existence. Write
\[
\mathcal J_\lambda(G)=\int e^{\lambda|v|^2}|2\nabla\sqrt G+v\sqrt G|^2\rd v .
\]
This notation uses the weak derivative of $\sqrt G$ and allows $G$ to vanish.

\begin{theo}[Large data, $-3<\gamma\le-2$]\label{h:thm:fixed}
Let $G_0\in C^2(\R^3)$ be nonnegative and normalized, and let \eqref{h:eq:data} hold.

(i) There is a nonnegative solution $G\in C^1([0,\infty);L^1)$ of
$\partial_sG=Q(G,G)$ with $G(0)=G_0$ which conserves mass, momentum and energy. Both gain
and loss belong to $C([0,\infty);L^1)$ and $G=G_{\rm b}$ on $[0,T_*)$. For $s\ge0$
\[
\big\|e^{\lambda|v|^2}(G(s)-M)\big\|_{L^1\cap L^3}
+\mathcal J_\lambda(G(s))+\big\|e^{\lambda|v|^2}\partial_sG(s)\big\|_{L^1}
\le C e^{-cs^{\beta_\gamma}},
\]
where $\lambda,c,C>0$ depend only on $K,q,b_+,b_2$. In particular \eqref{h:eq:mainL1} holds
throughout this interval of $\gamma$, with $q_*=\lambda$.

(ii) The following conditions on $G_{\rm b}$ are equivalent.
\begin{itemize}
\item[(a)] $T_*=\infty$ and \eqref{h:eq:mainG} holds for some $q_*,A_0>0$.
\item[(b)] $T_*=\infty$ and $\liminf_{s\to\infty}s^{-\ell}\|G_{\rm b}(s)\|_{L^\infty}<\infty$
for some $\ell\ge0$.
\end{itemize}
\end{theo}

The constants in (i) are independent of $T_*$ and of the maximum of the solution. We make no
uniqueness assertion for a continuation beyond a finite $T_*$. For the profiles of
Theorem~\ref{h:thm:B2}, the solutions constructed in (i), after undoing the normalization, satisfy
the second estimate in (B2) with $\varpi(s)=Ce^{-cs^{\beta_\gamma}}$ on the whole interval
$-3<\gamma\le-2$. The first estimate in (B2) remains open in general. The power
$\beta_\gamma$ in (i) cannot be increased in general. For some $K,q>0$ there are data with
\eqref{h:eq:data} for which a lower bound of the same form holds, as we show at the end of
Subsection~\ref{sec:dillarge}.

The next theorem holds for all $-3<\gamma\le-2$ and for data without derivatives. It reduces (B2)
to a bound for single solutions. For $a>0$ let $\mathcal X_a$ be the space of all measurable
functions with $\|\psi\|_a=\operatorname{ess\,sup}\br x^4e^{a|x|^2}|\psi(x)|<\infty$, and let
$p_c=\frac3{3-|\gamma|}$. For $0\le G_0\in\mathcal X_q$, $G_0\ne0$, let $G$ be the maximal solution
in $L^1\cap L^\infty$, and let $\mathcal M$ be the Maxwellian with the mass, momentum and energy of
$G_0$. We say that $G$ \emph{relaxes} if $T_*=\infty$, $\sup_s\|G(s)\|_{q_*}<\infty$ for some
$q_*>0$, and $G(s)\to\mathcal M$ in $L^1$ as $s\to\infty$.

\begin{theo}[Single solutions]\label{h:thm:single}
Let $-3<\gamma\le-2$, and let $b$ be bounded and positive almost everywhere.

(i) Let $0\le G_0\in\mathcal X_q$, $G_0\ne0$, $q>0$. The solution $G$ relaxes if and only if there
are $q_0>0$ and $p>p_c$ with
\begin{equation}\label{h:eq:ab}
\sup_{s<T_*}\Big(\|G(s)\|_{L^p}+\int G(s)e^{q_0|v|^2}\rd v\Big)<\infty .
\end{equation}

(ii) Let (B1) hold, let $\mathcal K=\{G_0(\cdot,v):v\in\R^3\}$, and let $\overline{\mathcal K}$ be
its closure for the weak-$*$ convergence in $L^\infty$. Then (B2) holds if and only if the solution
with the initial value $\psi$ relaxes for every $\psi\in\overline{\mathcal K}$.
\end{theo}

In (i) the convergence is a consequence of the bound. In (ii) the uniformity in $v$, which is
required in (B2), is a consequence of the relaxation of the single solutions. Together with
Theorem~\ref{thm:basin} we obtain the thermalization of the leaves for small $\varepsilon$ if
\eqref{h:eq:ab} holds for every initial value in $\overline{\mathcal K}$, with a bound which may
depend on this value. Theorems~\ref{h:thm:main}, \ref{h:thm:B2} and
\ref{h:thm:fixed} are proved in Subsection~\ref{sec:gamma2}, Theorem~\ref{h:thm:dil} in
Subsection~\ref{sec:dillarge}, and Theorem~\ref{h:thm:single} in Subsection~\ref{sec:single}.

\section{The leaf equation and the collision operator}\label{sec:opleaf}

In this section we derive the equations of a leaf in relative variables, and we estimate the
collision operator in the variable $z$ for fixed $\xi$. We consider the linearized operator at a
local Maxwellian in three types of Gaussian weights, and then the bilinear operator.

\subsection{The equations in relative variables}\label{ssec:rel}

Let $F>0$ be a smooth solution of \eqref{eq:leaf} with sufficient decay in $z$, and let $\varrho$,
$\ell$, $G$, $u$, $\theta$ and $g$ be as in \eqref{eq:reldef}. Let
$\Sigma_{ik}=\int(z-u)_i(z-u)_kg\rd z$ and $\mathsf q_i=\int|z-u|^2(z-u)_ig\rd z$ (micro stress and
heat flux), and $\Sigma:\nabla u=\Sigma_{ik}\partial_ku_i$.

\begin{lem}[Relative leaf equation]\label{lem:rel}
We have
\begin{align}
\partial_\sigma G&=z\cdot\nabla_\xi G+\big((z-u)\cdot\nabla\ell-\nabla\cdot u\big)G
+\hat\nu\varrho\,Q(G,G),\label{eq:G}\\
\partial_\sigma\ell&=u\cdot\nabla\ell+\nabla\cdot u,\label{eq:ell}\\
\partial_\sigma u_i&=u\cdot\nabla u_i+\partial_i\theta+\theta\partial_i\ell
+\partial_k\Sigma_{ik}+\Sigma_{ik}\partial_k\ell,\label{eq:u}\\
\partial_\sigma\theta&=u\cdot\nabla\theta+\tfrac23\theta\nabla\cdot u
+\tfrac13\big(\nabla\cdot \mathsf q+\mathsf q\cdot\nabla\ell+2\Sigma:\nabla u\big),\label{eq:theta}
\end{align}
with summation over $k$. Moreover $Q(G,G)=L_pg+Q(g,g)$ with $L_pg=Q(M_p,g)+Q(g,M_p)$.
No negative power of $\varrho$ occurs.
\end{lem}
\begin{proof}
Integrating \eqref{eq:leaf} in $z$ and using $\int Q(F,F)\rd z=0$ we obtain
$\partial_\sigma\varrho=\nabla\cdot\int zF\rd z=\nabla\cdot(\varrho u)$, which implies
\eqref{eq:ell}. Writing $F=\varrho G$ in \eqref{eq:leaf} and dividing by $\varrho$, we have
$\partial_\sigma G=z\cdot\nabla G+(z\cdot\nabla\ell-\partial_\sigma\ell)G+\hat\nu\varrho
Q(G,G)$, since $Q$ is bilinear. With \eqref{eq:ell} this is \eqref{eq:G}. For
$\varphi(z)\in\{1,z_i,|z|^2\}$, \eqref{eq:G} and the conservation of $1,z,|z|^2$ by $Q$
imply
\[
\partial_\sigma\int\varphi G=\partial_k\int\varphi z_kG+\partial_k\ell\int\varphi(z-u)_kG
-(\nabla\cdot u)\int\varphi G .
\]
Since $g$ is moment-free, $\int z_iz_kG=u_iu_k+\theta\delta_{ik}+\Sigma_{ik}$,
$\int|z|^2z_kG=u_k(|u|^2+5\theta)+2u_j\Sigma_{jk}+\mathsf q_k$ and
$\int|z|^2(z-u)_kG=2u_j(\theta\delta_{jk}+\Sigma_{jk})+\mathsf q_k$. With $\varphi=z_i$ we obtain
\eqref{eq:u}. With $\varphi=|z|^2$ we obtain an equation for $|u|^2+3\theta$, and subtracting
$2u\cdot\partial_\sigma u$ from \eqref{eq:u} we obtain \eqref{eq:theta}. The terms
$\partial_k(u_k|u|^2)-|u|^2\nabla\cdot u-2u_iu_k\partial_ku_i$ and
$2u_j\Sigma_{jk}\partial_k\ell-2u_i\Sigma_{ik}\partial_k\ell$ vanish, and
$\partial_k(2u_j\Sigma_{jk})-2u_j\partial_k\Sigma_{jk}=2\Sigma:\nabla u$. We used
$\operatorname{tr}\Sigma=0$, which holds since $g$ is moment-free.
Finally
$Q(M_p,M_p)=0$. This completes the proof.
\end{proof}

The fluxes $\Sigma$, $\mathsf q$ are bounded by relative quantities, with no lower bound on
$\varrho$. The coefficient $(z-u)\cdot\nabla\ell-\nabla\cdot u$ in \eqref{eq:G} has no rate and
grows linearly in $z$.

\subsection{The linearized operator}\label{sec:lin}
\subsubsection{The kernel}\label{ssec:kernel}
In this subsection $x,y\in\R^3$ are normalized velocities, $\mu(x)=(2\pi)^{-3/2}e^{-|x|^2/2}$ and
$-3<\gamma<0$. In the variables of \cite{Caf80a} (relative speed $V$, apse angle, written
$\theta$ in this subsection) a bounded angular function $b$ in the $\sigma$-representation means
\begin{equation}\label{eq:Bk}
0\le B(\theta,V)=V^{\gamma}\beta(\theta)\le c_b\,V^{\gamma}\,|\sin\theta\cos\theta| ,
\end{equation}
and $\beta_0:=\int\beta(\theta)\rd\theta>0$ since $b$ is not identically zero. The exponent
$\gamma$ of
\cite{Caf80a} is $-\gamma$ here. For $\varphi=\mu^{1/2}f$ we write
\[
Q(\mu,\varphi)+Q(\varphi,\mu)=\mu^{1/2}\,(-\nu f+\mathsf Kf),\qquad
\mathsf Kf(x)=\int_{\R^3}k(x,y)f(y)\rd y ,
\]
with $k=k_2-k_1$ symmetric. By \cite[(2.5)]{Caf80a},
$\nu(x)=2\pi\beta_0\int|y-x|^{\gamma}\mu(y)\rd y$.

\begin{lem}\label{lem:nu}
There are constants $0<\nu_0\le\nu_1$, depending only on $\gamma$, $c_b$, $\beta_0$, with
\begin{equation}\label{eq:nu}
\nu_0\,(1+|x|)^{\gamma}\le\nu(x)\le\nu_1\,(1+|x|)^{\gamma}.
\end{equation}
\end{lem}
\begin{proof}
Let $I(x)=\int|y-x|^{\gamma}\mu(y)\rd y$. For $|y|\le1$ we have
$|y-x|\le1+|x|$, hence $|y-x|^\gamma\ge(1+|x|)^\gamma$ since $\gamma\le0$, and
$I(x)\ge(1+|x|)^{\gamma}\int_{|y|\le1}\mu$. For the upper bound, since
$\gamma>-3$, $\int_{|y-x|\le1}|y-x|^{\gamma}\rd y=4\pi/(3+\gamma)$. If
$|x|\le2$, then $I(x)\le(2\pi)^{-3/2}4\pi/(3+\gamma)+1\le C3^{-\gamma}(1+|x|)^{\gamma}$.
If $|x|>2$, the region $|y|\le|x|/2$ contributes at most $(|x|/2)^{\gamma}\le
3^{-\gamma}(1+|x|)^{\gamma}$, because $|y-x|\ge|x|/2$ there. On $|y|>|x|/2$ we
have $\mu(y)\le(2\pi)^{-3/2}e^{-|y|^2/4}e^{-|x|^2/16}$, so this region contributes at
most $e^{-|x|^2/16}\big((2\pi)^{-3/2}4\pi/(3+\gamma)+\int e^{-|y|^2/4}\rd y\big)$,
and $\sup_s(1+s)^{-\gamma}e^{-s^2/16}<\infty$. This completes the proof.
\end{proof}

\paragraph{Grad's formula.} For $x\ne y$ let
\[
v=|y-x|,\qquad \zeta=\tfrac12(x+y)=\zeta_1\,\tfrac{y-x}{v}+\zeta_2,\qquad
\zeta_2\perp y-x ,\qquad \zeta_1=\frac{|y|^2-|x|^2}{2v}.
\]
The following formulas are due to Grad \cite{Gra63}. We use them in the form of
\cite[Section~2]{Caf80a}, where they are stated for a general kernel $B(\theta,V)$. By
\cite[(2.8), (2.9), (2.13)]{Caf80a},
\begin{align}
k_1(x,y)&=2\pi\,\mu^{1/2}(x)\mu^{1/2}(y)\int B(\theta,v)\rd\theta ,\label{eq:k1}\\
k_2(x,y)&=\frac{2}{(2\pi)^{3/2}}\,\frac1{v^{2}}\,
\exp\Big\{-\frac{v^2}8-\frac{\zeta_1^2}2\Big\}\int_{\Omega}
\exp\Big\{-\frac12|w+\zeta_2|^2\Big\}\,\mathcal B(v,w)\rd w,\label{eq:k2}
\end{align}
where $\Omega=\{w\in\R^3:\ w\perp y-x\}$ and $\mathcal B(v,w)$ is a sum of two values of
$B(\cdot,V)/(2|\sin\theta|)$ with $V^2=v^2+|w|^2$, $v=V\cos\theta$, $|w|=V\sin\theta$. In
particular, by \eqref{eq:Bk},
\begin{equation}\label{eq:Qbound}
0\le \mathcal B(v,w)\le c_b\,v\,(v^2+|w|^2)^{\frac{\gamma-1}2}.
\end{equation}
For the kernel $B=V^\gamma b$ of Section~\ref{sec:set} the two formulas can also be verified
directly. The first one is the loss term $\mu(\Phi*\varphi)b_1$ with $\Phi=|\cdot|^\gamma$. By
Carleman's representation we have
\[
Q^+(\mu,\varphi)(x)+Q^+(\varphi,\mu)(x)=4\int\frac{\varphi(y)}v\int_\Omega V^{\gamma-1}
\big(b(\lambda)+b(-\lambda)\big)\mu(x+w)\rd w\rd y,\qquad\lambda=\frac{|w|^2-v^2}{V^2},
\]
and $|x+w|^2=(\zeta_1-\frac v2)^2+|w+\zeta_2|^2$, $|x|^2-|y|^2=-2v\zeta_1$, so that
$-\frac12|x+w|^2+\frac14|x|^2-\frac14|y|^2=-\frac{v^2}8-\frac{\zeta_1^2}2-\frac12|w+\zeta_2|^2$.
This is \eqref{eq:k2} with $\mathcal B=2vV^{\gamma-1}(b(\lambda)+b(-\lambda))$, which satisfies
\eqref{eq:Qbound} for $c_b\ge4\|b\|_\infty$.

The same computation holds if $B$ is multiplied by a function of $V$.

For $0<m\le 1$ we split $B=B^c+B^m$, $B^c=B\,\mathbf 1_{V\ge m}$, and accordingly
$\mathsf K=\mathsf K^c+\mathsf K^m$ with kernels $l=l_2-l_1$ and $k^m=k^m_2-k^m_1$. The formulas
\eqref{eq:k1}, \eqref{eq:k2} hold for each part, with $\mathcal B$ multiplied by
$\mathbf 1_{v^2+|w|^2\ge m^2}$, respectively $\mathbf 1_{v^2+|w|^2<m^2}$.

Constants $C$ in the following statements depend only on $\gamma$, $c_b$, $\beta_0$ and on the
parameters named there.

\begin{lem}[A two-dimensional integral]\label{lem:J}
Let $0<m\le1$, $v>0$, $\zeta_2\in\Omega$. Then
\[
J:=\frac1v\int_\Omega e^{-\frac12|w+\zeta_2|^2}\mathcal B(v,w)\mathbf 1_{v^2+|w|^2\ge m^2}\rd w
\le C\,m^{\gamma-1}\,(1+v+|\zeta_2|)^{\gamma-1}.
\]
\end{lem}
\begin{proof}
By \eqref{eq:Qbound} and the change $w\mapsto w-\zeta_2$,
$J\le c_b\int_{\R^2}e^{-|w|^2/2}A^{\gamma-1}\mathbf 1_{A\ge m}\rd w$ with
$A=(v^2+|w-\zeta_2|^2)^{1/2}$. On $\{|w|\le|\zeta_2|/2\}$ we have
$A\ge\max\{m,\frac12(v^2+|\zeta_2|^2)^{1/2}\}\ge\frac m6(1+v+|\zeta_2|)$: if $v+|\zeta_2|\le1$
this follows from $A\ge m$, and otherwise from
$\frac12(v^2+|\zeta_2|^2)^{1/2}\ge\frac{v+|\zeta_2|}{2\sqrt2}\ge\frac{1+v+|\zeta_2|}{4\sqrt2}$.
Since $\gamma-1<0$, this part is bounded by
$2\pi c_b(6/m)^{1-\gamma}(1+v+|\zeta_2|)^{\gamma-1}$. On $\{|w|>|\zeta_2|/2\}$ we have
$A\ge\max\{m,v\}\ge\frac m2(1+v)$ and $\int_{|w|>|\zeta_2|/2}e^{-|w|^2/2}\rd w=
2\pi e^{-|\zeta_2|^2/8}$, so this part is bounded by
$2\pi c_b(2/m)^{1-\gamma}(1+v)^{\gamma-1}e^{-|\zeta_2|^2/8}$. Finally
$(1+v)^{\gamma-1}\le(1+|\zeta_2|)^{1-\gamma}(1+v+|\zeta_2|)^{\gamma-1}$ and
$\sup_{s\ge0}(1+s)^{4}e^{-s^2/8}<\infty$. This completes the proof.
\end{proof}

\begin{lem}[Pointwise bound of the regular part]\label{lem:l}
For every $0<\epsilon<1$ and $0<m\le 1$,
\begin{equation}\label{eq:lbound}
|l(x,y)|\le C_\epsilon\,m^{\gamma-1}\,\frac1v\,(1+|x|+|y|)^{\gamma-1}
\exp\Big\{-(1-\epsilon)\Big(\frac{v^2}8+\frac{\zeta_1^2}2\Big)\Big\}.
\end{equation}
\end{lem}
\begin{proof}
By \eqref{eq:k2} and Lemma~\ref{lem:J},
$l_2\le Cm^{\gamma-1}v^{-1}(1+v+|\zeta_2|)^{\gamma-1}e^{-v^2/8-\zeta_1^2/2}$. Since
$|x|,|y|\le|\zeta_1|+|\zeta_2|+v/2$, we have
$1+|x|+|y|\le 2(1+v+|\zeta_1|+|\zeta_2|)\le 2(1+|\zeta_1|)(1+v+|\zeta_2|)$, hence
$(1+v+|\zeta_2|)^{\gamma-1}\le 2^{1-\gamma}(1+|\zeta_1|)^{1-\gamma}(1+|x|+|y|)^{\gamma-1}$,
and $(1+|\zeta_1|)^{1-\gamma}\le C_\epsilon e^{\epsilon\zeta_1^2/2}$. This implies
\eqref{eq:lbound} for $l_2$. For $l_1$ we use \eqref{eq:k1}, \eqref{eq:Bk} and
$|x|^2+|y|^2=2|\zeta|^2+v^2/2$:
\[
l_1\le C\,v^{\gamma}\mathbf 1_{v\ge m}\,e^{-\frac{v^2}8-\frac{|\zeta|^2}2}
\le C\,m^{\gamma-1}\,\frac1v\,(1+v)^{2}\,e^{-\frac{v^2}8-\frac{\zeta_1^2}{2}}
e^{-\frac{|\zeta_2|^2}2},
\]
because $v^{\gamma+1}\mathbf 1_{v\ge m}\le m^{\gamma-1}(1+v)^2$. The factor
$(1+v)^2(1+|x|+|y|)^{1-\gamma}e^{-\epsilon(v^2/8+\zeta_1^2/2)-|\zeta_2|^2/2}$ is bounded
by $C_\epsilon$. This completes the proof.
\end{proof}

\begin{lem}[A Gaussian integral, {\cite[Prop.~5.3]{Caf80a}}]\label{lem:53}
For $\lambda>-3$ and $a,b>0$,
$\int_{\R^3}v^{\lambda}e^{-av^2-b\zeta_1^2}\rd y\le C(\lambda,a,b)\,(1+|x|)^{-1}$.
\end{lem}
\begin{proof}
With $y=x+ve$, $|e|=1$, $\tau=e\cdot x/|x|$ we have $\zeta_1=|x|\tau+v/2$. The integral
equals $2\pi\int_0^\infty v^{\lambda+2}e^{-av^2}\int_{-1}^1e^{-b(|x|\tau+v/2)^2}\rd\tau\rd v$, and
the inner integral is at most $\min\{2,\sqrt{\pi/b}/|x|\}$.
\end{proof}

\begin{prop}[Weighted row sums]\label{prop:rows}
Let $|\alpha|<\frac14$, $\varkappa\ge0$, $s\in\R$, $0<m\le1$. Then for all $x\in\R^3$,
\begin{align}
\int|l(x,y)|\,e^{\alpha(|x|^2-|y|^2)+\varkappa|x-y|}(1+|y|)^{s}\rd y
&\le C\,m^{\gamma-1}\,(1+|x|)^{\gamma-2+s},\label{eq:rowc}\\
\int|k^m(x,y)|\,e^{\alpha(|x|^2-|y|^2)+\varkappa|x-y|}(1+|y|)^{s}\rd y
&\le C\,m^{3+\gamma}\,e^{-|x|^2/16},\label{eq:rowm}
\end{align}
with $C=C(\gamma,c_b,\alpha,\varkappa,s)$. For $|\alpha|\le\alpha_0<\frac14$ the constants
can be taken independent of $\alpha$ (in the proof take $\epsilon=(1-4\alpha_0)/2$, and
$\vartheta=(1-4\alpha_0)/16$ in \eqref{eq:rowfar}). Moreover, for $\rho\ge 0$,
\begin{equation}\label{eq:rowfar}
\int_{|x-y|\ge\rho}|l(x,y)|\,e^{\alpha(|x|^2-|y|^2)+\varkappa|x-y|}
(1+|y|)^{s}\rd y\le C\,m^{\gamma-1}\,e^{-\vartheta\rho^2/4}(1+|x|)^{\gamma-2+s},
\qquad\vartheta=\frac{1-4|\alpha|}{16}.
\end{equation}
Since $l$ and $k^m$ are symmetric, the same bounds hold for the integrals in $x$ at fixed
$y$ (with $\alpha$ replaced by $-\alpha$).
\end{prop}
\begin{proof}
We have $|x|^2-|y|^2=-2v\zeta_1$. Take $\epsilon=(1-4|\alpha|)/2$ in \eqref{eq:lbound}.
By $2|\alpha|v|\zeta_1|\le\frac{|\alpha|}2(v^2+4\zeta_1^2)$,
\[
(1-\epsilon)\Big(\frac{v^2}8+\frac{\zeta_1^2}2\Big)+2\alpha v\zeta_1
\ge\frac{1-\epsilon-4|\alpha|}8\,(v^2+4\zeta_1^2)=\vartheta\,(v^2+4\zeta_1^2).
\]
Moreover $(1+|x|+|y|)^{\gamma-1}\le(1+|x|)^{\gamma-1}$,
$(1+|y|)^s\le(1+|x|)^s(1+v)^{|s|}$ and
$(1+v)^{|s|}e^{\varkappa v}e^{-\vartheta v^2/2}\le C$. Hence the left side of \eqref{eq:rowc}
is bounded by $Cm^{\gamma-1}(1+|x|)^{\gamma-1+s}\int v^{-1}e^{-\vartheta v^2/2-4\vartheta
\zeta_1^2}\rd y$, and \eqref{eq:rowc} follows from Lemma~\ref{lem:53} with $\lambda=-1$. For
\eqref{eq:rowfar} we keep a factor $e^{-\vartheta v^2/4}\le e^{-\vartheta\rho^2/4}$.

For \eqref{eq:rowm}: $k^m_1\le Cv^{\gamma}\mathbf 1_{v<m}e^{-v^2/8-|\zeta|^2/2}$ by
\eqref{eq:k1}. In \eqref{eq:k2} for $k^m_2$ the integrand is supported in $v<m$, $|w|<m$,
where $e^{-|w+\zeta_2|^2/2}\le e^{-(|\zeta_2|-1)_+^2/2}$, and by \eqref{eq:Qbound}
\[
\frac1v\int_{|w|<m}\mathcal B\rd w\le 2\pi c_b\int_0^m(v^2+r^2)^{\frac{\gamma-1}2}r\rd r
\le C\,\Big(v^{\gamma+1}\big(1+\log\tfrac mv\big)+m^{\gamma+1}\Big)\quad(v<m).
\]
Indeed, for $\gamma<-1$ the integral in $r$ is at most $v^{\gamma+1}/|\gamma+1|$, for
$\gamma=-1$ it equals $\frac12\log(1+m^2/v^2)$, and for $\gamma>-1$ it is at most
$(2m^2)^{(\gamma+1)/2}/(\gamma+1)\le 2m^{\gamma+1}/(\gamma+1)$, in which case we use
this last bound. Hence, in all cases,
$|k^m|\le C\,\mathbf 1_{v<m}\,v^{-1}\big(v^{\gamma+1}(1+\log\frac mv)+m^{\gamma+1}\big)
e^{-\zeta_1^2/2-(|\zeta_2|-1)_+^2/2}$. On $v<m\le 1$ we have $|\zeta|\ge|x|-\frac12$,
$\big||x|^2-|y|^2\big|\le 2|\zeta_1|$ and $|y|\le|x|+1$, so the weight and the
Gaussian factors are bounded by $C(1+|x|)^{|s|}e^{-|\zeta|^2/4}\le Ce^{-|x|^2/16}$.
Finally $\int_{v<m}v^{-1}\big(v^{\gamma+1}(1+\log\frac mv)+m^{\gamma+1}\big)\rd y=
Cm^{3+\gamma}$. This completes the proof.
\end{proof}

\begin{lem}[Schur test in the $\nu$-norm]\label{lem:schur}
Let $\kappa(x,y)$ be measurable with
$\int|\kappa(x,y)|\rd y\le\Lambda_1\nu(x)$ and
$\int|\kappa(x,y)|\rd x\le\Lambda_2\nu(y)$. Then
\[
\Big|\iint\kappa(x,y)F(y)G(x)\rd y\rd x\Big|\le(\Lambda_1\Lambda_2)^{1/2}
\Big(\int\nu F^2\Big)^{1/2}\Big(\int\nu G^2\Big)^{1/2}.
\]
\end{lem}
\begin{proof}
By the Cauchy--Schwarz inequality the left side is at most
$(\iint|\kappa|F(y)^2)^{1/2}(\iint|\kappa|G(x)^2)^{1/2}$.
\end{proof}

\subsubsection{Local Maxwellians and Gaussian weights}\label{ssec:Lp}
Let $p=(u,\theta)$ with $|u|\le U$, $0<\theta_-\le\theta\le\theta_+$, and
$L_pf=Q(M_p,f)+Q(f,M_p)$. With $x=(z-u)/\theta^{1/2}$ and
$f(z)=\theta^{-3/2}\mu^{1/2}(x)\mathsf f(x)$ we
have by the homogeneity of $Q$
\[
L_pf(z)=\theta^{\gamma/2}\,\theta^{-3/2}\mu^{1/2}(x)\,(-\nu\mathsf f+\mathsf K\mathsf f)(x).
\]
We write $L_p=-\nu_p+K_p$, $\nu_p(z)=\theta^{\gamma/2}\nu(x)$, and
$\tilde k_p(z,z')=\theta^{\gamma/2-3/2}k(x,x')$ for the symmetric kernel of
$M_p^{-1/2}K_pM_p^{1/2}$. By Lemma~\ref{lem:nu}, $\nu_p$ is comparable to $\br z^\gamma$. Let
$P_p$ be the projection onto $M_p\,{\rm span}\{1,z,|z|^2\}$ along the functions with vanishing
moments against $1,z,|z|^2$. It
is
orthogonal in $L^2(M_p^{-1}\rd z)$. We write $|P_pf|$ for the norm of the coefficients of $P_pf$,
which are bounded by the moments of $f$. By \cite[Lemma~3]{Guo03} there is $\delta_0>0$,
depending on $\theta_\pm$, $\gamma$, $b$, with
\begin{equation}\label{eq:coer}
\int (L_pf)\,f\,M_p^{-1}\rd z\le-\delta_0\int\nu_p\,|(I-P_p)f|^2M_p^{-1}\rd z .
\end{equation}
In \cite{Guo03} the angular factor satisfies $0<B(\theta)\le C|\cos\theta|$ in the
$\omega$-representation. The upper bound is \eqref{eq:Bk}. The strict positivity is not
needed. The lower bound of $\nu$ in Lemma~\ref{lem:nu} requires only $b_1>0$, and $b_1>0$ is also
sufficient to identify the null space. Indeed, let
$\phi(v)+\phi(v_*)=\phi(v')+\phi(v'_*)$ for almost all $(v,v_*,\sigma)$ with $b(\cos\theta)>0$.
With $V=\frac{v+v_*}2$ and $r=|v-v_*|$, for almost all $(V,r)$ the function
$\psi(k)=\phi(V+\frac r2k)+\phi(V-\frac r2k)$ on $S^2$ satisfies
$b_1\psi(k)=\int_{S^2}b(k\cdot\sigma)\psi(\sigma)\rd\sigma$. By the Funk--Hecke formula
this integral operator acts on the spherical harmonics of degree $n\ge1$ as the multiplication by
$2\pi\int_{-1}^1b(s)\mathsf P_n(s)\rd s<b_1$, where $\mathsf P_n$ is the Legendre polynomial. So
$\psi$ is constant, and $\phi$ satisfies the same identity for almost all $\sigma\in S^2$, as in
the case $b>0$. The other part of the argument in \cite{Guo03} is a compactness argument, which in
our setting is the following. Suppose that \eqref{eq:coer} fails for $\theta=1$, $u=0$. Then there
are $\mathsf f_n$ with $\int\nu\mathsf f_n^2=1$ and
$\int\mathsf f_n(\nu-\mathsf K)\mathsf f_n\to0$, such that $\mu^{1/2}\mathsf f_n$ has vanishing
moments against $1,x,|x|^2$, and we may assume that $\mathsf f_n$ converges weakly to $\mathsf f$
in $L^2(\nu\rd x)$. By Proposition~\ref{prop:rows} with $\alpha=\varkappa=s=0$,
Lemma~\ref{lem:schur} and Lemma~\ref{lem:l}, removing $k^m$ and restricting $l$ to
$|x|,|y|\le R$ costs at most $C(m^{3+\gamma}+m^{\gamma-1}/R)$ in the form norm on
$L^2(\nu\rd x)$. We take first $m$ small and then $R$ large. The remaining kernel
is Hilbert--Schmidt, since $|x-y|^{-1}$ is locally square integrable. So
$\int\mathsf f\mathsf K\mathsf f=\lim\int\mathsf f_n\mathsf K\mathsf f_n=1$, and
$0\le\int\mathsf f(\nu-\mathsf K)\mathsf f=\int\nu\mathsf f^2-1\le0$. Hence $\mathsf f$ belongs
to the null space, $\mathsf f\ne0$, and $\mu^{1/2}\mathsf f$ has vanishing moments, which is a
contradiction. The general case follows by scaling.

We fix exponents
\begin{equation}\label{eq:exps}
0<q_-<q_1<q<\tfrac1{4\theta_+},\qquad
\tfrac14<\varsigma_A,\quad\varsigma_A+b_0\theta_+<\varsigma_{N-1}<\dots<\varsigma_1<\varsigma_0
<\tfrac12,\qquad b_0>0 .
\end{equation}
The first group belongs to weights which do not depend on the leaf, and $q_1$, $q$ will decrease
slowly in $\sigma$, such that \eqref{eq:exps} holds with fixed gaps. The numbers of the second
group are constants. They are used only relative to the temperature of the leaf, in the exponents
\[
q_A=\frac{\varsigma_A}\theta,\qquad q_{B,k}=\frac{\varsigma_k}\theta\quad(0\le k\le N-1),\qquad
\tfrac1{4\theta}<q_A<q_A+b_0<q_{B,k}<\tfrac1{2\theta} .
\]
So there is no condition on $\theta_+/\theta_-$. The results of this section concern one leaf, and
of the exponents $q_A$, $q_{B,k}$ their proofs use only the last chain of inequalities, with gaps
which
are bounded from below. So they hold for all exponents with this property, for instance for
exponents which are fixed in $\sigma$ while $\theta$ changes slightly. The
constants in this subsection and in Subsection~\ref{sec:bil} depend on $\gamma$, $b$, $U$,
$\theta_\pm$ and on the
gaps in \eqref{eq:exps}, and they are uniform in $p$. For an exponent $q_*\ge0$ let
$w_*=e^{q_*|z|^2}$, and
\[
|f|_{w_*}^2=\int w_*^2f^2\rd z,\qquad|f|_{\nu,w_*}^2=\int\br z^\gamma w_*^2f^2\rd z .
\]
In particular $w=e^{q|z|^2}$, $w_1=e^{q_1|z|^2}$, $w_A=e^{q_A|z|^2}$,
$w_{B,k}=e^{q_{B,k}|z|^2}$, and we write $q_B$, $w_B$ for $q_{B,0}$, $w_{B,0}$. The weights $w_A$
and
$w_{B,k}$ depend on the leaf, and $w_A\le w_{B,N-1}\le\dots\le w_{B,0}=w_B$. For
$q_*\ge q_-$ we have $|P_pf|\le C|f|_{\nu,w_*}$. In the normalized variables
\begin{equation}\label{eq:ratio}
\frac{w_*(z)M_p(z)^{1/2}}{w_*(z')M_p(z')^{1/2}}
=e^{\alpha(|x|^2-|x'|^2)+2q_*\theta^{1/2}u\cdot(x-x')},\qquad\alpha=q_*\theta-\tfrac14 .
\end{equation}

\begin{lem}\label{lem:K}
Let $q_-\le q_*$ and $q_*\theta\le\frac12-s_1$ with $s_1>0$. For every $m\in(0,1]$ the kernel
$\kappa_*(z,z')=w_*(z)K_p(z,z')/w_*(z')$ is a sum $\kappa^c+\kappa^m$, where the row sums
(integrals in $z'$) and the column sums (integrals in $z$) of $|\kappa^c|$ are at most
$Cm^{\gamma-1}\br\cdot^{-2}\nu_p$, and
those of $|\kappa^m|$ are at most $Cm^{3+\gamma}\nu_p$. The same holds for the row sums after
multiplication by $\br z^4\br{z'}^{-4}$. Here $C$ depends also on $s_1$.
\end{lem}
\begin{proof}
The parts $\kappa^c$, $\kappa^m$ are those with the kernels $l$, $k^m$ in place of $k$.
By \eqref{eq:ratio} the weight ratio is at most $e^{\alpha(|x|^2-|x'|^2)+\varkappa|x-x'|}$ with
$-\frac14+q_-\theta_-\le\alpha\le\frac14-s_1$, so $|\alpha|\le\alpha_0<\frac14$. The row and column
sums are those of Proposition~\ref{prop:rows} with exponents $\pm\alpha$, and with $s=0$ or
$s=-4$ there.
We use
Lemma~\ref{lem:nu} and that $1+|x|$ and $\br z$ are comparable.
\end{proof}

The exponent $q_*$ may depend on $\theta$.
The lemma covers both cases $q_*\theta<\frac14$ and $q_*\theta>\frac14$, that is, weights which
are weaker or stronger than $M_p^{-1/2}$. In an estimate in $L^1_z$ we need the supremum over
$p$ under the integral.

\begin{lem}[Envelope of the kernels]\label{lem:env}
Let $\mathcal K^c$, $\mathcal K^m$ be the suprema over $|u|\le U$, $\theta\in[\theta_-,\theta_+]$
of the absolute values of the two parts of the kernel $K_p(z,z')$, those with $l$ and with $k^m$,
multiplied by $w_1(z)/w_1(z')$ and by $e^{\varkappa'|z-z'|}$, $\varkappa'\ge0$. Their row and
column sums have the bounds of Lemma~\ref{lem:K} with $\br\cdot^\gamma$ in place of $\nu_p$, and
with $C$ depending also on $\varkappa'$. For every $\epsilon>0$
there
are $m$ and $R$ with
\[
\int_{|z|>R}(\mathcal K^c+\mathcal K^m)(z,z')\rd z\le\epsilon\br{z'}^\gamma\qquad(z'\in\R^3).
\]
\end{lem}
\begin{proof}
By Lemma~\ref{lem:l} and the computation in the proof of Proposition~\ref{prop:rows}, the first
kernel is at most
$Cm^{\gamma-1}v^{-1}(1+|x|+|x'|)^{\gamma-1}e^{-\vartheta(v^2+4\zeta_1^2)+Cv}$ with $v=|x-x'|=
\theta^{-1/2}|z-z'|$ and
\[
\zeta_1=\frac{|x'|^2-|x|^2}{2v}=\theta^{-1/2}(\zeta_0-u\cdot e),\qquad
\zeta_0=\frac{|z'|^2-|z|^2}{2|z-z'|},\quad e=\frac{z'-z}{|z'-z|}.
\]
Since $(\zeta_0-u\cdot e)^2\ge\frac12\zeta_0^2-U^2$, the supremum is at most
$Cm^{\gamma-1}|z-z'|^{-1}(1+|z|+|z'|)^{\gamma-1}e^{-c(|z-z'|^2+\zeta_0^2)}$, and
Lemma~\ref{lem:53} bounds its row and column sums. The pointwise bound of $k^m$ in the proof of
Proposition~\ref{prop:rows} is supported in $|z-z'|\le\theta_+^{1/2}m$ and
decreases in $v$, so it has an envelope of the same form with
the factor $e^{-c|z|^2}$ and row and column sums $\le Cm^{3+\gamma}\br\cdot^\gamma$. For the last
claim we fix $m$ first. If $|z'|\ge R/2$, the column sum of $\mathcal K^c$ is at most
$Cm^{\gamma-1}R^{-2}\br{z'}^\gamma$. If $|z'|<R/2$, then $|z-z'|\ge R/2$ and half of the
Gaussian factor in $|z-z'|$ is at most $e^{-cR^2}$. So the column sum is at most
$Cm^{\gamma-1}e^{-cR^2}\br{z'}^\gamma$.
\end{proof}

\begin{lem}\label{lem:Kinf}
Let $q_*$ and $q_\sharp$ satisfy the conditions of Lemma~\ref{lem:K}, and let
$w_\sharp=e^{q_\sharp|z|^2}$. For every $\epsilon>0$ there is $C_\epsilon$ such that
\[
\br z^4w_*(z)|K_pf(z)|\le\nu_p(z)\big(\epsilon\,\|\br\cdot^4w_*f\|_{L^\infty}
+C_\epsilon|f|_{w_\sharp}\big)
\qquad(z\in\R^3).
\]
\end{lem}
\begin{proof}
We split $K_p$ as in Lemma~\ref{lem:K}. The row sums with the factor $\br z^4\br{z'}^{-4}$ bound
the left side by $C_1\nu_p(m^{\gamma-1}\br z^{-2}+m^{3+\gamma})\|\br\cdot^4w_*f\|_{L^\infty}$. We
fix $m$ with
$C_1m^{3+\gamma}\le\epsilon/2$ and then $\rho\ge1$ with $C_1m^{\gamma-1}\rho^{-2}\le\epsilon/2$.
This proves the claim for $|z|\ge\rho$. For $|z|<\rho$ the part with $\kappa^m$ is treated in the
same way, and
$w_*(z)\le C_\rho$. So we may bound the part with $\kappa^c$ with the weight ratio
$w_\sharp(z)/w_\sharp(z')$, by the Cauchy--Schwarz inequality. By Lemma~\ref{lem:l} and the
computation at the beginning of the proof of Proposition~\ref{prop:rows}, with $v=|x-x'|$ and
$\vartheta>0$, it is at most
\[
Cm^{\gamma-1}\Big(\int v^{-2}e^{-2\vartheta v^2+2\varkappa v}\rd x'\Big)^{1/2}|f|_{w_\sharp}\le
C_m|f|_{w_\sharp},
\]
since $v^{-2}$ is locally integrable on $\R^3$. As $\br z^4\le C_\rho\nu_p(z)$ on $|z|<\rho$, this
completes the proof.
\end{proof}

\subsubsection{Dissipation in the three weights}
For $R_A\ge1$ let
\begin{equation}\label{eq:defB}
Bf=-\nu_pf+\ind_{|z|>R_A}K_pf ,\qquad L_pf=Bf+\ind_{|z|\le R_A}K_pf .
\end{equation}
Inside collision integrals $B$ denotes the kernel $|v-v_*|^\gamma b(\cos\theta)$, and $B$ applied
to a function is the operator \eqref{eq:defB}.

\begin{prop}[The operator $B$]\label{prop:B}
There is $R_A$, depending only on the quantities named after \eqref{eq:exps}, such that for every
$q_*\in[q_-,q]$ and all $f$
\[
\int(Bf)\,f\,w_*^2\rd z\le-\tfrac12\int\nu_pf^2w_*^2\rd z,\qquad
\br z^4w_*\ind_{|z|>R_A}|K_pf|\le\frac{\nu_p}{2e^{2+U}}\,\|\br\cdot^4w_*f\|_{L^\infty} .
\]
\end{prop}
\begin{proof}
By Lemma~\ref{lem:K}, on $|z|>R_A$ the row sums of $|\kappa^c|$ are at most
$Cm^{\gamma-1}R_A^{-2}\nu_p$, and its
column sums are at most $Cm^{\gamma-1}\nu_p$. By Lemma~\ref{lem:schur}
\[
\Big|\int_{|z|>R_A}(K_pf)fw_*^2\rd z\Big|\le
C\big(m^{\gamma-1}R_A^{-1}+m^{3+\gamma}\big)\int\nu_pf^2w_*^2\rd z .
\]
We fix $m$ and then $R_A$, such that the factor is at most $\frac12$. The second claim follows in
the same way from the row sums with the factor $\br z^4\br{z'}^{-4}$.
\end{proof}

We enlarge $R_A$ below in Lemma~\ref{lem:clock}, where only the same quantities enter. For
$R\ge1$ let
\[
\omega_R(z)=\omega_0(|z|/R),\qquad\chi_R(z)=\exp\{-b_0(4R^2-|z|^2)_+\},
\]
with $\omega_0$ nonincreasing, $\omega_0=1$ on $[0,3]$, $\omega_0=0$ on $[4,\infty)$,
$|\omega_0'|\le2$. We use the weights
\begin{equation}\label{eq:weights}
W=\omega_R^2M_p^{-1}+\chi_R^2w_A^2,\qquad W_{B,k}=A_B\,\omega_{R_B}^2M_p^{-1}+w_{B,k}^2 ,
\end{equation}
where $R$ will grow in time and $A_B,R_B\ge1$ are constants. In the rest of this section $w_B$,
$W_B$ stand for any of the weights $w_{B,k}$, $W_{B,k}$, and no constant depends on $k$. We use the
norms
\[
\|f\|_\nu^2=\int\br z^\gamma f^2W\rd z,\qquad\|f\|_{\nu,G}^2=\int\br z^\gamma f^2\chi_R^2w_A^2\rd
z .
\]
By $\varsigma_A,\varsigma_k>\frac14$ there are $c_1>0$ and $C$ with
\begin{equation}\label{eq:Mw}
M_p^{-1}\le C\,e^{-2c_1|z|^2}\min\{w_A^2,w_B^2\},\qquad M_p^{-1}\le CW .
\end{equation}
The second bound follows from the first one, since $\omega_R=1$ on $|z|\le3R$ and $\chi_R=1$ on
$|z|\ge2R$. Moreover $c\,w_B^2\le W_B\le Cw_B^2$ and $W\le Cw_B^2$ by \eqref{eq:Mw} and
$q_A<q_B$. Finally $w^2\le CW$: on $|z|\le3R$ we have $w^2\le CM_p^{-1}$ since
$2q<\frac1{2\theta_+}$, and on $|z|\ge2R$ we have $w^2\le w_A^2$ since
$q<\frac1{4\theta_+}<q_A$. The constants do
not depend on $R$ and $p$, and those in the bounds of $W_B$ depend on $A_B$.

\begin{prop}[Two-zone weights]\label{prop:twozone}
There are $c_2,c_3>0$ and $C,R_*$, uniform in $p$ and independent of $R$, such that the
following holds.

(i) If $R\ge R_*$, then for every $f$ with vanishing moments against $1,z,|z|^2$
\[
2\int(L_pf)fW\rd z\le-c_2\|f\|_\nu^2 .
\]

(ii) The constants $A_B$, $R_B$ can be chosen such that for all $f$
\[
2\int(L_pf)fW_B\rd z\le-c_3|f|_{\nu,w_B}^2+C|P_pf|^2 .
\]
\end{prop}
\begin{proof}
Let $g=M_p^{-1/2}f$. By Lemma~\ref{lem:schur} and Proposition~\ref{prop:rows} with
$\alpha=\varkappa=s=0$, $m=1$,
\begin{equation}\label{eq:schurk}
\iint|\tilde k_p|\,|G(z')H(z)|\rd z'\rd z\le
C\Big(\int\nu_pG^2\Big)^{1/2}\Big(\int\nu_pH^2\Big)^{1/2}.
\end{equation}

\emph{Step 1: the core.} Let $\omega=\omega_R$. Since $\tilde k_p$ is symmetric,
\[
\int(L_pf)\,\omega^2f\,M_p^{-1}=\int L_p(\omega f)\,\omega f\,M_p^{-1}
+\frac12\iint\tilde k_p(z,z')g(z)g(z')\big(\omega(z)-\omega(z')\big)^2\rd z\rd z' .
\]
By \eqref{eq:coer} the first term is at most
$-\frac{\delta_0}2\int\nu_p\omega^2f^2M_p^{-1}+C|P_p(\omega f)|^2$, and
$P_p(\omega f)=P_pf-P_p((1-\omega)f)$, where $|P_p((1-\omega)f)|\le
Ce^{-cR^2}(\int_{|z|\ge3R}\nu_pf^2
w_A^2)^{1/2}$. The integrand of the second term vanishes unless $\max\{|z|,|z'|\}\ge3R$. If both
points satisfy $|z|,|z'|\ge2R$, then $|g|\le Ce^{-4c_1R^2}w_A|f|$ at both points by
\eqref{eq:Mw}, and \eqref{eq:schurk} bounds this part by
$Ce^{-8c_1R^2}\int_{|z|\ge2R}\nu_pf^2w_A^2$. Otherwise
$|z-z'|\ge R$,
only the part $l$ of the kernel with $m=1$ contributes for $R\ge\theta_+^{1/2}$,
and by \eqref{eq:rowfar} with $\alpha=0$
this part is at most
$Ce^{-cR^2}\int\nu_pf^2M_p^{-1}$. Since $\chi_R=1$ on $|z|\ge2R$, we obtain with \eqref{eq:Mw},
for $R\ge\theta_+^{1/2}$,
\begin{equation}\label{eq:core}
\int(L_pf)\,\omega_R^2f\,M_p^{-1}\le-\frac{\delta_0}2\int\nu_p\omega_R^2f^2M_p^{-1}+C|P_pf|^2
+Ce^{-cR^2}\|f\|_\nu^2 .
\end{equation}
The same holds with $R_B$ in place of $R$ and $|f|_{\nu,w_B}$ in place of $\|f\|_\nu$, since only
\eqref{eq:Mw} for $w_B$ is used in addition.

\emph{Step 2: the tail.} Let $\mathsf w=\chi_Rw_A$ or $\mathsf w=w_B$. The function
$s\mapsto q_As-b_0(4R^2-s)_+$ has slope in $[q_A,q_A+b_0]$, so the ratio
$\mathsf w(z)/\mathsf w(z')$ is at most the
maximum of $w_*(z)/w_*(z')$ over $q_*\in\{q_A,q_A+b_0,q_B\}$, and Lemma~\ref{lem:K} applies to
the kernel $\mathsf w(z)|K_p(z,z')|/\mathsf w(z')$. We choose $m$ and $\rho_2\ge1$ such that its
restriction to
$|z|,|z'|\ge\rho_2$ has row and column sums at most $\frac14\nu_p$. We have
\[
\int(L_pf)f\mathsf w^2=-\int\nu_pf^2\mathsf w^2+I,\qquad
I=\iint\tilde k_p(z,z')g(z')\,M_p(z)^{1/2}f(z)\mathsf w^2(z)\rd z'\rd z .
\]
(a) The part of $I$ with $|z|,|z'|\ge\rho_2$ is at most $\frac14\int\nu_pf^2\mathsf w^2$.

(b) The part with $|z|<\rho_2$. The integrand is $\tilde k_pg(z')g(z)\,\mathsf w^2M_p(z)$, where
$\mathsf w^2M_p\le C$ in the case $\mathsf w=w_B$, and $\mathsf w^2M_p\le Ce^{-8b_0R^2}$ in the
case $\mathsf w=\chi_Rw_A$. By \eqref{eq:schurk} it is at most
$C(\int\nu_pg^2)^{1/2}(\int_{|z|<\rho_2}\nu_pg^2)^{1/2}$,
respectively $Ce^{-8b_0R^2}\int\nu_pg^2$.

(c) The part with $|z|\ge\rho_2$, $|z'|<\rho_2$. The integrand is
$\tilde k_p(z,z')g(z')\,(\mathsf wf)(z)\,\Psi(z)$ with $\Psi=\mathsf wM_p^{1/2}$. In the case
$\mathsf w=w_B$ we use $\Psi(z)\le C\Psi(z)/\Psi(z')$ and Lemma~\ref{lem:K}, and obtain the bound
$C(\int_{|z'|<\rho_2}\nu_pg^2)^{1/2}(\int\nu_pf^2w_B^2)^{1/2}$. In the case $\mathsf w=\chi_Rw_A$
we claim that
\[
\Psi(z)\le Ce^{-c_4R^2}\,e^{\alpha'(|x|^2-|x'|^2)+C|x-x'|}\qquad(|z'|<\rho_2)
\]
with some $\alpha'<\frac14$ and $c_4>0$. Let $\alpha_+=\varsigma_A+b_0\theta_+-\frac14<\frac14$ and
$\alpha'=\frac12(\alpha_++\frac14)$. By \eqref{eq:ratio} with $q_*=q_A+b_0$ and
$\chi_R\le1$,
\[
\Psi(z)\le C\chi_R(z)e^{-b_0|z|^2}e^{\alpha_+|x|^2+C|x|} ,
\]
since $(q_A+b_0)\theta-\frac14\le\alpha_+$.
For $|z|\le2R$ we have $\chi_R(z)e^{-b_0|z|^2}=e^{-4b_0R^2}$. For $|z|>2R$ we have $|x|\ge cR$
for $R\ge R_*$, so $e^{\alpha_+|x|^2}\le e^{\alpha'|x|^2-c R^2}$. Since $|x'|\le C$, this proves
the claim. By Proposition~\ref{prop:rows} and Lemma~\ref{lem:schur} the part (c) is at most
$Ce^{-c_4R^2}(\int\nu_pg^2)^{1/2}(\int\nu_pf^2\mathsf w^2)^{1/2}$.

By \eqref{eq:Mw}, $\int\nu_pg^2\le C\|f\|_\nu^2$ and $\int\nu_pg^2\le C|f|_{\nu,w_B}^2$. With
Young's inequality
\begin{align*}
\int(L_pf)f\chi_R^2w_A^2&\le-\tfrac12\int\nu_pf^2\chi_R^2w_A^2+Ce^{-cR^2}\|f\|_\nu^2,\\
\int(L_pf)fw_B^2&\le-\tfrac12\int\nu_pf^2w_B^2+C_5\int_{|z|<\rho_2}\nu_pf^2M_p^{-1} .
\end{align*}

\emph{Step 3: conclusion.} For (i) we add the first of these bounds and \eqref{eq:core} with
$P_pf=0$, and
take $R_*$ large. For (ii) we first choose $A_B$ with $A_B\delta_0\ge4C_5$, then
$R_B\ge\theta_+^{1/2}$ with $3R_B\ge\rho_2$ such that
$A_BCe^{-cR_B^2}|f|_{\nu,w_B}^2\le\frac18\int\nu_pf^2w_B^2$, and add the second bound and $A_B$
times \eqref{eq:core}.
\end{proof}

The gain terms will be cut off at a large radius $L$. The part which is removed is small in the
strong norms.
\begin{lem}[Exterior part of $K_p$]\label{lem:extK}
For every $\epsilon>0$ there is $L_\epsilon$, depending on $\epsilon$ and on the quantities named
after \eqref{eq:exps}, such that for $L\ge\max\{L_\epsilon,8R,8R_B\}$ and all $f$, $g$
\[
\int_{|z|\ge\frac34L}|K_pf|\,|g|\,W\rd z\le\epsilon\|f\|_\nu\|g\|_\nu,\qquad
\int_{|z|\ge\frac34L}|K_pf|\,|g|\,W_B\rd z\le\epsilon|f|_{\nu,w_B}|g|_{\nu,w_B}.
\]
\end{lem}
\begin{proof}
On $|z|\ge\frac34L$ the weights are $W=w_A^2$ and $W_B=w_B^2$. Let $\mathsf w=\chi_Rw_A$ or
$\mathsf w=w_B$. As in Step~2 of the preceding proof, Lemma~\ref{lem:K} applies to
$\mathsf w(z)|K_p(z,z')|/\mathsf w(z')$. On $|z|\ge\frac34L$ the row sums of the first part are at
most $Cm^{\gamma-1}L^{-2}\nu_p$ and its column sums at most $Cm^{\gamma-1}\nu_p$, and those of the
second part are at most $Cm^{3+\gamma}\nu_p$. We apply Lemma~\ref{lem:schur} to each part, and the
integrals are at most
$C(m^{\gamma-1}L^{-1}+m^{3+\gamma})$ times the norms, since $\mathsf w^2\le W$, respectively
$\mathsf w^2\le W_B$, on $\R^3$. We fix $m$ and then $L_\epsilon$.
\end{proof}

\subsection{Bilinear estimates}\label{sec:bil}
For $-3<\gamma<0$ let $\Phi(w)=|w|^{\gamma}$, $\Phi_n=\Phi\mathbf 1_{|w|\le1}$,
$\Phi_f=\Phi-\Phi_n$. We write $Q=Q^+-Q^-$ with $Q^+(f,g)=\iint Bf'_*g'$ and $Q^-(f,g)=g\iint
Bf_*=b_1\,g\,(\Phi*f)$, and $\Qa(f,g)=Q^+(|f|,|g|)+Q^-(|f|,|g|)$. All bounds of this subsection
are bounds of $\Qa$.

\subsubsection{The loss part}
\begin{lem}\label{lem:loss}
For measurable $c,f,h$ and a weight $\mathsf W\ge0$,
\[
\Big|\int c\,(\Phi*f)\,h\,\mathsf W\rd z\Big|\le\frac{4\pi}{3+\gamma}
\|c\mathsf Wh\|_{L^2}\|f\|_{L^2}
+\|c\mathsf Wh\|_{L^1}\|f\|_{L^1}.
\]
If $\mathsf W\ge e^{2q'|z|^2}$ for some $q'>0$, then
$\|f\|_{L^1}+\|f\|_{L^2}\le C(q',\gamma)\,\|\br z^{\gamma/2}\mathsf W^{1/2}f\|_{L^2}$.
\end{lem}
\begin{proof}
We have $\Phi*f=\Phi_n*f+\Phi_f*f$ with $\|\Phi_n\|_{L^1}=4\pi/(3+\gamma)$, finite since
$\gamma>-3$, and $0\le\Phi_f\le1$. By Young's inequality
$\|\Phi_n*f\|_{L^2}\le\|\Phi_n\|_{L^1}\|f\|_{L^2}$, and $|\Phi_f*f|\le\|f\|_{L^1}$. The first
claim follows by the Cauchy--Schwarz inequality. For the second, $|f|=
(\br z^{\gamma/2}\mathsf W^{1/2}|f|)\,\br z^{-\gamma/2}\mathsf W^{-1/2}$, and
$\br z^{-\gamma/2}\mathsf W^{-1/2}\le\br z^{3/2}e^{-q'|z|^2}$ belongs to $L^2\cap L^\infty$. This
completes the proof.
\end{proof}

No derivative in $z$ is used: the singularity $|w|^\gamma$ is integrable since $\gamma>-3$.

\subsubsection{The gain part}

\begin{lem}[Pre-post change]\label{lem:prepost}
For measurable $f,g,\varphi\ge0$,
\[
\int Q^+(f,g)\varphi\rd v=\iiint B\,f(v_*)g(v)\varphi(v')\rd\sigma\rd v_*\rd v .
\]
\end{lem}
\begin{proof}
In the variables $V=\frac{v+v_*}2$, $w=v-v_*=rk$ ($r>0$, $k\in S^2$) we have
$\rd v\rd v_*\rd\sigma=r^2\rd V\rd r\rd k\rd\sigma$, and $v'=V+\frac r2\sigma$,
$v'_*=V-\frac r2\sigma$, $\cos\theta=k\cdot\sigma$. The map $(V,r,k,\sigma)\mapsto
(V,r,\sigma,k)$ preserves this measure and $B$, and it exchanges $(v,v_*)$ with $(v',v'_*)$.
This completes the proof.
\end{proof}

\begin{lem}[Two changes of variables]\label{lem:cov}
Let $-3<\gamma<-1$ and $c_\gamma=8\pi\|b\|_\infty/(|\gamma|-1)$. For measurable $\varphi\ge0$,
\begin{align*}
\iint B(v-v_*,\sigma)\varphi(v')\rd\sigma\rd v&\le c_\gamma\,(\Phi*\varphi)(v_*)
\qquad(v_*\ \text{fixed}),\\
\iint B(v-v_*,\sigma)\varphi(v')\rd\sigma\rd v_*&\le c_\gamma\,(\Phi*\varphi)(v)
\qquad(v\ \text{fixed}),
\end{align*}
with equality if $b\equiv\|b\|_\infty$.
\end{lem}
\begin{proof}
Fix $v_*$ and $\sigma$, and let $w=v-v_*$, $y=v'-v_*=\frac12(w+|w|\sigma)$. The map $w\mapsto
y$ is injective on $\R^3\setminus\{w=-s\sigma,\ s\ge0\}$, with image $\{y\cdot\sigma>0\}$
and inverse $|w|=|y|^2/(y\cdot\sigma)$, $w=2y-|w|\sigma$. Its Jacobian matrix is
$\frac12(I+\sigma\otimes\hat w)$, with determinant $\frac18(1+\sigma\cdot\hat w)$. Since
$y\cdot\sigma=\frac12|w|(1+\sigma\cdot\hat w)$ and $|y|^2=\frac12|w|^2(1+\sigma\cdot\hat w)$,
we have $1+\sigma\cdot\hat w=2\cos^2\psi$ and $|w|=|y|/\cos\psi$, where $\cos\psi=
\hat y\cdot\sigma>0$. Hence $\rd w=4\cos^{-2}\psi\rd y$ and
$|w|^\gamma=|y|^\gamma\cos^{|\gamma|}\psi$, so that
\[
\int B\varphi(v')\rd v\le4\|b\|_\infty\int_{y\cdot\sigma>0}|y|^\gamma
(\hat y\cdot\sigma)^{|\gamma|-2}\varphi(v_*+y)\rd y .
\]
We integrate in $\sigma$ and use $\int_{\hat y\cdot\sigma>0}(\hat y\cdot\sigma)^{|\gamma|-2}\rd\sigma=
2\pi\int_0^1s^{|\gamma|-2}\rd s=2\pi/(|\gamma|-1)$, finite since $|\gamma|>1$. This proves the
first bound, by Tonelli's theorem. For the second, fix $v$ and $\sigma$. With $w=v_*-v$ we have
$v'-v=\frac12(w+|w|\sigma)$, and the same computation applies. For $b$ constant all
inequalities are equalities.
\end{proof}

\begin{lem}\label{lem:conv}
For $z_0\in\R^3$, $\br z_0:=\br{z-z_0}$ and $m>3$,
$\Phi*\br\cdot_0^{-m}\le C_m\br\cdot_0^{\gamma}$
with $C_m=C(m,\gamma)$.
\end{lem}
\begin{proof}
By translation we may take $z_0=0$. On $\{|v-v_*|\le\br v/2\}$ we have $\br{v_*}\ge\br v/4$,
so this part is at most $4^m\br v^{-m}\int_{|w|\le\br v/2}|w|^\gamma\rd w\le C\br
v^{3+\gamma-m}\le C\br v^\gamma$. On the complement $|v-v_*|^\gamma\le2^{-\gamma}\br
v^\gamma$, and $\int\br{v_*}^{-m}\rd v_*<\infty$. This completes the proof.
\end{proof}

For $z_0\in\R^3$ and $\lambda>0$ let $\mathsf W(z)=e^{2\lambda|z-z_0|^2}$ and
\[
\|f\|_{\nu,\mathsf W}=\big\|\br z_0^{\gamma/2}\mathsf W^{1/2}f\big\|_{L^2},\qquad
\Nn(f)=\big\|\br z_0^{4}\mathsf W^{1/2}f\big\|_{L^\infty}.
\]

\begin{prop}[Trilinear bound]\label{prop:tri}
Let $-3<\gamma<-1$ and $b$ bounded. There is $C_*=C(\gamma,\|b\|_\infty,\lambda)$, independent of
$z_0$ and nonincreasing in $\lambda$, such that for all $f_1,f_2,h$
\[
\Big|\int Q(f_1,f_2)\,h\,\mathsf W\rd z\Big|\le C_*\min\big\{\Nn(f_1)\|f_2\|_{\nu,\mathsf W},\
\Nn(f_2)\|f_1\|_{\nu,\mathsf W}
\big\}\,\|h\|_{\nu,\mathsf W} .
\]
\end{prop}
\begin{proof}
Let $X=|f_1|\mathsf W^{1/2}$, $Y=|f_2|\mathsf W^{1/2}$, $H=|h|\mathsf W^{1/2}$.

\emph{Gain part.} By conservation of momentum and energy,
$|v'-z_0|^2\le|v-z_0|^2+|v_*-z_0|^2$, hence $\mathsf W(v')\le \mathsf W(v)\mathsf W(v_*)$ and
$\mathsf W(v')\le \mathsf W^{1/2}(v')\mathsf W^{1/2}(v)\mathsf W^{1/2}(v_*)$. By
Lemma~\ref{lem:prepost}, $|\int Q^+(f_1,f_2)h\mathsf W|\le I:=\iiint B\,X(v_*)Y(v)H(v')$. If
$\Nn(f_1)<\infty$, then $X\le \Nn(f_1)\br\cdot_0^{-4}$ and, by the Cauchy--Schwarz inequality,
\[
I\le \Nn(f_1)\Big(\iiint B\br{v_*}_0^{-4}Y(v)^2\Big)^{1/2}
\Big(\iiint B\br{v_*}_0^{-4}H(v')^2\Big)^{1/2}.
\]
The first integral is at most $b_1\int Y^2(\Phi*\br\cdot_0^{-4})\le
b_1C_4\|f_2\|_{\nu,\mathsf W}^2$ by Lemma~\ref{lem:conv}. By the first bound of
Lemma~\ref{lem:cov}, the second is at most
$c_\gamma\int\br{v_*}_0^{-4}(\Phi*H^2)(v_*)\rd v_*=c_\gamma\int H^2(\Phi*\br\cdot_0^{-4})\le
c_\gamma C_4\|h\|_{\nu,\mathsf W}^2$. If $\Nn(f_2)<\infty$, we exchange the roles of $v$ and
$v_*$ and use the second bound of Lemma~\ref{lem:cov}.

\emph{Loss part.} We have $\int Q^-(f_1,f_2)h\mathsf W=b_1\int f_2(\Phi*f_1)h\mathsf W$. If
$\Nn(f_1)<\infty$, then $|f_1|\le \Nn(f_1)\br\cdot_0^{-4}$ since $\mathsf W\ge1$, so
$\Phi*|f_1|\le C_4\Nn(f_1)\br\cdot_0^\gamma$ and the integral is at most
$b_1C_4\Nn(f_1)\|f_2\|_{\nu,\mathsf W}\|h\|_{\nu,\mathsf W}$. If $\Nn(f_2)<\infty$, then
$|f_2|\mathsf W\,|h|\le \Nn(f_2)
\br\cdot_0^{-4}H$. We use Lemma~\ref{lem:loss} with $c=1$, $\mathsf W=1$, applied to the functions
$\Nn(f_2)\br\cdot_0^{-4}H$ and $f_1$:
\[
\Big|\int f_2(\Phi*f_1)h\mathsf W\Big|\le \Nn(f_2)\Big(\frac{4\pi}{3+\gamma}
\|\br\cdot_0^{-4}H\|_{L^2}\|f_1\|_{L^2}+\|\br\cdot_0^{-4}H\|_{L^1}\|f_1\|_{L^1}\Big).
\]
Since $-4<\gamma/2$, $\|\br\cdot_0^{-4}H\|_{L^2}\le\|h\|_{\nu,\mathsf W}$, and
$\|\br\cdot_0^{-4}H\|_{L^1}\le\|\br\cdot_0^{-4-\gamma/2}\|_{L^2}\|h\|_{\nu,\mathsf W}$. Finally
$\|f_1\|_{L^1}+\|f_1\|_{L^2}\le C(\lambda,\gamma)\|f_1\|_{\nu,\mathsf W}$ by Lemma~\ref{lem:loss}
(centered at $z_0$, by translation). This completes the proof.
\end{proof}

\subsubsection{Two-zone weights}
Let $W$, $W_B$ be the weights \eqref{eq:weights}, $W_G=\chi_R^2w_A^2$, and
\[
\|f\|_{\nu,M}=\|\br z^{\gamma/2}\omega_RM_p^{-1/2}f\|_{L^2},\qquad
\Nn_+(f)=\|\br z^{4}e^{(q_A+b_0)|z|^2}f\|_{L^\infty},\qquad \Nn_B(f)=\|\br z^4w_Bf\|_{L^\infty},
\]
so that $\|f\|_\nu$ is comparable to $\|f\|_{\nu,M}+\|f\|_{\nu,G}$ and $\Nn_+\le\Nn_B$. All
norms are taken on one leaf, with the exponents of this leaf.
\begin{lem}\label{lem:twozone}
There is $C_+$, independent of $R\ge1$ and of $p$ in the range above, such that
\begin{align*}
\int \Qa(f_1,f_2)\,|h|\,W_G\rd z&\le C_+\min\big\{\Nn_+(f_1)\|f_2\|_{\nu},\
\Nn_+(f_2)\|f_1\|_{\nu}\big\}\|h\|_{\nu,G},\\
\int \Qa(f_1,f_2)\,|h|\,W\rd z&\le C_+\min\big\{\Nn_+(f_1)\|f_2\|_{\nu},\
\Nn_+(f_2)\|f_1\|_{\nu}\big\}\|h\|_{\nu},\\
\int \Qa(f_1,f_2)\,|h|\,W_B\rd z&\le C_+\min\big\{\Nn_B(f_1)|f_2|_{\nu,w_B},\
\Nn_B(f_2)|f_1|_{\nu,w_B}\big\}|h|_{\nu,w_B}.
\end{align*}
\end{lem}
\begin{proof}
\emph{Tail weight.} Write $W_G=e^{2\Psi(|z|^2)}$, $\Psi(s)=q_As-b_0(4R^2-s)_+$. The function
$\hat\Psi=\Psi+4b_0R^2=q_As+b_0\min\{s,4R^2\}$ is concave, nondecreasing and vanishes at $0$,
hence subadditive, and $\hat\Psi(s)\le(q_A+b_0)s$. Since $|v'|^2\le|v|^2+|v_*|^2$ and $\Psi$ is
nondecreasing,
\[
\Psi(|v'|^2)\le\hat\Psi(|v|^2)+\hat\Psi(|v_*|^2)-4b_0R^2=\Psi(|v|^2)+\hat\Psi(|v_*|^2),
\]
and symmetrically with $v$, $v_*$ exchanged. Hence $W_G(v')\le e^{\Psi(v')}e^{\Psi(v)}
e^{\hat\Psi(v_*)}$, where we write $\Psi(v)$ for $\Psi(|v|^2)$. If $\Nn_+(f_1)<\infty$, then
$X=|f_1|e^{\hat\Psi}\le \Nn_+(f_1)\br\cdot^{-4}$, and by Lemma~\ref{lem:prepost}
$|\int Q^+(f_1,f_2)hW_G|\le\iiint BX(v_*)Y(v)H(v')$ with $Y=|f_2|e^\Psi$, $H=|h|e^\Psi$. The
proof of Proposition~\ref{prop:tri} (gain part, $z_0=0$) bounds this by
$(b_1c_\gamma)^{1/2}C_4\Nn_+(f_1)\|f_2\|_{\nu,G}\|h\|_{\nu,G}$. If $\Nn_+(f_2)<\infty$ we put
$X=|f_2|e^{\hat\Psi}$ at $v$, $Y=|f_1|e^\Psi$ at $v_*$, and use the second bound of
Lemma~\ref{lem:cov}. For the loss part $b_1\int f_2(\Phi*f_1)hW_G$ we argue as follows.
If $\Nn_+(f_1)<\infty$, then $\Phi*|f_1|\le C_4\Nn_+(f_1)\br\cdot^\gamma$
by Lemma~\ref{lem:conv}. If $\Nn_+(f_2)<\infty$, then $|f_2|W_G|h|\le \Nn_+(f_2)\br\cdot^{-4}H$
since $\Psi\le\hat\Psi$, and Lemma~\ref{lem:loss} (with $c=1$, $\mathsf W=1$) bounds the integral
by $C\Nn_+(f_2)\|h\|_{\nu,G}(\|f_1\|_{L^1}+\|f_1\|_{L^2})$. On $|z|\le3R$ we have $\omega_R=1$ and
$\br z^{-\gamma/2}M_p^{1/2}\in L^2\cap L^\infty$,
on $|z|\ge2R$ we have $\chi_R=1$ and
$\br z^{-\gamma/2}e^{-q_A|z|^2}\in L^2\cap L^\infty$, uniformly in $p$, hence
$\|f_1\|_{L^1}+\|f_1\|_{L^2}\le C(\|f_1\|_{\nu,M}+\|f_1\|_{\nu,G})$.

\emph{Core weight.} We apply Proposition~\ref{prop:tri} with $\mathsf W=M_p^{-1}$ (that is,
$z_0=u$,
$\lambda=1/(4\theta)\ge1/(4\theta_+)$, up to the factor $(2\pi\theta)^{3/2}$) to $f_1$, $f_2$ and
$\omega_R^2h$. Since $q_A>\frac1{4\theta}$, $\br{z-u}^4M_p^{-1/2}\le C\br z^4e^{(q_A+b_0)|z|^2}$,
so the norm $\Nn$ of Proposition~\ref{prop:tri} is at most $C\Nn_+$. The full norm
$\|\br{z-u}^{\gamma/2}M_p^{-1/2}f\|_{L^2}$ is at most $C(\|f\|_{\nu,M}+\|f\|_{\nu,G})$, because on
$|z|\ge3R$ we have $\chi_R=1$ and $M_p^{-1}\le Cw_A^2$ by \eqref{eq:Mw}. Finally
$\br{z-u}$ and $\br z$ are comparable within the factor $1+U$.

\emph{Weight $W_B$.} We apply Proposition~\ref{prop:tri} with $\mathsf W=w_B^2$, and with
$\mathsf W=M_p^{-1}$ to $f_1$, $f_2$ and
$\omega_{R_B}^2h$, and use $\br{z-u}^4M_p^{-1/2}\le C\br z^4w_B$ and \eqref{eq:Mw}.
\end{proof}

The $L^\infty$ factor carries the Gaussian $e^{(q_A+b_0)|z|^2}$, which is larger than $w_A$. With
the norm $\|\br z^4W^{1/2}f\|_{L^\infty}$
in place of $\Nn_+$ the first bound does not hold with a constant independent of $R$. Indeed, let
$u=0$, $|v'|=2R$ and $v'_*=0$, so that $|v|^2+|v_*|^2=4R^2$, and let $|v|,|v_*|\ge c_0R$. Then
$W_G^{1/2}(v')=e^{4q_AR^2}$, while $W^{1/2}(v)W^{1/2}(v_*)\le Ce^{(4q_A-c)R^2}$ with $c>0$
depending on $c_0$, since $\frac1{4\theta}<q_A$ and $b_0>0$. To choose the velocities, take
a density point $\lambda\in(-1,1)$ of $\{b\ge c_b'\}$ for some $c_b'>0$, and unit vectors
$k,e$ with $k\cdot e=\lambda$. Take $v=R(e+k)$, $v_*=R(e-k)$ and $\sigma=e$. Then
$v'=2Re$, $v_*'=0$. Let $f_1,f_2$ be the indicators of balls of radius $1/R$ about
$v_*,v$ and $h$ that of a ball of radius $10/R$ about $2Re$. For incoming velocities
in these balls and $|\sigma-e|<R^{-2}$ the outgoing velocity lies in the last ball.
For each such incoming pair the angles where $b\ge c_b'$ occupy at least $cR^{-4}$
of surface measure in this cap for large $R$. Indeed the incoming direction differs
from $k$ by $O(R^{-2})$, and in polar coordinates about this direction the cosine
ranges over an interval within $C R^{-2}$ of $\lambda$, with azimuthal length at most
$C R^{-2}$ in the cap. The exceptional cosines have measure $o(R^{-2})$. Thus in the
gain integral we lose at most powers of $R$, while the weights vary by bounded factors
on the balls. This proves the assertion.

The next lemma is used for the macroscopic part of the unknown, for which there is no dissipation.
\begin{lem}\label{lem:macro}
Let $m=M_pP$, where $P\in{\rm span}\{1,z,|z|^2\}$ has coefficients bounded by $a$. If
$\int F\psi\rd z=0$ for $\psi\in\{1,z_i,|z|^2\}$, then for $R\ge R_*$
\[
\int FmW\rd z=\int F\psi_mW_G\rd z,\qquad\|\psi_m\|_{\nu,G}\le Ce^{-cR^2}a .
\]
\end{lem}
\begin{proof}
Since $\int FmM_p^{-1}=0$, the identity holds with $\psi_m=(\omega_R^2-1)m/(M_pW_G)+m$. The first
part is supported in $|z|\ge3R$, where $W_G=w_A^2$, and it is at most $C|P|w_A^{-2}$. For the
second part we use
$\chi_R^2\le e^{-8b_0R^2}e^{2b_0|z|^2}$ and $\int M_p^2|P|^2e^{2(q_A+b_0)|z|^2}\rd z\le Ca^2$,
which holds since
$q_A+b_0<\frac1{2\theta}$.
\end{proof}

\subsubsection{A pointwise bound}
\begin{lem}[Pointwise bilinear bound]\label{lem:ptw}
Let $-3<\gamma<-1$, $b$ bounded and $w_*=e^{q_*|z|^2}$ with $q_*\ge0$. There is
$C_Q=C(\gamma,\|b\|_\infty)$, independent of $q_*$, such that for all measurable $f_1,f_2$
with finite norms on the right and almost every $v$ (every $v$ for continuous functions)
\[
\br v^4w_*(v)\big(Q^+(|f_1|,|f_2|)+Q^-(|f_1|,|f_2|)\big)(v)\le C_Q\br v^\gamma\,
\|\br\cdot^4w_*f_1\|_{L^\infty}\|\br\cdot^4w_*f_2\|_{L^\infty}.
\]
\end{lem}
\begin{proof}
We may assume that both norms on the right are equal to $1$.

\emph{Gain part.} By conservation of energy $|v|^2\le|v'|^2+|v'_*|^2$, hence
$w_*(v)\le w_*(v')w_*(v'_*)$ and
\[
w_*(v)Q^+(|f_1|,|f_2|)(v)\le\iint B\,\br{v'_*}^{-4}\br{v'}^{-4}\rd\sigma\rd v_* .
\]
At least one of $|v'|$, $|v'_*|$ is not smaller than $|v|/\sqrt2$, and the corresponding factor
is at most $4\br v^{-4}$. Hence the integral is at most
$4\br v^{-4}\iint B\,(\br{v'}^{-4}+\br{v'_*}^{-4})\rd\sigma\rd v_*$. By the second bound of
Lemma~\ref{lem:cov} the term with $\br{v'}^{-4}$ is at most $c_\gamma(\Phi*\br\cdot^{-4})(v)$. The
change $\sigma\mapsto-\sigma$ exchanges $v'$ and $v'_*$ and replaces $b(\cos\theta)$ by
$b(-\cos\theta)$, which has the same bound $\|b\|_\infty$, so the other term has the same
bound. By Lemma~\ref{lem:conv} with $m=4$ the gain part is at most
$8c_\gamma C_4\br v^{\gamma-4}$.

\emph{Loss part.} Since $w_*\ge1$, we have $\Phi*|f_1|\le\Phi*\br\cdot^{-4}\le C_4\br\cdot^\gamma$,
and $\br v^4w_*(v)|f_2(v)|\le1$. This completes the proof.
\end{proof}

\section{The a priori estimate}\label{sec:apr}

In this section we prove an a priori estimate for smooth solutions of \eqref{eq:leaf} whose data at
the time $T_0$ are well-prepared. The result is Theorem~\ref{thm:apriori}.

\subsection{The hierarchy and the splitting}\label{sec:hier}
Let $F>0$ be a smooth solution of \eqref{eq:leaf} on $[\sigma_0,\sigma_1]$, $\sigma_0=-1/T_0$,
$\sigma_1<0$, with sufficient decay in $z$. We write $\bar p=(\ell,u,\theta)$,
$\partial^\alpha=\partial^\alpha_\xi$,
$h=F-\varrho M_p=\varrho g$, $r=\hat\nu\varrho$ and
\[
h_\alpha=\varrho^{-1}\partial^\alpha h ,\qquad L'[c]f=Q(c,f)+Q(f,c),\qquad
c_{\rm r}=(z-u)\cdot\nabla\ell-\nabla\cdot u .
\]

\subsubsection{Unknowns}
\begin{lem}\label{lem:hier}
(i) For $|\beta|\ge1$, $\partial^\beta(\varrho M_p)=\varrho M_pP_\beta$, where $P_\beta$ is a
polynomial in $z$ of degree at most $2|\beta|$ whose coefficients are sums of products
$\prod_i\partial^{\gamma_i}\bar p_{j_i}$ with $|\gamma_i|\ge1$, $\sum_i|\gamma_i|=|\beta|$,
multiplied by polynomials in $u$, $\theta^{-1}$. The terms with one factor are
$P_1\cdot\partial^\beta\bar p:=\partial^\beta\ell+\theta^{-1}(z-u)\cdot\partial^\beta u
+\big(\frac{|z-u|^2}{2\theta^2}-\frac3{2\theta}\big)\partial^\beta\theta$. We put $P_0=1$.

(ii) $h_\alpha$ has vanishing moments against $1,z,|z|^2$, and
$\varphi_\alpha:=h_\alpha+M_pP_1\cdot\partial^\alpha\bar p$ ($|\alpha|\ge1$), $\varphi_0:=g$,
satisfies $\varrho\varphi_\alpha=\partial^\alpha F-\Upsilon_\alpha$ with
$\Upsilon_\alpha=\varrho M_p(P_\alpha-P_1\cdot\partial^\alpha\bar p)$. The coefficients of
$\Upsilon_\alpha/(\varrho M_p)$ are products of at least two factors, each of order at most
$|\alpha|-1$ ($|\alpha|\ge1$). For $\alpha=0$ we put $\Upsilon_0=\varrho M_p$, and in all formulas
below $P_1\cdot\partial^\alpha\bar p$ is replaced by $0$.

(iii) Let $\mathcal C_\alpha=L_ph_\alpha+\sum_{0<\beta\le\alpha}\binom\alpha\beta
L'[M_pP_\beta]h_{\alpha-\beta}+\sum_{\beta\le\alpha}\binom\alpha\beta
Q(h_\beta,h_{\alpha-\beta})$.
Then
\begin{align}
(\partial_\sigma-z\cdot\nabla_\xi-c_{\rm r})\varphi_\alpha&=r\,\mathcal C_\alpha
-G_\alpha,\qquad G_\alpha=\varrho^{-1}(\partial_\sigma-z\cdot\nabla_\xi)\Upsilon_\alpha,
\label{eq:phieq}\\
(\partial_\sigma-z\cdot\nabla_\xi-c_{\rm r})h_\alpha&=r\,\mathcal C_\alpha-S_\alpha,
\qquad S_\alpha=G_\alpha+(\partial_\sigma-z\cdot\nabla_\xi-c_{\rm r})(M_pP_1\cdot
\partial^\alpha\bar p).\label{eq:heqa}
\end{align}
(iv) $\int\mathcal C_\alpha\psi\rd z=\int(\mathcal C_\alpha-L_ph_\alpha)\psi\rd z=0$ for
$\psi\in\{1,z_i,|z|^2\}$.

(v) After $\partial_\sigma\bar p$ is replaced by the right-hand sides of
\eqref{eq:ell}--\eqref{eq:theta}, $G_\alpha$ is $M_p$ times a polynomial in $z$ of degree at
most $2|\alpha|+3$ whose coefficients are sums of products of derivatives of $\bar p$ and of
$\Sigma$, $\mathsf q$, each factor of order at most $|\alpha|$ (derivatives of $\Sigma$,
$\mathsf q$ of order at most $|\alpha|$, those of $\bar p$ of order between $1$ and $|\alpha|$),
with at most one factor of order larger than $(|\alpha|+1)/2$. The same holds for $S_\alpha$,
where the orders are at most $|\alpha|+1$, again with at most one factor of order larger than
$(|\alpha|+1)/2$. For $\alpha=0$ the bounds of $G_0=S_0$ are
those of $S_\alpha$.
\end{lem}
\begin{proof}
(i) We argue by induction on $|\beta|$: $\partial_k(\varrho M_pP)=\varrho M_p\big(P\,
\partial_k(\ell+\log M_p)+\partial_kP\big)$, and $\partial_k(\ell+\log M_p)=
P_1\cdot\partial_k\bar p$ by the formula for $\log M_p$. Differentiating the coefficients
raises the order of one factor, and multiplying by $P_1\cdot\partial_k\bar p$ adds a factor of
order one. (ii) Moments in $z$ at fixed $\xi$ commute with $\partial^\alpha$ and $g$ is
moment-free. By (i), $\partial^\alpha h=\partial^\alpha F-\Upsilon_\alpha-\varrho M_pP_1\cdot
\partial^\alpha\bar p$. (iii) The transport $\partial_\sigma-z\cdot\nabla_\xi$ commutes with
$\partial^\alpha$ at fixed $z$, so $(\partial_\sigma-z\cdot\nabla_\xi)\partial^\alpha F
=\hat\nu\partial^\alpha Q(F,F)$. Since $Q(M_p,M_p)=0$, $Q(F,F)=Q(\varrho M_p,h)+Q(h,\varrho M_p)
+Q(h,h)$, and the Leibniz rule with $\partial^\beta h=\varrho h_\beta$, $\partial^\beta(\varrho
M_p)=\varrho M_pP_\beta$ implies $\varrho^{-1}\partial^\alpha Q(F,F)=\varrho\,\mathcal C_\alpha$.
Next, $(\partial_\sigma-z\cdot\nabla_\xi)(\varrho\varphi)=\varrho\big((\partial_\sigma-z\cdot
\nabla_\xi)\varphi+\varphi(\partial_\sigma-z\cdot\nabla_\xi)\ell\big)$, and by \eqref{eq:ell}
$(\partial_\sigma-z\cdot\nabla_\xi)\ell=-c_{\rm r}$. This proves \eqref{eq:phieq},
and \eqref{eq:heqa} follows from (ii). (iv) $\int Q(F,F)\psi=0$ at every $\xi$, hence
$\int\partial^\alpha Q(F,F)\psi=0$, and $\int L_ph_\alpha\psi=0$. (v) By (ii),
$(\partial_\sigma-z\cdot\nabla_\xi)\Upsilon_\alpha$ is $\varrho M_p$ times
$\big((\partial_\sigma-z\cdot\nabla_\xi)(\ell+\log M_p)\big)\Pi+(\partial_\sigma-z\cdot\nabla_\xi)
\Pi$, $\Pi=P_\alpha-P_1\cdot\partial^\alpha\bar p$. The first factor contains $\partial_\sigma
\bar p$ and $\nabla\bar p$. In the second, one factor $\partial^\gamma\bar p$, $|\gamma|\le
|\alpha|-1$, is replaced by $\partial^\gamma\partial_\sigma\bar p$ or $z\cdot\nabla
\partial^\gamma\bar p$, of order at most $|\alpha|$ after \eqref{eq:ell}--\eqref{eq:theta}.
Two factors of order larger than $(|\alpha|+1)/2$ would have total order larger than
$|\alpha|+1$. For $S_\alpha$ the additional term contains $\partial^\alpha\partial_\sigma\bar p$
and $z\cdot\nabla\partial^\alpha\bar p$, of order at most $|\alpha|+1$. This completes the
proof.
\end{proof}

For $|\alpha|\ge1$ the equation of $\varphi_\alpha$ has no term of order $|\alpha|+1$, while the
source $S_\alpha$
of $h_\alpha$ contains moments of $h_{\alpha+e_k}$ and $\partial^{\alpha+e_k}\bar p$. The energy
of the micro part in the
strong weight is therefore used only for $|\alpha|\le N-1$.

\subsubsection{The splitting}
For a function $c(\xi,z)$ let $K[c]f=Q^+(c,f)+Q(f,c)$, so that $L'[c]f=-b_1(\Phi*c)f+K[c]f$ and
$K[M_p]=K_p$. Let $c_\beta=M_pP_\beta$, so $\partial^\beta(\varrho M_p)=\varrho c_\beta$.

The strong weights depend on the leaf, and $z\cdot\nabla_\xi$ applied to them is cubic in $z$. We
use that $z$ is constant along the transport, and we keep the second part of the solution in a ball
$|z|\le L(\sigma)$, whose radius increases slowly. Let $L$ be a positive smooth increasing function
of $\sigma$, which is chosen in Subsection~\ref{ssec:norms}, and
\[
\omega(\sigma,z)=\omega_0(4|z|/L(\sigma)),\qquad M^{\rm e}=(1-\omega)M_p,\qquad
c^{\rm e}_\beta=(1-\omega)c_\beta .
\]
So $\omega=1$ for $|z|\le\frac34L$ and $\omega=0$ for $|z|\ge L$, and $\omega$ does not depend on
$\xi$. We may assume that $\omega_0$ is smooth. We
write
\begin{equation}\label{eq:Fsplit}
F=\varrho\,\omega M_p+f_1+f_2,\qquad\text{that is}\qquad h=f_1+f_2-\varrho M^{\rm e},
\end{equation}
where $f_1(\sigma_0)=F(\sigma_0)-\varrho\,\omega M_p$, $f_2(\sigma_0)=0$ and, with $R_A$ and $B$
as in \eqref{eq:defB},
\begin{align}
(\partial_\sigma-z\cdot\nabla_\xi)f_1&=\hat\nu\big(\varrho
Bf_1+Q(f_1,f_1)+Q(f_1,f_2)+Q(f_2,f_1)+\mathcal X\big)-(\partial_\sigma\omega)\varrho M_p,
\label{eq:f1}\\
(\partial_\sigma-z\cdot\nabla_\xi)f_2&=\hat\nu\big(\varrho L_pf_2+\varrho\ind_{|z|\le R_A}K_pf_1
+Q(f_2,f_2)-(1-\omega)\mathcal T\big)-\omega(\partial_\sigma-z\cdot\nabla_\xi)(\varrho M_p),
\label{eq:f2}
\end{align}
where
\begin{align*}
\mathcal T&=\varrho K_pf_2+Q^+(f_2,f_2),\\
\mathcal X&=(1-\omega)\mathcal T+\varrho^2Q(\omega M_p,\omega M_p)-\varrho L'[M^{\rm e}](f_1+f_2) .
\end{align*}
The initial values and the exterior part of the gain terms are in $f_1$. All sources, which
are Gaussian, are in $f_2$, except their exterior part, which is contained in the first term of
\eqref{eq:Fsplit}. We assume $L(\sigma_0)\ge R_A$.

\begin{lem}\label{lem:fsum}
The sum of \eqref{eq:f1} and \eqref{eq:f2} is equivalent to \eqref{eq:leaf} for
$F=\varrho\,\omega M_p+f_1+f_2$, and $f_2(\sigma,\xi,z)=0$ for $|z|\ge L(\sigma)$.
\end{lem}
\begin{proof}
The sum of the last terms of the two equations is
$-(\partial_\sigma-z\cdot\nabla_\xi)(\varrho\,\omega M_p)$. The sum of the other terms is
$\hat\nu$ times
\[
\varrho L_p(f_1+f_2)+Q(f_1+f_2,f_1+f_2)+\varrho^2Q(\omega M_p,\omega M_p)-\varrho
L'[M^{\rm e}](f_1+f_2) ,
\]
which is equal to $Q(F,F)$, since $L_p-L'[M^{\rm e}]=L'[\omega M_p]$. In \eqref{eq:f2} we have
$\varrho L_pf_2+Q(f_2,f_2)-(1-\omega)\mathcal T=\omega\mathcal T-\varrho\nu_pf_2-Q^-(f_2,f_2)$. For
$|z|\ge L(\sigma)$ the right side of \eqref{eq:f2} is therefore
$-\hat\nu(\varrho\nu_p+b_1\Phi*f_2)f_2$. Since $z$ is constant along the characteristics
and $L$ is increasing, a characteristic which ends at $(\sigma,\xi,z)$ with
$|z|\ge L(\sigma)$ satisfies $|z|\ge L(s)$ at all earlier times $s$. So $f_2$ solves a linear
homogeneous equation along it, and $f_2(\sigma_0)=0$ implies the second claim.
\end{proof}

For $|\alpha|\le N$ let $h_{\alpha,i}=\varrho^{-1}\partial^\alpha f_i$,
$m^{\rm e}_\alpha=(1-\omega)M_pP_1\cdot\partial^\alpha\bar p$ and
\[
\varphi_\alpha=h_{\alpha,2}+\omega M_pP_1\cdot\partial^\alpha\bar p ,
\]
where $m_\alpha^{\rm e}$ and the last term are omitted for $\alpha=0$. From now on $\varphi_\alpha$
denotes this function. It vanishes for $|z|\ge L$.

\begin{lem}\label{lem:split}
With $D_\sigma=\partial_\sigma-z\cdot\nabla_\xi-c_{\rm r}$ and $G_\alpha$, $S_\alpha$ as in
Lemma~\ref{lem:hier},
\begin{align*}
D_\sigma h_{\alpha,1}&=r\Big(Bh_{\alpha,1}+\!\!\sum_{0<\beta\le\alpha}\!\tbinom\alpha\beta
\big(-b_1(\Phi*c_\beta)
+\mathbf 1_{|z|>R_A}K[c_\beta]\big)h_{\alpha-\beta,1}+\mathcal N_{\alpha,1}+\mathcal X_\alpha\Big)
-(\partial_\sigma\omega)c_\alpha,\\
D_\sigma\varphi_\alpha&=r\,\mathcal C_{\alpha,2}-\omega G_\alpha
+(\partial_\sigma\omega)M_pP_1\cdot\partial^\alpha\bar p,\qquad D_\sigma
h_{\alpha,2}=r\,\mathcal C_{\alpha,2}-\omega S_\alpha,\\
\mathcal C_{\alpha,2}&=L_ph_{\alpha,2}+F_{\alpha,2}-(1-\omega)\mathcal T_\alpha+\mathbf 1_{|z|\le
R_A}\sum_{\beta\le\alpha}\tbinom\alpha\beta
K[c_\beta]h_{\alpha-\beta,1},\\
F_{\alpha,2}&=\!\!\sum_{0<\beta\le\alpha}\!\tbinom\alpha\beta
\big(Q(c_\beta,h_{\alpha-\beta,2})+Q(h_{\alpha-\beta,2},c_\beta)\big)
+\sum_{\beta\le\alpha}\tbinom\alpha\beta Q(h_{\beta,2},h_{\alpha-\beta,2}),\\
\mathcal T_\alpha&=\sum_{\beta\le\alpha}\tbinom\alpha\beta
\big(K[c_\beta]h_{\alpha-\beta,2}+Q^+(h_{\beta,2},h_{\alpha-\beta,2})\big),\\
\mathcal X_\alpha&=(1-\omega)\mathcal T_\alpha-\sum_{\beta\le\alpha}\tbinom\alpha\beta
\big(Q(c^{\rm e}_\beta,c_{\alpha-\beta})+Q(\omega c_\beta,c^{\rm e}_{\alpha-\beta})
+L'[c^{\rm e}_\beta](h_{\alpha-\beta,1}+h_{\alpha-\beta,2})\big),
\end{align*}
where $\mathcal N_{\alpha,1}$ is the sum over $\beta\le\alpha$ of
$\binom\alpha\beta Q(h_{\beta,i},h_{\alpha-\beta,j})$ with
$(i,j)\ne(2,2)$, and in the second equation the last term is omitted for $\alpha=0$. The function
$F_{\alpha,2}$ has vanishing moments against $1,z,|z|^2$.
(In the second sum of $F_{\alpha,2}$ this holds for the terms with $\beta$ and $\alpha-\beta$
together.) Moreover
\begin{equation}\label{eq:tilde}
\varphi_\alpha=\tilde h_\alpha+\tilde m_\alpha,\qquad\tilde m_\alpha=P_p\varphi_\alpha,\qquad
L_ph_{\alpha,2}=L_p\tilde h_\alpha+L_pm^{\rm e}_\alpha,
\end{equation}
where $\tilde h_\alpha$ has vanishing moments and, with the terms containing
$\partial^\alpha\bar p$ and $m^{\rm e}_\alpha$ omitted for $\alpha=0$,
\begin{equation}\label{eq:tilde2}
\begin{aligned}
\tilde m_\alpha&=M_pP_1\cdot\partial^\alpha\bar p-P_ph_{\alpha,1}
+P_p(c^{\rm e}_\alpha-m^{\rm e}_\alpha),\\
h_{\alpha,2}&=\tilde h_\alpha-P_ph_{\alpha,1}+P_pc^{\rm e}_\alpha+(I-P_p)m^{\rm e}_\alpha .
\end{aligned}
\end{equation}
\end{lem}
\begin{proof}
The function $\omega$ commutes with $\partial^\alpha$, and
$D_\sigma(\varrho^{-1}f)=\varrho^{-1}(\partial_\sigma-z\cdot\nabla_\xi)f$. With
$\varrho L_pf=Q(\varrho M_p,f)+Q(f,\varrho M_p)$ the equations of $h_{\alpha,i}$ follow by the
Leibniz rule as in the proof of Lemma~\ref{lem:hier}, where
$S_\alpha=\varrho^{-1}\partial^\alpha(\partial_\sigma-z\cdot\nabla_\xi)(\varrho M_p)$. In
$\mathcal X_\alpha$ we use $\partial^\alpha Q(\varrho M_p,\varrho M_p)=0$ and
$Q(\omega c,\omega c')=Q(c,c')-Q(c^{\rm e},c')-Q(\omega c,c'^{\rm e})$ for functions $c$, $c'$,
where $c^{\rm e}=(1-\omega)c$, $c'^{\rm e}=(1-\omega)c'$.
Since $\varrho\varphi_\alpha=\partial^\alpha(\varrho\,\omega M_p+f_2)-\omega\Upsilon_\alpha$, and
$(\partial_\sigma-z\cdot\nabla_\xi)(\varrho\,\omega M_p+f_2)$ is $\hat\nu$ times the collision terms
in \eqref{eq:f2} plus $(\partial_\sigma\omega)\varrho M_p$, we obtain
\[
D_\sigma\varphi_\alpha=r\,\mathcal C_{\alpha,2}+(\partial_\sigma\omega)c_\alpha
-\varrho^{-1}(\partial_\sigma-z\cdot\nabla_\xi)(\omega\Upsilon_\alpha),
\]
and $c_\alpha-\varrho^{-1}\Upsilon_\alpha=M_pP_1\cdot\partial^\alpha\bar p$ for $\alpha\ne0$, and
$=0$ for $\alpha=0$. This proves the equation of $\varphi_\alpha$. By
\eqref{eq:Fsplit}, $h_\alpha=h_{\alpha,1}+h_{\alpha,2}-c^{\rm e}_\alpha$. The moments of $h_\alpha$
vanish, so $P_ph_{\alpha,2}=-P_ph_{\alpha,1}+P_pc^{\rm e}_\alpha$. With
$\varphi_\alpha=h_{\alpha,2}+M_pP_1\cdot\partial^\alpha\bar p-m_\alpha^{\rm e}$ this implies
\eqref{eq:tilde2}, and also \eqref{eq:tilde}, since $L_pP_p=0$.
\end{proof}

For $|\alpha|\ge1$ the equations of $h_{\alpha,1}$ and $\varphi_\alpha$ contain no derivative of
order $|\alpha|+1$. For $\alpha=0$ the source $G_0=S_0$ and $c_{\rm r}$ contain derivatives of order
one, which are controlled by (H2) and by the energies of order one.
This is the reason for the first term in \eqref{eq:Fsplit}: if $(1-\omega)$ times the source of
\eqref{eq:f2} were added to \eqref{eq:f1}, then the equation of $h_{\alpha,1}$ with $|\alpha|=N$
would contain derivatives of $\bar p$ of order $N+1$.

\subsubsection{Hypotheses on the parameters, cells and exponents}\label{ssec:norms}
We assume on $[\sigma_0,\sigma_1]$, for constants $U$, $\theta_\pm$, $\varrho_+$, $K$, $K_N$ and
$r_0\in(0,1]$:
\begin{itemize}
\item[(H1)] $|u|\le U$, $\theta_-\le\theta\le\theta_+$, $\varrho\le\varrho_+$.
\item[(H2)] $|\nabla^k\bar p|\le K$ for $1\le k\le N_1$, and
$r_0^{-3}\int_{\mathcal Q}|\nabla^k\bar p|^2\rd\xi\le K_N^2$ for $1\le k\le N$ and every cube
$\mathcal Q$ of side $r_0$, with $r_0K\le1$.
\end{itemize}
They are derived from the data in Subsection~\ref{sec:apriori}. By (H2),
\begin{equation}\label{eq:rvar}
r(\sigma,\xi)\le e^{K|\xi-\xi'|}r(\sigma,\xi') .
\end{equation}
Let $\kappa=2(K+1/r_0)$. We fix exponents with \eqref{eq:exps} and use
$q(\sigma)=q-\kappa(\sigma-\sigma_0)$, $q_1(\sigma)=q_1-\kappa(\sigma-\sigma_0)$ in the weights $w$,
$w_1$. The numbers $q_-$, $b_0$, $\varsigma_A$, $\varsigma_k$ are constant, and $w_A$, $w_{B,k}$
depend on $(\sigma,\xi)$ only through $\theta$. From now on $w_B=w_{B,0}$. We assume
\begin{equation}\label{eq:T0}
T_0r_0\ge1,\qquad K\le T_0,\qquad \kappa/T_0\le\tfrac12s_* ,
\end{equation}
where $s_*$ is the smallest gap in \eqref{eq:exps}. Then \eqref{eq:exps} holds on the whole
interval with gaps at least $\frac12s_*$. For $\xi_c\in\R^3$ let
$\chi_c(\xi)=\exp(-\br{(\xi-\xi_c)/r_0})$ be
the weight of
the cell $c$. We have $|\nabla\chi_c^2|\le\frac2{r_0}\chi_c^2$. The radius of the two-zone weight
is
\begin{equation}\label{eq:R}
R(\sigma)^2=R_1^2+\frac{|\gamma|-1}{c_h}\log t ,\qquad R_1\ge R_*,
\end{equation}
where $c_h\in(0,1]$ is a constant which depends only on the quantities named after \eqref{eq:exps}
and is smaller than all exponents $c$ in the errors $e^{-cR^2}$, $e^{-cL^2}$ below. The
radius of the ball in which $f_2$ is supported is
\begin{equation}\label{eq:L}
L(\sigma)^2=T_0^{1/2}+C_L\log t,\qquad C_L=\frac{64(|\gamma|-1)}{c_h} .
\end{equation}
We assume that $T_0$ is so large that $T_0^{1/2}\ge64R_1^2$ and that $L(\sigma_0)$ is larger than
$R_A$, $8R_B$ and the numbers $L_\epsilon$ of Lemma~\ref{lem:extK} for the finitely many $\epsilon$
which are used below. These depend only on the quantities named after \eqref{eq:exps}. In particular
$8R\le L$. Let
\[
\mathsf e_0=e^{-\frac12c_hT_0^{1/2}} .
\]
Since $c_hC_L\ge\max\{1,|\gamma|-1\}$ and $\partial_\sigma\log t=t$, we have for
$L'=\partial_\sigma L
=\frac{C_Lt}{2L}$
\begin{equation}\label{eq:eL}
\Big(\varrho_+t^{|\gamma|-1}+\frac{L'}L\Big)e^{-c_hL^2}\le C(1+\varrho_+)\,\mathsf e_0^2 .
\end{equation}
With $R'=\partial_\sigma R\ge0$ let
\[
\Lambda_h=(1+L)^3+\frac{R'}Re^{-c_hR^2}+\varrho_+t^{|\gamma|-1}e^{-c_hR^2} .
\]
We have $t^{|\gamma|-1}e^{-c_hR^2}=e^{-c_hR_1^2}$, $\rd\sigma=t^{-2}\rd t$, and
$\int R'R^{-1}e^{-c_hR^2}\rd\sigma\le Ce^{-c_hR(\sigma_0)^2}\le C/T_0$ for $|\gamma|\ge2$. Moreover
$\int_{T_0}^\infty(T_0^{3/4}+(\log t)^{3/2})t^{-2}\rd t\le CT_0^{-1/4}$. So
\begin{equation}\label{eq:intL}
\int_{\sigma_0}^0\Lambda_h\rd\sigma\le C(1+\varrho_+)T_0^{-1/4} ,
\end{equation}
with $C$ depending on $R_1$ and $c_h$. The first term of $\Lambda_h$ bounds the
transport terms in the strong weights on the support of $f_2$, where they are at most
$C(1+|z|)^3$. No decrease of the exponents $\varsigma_A$, $\varsigma_k$ is needed.

\subsubsection{Norms}
For $|\alpha|\le N$ and a cell $c$ let
\begin{align*}
E^1_\alpha&=\int\chi_c^2|h_{\alpha,1}|_w^2\rd\xi,
&D^1_\alpha&=\int\chi_c^2r|h_{\alpha,1}|_{\nu,w}^2\rd\xi,\\
E^A_\alpha&=\iint\chi_c^2\varphi_\alpha^2W\rd z\rd\xi,&D^A_\alpha&=\int\chi_c^2r\|\tilde
h_\alpha\|_\nu^2\rd\xi,\\
E^B_\alpha&=\iint\chi_c^2h_{\alpha,2}^2W_{B,|\alpha|}\rd
z\rd\xi,&D^B_\alpha&=\int\chi_c^2r|h_{\alpha,2}|_{\nu,w_{B,|\alpha|}}^2\rd\xi
\quad(|\alpha|\le N-1).
\end{align*}
The dissipation $D^A_\alpha$ contains only $\tilde h_\alpha$, and there is no dissipation for
$\tilde m_\alpha$. In $E^B_\alpha$ the exponent decreases with the order. In a weight which depends
on the leaf the Sobolev embedding in $\xi$ produces powers of $|z|$, which are absorbed by the gaps
between the exponents. On an interval $[\sigma_0,\sigma]$ let, for $k\le N$,
\begin{align*}
Z_k^2&=\max_{|\alpha|\le k}\sup_c\Big(\sup_{\sigma'}E^1_\alpha+\int
D^1_\alpha\rd\sigma'\Big),\qquad
Y^2=\max_{|\alpha|\le N}\sup_c\Big(\sup_{\sigma'}E^A_\alpha+\int D^A_\alpha\rd\sigma'\Big),\\
V_B^2&=\max_{|\alpha|\le N-1}\sup_c\Big(\sup_{\sigma'}E^B_\alpha+\int
D^B_\alpha\rd\sigma'\Big),\qquad Z=Z_N,\\
\mathfrak M_1&=\sup_{\sigma',\xi}\max_{|\beta|\le N_1}\|\br z^4wh_{\beta,1}\|_{L^\infty_z},\qquad
\mathfrak M_2=\sup_{\sigma',\xi}\max_{|\beta|\le N_1}\|\br z^4w_Bh_{\beta,2}\|_{L^\infty_z},\qquad
\mathfrak M=\mathfrak M_1+\mathfrak M_2 .
\end{align*}
We also put $\mathsf J=1+Y+Z+V_B$.

\emph{Constants.} In Subsections~\ref{sec:hier}--\ref{sec:f2}, $C$ depends on $N$, $\gamma$, $b$, on
the constants
in (H1), (H2), on $r_0$, on the exponents and on $R_1$, $c_h$, but not on $T_0$, on the interval
and on the clock $\int r\rd\sigma$. The constants called $C_1$ and the radius $R_A$ do not depend
on $K$, $K_N$, $r_0$.
We always assume $\mathfrak M\le1$, and that all norms are finite.

By Lemma~\ref{lem:hier}(i) the coefficients of $P_\beta$, $0<|\beta|\le N$, are bounded by functions
$a_\beta(\xi)$, and at most one factor of a coefficient has order larger than $N_1$, since
$2(N_1+1)>N$. By (H2) we may take
\begin{equation}\label{eq:abeta}
a_\beta\le C\ \text{ if }|\beta|\le N_1,\qquad
a_\beta\le C\Big(1+\sum_{N_1<|\gamma'|\le|\beta|}|\partial^{\gamma'}\bar p|\Big)\ \text{ if
}|\beta|>N_1,
\end{equation}
so that $\int\chi_c^2a_\beta^2\rd\xi\le C$ for every $\beta$. We put $a_0=1$. On $|z|\ge\frac34L$
the
Maxwellian $M_p$ is small in every weight above. Since $q<\frac1{4\theta_+}$ and
$\varsigma_A,\varsigma_k<\frac12$, the functions $f\in\{c^{\rm e}_\beta,m^{\rm e}_\beta\}$ satisfy
\begin{equation}\label{eq:ce}
\Nn_B(f)+\|\br z^4wf\|_{L^\infty}+|f|_{\nu,w}+\|f\|_\nu+|P_pf|\le Ce^{-c_hL^2}a_\beta .
\end{equation}

\begin{lem}\label{lem:equiv}
For $R_1\ge R_*$, with a lower bound $R_*$ which depends only on the quantities named after
\eqref{eq:exps}, and with $\tilde m_\alpha=M_pP_1\cdot\tilde a_\alpha$,
\[
C_1^{-1}E^A_\alpha\le\int\chi_c^2\Big(\int\tilde h_\alpha^2W\rd z+|\tilde
a_\alpha|^2\Big)\rd\xi\le C_1E^A_\alpha .
\]
Moreover $\int\chi_c^2|\partial^\alpha\bar p|^2\rd\xi\le C_1(E^A_\alpha+E^1_\alpha)
+C\mathsf e_0^2$ for $1\le|\alpha|\le N$, and
\begin{equation}\label{eq:h2nu}
\begin{gathered}
|h_{\alpha,2}|_{\nu,w}+\|h_{\alpha,2}\|_\nu\le C_1\big(\|\tilde
h_\alpha\|_\nu+|h_{\alpha,1}|_{\nu,w}\big)+Ce^{-c_hL^2}a_\alpha ,\\
\iint\chi_c^2h_{\alpha,2}^2W\rd z\rd\xi\le C\big(E^A_\alpha+E^1_\alpha+\mathsf e_0^2\big).
\end{gathered}
\end{equation}
\end{lem}
\begin{proof}
Since $\tilde h_\alpha$ is moment-free, $\int\tilde h_\alpha\tilde m_\alpha M_p^{-1}\rd z=0$, and
$\int\tilde m_\alpha^2M_p^{-1}\rd z\ge c|\tilde a_\alpha|^2$ with $c>0$ depending on
$\theta_\pm$, $U$. As in the proof of Lemma~\ref{lem:macro} the cutoffs change these identities
by at most $Ce^{-cR^2}(|\tilde a_\alpha|^2+\int\tilde h_\alpha^2W)$, which is absorbed for $R\ge
R_*$. By \eqref{eq:tilde2}
the difference $P_1\cdot(\partial^\alpha\bar p-\tilde a_\alpha)$ is given by the moments of
$h_{\alpha,1}$, which are bounded by $C_1|h_{\alpha,1}|_w$ and by $C_1|h_{\alpha,1}|_{\nu,w}$, and
by terms which are bounded by \eqref{eq:ce}.
This implies the second claim. With the second line of \eqref{eq:tilde2} and $w^2\le CW$ we obtain
\eqref{eq:h2nu}.
\end{proof}

\subsubsection{Terms without rate, embeddings and sources}
\begin{lem}\label{lem:norate}
Let $D_\sigma f=J$ with $D_\sigma=\partial_\sigma-z\cdot\nabla_\xi-c_{\rm r}$. Then
\[
\frac{\rd}{\rd\sigma}\iint\chi_c^2f^2w^2\le
C\iint\chi_c^2f^2w^2+2\iint\chi_c^2fJw^2 .
\]
If $f=0$ for $|z|\ge L(\sigma)$ and $|\partial_\sigma\bar p|\le C$, then for $\mathsf W=W$ and for
$\mathsf W=W_{B,k}$
\[
\frac{\rd}{\rd\sigma}\iint\chi_c^2f^2\mathsf W\le C\Lambda_h\iint\chi_c^2f^2\mathsf W
+2\iint\chi_c^2fJ\mathsf W .
\]
\end{lem}
\begin{proof}
For each of the weights we have
\[
\frac{\rd}{\rd\sigma}\iint\chi_c^2f^2\mathsf W=\iint f^2\big(\chi_c^2\partial_\sigma\mathsf W
-z\cdot\nabla_\xi(\chi_c^2\mathsf W)+2c_{\rm r}\chi_c^2\mathsf W\big)+2\iint\chi_c^2fJ\mathsf W .
\]
By (H2), $|c_{\rm r}|\le K(\sqrt3+U+|z|)$, and $|z\cdot\nabla\chi_c^2|\le\frac2{r_0}|z|\chi_c^2$.
The weight $w^2$ does not depend on $\xi$, its derivative in
$\sigma$ is $-2\kappa|z|^2w^2$, and
\[
2K(\sqrt3+U+|z|)+\tfrac2{r_0}|z|-2\kappa|z|^2\le2K(\sqrt3+U)+\kappa(|z|-2|z|^2)\le C .
\]
This proves the first claim. For the second one we may restrict to $|z|\le L$. There the terms with
$c_{\rm r}$ and with $\nabla\chi_c^2$ are at most $C(1+L)$ times the energy. For the tail parts,
with $\varsigma\in\{\varsigma_A,\varsigma_k\}$,
\begin{equation}\label{eq:Dw}
\Big|(\partial_\sigma-z\cdot\nabla_\xi)\frac{\varsigma|z|^2}\theta\Big|
=\frac{\varsigma|z|^2}{\theta^2}\,\big|\partial_\sigma\theta-z\cdot\nabla\theta\big|
\le C(1+|z|)^3\le C(1+L)^3 ,
\end{equation}
and $\partial_\sigma\chi_R\le0$. For the core parts we use on $|z|\le4R$ (respectively $4R_B$)
\[
|\partial\log M_p^{-1}|=\Big|\frac{3\partial\theta}{2\theta}-\frac{\partial u\cdot(z-u)}\theta
-\frac{|z-u|^2\partial\theta}{2\theta^2}\Big|\le
C(1+|z|)^2\qquad(\partial=\partial_\sigma,\partial_{\xi_k}),
\]
so that these terms are at most $C(1+L)^3$ times the energy.
Finally $\partial_\sigma\omega_R^2$ is supported in $3R\le|z|\le4R$ and bounded by $16R'/R$, and
there $M_p^{-1}\le Ce^{-18c_1R^2}\chi_R^2w_A^2$ by \eqref{eq:Mw}.
\end{proof}

\begin{lem}\label{lem:sob}
(i) We have
\begin{align*}
\sup_\xi|h_{\beta,1}|_w&\le C\max_{|\beta'|\le|\beta|+2}\sup_c(E^1_{\beta'})^{1/2}
&&(|\beta|\le N-2),\\
\sup_\xi\big(|h_{\beta,2}|_w+|h_{\beta,2}|_{w_{B,k}}\big)&\le
C\max_{|\beta'|\le|\beta|+2}\sup_c(E^B_{\beta'})^{1/2}
&&(|\beta|+2\le k\le N-1),
\end{align*}
and $|\nabla^k\bar p|\le C$ for $1\le k\le N-2$.

(ii) Let $0<\beta\le\alpha$, $|\alpha|\le N$, and let $a_\beta$ be as in \eqref{eq:abeta}. If
$|\beta|>N_1$, then $|\alpha-\beta|+2\le|\alpha|-1$. For $i\in\{1,2\}$, every
$\epsilon>0$ and every $G(\xi)\ge0$
\[
\int\chi_c^2r\,a_\beta\,|h_{\alpha-\beta,i}|_{(i)}\,G\rd\xi\le\epsilon\int\chi_c^2rG^2\rd\xi
+C_\epsilon\sum_{|\beta'|<|\alpha|}D^{(i)}_{\beta'} ,
\]
where $|\cdot|_{(1)}=|\cdot|_{\nu,w}$, $D^{(1)}=D^1$, $|\cdot|_{(2)}=|\cdot|_{\nu,w_{B,k}}$ with
$k=\min\{|\alpha|,N-1\}$, $D^{(2)}=D^B$.
\end{lem}
\begin{proof}
(i) On the cube $\mathcal Q$ of side $r_0$ with center $\xi_c$ we have $\chi_c\ge e^{-2}$. We use
the embedding $H^2(\mathcal Q;L^2_z)\subset L^\infty(\mathcal Q;L^2_z)$ and
$\partial_kh_{\beta,i}=h_{\beta+e_k,i}-(\partial_k\ell)h_{\beta,i}$. For $wh_{\beta,1}$ and
$wh_{\beta,2}$ the weight does not depend on $\xi$, and $w\le w_{B,k}$. For
$w_{B,k}h_{\beta,2}$ a derivative which falls on the weight produces a factor which is at
most $C(1+|z|)^2$, by the bounds of $\nabla\theta$, $\nabla^2\theta$. The derivatives of
$w_{B,k}h_{\beta,2}$ of order at most two are therefore bounded by terms
$C(1+|z|)^{2n}w_{B,k}|h_{\beta',2}|$ with $|\beta'|+n\le|\beta|+2\le k$. If $n=0$, then
$w_{B,k}\le w_{B,|\beta'|}$. If $n\ge1$, then
$|\beta'|<k$ and $(1+|z|)^{2n}w_{B,k}\le Cw_{B,|\beta'|}$ by the gap between the exponents. The
last claim follows from (H2).

(ii) If $|\beta|>N_1$, then $|\alpha-\beta|\le|\alpha|-N_1-1$. If $|\beta|\le N_1$, the claim is the
Cauchy--Schwarz inequality, where $w_{B,k}\le w_{B,|\alpha-\beta|}$ for $i=2$. In the second case we
decompose the integral
into cubes $\mathcal Q_j$ of side
$r_0$, on which $\chi_c^2$ and $r$ vary at most by constant factors, bound $a_\beta$ in
$L^2(\mathcal Q_j)$ by (H2), and $|h_{\alpha-\beta,i}|_{(i)}$ in $L^\infty(\mathcal Q_j)$ by the
Sobolev embedding as in (i), with $|\alpha-\beta|+2\le k$. The orders which occur are at most
$|\alpha|-1$.
\end{proof}

\begin{lem}\label{lem:sources}
We have $|\partial_\sigma\bar p|\le C$. For $|\alpha|\le N$, respectively $|\alpha|\le N-1$ and
$|\beta|\le N_1$,
\begin{gather*}
\Big(\int\chi_c^2\int G_\alpha^2W\rd z\rd\xi\Big)^{1/2}\le C(1+Y+Z),\qquad
\Big(\int\chi_c^2|S_\alpha|_{w_B}^2\rd\xi\Big)^{1/2}\le C(1+Y+Z),\\
\br z^4w_B|S_\beta|\le C(1+Y+Z)\qquad(z\in\R^3).
\end{gather*}
\end{lem}
\begin{proof}
The moments of $h_\beta=h_{\beta,1}+h_{\beta,2}-c^{\rm e}_\beta$,
$|\beta|\le N_1$, are bounded by $C(\mathfrak M+\mathsf e_0)\le C$, which implies the first claim
by \eqref{eq:ell}--\eqref{eq:theta}. By
Lemma~\ref{lem:hier}(v), $G_\alpha$ and $S_\alpha$
are $M_p$ times polynomials in $z$, and $M_p|z|^j$ is bounded in all norms of the lemma, since
$q_B<\frac1{2\theta}$. Their coefficients are products of derivatives of $\bar p$ and of
$\Sigma$, $\mathsf q$, and all factors except at most one have order at most $N_1$ and are
bounded by $C$. The remaining factor has
order at most $\max\{|\alpha|,1\}$ for
$G_\alpha$ and at most $|\alpha|+1\le N$ for $S_\alpha$. It is
bounded in
$L^2(\chi_c^2\rd\xi)$ by (H2), if it is a derivative of $\bar p$, and otherwise it is a sum of
moments of $h_{\beta'}$ with bounded coefficients, up to products with derivatives of $\ell$, $u$
of lower order, and of
moments of lower order with derivatives of $\ell$, $u$, which are estimated by (H2). The moments
of $h_{\beta',1}$ are bounded by $C(E^1_{\beta'})^{1/2}$ and those of
$h_{\beta',2}$
by $C(E^A_{\beta'}+E^1_{\beta'}+\mathsf e_0^2)^{1/2}$ in this norm, by \eqref{eq:h2nu}. For the
pointwise bound the orders are at most $N_1+1$, and the same quantities are bounded in
$L^\infty_\xi$ by the Sobolev embedding on cubes, since $N_1+3\le N$. It is applied to the
moments, which are functions of $\xi$.
\end{proof}

The next lemma bounds the exterior terms in the equation of $h_{\alpha,1}$. They have the rate, but
they are integrable in the clock.

\begin{lem}[Exterior terms]\label{lem:ext}
We assume only $\mathfrak M_2\le1$ in place of $\mathfrak M\le1$.
For $|\alpha|\le N$, every cell $c$ and every $\sigma$
\begin{equation}\label{eq:ext1}
\Big(\int\chi_c^2\int\br z^{|\gamma|}w^2\mathcal X_\alpha^2\rd z\rd\xi\Big)^{1/2}\le
Ce^{-c_hL^2}\,\mathsf J,\qquad
\Big(\int\chi_c^2|(\partial_\sigma\omega)c_\alpha|_w^2\rd\xi\Big)^{1/2}\le
C\,\frac{L'}L\,e^{-c_hL^2},
\end{equation}
and $\br z^4w|\mathcal X_\beta|\le C(1+\mathfrak M_1)e^{-c_hL^2}\nu_p$,
$\br z^4w|(\partial_\sigma\omega)c_\beta|\le C\frac{L'}Le^{-c_hL^2}$ for $|\beta|\le N_1$. The
second
bound in \eqref{eq:ext1} holds also for
$(\partial_\sigma\omega)M_pP_1\cdot\partial^\alpha\bar p$ in the weight $W$.
\end{lem}
\begin{proof}
Let $w_\flat=M_p^{-1/2}$. By duality, Proposition~\ref{prop:tri} with $\mathsf W=M_p^{-1}$, up to a
constant factor, implies
\[
\Big(\int\br z^{|\gamma|}w_\flat^2\Qa(f_1,f_2)^2\rd z\Big)^{1/2}\le
C\min\{\Nn(f_1)\|f_2\|_{\nu,M_p^{-1}},\Nn(f_2)\|f_1\|_{\nu,M_p^{-1}}\} ,
\]
and the same holds with $w$ in place of $w_\flat$ and $|\cdot|_{\nu,w}$ in place of
$\|\cdot\|_{\nu,M_p^{-1}}$. Here $\Nn\le C\Nn_+$ and $\|\cdot\|_{\nu,M_p^{-1}}\le C\|\cdot\|_\nu$
for
$\mathsf W=M_p^{-1}$, by the proof of Lemma~\ref{lem:twozone}. In $\mathcal T_\alpha$ we take the
norm $\Nn$ of $c_\beta$, which is at most $Ca_\beta$, and in the quadratic terms that of the factor
of order at
most $N/2\le N_1$, which is at most $C\mathfrak M_2\le C$. Since $q<\frac1{4\theta_+}$, we have
$w\le Ce^{-cL^2}w_\flat$ on $|z|\ge\frac34L$, and so
\[
\Big(\int\br z^{|\gamma|}w^2(1-\omega)^2\mathcal T_\alpha^2\rd z\Big)^{1/2}\le
Ce^{-cL^2}\sum_{\beta\le\alpha}a_\beta\|h_{\alpha-\beta,2}\|_\nu .
\]
If $a_\beta\le C$, then the norm of the term in $L^2(\chi_c^2\rd\xi)$ is bounded by \eqref{eq:h2nu}.
If not, then $|\alpha-\beta|+2\le N-1$, we use \eqref{eq:abeta} on cubes, and
$\|h_{\alpha-\beta,2}\|_\nu\le C|h_{\alpha-\beta,2}|_{w_{B,N-1}}$ is bounded by
Lemma~\ref{lem:sob}(i). The other terms of $\mathcal X_\alpha$ contain a factor $c^{\rm e}_\beta$.
We
use the bound with $w$, the norm $\Nn$ of $c_\beta^{\rm e}$ from \eqref{eq:ce}, and
$|c_{\alpha-\beta}|_{\nu,w}\le Ca_{\alpha-\beta}$, where at most one of $a_\beta$,
$a_{\alpha-\beta}$
is not bounded by $C$. The terms with
$h_{\alpha-\beta,i}$ are estimated as before. This proves the first bound. The second one follows
from $|\partial_\sigma\omega|\le C\frac{L'}L\ind_{|z|\ge\frac34L}$. For the pointwise bounds we use
Lemma~\ref{lem:ptw} at fixed $\xi$, for $\mathcal T_\beta$ with the weight $e^{|z|^2/(4\theta)}$,
which
is at most $w_B$ and at least $e^{cL^2}w$ on $|z|\ge\frac34L$, and for the other terms with the
weight $w$. This completes the proof.
\end{proof}

\subsection{Estimates of \texorpdfstring{$f_1$}{f1}}\label{sec:f1}
\subsubsection{A bound which is integrable in the clock}\label{ssec:clock}
The unknown $\varphi_\alpha$ contains a macroscopic part, for which there is no dissipation. A
term with the rate $r$ and one factor $h_{\beta,1}$ must therefore be integrable in the clock
with the first power of
$h_{\beta,1}$. The energies do not imply this. We obtain it from an estimate in $L^1_z$, since
$B$ is dissipative there as well.

Let $\tau=\sigma-\sigma_0\in[0,1/T_0]$ and $\tilde f(\sigma,y,z)=f(\sigma,y-\tau z,z)$. In the
variables $(\sigma,y,z)$ the transport disappears. Let $\mathcal Q$ run through the cubes of side
$r_0$ of a lattice, with
centers $y_{\mathcal Q}$, and for a cell $c$ let
$\mu_c(\mathcal Q)=e^{-2|y_{\mathcal Q}-\xi_c|/r_0}$. Let
\begin{align*}
b_{\mathcal Q}[f](\sigma,z)&=\|\tilde f(\sigma,\cdot,z)\|_{L^2(\mathcal Q)},\qquad
r_{\mathcal Q}(\sigma,z)=\sup_{y\in\mathcal Q}r(\sigma,y-\tau z),\\
n_c[f]&=\sum_{\mathcal Q}\mu_c(\mathcal Q)\int w_1b_{\mathcal Q}[f]\rd z,\qquad
d^{(j)}_c[f]=\sum_{\mathcal Q}\mu_c(\mathcal Q)\int w_1\br
z^{j\gamma}r_{\mathcal Q}b_{\mathcal Q}[f]\rd z
\quad(j=0,1).
\end{align*}
By \eqref{eq:rvar} and $Kr_0\le1$ we have $r\ge e^{-\sqrt3}r_{\mathcal Q}$ at the points
$y-\tau z$, $y\in\mathcal Q$.

\begin{lem}\label{lem:clock}
Let $D_\sigma f=r(Bf+F_1)$. If $R_A$ is large, depending on the quantities named after
\eqref{eq:exps}, then for every cell $c$
\begin{gather*}
\sup_\sigma n_c[f]+\int_{\sigma_0}^{\sigma_1}d^{(1)}_c[f]\rd\sigma\le C_1\Big(n_c[f](\sigma_0)+
\int_{\sigma_0}^{\sigma_1}d^{(0)}_c[F_1]\rd\sigma\Big),\\
n_c[f](\sigma_0)\le C_1\sup_{c'}\Big(\int\chi_{c'}^2|f(\sigma_0)|_w^2\rd\xi\Big)^{1/2}.
\end{gather*}
\end{lem}
\begin{proof}
At fixed $z$ the equation implies for almost every $\sigma$
\[
\partial_\sigma b_{\mathcal Q}[f]\le K(\sqrt3+U+|z|)b_{\mathcal Q}[f]
-c\br z^\gamma r_{\mathcal Q}b_{\mathcal Q}[f]+r_{\mathcal Q}\,b_{\mathcal Q}[\ind_{|z|>R_A}K_pf]
+r_{\mathcal Q}b_{\mathcal Q}[F_1] .
\]
By Minkowski's inequality $b_{\mathcal Q}[K_pf](z)$ is at most the integral in $z'$ of
$\sup_p|K_p(z,z')|$ times the $L^2$ norm of $y\mapsto f(\sigma,y-\tau z,z')$ on $\mathcal Q$. Here
$y-\tau z=y'-\tau z'$ with $y'=y+\tau(z'-z)$, and the cube $\mathcal Q+\tau(z'-z)$ is covered by
at most $8$ cubes $\mathcal Q'$ of the lattice. For these the points $\xi=y-\tau z$ in the
definitions of $r_{\mathcal Q}(\sigma,z)$ and $r_{\mathcal Q'}(\sigma,z')$ have a common value, so
$r_{\mathcal Q}(\sigma,z)\le e^{\sqrt3}r_{\mathcal Q'}(\sigma,z')$, and
$|y_{\mathcal Q}-y_{\mathcal Q'}|\le2\sqrt3r_0+\tau|z-z'|$, so
$\mu_c(\mathcal Q)\le Ce^{2|z-z'|}\mu_c(\mathcal Q')$ by $\tau\le1/T_0\le r_0$. Every
$\mathcal Q'$ occurs for at most $8$ cubes $\mathcal Q$. By Lemma~\ref{lem:env} with
$\varkappa'=2$,
\[
\sum_{\mathcal Q}\mu_c(\mathcal Q)\int_{|z|>R_A}w_1r_{\mathcal Q}b_{\mathcal Q}[K_pf]\rd z\le
C\epsilon\,d^{(1)}_c[f] .
\]
We take $\epsilon$ small and then $R_A$ large. Since $\partial_\sigma w_1=-\kappa|z|^2w_1$ and
$\kappa\ge2K$, the first term contributes at most $CK\,n_c$. So
$\partial_\sigma n_c[f]+c\,d^{(1)}_c[f]\le CK\,n_c[f]+d_c^{(0)}[F_1]$, and we integrate over the
interval of length at most $1/T_0$, with $K/T_0\le1$. The bound of $n_c[f](\sigma_0)$, where
$\tau=0$, follows from the
Cauchy--Schwarz inequality in $z$, by $q_1<q$, and since the sum of $\mu_c$ over the cubes is
bounded. The quantities $K$, $r_0$, $T_0$ enter only through \eqref{eq:T0} and $Kr_0\le1$. The
norms in $n_c$ and in the last
bound are $L^2$ norms on cubes of side $r_0$, and no power of $r_0$ occurs.
\end{proof}

\begin{lem}[The cross term]\label{lem:cross}
Let $a(\sigma,\xi)\ge0$ and
$a_*=\sup_{\sigma}\sup_{\mathcal Q}\|a(\sigma,\cdot)\|_{L^2(\mathcal Q)}$.
Then
\[
\int_{\sigma_0}^{\sigma_1}\!\int\chi_c^2\,r\,a\int\br z^\gamma e^{q_-'|z|^2}|f|\rd
z\rd\xi\rd\sigma\le
C_1\,a_*\,\sup_{c'}\int_{\sigma_0}^{\sigma_1}d^{(1)}_{c'}[f]\rd\sigma\qquad(q_-'<q_-).
\]
\end{lem}
\begin{proof}
We decompose the integral in $\xi$ into cubes $\mathcal Q_0$ of the lattice. At fixed $z$ the
integral over $\mathcal Q_0$ is at most $\chi_c^2$ (up to a factor) times
$\|a\|_{L^2(\mathcal Q_0)} \|rf(\cdot,z)\|_{L^2(\mathcal Q_0)}$, and $\mathcal Q_0+\tau z$ is
covered by $8$ cubes $\mathcal Q'$ with $|y_{\mathcal Q'}-y_{\mathcal Q_0}|\le2\sqrt3r_0+r_0|z|$.
So $1\le Ce^{2|z|}\mu_{c'}(\mathcal Q')$, where $c'$ is the cell with center $y_{\mathcal Q_0}$,
and $e^{2|z|}e^{q'_-|z|^2}\le Cw_1$. Hence the contribution of $\mathcal Q_0$ is at most
$C\chi_c^2a_*\int d^{(1)}_{c'}[f]\rd\sigma$. The sum of $\chi_c^2$ over the cubes is bounded.
\end{proof}

\begin{lem}\label{lem:L1bil}
Let $\Qa$ be as in Subsection~\ref{sec:bil}, and let $q''>q_1$,
$\bar c(z)=\br z^{-4}e^{-q''|z|^2}$.

(i) If $|c(\xi,z)|\le a(\xi)\bar c(z)$, then
$d^{(0)}_c[\Qa(c,f)]+d^{(0)}_c[\Qa(f,c)]$ is at most
\[
C\,\|a\|_{L^\infty}d^{(1)}_c[f]\qquad\text{and at most}\qquad
C\sup_{\mathcal Q}\|a\|_{L^2(\mathcal Q)}\sum_{i\le2}d^{(1)}_c[|\nabla_\xi^if|],
\]
where the supremum is taken over all cubes of side $r_0$.

(ii) $d_c^{(0)}[\Qa(f,g)]\le
C\sup_{c'}\Big(\sum_{i\le2}\int\chi_{c'}^2r|\nabla_\xi^if|_{\nu,w}^2\rd\xi\Big)^{1/2}
\sup_{c'}\Big(\int\chi_{c'}^2r|g|_{\nu,w}^2\rd\xi\Big)^{1/2}$, and the same holds for $\Qa(g,f)$.
After
integration in $\sigma$ the right side may be replaced by the product of the square roots of the
integrals in $\sigma$, with the suprema over $c'$ outside.
\end{lem}
\begin{proof}
(i) By Minkowski's inequality and Lemma~\ref{lem:prepost},
\[
\int w_1b_{\mathcal Q}[Q^+(|c|,|f|)]\rd z\le\iiint B\,\bar
c(v_*)\,w_1(v')\,\|af(\cdot,v)\|_{L^2(\mathcal Q-\tau v')}
\rd\sigma\rd v_*\rd v ,
\]
where the norm is taken in $\xi$ and $\rd\sigma$ is the measure of the angular variable on $S^2$
(the time $\sigma$ is fixed). The cube $\mathcal Q-\tau v'$ is covered by $8$ sets
$\mathcal Q'-\tau v$ with cubes $\mathcal Q'$ of the lattice, as in the proof of
Lemma~\ref{lem:clock}, with $\mu_c(\mathcal Q)\le Ce^{2|v-v'|}\mu_c(\mathcal Q')$ and
$r_{\mathcal Q}(\sigma,v')\le e^{\sqrt3}r_{\mathcal Q'}(\sigma,v)$. Since
$v'-v=v_*-v'_*$ and $w_1(v')w_1(v'_*)=w_1(v)w_1(v_*)$,
\[
e^{2|v-v'|}w_1(v')\le w_1(v)\,w_1(v_*)e^{2|v_*|}\,\frac{e^{2|v'_*|}}{w_1(v'_*)}\le
C\,w_1(v)\,w_1(v_*)e^{2|v_*|} .
\]
On $\mathcal Q'-\tau v$, which is a cube of side $r_0$, we have
$\|af\|_{L^2}\le\|a\|_\infty\|f\|_{L^2}$, and
$\|af\|_{L^2}\le\|a\|_{L^2}\|f\|_{L^\infty}\le C\|a\|_{L^2}\sum_{i\le2}\|\nabla^if\|_{L^2}$ by
the Sobolev embedding. We sum over
$\mathcal Q$ and use $\Phi*(w_1e^{2|\cdot|}\bar c)\le C\br\cdot^\gamma$, which holds since
$q''>q_1$. This proves the claim for
$Q^+(c,f)$, and $Q^+(f,c)$ is treated in the same way, with $\sigma\mapsto-\sigma$. The term
$Q^-(c,f)=b_1f(\Phi*c)$ is bounded directly. For $Q^-(f,c)=b_1c(\Phi*f)$ the cubes
$\mathcal Q-\tau z$ are covered by
$\mathcal Q'-\tau z'$, and
$e^{2|z-z'|}w_1(z)\bar c(z)\le Cw_1(z')\cdot w_1(z)\bar c(z)e^{2|z|}$, where the last function is
at most $C\br z^{-4}$.

(ii) Again by Minkowski's inequality and Lemma~\ref{lem:prepost} we have to bound
\[
\iiint Bw_1(v')\|f(\cdot,v_*)g(\cdot,v)\|_{L^2(\mathcal Q-\tau v')}\rd\sigma\rd v_*\rd v .
\]
We cover
$\mathcal Q-\tau v'$ by $8$ cubes
$\mathcal Q'$ of the lattice, with $\mu_c(\mathcal Q)\le Ce^{2|v'|}\mu_c(\mathcal Q')$, and use
$e^{2|v'|}w_1(v')\le C\tilde w(v')\le C\tilde w(v)\tilde w(v_*)$ with
$\tilde w=e^{\tilde q|z|^2}$, $q_1<\tilde q<q$. On
$\mathcal Q'$ the norm of the product is at most
$Cr_0^{-3/2}\sum_i\|\nabla^if(\cdot,v_*)\|_{L^2(\mathcal Q')}
\|g(\cdot,v)\|_{L^2(\mathcal Q')}$. After integration in the angle and by the
Hardy--Littlewood--Sobolev inequality,
\[
\iint\Phi(v-v_*)X(v_*)Y(v)\le C\|X\|_{L^{s}}\|Y\|_{L^{s}},\qquad
s=\frac6{6+\gamma}\in[\tfrac32,2) ,
\]
with $X=\tilde w\|\nabla^if\|_{L^2(\mathcal Q')}$ and $Y=\tilde w\|g\|_{L^2(\mathcal Q')}$. Since
$\tilde q<q$, these norms are at most $C$ times those of $\br z^{\gamma/2}wX/\tilde w$, $\br
z^{\gamma/2}wY/\tilde w$ in $L^2$.
The rate is comparable to
its value on $\mathcal Q'$, and the sum of $\mu_c$ over the cubes is bounded. For the loss part
we use $w_1(v)e^{2|v|}\le C\tilde w(v)$. For the last claim we apply the Cauchy--Schwarz
inequality in $\sigma$ for each fixed $\mathcal Q'$ before summing with the weights
$\mu_c(\mathcal Q')$. Thus the suprema over the cells are taken after integration in time.
\end{proof}

\subsubsection{The estimates}
For $k\le N$ let
\[
X_k=\max_{|\alpha|\le k}\sup_c\Big(\sup_{\sigma'}n_c[h_{\alpha,1}]+\int
d_c^{(1)}[h_{\alpha,1}]\rd\sigma'\Big).
\]
\begin{prop}\label{prop:f1}
Let (H1), (H2), \eqref{eq:T0} hold on $[\sigma_0,\sigma_1]$. There is $\mathfrak M_*\in(0,1]$
such that $\mathfrak M\le\mathfrak M_*$ implies
\begin{align}
\mathfrak M_1&\le C\big(\mathfrak M_1(\sigma_0)+\mathsf e_0\big),\label{eq:M1}\\
Z_{N-1}&\le C\big(\max_{|\alpha|\le
N-1}\sup_cE^1_\alpha(\sigma_0)^{1/2}+\mathfrak M_1Y+\mathsf e_0\mathsf J\big),\label{eq:E1n}\\
X_{N-1}&\le C\big(\max_{|\alpha|\le
N-1}\sup_cE^1_\alpha(\sigma_0)^{1/2}+Z_{N-1}(Z_{N-1}+Y)+\mathsf e_0\mathsf J\big),
\label{eq:Xn}
\end{align}
and for $|\alpha|=N$
\begin{align}
\sup_{\sigma,c}E^1_\alpha+\sup_c\int D^1_\alpha\rd\sigma&\le C_1\sup_cE^1_\alpha(\sigma_0)
+C\big(Z_{N-1}^2+\mathfrak M_1^2Y^2+\mathsf e_0^2\mathsf J^2\big),\label{eq:E1top}\\
\sup_c\int d_c^{(1)}[h_{\alpha,1}]\rd\sigma&\le C_1\sup_cE^1_\alpha(\sigma_0)^{1/2}
+C\big(X_{N-1}+\mathfrak M X_N+Z_{N-1}(Z+Y)+\mathsf e_0\mathsf J\big).\label{eq:Xtop}
\end{align}
\end{prop}
\begin{proof}
By Lemma~\ref{lem:split}, $D_\sigma h_{\alpha,1}=r(Bh_{\alpha,1}+\text{Leibniz
terms}+\mathcal N_{\alpha,1}+\mathcal X_\alpha)-(\partial_\sigma\omega)c_\alpha$. The last two terms
are the only sources, and they are exterior terms.

\emph{\eqref{eq:M1}.} Let $|\beta|\le N_1$. We fix $(\sigma,\xi,z)$ and put
$\xi(s)=\xi+(\sigma-s)z$ and
$y(s)=\br z^4w(s,z)h_{\beta,1}(s,\xi(s),z)$ for $s\in[\sigma_0,\sigma]$. Since
$\frac{\rd}{\rd s}$ along $\xi(s)$ is $\partial_\sigma-z\cdot\nabla_\xi$,
\begin{equation}\label{eq:Ych}
y'+\big(r\nu_p+\kappa|z|^2-c_{\rm r}\big)y=\br z^4w\,\big(rJ-(\partial_\sigma\omega)c_\beta\big),
\qquad
J=\ind_{|z|>R_A}K_ph_{\beta,1}+\text{Leibniz terms}+\mathcal N_{\beta,1}+\mathcal X_\beta,
\end{equation}
with all functions evaluated at $(s,\xi(s),z)$. By $\kappa\ge2K$ we have
$c_{\rm r}-\kappa|z|^2\le K(\sqrt3+U+|z|-2|z|^2)\le K(2+U)$, whose integral is at most $2+U$ by
\eqref{eq:T0}. Hence, with $\Gamma(s)=\int_s^\sigma r\nu_p\rd s'$ along the characteristic,
\begin{equation}\label{eq:duh}
|y(\sigma)|\le e^{2+U}\Big(|y(\sigma_0)|+\int_{\sigma_0}^\sigma e^{-\Gamma(s)}r\,\br z^4w|J|\rd
s+\int_{\sigma_0}^\sigma\br z^4w|(\partial_\sigma\omega)c_\beta|\rd s\Big).
\end{equation}
If $\br z^4w|J|\le a\,\nu_p$ along the characteristic, then
\begin{equation}\label{eq:clockfree}
\int_{\sigma_0}^\sigma e^{-\Gamma}r\,\br z^4w|J|\rd s\le
a\int_{\sigma_0}^\sigma(-\Gamma')e^{-\Gamma}\rd s
\le a .
\end{equation}
This holds for every nonnegative function $r$ of $s$, so neither the size of the rate nor its
variation along the characteristic enters. By Proposition~\ref{prop:B} the first term of $J$
contributes at most half
of $\sup\br z^4w|h_{\beta,1}|$. The Leibniz terms contain $c_{\beta'}$ with $|\beta'|\le N_1$, so
$\|\br z^4wc_{\beta'}\|_\infty\le C$, and by Lemma~\ref{lem:ptw} they are at most $C\nu_p$ times
the norms of the lower orders. The quadratic terms are at most $C\mathfrak M\nu_p$ times
$\max_{\beta'\le\beta}\sup\br z^4w|h_{\beta',1}|$, since each contains a factor $h_{\beta',1}$
and $w\le w_B$. By Lemma~\ref{lem:ext} and \eqref{eq:eL} the exterior terms contribute at most
$C\mathsf e_0^2$, for $\mathcal X_\beta$ by \eqref{eq:clockfree}.
This implies \eqref{eq:M1} by induction on the order, if $\mathfrak M_*$ is small.

\emph{\eqref{eq:E1n}, \eqref{eq:E1top}.} By Lemma~\ref{lem:norate} and Proposition~\ref{prop:B}
the terms which
contain only $h_{\alpha,1}$ are at most $CE^1_\alpha-cD^1_\alpha$ with $c>0$ independent of $K$,
$K_N$, $r_0$. By Proposition~\ref{prop:tri} with $\mathsf W=w^2$ a Leibniz term is at most
$Cr\,a_\beta|h_{\alpha-\beta,1}|_{\nu,w}|h_{\alpha,1}|_{\nu,w}$, and by Lemma~\ref{lem:sob}(ii)
its contribution is at most $\epsilon D^1_\alpha+C_\epsilon\sum_{|\beta'|<|\alpha|}D^1_{\beta'}$.
In a quadratic term one of the two
orders is at most $N/2\le N_1$. We put the norm $\Nn$ on this factor. It is bounded by
$\mathfrak M$, and by $\mathfrak M_1$ if the factor is of type $1$. If the factor of lower order
is of type $2$, the other one is of
type $1$. With \eqref{eq:h2nu} the quadratic terms contribute at most
\[
C\mathfrak M\sum_{\beta'\le\alpha}D^1_{\beta'}
+C\mathfrak M_1\sum_{\beta'\le\alpha}(D^A_{\beta'}+D^1_{\beta'})^{1/2}(D^1_\alpha)^{1/2}
\le(C\mathfrak M+\epsilon)D^1_\alpha+C\sum_{|\beta'|<|\alpha|}D^1_{\beta'}
+C_\epsilon\mathfrak M_1^2\sum_{\beta'\le\alpha}D^A_{\beta'} ,
\]
and the last term in the first line of \eqref{eq:h2nu} leads to an additional term
$C\int\chi_c^2re^{-2c_hL^2}a_{\beta'}^2\rd\xi$, whose integral in $\sigma$ is at most
$C\mathsf e_0^2$
by \eqref{eq:eL}. By Lemma~\ref{lem:ext} the exterior terms contribute at most
\[
\epsilon D^1_\alpha+C_\epsilon\varrho_+t^{|\gamma|-1}e^{-2c_hL^2}\mathsf J^2
+C\frac{L'}Le^{-c_hL^2}(E^1_\alpha)^{1/2},
\]
and the integral of the last two terms is at most $C\mathsf e_0^2\mathsf J^2$. We integrate over
the interval of length at most $1/T_0$ and use induction on $|\alpha|$. By the
proof of Lemma~\ref{lem:norate} the term $CE^1_\alpha$ has the constant
$2K(\sqrt3+U)+\frac\kappa8$, whose product with $1/T_0$ is at most $2(\sqrt3+U)+s_*$ by
\eqref{eq:T0}. So the factor from Gronwall's inequality, which is the constant in front of the
initial value for $|\alpha|=N$, is of the type $C_1$.

\emph{\eqref{eq:Xn}, \eqref{eq:Xtop}.} We apply Lemma~\ref{lem:clock} to $h_{\alpha,1}$, where
$F_1$ consists of the
Leibniz, the quadratic and the exterior terms. For the Leibniz terms Lemma~\ref{lem:L1bil}(i) with
$c=c_\beta$
bounds $d_c^{(0)}$ by $C\sum_{|\beta'|<|\alpha|}d_c^{(1)}[h_{\beta',1}]$, by the first bound
there if $a_\beta\le C$ and by the
second one if not, since $\|a_\beta\|_{L^2(\mathcal Q)}\le C$ by (H2) and
$|\alpha-\beta|+2\le|\alpha|-1$. For a
quadratic term whose factor of higher order is of type $1$, the first bound with the constant
function $a=C\mathfrak M$ and $q''=q$ applies (the difference $q(\sigma)-q_1(\sigma)$ is
constant). It leads to
$C\mathfrak M\sum_{\beta'\le\alpha}d^{(1)}_c[h_{\beta',1}]$. If the factor of higher order is of
type $2$, the factor of lower order is of type $1$ and of order at most $N/2\le N-3$. We use
Lemma~\ref{lem:L1bil}(ii) with $f$ the
factor of lower order, and \eqref{eq:h2nu}. After integration in $\sigma$ this term is at most
$CZ_{N-1}(Z_{|\alpha|}+Y+\mathsf e_0)$. For $\mathcal X_\alpha$ we use that
$w_1\le Ce^{-c|z|^2}w$. Let $c'$ be the cell with the center $y_{\mathcal Q}$. The set
$\mathcal Q-\tau z$ consists of points with distance at most $C+|z|$, in units of $r_0$, from
$y_{\mathcal Q}$, so $\chi_{c'}^2\ge ce^{-2|z|}$ on it, and the Cauchy--Schwarz inequality in $z$
implies
\[
\int w_1b_{\mathcal Q}[\mathcal X_\alpha]\rd z\le C\Big(\int e^{-c|z|^2}\int_{\mathcal Q-\tau z}
w^2\mathcal X_\alpha^2\rd\xi\rd z\Big)^{1/2}\le C\Big(\int\chi_{c'}^2\int w^2\mathcal X_\alpha^2\rd
z\rd\xi\Big)^{1/2}.
\]
Since the sum of $\mu_c$ over the cubes is bounded, we obtain from Lemma~\ref{lem:ext}
\[
d_c^{(0)}[\mathcal X_\alpha]\le C\varrho_+t^{|\gamma|-1}e^{-c_hL^2}\mathsf J ,
\]
and the integral in $\sigma$ is at most $C\mathsf e_0^2\mathsf J$. The term
$(\partial_\sigma\omega)c_\alpha$ is not multiplied by $r$, and it is added to the right side of the
inequality for $b_{\mathcal Q}$ in the proof of Lemma~\ref{lem:clock}. It contributes at most
$C\mathsf e_0^2$ in the same way. The terms $C\mathfrak Md_c^{(1)}[h_{\beta',1}]$ are absorbed for
$|\alpha|\le N-1$, if $\mathfrak M_*$ is small, and \eqref{eq:Xn} follows by induction on
$|\alpha|$.
\end{proof}

By \eqref{eq:Xtop} and the same argument for $\sup_\sigma n_c$,
$X_N\le C(1+Z_N(\sigma_0)+X_{N-1}+Z_{N-1}(Z+Y)+\mathsf e_0\mathsf J)$ for
$\mathfrak M_*$ small, where $Z_N(\sigma_0)$ is the value of $Z_N$ at $\sigma_0$.

\subsection{Estimates of \texorpdfstring{$f_2$}{f2}}\label{sec:f2}
\begin{prop}\label{prop:f2}
Let (H1), (H2), \eqref{eq:T0} hold on $[\sigma_0,\sigma_1]$, $\mathfrak M\le\mathfrak M_*$ with
$\mathfrak M_*$ small, $\int\Lambda_h\rd\sigma\le1$ and $T_0\ge C$. Then
\begin{align}
V_B&\le C\big(Z_{N-1}+(1+Y+Z)T_0^{-1}+\mathsf e_0\big),\label{eq:EBn}\\
\mathfrak M_2&\le C\big(\mathfrak M_1+V_B+(1+Y+Z)T_0^{-1}+\mathfrak M_2^2\big),\label{eq:M2n}
\end{align}
and for every $|\alpha|\le N$, with $X_{(\alpha)}=\sup_c\int d_c^{(1)}[h_{\alpha,1}]\rd\sigma$,
\begin{equation}\label{eq:EAn}
\sup_{\sigma,c}E^A_\alpha+\sup_c\int D^A_\alpha\rd\sigma\le
C_1\Big(\sup_cE^A_\alpha(\sigma_0)+\sup_c\int D^1_\alpha\rd\sigma+X_{(\alpha)}^2\Big)+C\,\Delta,
\end{equation}
\[
\Delta=YX_{N-1}+Z_{N-1}^2+V_B^2+\mathfrak M_2(Z^2+Y^2)
+(1+Y+Z)Y\,T_0^{-1}+(1+Y^2)\int\Lambda_h\rd\sigma .
\]
\end{prop}
\begin{proof}
The functions $h_{\alpha,2}$, $\varphi_\alpha$ vanish for $|z|\ge L$, so Lemma~\ref{lem:norate}
applies to them.

\emph{Step 1: family $B$.} Let $|\alpha|\le N-1$ and $k=|\alpha|$. By Lemma~\ref{lem:split},
$D_\sigma h_{\alpha,2}=r\,\mathcal C_{\alpha,2}-\omega S_\alpha$. By Lemma~\ref{lem:norate} it
remains
to pair the right side with $2\chi_c^2h_{\alpha,2}W_{B,k}$, up to the term
$C\Lambda_hE^B_\alpha$.

(a) The principal terms. By Proposition~\ref{prop:twozone}(ii) and
$P_ph_{\alpha,2}=-P_ph_{\alpha,1}+P_pc^{\rm e}_\alpha$ the term with $L_ph_{\alpha,2}$ is at most
$-c\,D^B_\alpha+CD^1_\alpha+C\int\chi_c^2re^{-2c_hL^2}a_\alpha^2\rd\xi$, and the integral of the
last
term in $\sigma$ is at most $C\mathsf e_0^2$. By Lemma~\ref{lem:extK} the term with
$(1-\omega)K_ph_{\alpha,2}$ in $(1-\omega)\mathcal T_\alpha$ is at most $\epsilon D^B_\alpha$.

(b) The terms of $F_{\alpha,2}$ and the other terms of $(1-\omega)\mathcal T_\alpha$. By
Lemma~\ref{lem:twozone} for $W_{B,k}$, which is a bound of $\Qa$, the Leibniz terms are at most
\[
Cr\,a_\beta|h_{\alpha-\beta,2}|_{\nu,w_{B,k}}|h_{\alpha,2}|_{\nu,w_{B,k}} ,
\]
since
$\Nn_B(c_\beta)\le Ca_\beta$, and we use
Lemma~\ref{lem:sob}(ii). In the quadratic terms the factor of order at most $N/2$ is bounded by
$\mathfrak M_2$ in the norm $\Nn_B$, which is the largest one, and for the other factor we use
$w_{B,k}\le w_{B,|\beta'|}$ for $|\beta'|\le k$. Together these terms are at most $\epsilon
D^B_\alpha+C_\epsilon\sum_{|\beta'|<|\alpha|}D^B_{\beta'}
+C\mathfrak M_2\sum_{\beta'\le\alpha}D^B_{\beta'}$.

(c) The forcing by $f_1$. All weights are comparable on $|z|\le R_A$. By
Proposition~\ref{prop:tri} with $\mathsf W=w^2$,
applied to the test function $\ind_{|z|\le R_A}w^{-2}W_{B,k}h_{\alpha,2}$, the term with
$K[c_\beta]h_{\alpha-\beta,1}$ is at most
$Cr\,a_\beta|h_{\alpha-\beta,1}|_{\nu,w}|h_{\alpha,2}|_{\nu,w_{B,k}}$, and by
Lemma~\ref{lem:sob}(ii)
it contributes at most $\epsilon D^B_\alpha+C_\epsilon\sum_{|\beta'|\le|\alpha|}D^1_{\beta'}$.

(d) The source contributes at most $C(1+Y+Z)(E^B_\alpha)^{1/2}$ by Lemma~\ref{lem:sources}.

We take the sum over $|\alpha|\le N-1$ with weights
$\lambda_1^{|\alpha|}$, where $\lambda_1$ is small,
and $\mathfrak M_*$
small. Since $h_{\alpha,2}(\sigma_0)=0$ and $\int\Lambda_h\rd\sigma\le1$, integration over the
interval of length at most $1/T_0$ implies \eqref{eq:EBn}.

\emph{Step 2: $L^\infty$.} Let $|\beta|\le N_1$. We argue as for \eqref{eq:M1} with
$y(s)=\br z^4w_Bh_{\beta,2}$ along $\xi(s)$, where $w_B$ is evaluated at $(s,\xi(s),z)$, and
$y(\sigma_0)=0$. If $y(s)\ne0$, then $|z|\le L(s)$, and by \eqref{eq:Dw} the derivative of $\log
w_B$
along the characteristic and $c_{\rm r}$ are at most $C\Lambda_h$. So, for $T_0\ge C$,
\begin{equation}\label{eq:duh2}
|y(\sigma)|\le2\int_{\sigma_0}^\sigma e^{-\Gamma(s)}r\,\br z^4w_B
|\mathcal C_{\beta,2}+\nu_ph_{\beta,2}|\rd s+2\int_{\sigma_0}^\sigma\br z^4w_B|S_\beta|\rd s .
\end{equation}
The first integrand contains $\omega K_ph_{\beta,2}$. By Lemma~\ref{lem:Kinf} with the exponents
$q_*=q_B$, $q_\sharp=q$ and
$\epsilon=\frac14$, and by Lemma~\ref{lem:sob}(i), where $N_1+2\le N-1$ since $N\ge11$, this
term contributes at most $\frac12\sup\br z^4w_B|h_{\beta,2}|+CV_B$. The Leibniz
terms, also those in $(1-\omega)\mathcal T_\beta$, are at most
$C\nu_p$ times the norms of the lower orders and the quadratic terms at most
$C\nu_p\mathfrak M_2^2$, by Lemma~\ref{lem:ptw} with $w_B$ at fixed $\xi$. The forcing by $f_1$ is
at
most $C\nu_p\mathfrak M_1$, by Lemma~\ref{lem:ptw} with $w$
and since $w_B\le Cw$ on $|z|\le R_A$. The source is bounded by Lemma~\ref{lem:sources}, and its
integral is at most $C(1+Y+Z)T_0^{-1}$. By induction on $|\beta|$ we obtain \eqref{eq:M2n}.

\emph{Step 3: family $A$.} Let $|\alpha|\le N$. By Lemma~\ref{lem:split},
$D_\sigma\varphi_\alpha=r\,\mathcal C_{\alpha,2}-\omega G_\alpha
+(\partial_\sigma\omega)M_pP_1\cdot\partial^\alpha\bar p$, and we pair the right side with
$2\chi_c^2\varphi_\alpha W$, $\varphi_\alpha=\tilde h_\alpha+\tilde m_\alpha$. By
Lemma~\ref{lem:norate} the terms without
rate are at most
$C\Lambda_hE^A_\alpha$. In this step a cutoff term is a term which is at most
\[
\epsilon D_\alpha^A+C_\epsilon\int\chi_c^2r\,e^{-2cR^2}\big(|\tilde
a_\alpha|^2+a_\alpha^2\big)\rd\xi\le\epsilon D_\alpha^A+C_\epsilon\Lambda_h(1+E^A_\alpha) .
\]
Since $R\le L$, errors with $e^{-cL^2}$ in place of $e^{-cR^2}$ are also of this form.

(a) The principal terms. By \eqref{eq:tilde}, $L_ph_{\alpha,2}=L_p\tilde h_\alpha+L_pm^{\rm
e}_\alpha$. Proposition~\ref{prop:twozone}(i) bounds the pairing of $L_p\tilde h_\alpha$ with
$\tilde h_\alpha$ by $-c\,D^A_\alpha$,
with $c>0$ independent of $K$, $K_N$, $r_0$. For the pairing with $\tilde m_\alpha$ we use
Lemma~\ref{lem:macro} with $F=L_p\tilde h_\alpha$ and
Lemma~\ref{lem:twozone} with $\Nn_+(M_p)\le C$:
\[
\Big|\int(L_p\tilde h_\alpha)\tilde m_\alpha W\rd z\Big|\le C\|\tilde h_\alpha\|_\nu
e^{-cR^2}|\tilde a_\alpha| .
\]
This is a cutoff term. By \eqref{eq:ce} and Lemma~\ref{lem:twozone},
\[
\Big|\int(L_pm^{\rm e}_\alpha)\varphi_\alpha W\rd z\Big|\le Ce^{-c_hL^2}a_\alpha\big(\|\tilde
h_\alpha\|_\nu+|\tilde a_\alpha|\big),
\]
which is a cutoff term as well. The remaining principal term is
$-(1-\omega)K_ph_{\alpha,2}$, which is a part of $-(1-\omega)\mathcal T_\alpha$. Since
$\|(1-\omega)\tilde m_\alpha\|_\nu\le Ce^{-cL^2}|\tilde a_\alpha|$, Lemma~\ref{lem:extK} and
\eqref{eq:h2nu} bound its pairing with $\varphi_\alpha$ by
\[
\epsilon\big(C_1\|\tilde h_\alpha\|_\nu+C_1|h_{\alpha,1}|_{\nu,w}+Ce^{-c_hL^2}a_\alpha\big)
\big(\|\tilde h_\alpha\|_\nu+Ce^{-cL^2}|\tilde a_\alpha|\big).
\]
With another $\epsilon$ this is at most $\epsilon D^A_\alpha+C_1D^1_\alpha$ and a cutoff term.

(b) The terms of $F_{\alpha,2}$ and the other terms of $(1-\omega)\mathcal T_\alpha$. Since
$F_{\alpha,2}$ has vanishing moments,
Lemma~\ref{lem:macro} applies to its pairing with
$\tilde m_\alpha$. In the pairing of $(1-\omega)\mathcal T_\alpha$ with $\tilde m_\alpha$ the
function $(1-\omega)\tilde m_\alpha$ is at most $Ce^{-cL^2}|\tilde a_\alpha|$ in the norm
$\|\cdot\|_{\nu,G}$. So by Lemma~\ref{lem:twozone} the pairing of these terms with
$\varphi_\alpha$ is at most
\[
Cr\Big(\sum_{0<\beta\le\alpha}a_\beta\|h_{\alpha-\beta,2}\|_\nu
+\mathfrak M_2\sum_{\beta'\le\alpha}\|h_{\beta',2}\|_\nu\Big)
\big(\|\tilde h_\alpha\|_\nu+e^{-cR^2}|\tilde a_\alpha|\big),
\]
where $\Nn_+(h_{\beta,2})\le\mathfrak M_2$ for the factor of order at most $N/2$. In the first sum
$|\alpha-\beta|\le N-1$ and
$\|h_{\alpha-\beta,2}\|_\nu\le C|h_{\alpha-\beta,2}|_{\nu,w_{B,N-1}}$, so
by Lemma~\ref{lem:sob}(ii), and since $w_{B,N-1}\le w_{B,k}$ for $k\le N-1$, it contributes at
most $CD^B$, summed over the orders $\le N-1$, and a
cutoff term. In the second sum we use \eqref{eq:h2nu}. It contributes at most
$C\mathfrak M_2\sum_{\beta'\le\alpha}(D^A_{\beta'}+D^1_{\beta'})$ and a cutoff term.

(c) The forcing by $f_1$, paired with $\tilde h_\alpha$. Since $W\le C_1$ on $|z|\le R_A$,
uniformly in $R$, the term with
$\beta=0$ is at most $\epsilon D^A_\alpha+C_{1,\epsilon}D^1_\alpha$, by Lemma~\ref{lem:K} and
Lemma~\ref{lem:schur}. As in Step~1(c) the terms with $\beta\ne0$ are at most $\epsilon
D^A_\alpha+C_\epsilon\sum_{|\beta'|<|\alpha|}D^1_{\beta'}$.

(d) The forcing by $f_1$, paired with $\tilde m_\alpha$. This term has the rate and no
dissipation for $\tilde a_\alpha$. On
$|z|\le R_A$ we have $|\tilde m_\alpha|W\le C_1|\tilde a_\alpha|$. Let
$q_-'=\frac12q_-$. Lemma~\ref{lem:K} holds with $q_-'$ in place of $q_-$, since then
the number $q_*\theta-\frac14$ in \eqref{eq:ratio} is at least
$-\frac14+q_-'\theta_->-\frac14$, and the constant is still of the type
$C_1$. By its column sums for the weight $e^{q_-'|z|^2}$ if $\beta=0$, and
by Lemma~\ref{lem:prepost} and
Lemma~\ref{lem:conv} if
$\beta\ne0$, the integral over $z$ is at most
\[
C_1|\tilde a_\alpha|\int\br z^\gamma e^{q_-'|z|^2}|h_{\alpha,1}|\rd z
+C|\tilde a_\alpha|\sum_{0<\beta\le\alpha}a_\beta\int\br z^\gamma
e^{q'_-|z|^2}|h_{\alpha-\beta,1}|\rd z .
\]
Let $a_*=\sup_{\sigma,\mathcal Q}\|\tilde a_\alpha\|_{L^2(\mathcal Q)}\le
C_1\sup_{\sigma,c}(E^A_\alpha)^{1/2}$. By
Lemma~\ref{lem:cross} the integral of the first term in $\sigma$ is at most $C_1a_*X_{(\alpha)}$.
The terms with $a_\beta\le C$ contribute at most $Ca_*X_{N-1}$. If $a_\beta$ is not bounded, then
$\|a_\beta\|_{L^2(\mathcal Q)}\le C$,
and in the proof of Lemma~\ref{lem:cross} we use at fixed $z$ the Sobolev embedding on
$\mathcal Q_0$ for $h_{\alpha-\beta,1}(\cdot,z)$. This leads to $h_{\beta',1}$ with
$|\beta'|\le|\alpha|-1$, and again to $Ca_*X_{N-1}$.

(e) The sources without rate contribute at most $C(1+Y+Z)(E^A_\alpha)^{1/2}\le C(1+Y+Z)Y$ by
Lemma~\ref{lem:sources}, and by Lemma~\ref{lem:ext} for the term with $\partial_\sigma\omega$, since
$\frac{L'}Le^{-c_hL^2}\le C$.

\emph{Conclusion.} We choose $\epsilon$ small, depending only on $c$, and integrate in $\sigma$.
The term
$C\mathfrak M_2D^A_\alpha$ is absorbed if $\mathfrak M_*$ is small, or it is contained in
$\mathfrak M_2Y^2$. We obtain
\[
\sup_{\sigma,c}E^A_\alpha+c\sup_c\int D^A_\alpha\le2\sup_cE^A_\alpha(\sigma_0)+C_1\sup_c\int
D^1_\alpha
+C_1a_*X_{(\alpha)}+C\Delta ,
\]
where the term $C\int\Lambda_h(1+E^A_\alpha)\rd\sigma\le C(1+Y^2)\int\Lambda_h\rd\sigma$ is
contained in $\Delta$. With
$C_1a_*X_{(\alpha)}\le\frac12\sup_{\sigma,c}E^A_\alpha+C_1X_{(\alpha)}^2$ the
claim follows.
\end{proof}

\begin{remark}\label{rem:cross}
The term (d) is the reason for Subsection~\ref{ssec:clock}. With the energies alone it is bounded by
$r|h_{\alpha,1}|_{\nu,w}|\tilde a_\alpha|$, and $\int r|h_{\alpha,1}|_{\nu,w}\rd\sigma$ is not
controlled by Cauchy--Schwarz uniformly up to $\sigma=0$, since $\int r\rd\sigma=\infty$.
The bound in $L^1_z(w_1;L^2_\xi(\mathcal Q))$ controls the macroscopic pairing in (d)
directly.
\end{remark}

\subsection{The closed estimate}\label{sec:apriori}
A solution $F>0$ of \eqref{eq:leaf} on $[\sigma_0,\sigma_1]$ is called \emph{regular} if the
functions $\partial^\alpha f_1$, $\partial^\alpha f_2$, $|\alpha|\le N$, are so smooth and decay
so fast in $z$ (with the weight
$w$ and a polynomial factor, while $f_2$ vanishes for $|z|\ge L$), uniformly in $\xi$ after
division by
$\varrho$, that all integrations by parts above are justified, and if
$\mathfrak M_1$, $\mathfrak M_2$, $X_k$, $Y$, $Z_k$, $V_B$, taken on $[\sigma_0,\sigma]$, and the
quantities in (H1), (H2) are finite
and continuous in $\sigma$. The functions $f_1$, $f_2$, the weights and the cells depend on
$R_A$, $\kappa$, $r_0$, on the exponents and on the functions $L$ and $R$, that is, on $T_0$, $C_L$,
$R_1$ and $c_h$. In Theorem~\ref{thm:apriori} these are, except for $T_0$, the
constants fixed in Steps~0 and 3 of its proof, which depend only on the constants of the data.
Regularity is a qualitative assumption, and no estimate depends on its constants. The existence of
regular solutions is proved in Subsection~\ref{sec:exist}.

The positivity of $F$ is used in Sections~\ref{sec:opleaf}, \ref{sec:apr} and in
Subsection~\ref{sec:relax} only through $\varrho>0$,
which is needed for $\ell=\log\varrho$ and for the relative variables. The estimates of the linear
terms do not involve a sign of the solution, the quadratic terms are bounded with absolute values,
and the lower bound of $\theta$ is part of (H1). So these results hold as well for
$F_0\ge0$ and $F\ge0$, if $\varrho_0>0$ and $\varrho>0$. Moreover \eqref{eq:ell} and the bound
$|\partial_\sigma\ell|\le C$ of Lemma~\ref{lem:sources} imply
$\varrho\ge e^{-C/T_0}\varrho_0$.

\begin{theo}[A priori estimate]\label{thm:apriori}
Let $-3<\gamma\le-2$, $b$ bounded and not identically zero, $N\ge11$, and let $F_0$ be
well-prepared (Definition~\ref{def:wp}) with constants $\theta^0_\pm$, $U_0$, $\varrho^0_+$,
$K_0$, $\eta$ and with an exponent
$0<q<\frac1{4\theta^0_+}$. There are constants $\eta_0,T_*,C$ and the constants of (H1), (H2),
which depend only on these numbers except $\eta$, and on $N$, $\gamma$, $b$, such that for
$\eta\le\eta_0$ and $T_0\ge T_*$ every regular solution on
$[-1/T_0,\sigma_1]$ with $F(-1/T_0)=F_0$ satisfies (H1), (H2) and
\begin{gather}
\mathfrak M+X_{N-1}+Z_{N-1}+V_B\le C\Big(\eta+\frac1{T_0}\Big),\label{eq:apr}\\
Y+Z_N+X_N\le C,\qquad|\partial_\sigma\bar p|\le C .\notag
\end{gather}
The constants do not depend on $\sigma_1$ or on $\int r\rd\sigma$.
\end{theo}
\begin{proof}
\emph{Step 0: the first constants.} We take $U=U_0+1$, $\varrho_+=2\varrho^0_+$ and
$0<\theta_-<\theta_-^0$,
$\theta_+>\theta_+^0$ with $q<\frac1{4\theta_+}$. Then we fix the other
exponents in \eqref{eq:exps}, and $R_A$, $A_B$, $R_B$, $c_h$, $R_1$ and $C_L$ in \eqref{eq:L}.
None of these depends on
$K$, $K_N$, $r_0$, and the constants $C_1$ depend
only on them.

\emph{Step 1: the initial values.} At $\sigma_0$ we have $h_{\alpha,2}=0$ and
$h_{\alpha,1}=h_{0,\alpha}+c_\alpha^{\rm e}$, where $h_{0,\alpha}$ is the function in (W3). By
\eqref{eq:ce}, $\mathfrak M_1(\sigma_0)\le\eta+C\mathsf e_0$, $\mathfrak M_2(\sigma_0)=0$ and
$E^1_\alpha(\sigma_0)\le C(\eta+\mathsf e_0)^2$ for $|\alpha|\le N-1$. Moreover
$\varphi_\alpha(\sigma_0)=\omega M_{p_0}P_1\cdot\partial^\alpha\bar p_0$ for $\alpha\ne0$ and
$\varphi_0(\sigma_0)=0$. By (W2), (W3) and
$\int\chi_c^2\rd\xi\le C_1r_0^3$,
\begin{equation}\label{eq:init}
E^A_\alpha(\sigma_0)\le C_1r_0^3K_0^2\quad(|\alpha|\le N),\qquad E^1_\alpha(\sigma_0)\le
C_1r_0^3K_0^2+C\mathsf e_0^2\quad(|\alpha|=N).
\end{equation}

\emph{Step 2: the estimates under (H1), (H2).} Let $K$, $K_N$, $r_0$ be given. We consider the
largest interval on which
(H1), (H2), $\mathfrak M\le\mathfrak M_*$ and $Y\le Y_*$ hold, with $Y_*$ chosen below. From
here on $C_*$ denotes constants which
may depend on $Y_*$ (not the constant of Proposition~\ref{prop:tri}), and $C$ does not depend on
$Y_*$. Let
\[
\delta=\eta+\frac1{T_0}+\int_{\sigma_0}^0\Lambda_h\rd\sigma ,
\]
which tends to $0$ as $\eta\to0$, $T_0\to\infty$ by \eqref{eq:intL}. We may assume
$\mathsf e_0\le1/T_0$. By \eqref{eq:M1} and Step~1, $\mathfrak M_1\le C(\eta+1/T_0)$. We insert
this in
\eqref{eq:E1n}, and \eqref{eq:E1n} in \eqref{eq:EBn}. The terms with $\mathsf e_0V_B$ are absorbed
for
$T_0\ge C$, and we obtain
\[
Z_{N-1}+V_B\le C_*\Big(\eta+\frac1{T_0}\Big)(1+Z).
\]
By \eqref{eq:E1top} and \eqref{eq:init}, $Z^2\le C+C_*(\eta+1/T_0)^2(1+Z)^2$, so $Z\le C$ for
$\delta$
small, and $Z_{N-1}+V_B\le C_*(\eta+1/T_0)$. By \eqref{eq:Xn} also
$X_{N-1}\le C_*(\eta+1/T_0)$, and by the remark
after Proposition~\ref{prop:f1} $X_N\le C$. Moreover by \eqref{eq:M2n}
$\mathfrak M_2\le C_*(\eta+1/T_0)+C\mathfrak M_2^2$. Since
$\mathfrak M_2(\sigma_0)=0$ and
$\mathfrak M_2$ is continuous,
\begin{equation}\label{eq:M2b}
\mathfrak M_2\le2C_*(\eta+1/T_0)
\end{equation}
for $\delta$ small. Hence $\mathfrak M<\mathfrak M_*$ and $\Delta\le C_*\delta$. For
$|\alpha|\le N-1$ we have $\int D^1_\alpha+X_{(\alpha)}^2\le C_*(\eta+1/T_0)^2$, and for
$|\alpha|=N$, by
\eqref{eq:E1top}, \eqref{eq:Xtop} and \eqref{eq:init},
\[
\sup_c\int D^1_\alpha\rd\sigma+X_{(\alpha)}^2\le C_1r_0^3K_0^2+C_*\delta .
\]
By \eqref{eq:EAn} and \eqref{eq:init}, for every $|\alpha|\le N$,
\begin{equation}\label{eq:EAfinal}
\sup_{\sigma,c}E^A_\alpha+\sup_c\int D^A_\alpha\rd\sigma\le C_1r_0^3K_0^2+C_*\delta .
\end{equation}
So $Y^2\le C_2+C_*\delta$ with $C_2$ independent of $Y_*$. We take $Y_*^2=4C_2$ and then $\delta$
small, which implies $Y^2\le2C_2<Y_*^2$. By continuity the interval is the whole interval on
which (H1), (H2) hold, and \eqref{eq:apr}
follows on it. The bound of $\partial_\sigma\bar p$ is part of Lemma~\ref{lem:sources}.

\emph{Step 3: choice of $K_N$, $K$, $r_0$.} By Lemma~\ref{lem:equiv}, \eqref{eq:EAfinal} and the
bounds of $E^1_\alpha$,
\[
\int\chi_c^2|\partial^\alpha\bar p|^2\rd\xi\le C_1\big(E^A_\alpha+E^1_\alpha\big)+C\mathsf e_0^2\le
C_1r_0^3K_0^2+C_*\delta
\qquad(1\le|\alpha|\le N).
\]
On the cube $\mathcal Q$ of side $r_0$ with center $\xi_c$ we have $\chi_c^2\ge e^{-4}$, and
$|\nabla^k\bar p|^2\le3^N\max_{|\alpha|=k}|\partial^\alpha\bar p|^2$ also after integration, up
to a factor depending on $N$. So
\begin{equation}\label{eq:H2back}
r_0^{-3}\int_{\mathcal Q}|\nabla^k\bar p|^2\rd\xi\le C_3K_0^2+C_*r_0^{-3}\delta\qquad(1\le k\le N),
\end{equation}
where $C_3$ is a constant of the type $C_1$, that is, independent of $K$, $K_N$, $r_0$. We put
$K_N^2=2C_3K_0^2$, where we may assume
$C_3\ge1$. By the Sobolev embedding on cubes of side $r_0\le1$, the $L^2$ bound of (H2) implies
$|\nabla^k\bar p|\le C_SK_N$ for $1\le k\le N-2$, with $C_S$ independent of $r_0$, since
$\|f\|_{L^\infty(\mathcal Q)}\le C\sum_{i\le2}r_0^{i-3/2}\|\nabla^if\|_{L^2(\mathcal Q)}$. Here
$N_1\le N-2$. We put $K=2C_SK_N$ and $r_0=\min\{1,1/K\}$. Then $\kappa$, $\lambda_1$,
$\mathfrak M_*$, $C$, $Y_*$, $C_*$
are fixed in this order, and finally
$\eta_0$ and $T_*$. The conditions \eqref{eq:T0}, those after \eqref{eq:L} and those of
Proposition~\ref{prop:f2} are conditions on $T_*$.

\emph{Step 4: continuity.} At $\sigma_0$ the conditions (H1), (H2) hold with strict inequalities,
by (W1), (W2), if $C_3$ is
larger than a constant depending on $N$. For the pointwise part of (H2) we have
$|\nabla^k\bar p|\le C_SK_N=K/2$. On the interval of Step~2,
$|\bar p(\sigma)-\bar p_0|\le C/T_0$, so (H1) holds with strict inequalities for $T_*$ large, and
by \eqref{eq:H2back} the $L^2$ part of (H2) holds with a strict inequality for $\delta$ small,
and again $|\nabla^k\bar p|\le K/2$ for $k\le N_1$. By
continuity the interval is $[\sigma_0,\sigma_1]$.
\end{proof}

\begin{cor}[Convergence of the parameters]\label{cor:parconv}
If the solution of Theorem~\ref{thm:apriori} is regular on $[-1/T_0,\sigma_1]$ for every
$\sigma_1<0$, there is $\bar p_\infty=(\ell_\infty,u_\infty,\theta_\infty)$ such that
$|\nabla^k(\bar p-\bar p_\infty)|\le C/t$ for
$0\le k\le N_1$, uniformly in $\xi$. In particular $\theta_-\le\theta_\infty\le\theta_+$ and
$e^{-C/T_0}\varrho_0\le\varrho_\infty\le e^{C/T_0}\varrho_0$.
\end{cor}
\begin{proof}
We differentiate \eqref{eq:ell}--\eqref{eq:theta} $k\le N_1$ times. The right-hand sides contain
derivatives of $\bar p$, $\Sigma$,
$\mathsf q$ of order at most $N_1+1$, which are bounded uniformly in $(\sigma,\xi)$ by (H2),
Lemma~\ref{lem:sob}(i) and \eqref{eq:apr}, since $N_1+3\le N-1$. Hence
$|\partial_\sigma\nabla^k\bar p|\le C$, and we
integrate over $[\sigma,0)$, of length $1/t$. For
$\ell$ and $k=0$ this holds for the difference $\ell-\ell_0$.
\end{proof}

\section{Existence, thermalization and the sharp threshold}\label{sec:thm}

In this section we prove the results of Subsections~\ref{ssec:largetime} and \ref{ssec:datat0}.
In Subsection~\ref{ssec:dilat} we apply the estimates of Section~\ref{sec:opleaf} to homogeneous
dilatations.

\subsection{Relaxation of the leaves}\label{sec:relax}
Let $F$ be a solution as in Theorem~\ref{thm:apriori}, regular on $[-1/T_0,\sigma_1]$ for every
$\sigma_1<0$, and let $\bar\eta=\eta+1/T_0$. We decrease $\eta_0$ and increase $T_*$ if
necessary, depending only on the constants of the
data, $q$, $N$, $\gamma$, $b$. By Corollary~\ref{cor:parconv}, $|\ell-\ell_0|\le2C/T_0$, so
$\frac12\varrho_0\le\varrho\le2\varrho_0$ for $T_0\ge T_*$. For fixed $\xi$ the clock of the leaf
is
\[
s(\sigma,\xi)=\int_{-1/T_0}^{\sigma}r(\sigma',\xi)\rd\sigma'
=\int_{T_0}^{t}\tau^{|\gamma|-3}\varrho\rd\tau .
\]
Since $|\gamma|\ge2$ and $\varrho_0(\xi)>0$, $s$ is increasing in $\sigma$ and $s\to\infty$ as
$t\to\infty$. We put $\beta_\gamma=2/(2+|\gamma|)$. Let $\kappa$ be as in
Subsection~\ref{ssec:norms}, so that
$q(\sigma)\ge q-\kappa/T_0>q_-$. We fix an
exponent for the strong weight which does not depend on $\sigma$,
\[
q_B'(\xi)=\frac{\varsigma_A}{\theta(\sigma_0,\xi)},\qquad w'_B=e^{q_B'|z|^2} .
\]
Since $|\theta(\sigma,\xi)-\theta(\sigma_0,\xi)|\le C/T_0$, for $T_0\ge T_*$ we have
$\frac1{4\theta}<q_B'<q_{B,N-1}$ on the whole interval with gaps
which depend only on those in \eqref{eq:exps}.

\begin{lem}[Energy inequality on one leaf]\label{lem:leaf}
Let $q_-\le q'<q-\kappa/T_0$ and $w'=e^{q'|z|^2}$. For every $\xi$ there is a function
$e(\sigma)=e(\sigma,\xi)\ge0$ with
$C^{-1}e\le|h_{0,1}|_{w'}^2+|h_{0,2}|_{w'_B}^2\le Ce$ and
\begin{equation}\label{eq:leafen}
\partial_\sigma e+c\,r\,d\le Ce^{1/2},\qquad d=|h_{0,1}|_{\nu,w'}^2+|h_{0,2}|_{\nu,w'_B}^2 ,
\end{equation}
\begin{equation}\label{eq:leaftail}
e\le C\bar\eta^2,\qquad e\le C\rho^{|\gamma|}d+Ce^{-2c'\rho^2}\bar\eta^2\qquad(\rho\ge1).
\end{equation}
The constants do not depend on $\xi$. They depend on the gap $q-\kappa/T_0-q'$.
\end{lem}
\begin{proof}
By Lemma~\ref{lem:sob}(i) and \eqref{eq:apr},
\begin{equation}\label{eq:lowsup}
\sup_{\sigma,\xi}\big(|h_{\beta,1}|_w+|h_{\beta,2}|_{w_{B,N-1}}\big)\le
C\bar\eta\qquad(|\beta|\le N_1+1).
\end{equation}
Let $e_1=|h_{0,1}|_{w'}^2$ and $e_2=\int h_{0,2}^2W'_B\rd z$, where $W'_B$ is the weight $W_B$ in
\eqref{eq:weights} for the exponent
$q_B'$ in place of $q_B$, with constants $A_B$, $R_B$ as in Proposition~\ref{prop:twozone}(ii) for
this exponent. By the remark after \eqref{eq:exps} this proposition, Lemma~\ref{lem:extK} and the
third bound of Lemma~\ref{lem:twozone} hold for $q'_B$. We increase $T_*$, if necessary, so that
$L(\sigma_0)$ is also larger than $8R_B$ and the number $L_\epsilon$ of Lemma~\ref{lem:extK} for
these constants. We
put $e=\Lambda e_1+e_2$ with a constant $\Lambda\ge1$. The equations are those of
Lemma~\ref{lem:split} for $\alpha=0$.

\emph{Terms with the rate.} By Proposition~\ref{prop:B} with $q_*=q'$, the principal term for
$h_{0,1}$ contributes at most
$-c\,r|h_{0,1}|_{\nu,w'}^2$ to $\partial_\sigma e_1$. Every quadratic term in $\mathcal N_{0,1}$
has a factor $h_{0,1}$, and the other factor is bounded by
$\mathfrak M$ in the norm $\Nn$. By Proposition~\ref{prop:tri} with $\mathsf W=w'^2$ these terms
are at most $C\mathfrak Mr|h_{0,1}|_{\nu,w'}^2$, and they are absorbed for $\bar\eta$ small. The
constant depends on $q_-$, but not on $q'\ge q_-$. For $h_{0,2}$ the principal term
contributes at most $-c\,r|h_{0,2}|^2_{\nu,w'_B}+C\,r|P_ph_{0,2}|^2$ by
Proposition~\ref{prop:twozone}(ii). Since $P_ph_{0,2}=-P_ph_{0,1}+P_pM^{\rm e}$, and
$|P_pM^{\rm e}|\le Ce^{-c_hL^2}$ by \eqref{eq:ce}, we have
\[
|P_ph_{0,2}|^2\le|P_ph_{0,1}|^2+C|P_pM^{\rm e}|\big(|P_ph_{0,1}|+|P_ph_{0,2}|\big)\le
C|h_{0,1}|_{\nu,w'}^2+Ce^{-c_hL^2}e^{1/2},
\]
and $re^{-c_hL^2}\le C$ by \eqref{eq:eL}. The forcing $\ind_{|z|\le R_A}K_ph_{0,1}$ is treated as
in Step~1(c) of
the proof of Proposition~\ref{prop:f2}, with $w'$, $W'_B$ in place of $w$, $W_B$. The term
$Q(h_{0,2},h_{0,2})$ is at most $C\mathfrak M_2r|h_{0,2}|_{\nu,w'_B}^2$ and is absorbed for
$\bar\eta$ small. The term $(1-\omega)\mathcal T_0$ is treated in the same way, with
Lemma~\ref{lem:extK} for $K_ph_{0,2}$. By the proof of Lemma~\ref{lem:ext}, with $w'$ in place of
$w$ and without the integration in $\xi$, the term with $\mathcal X_0$ is at most
$Cre^{-c_hL^2}|h_{0,1}|_{\nu,w'}\le Ce^{1/2}$. None of these constants depends on the gap
$q-\kappa/T_0-q'$. With $\Lambda$
large the sum of all terms with the rate is at
most $-c\,r\,d+Ce^{1/2}$.

\emph{Terms without rate.} We treat the transport as a forcing. We have
$\partial_kh_{0,i}=h_{e_k,i}-(\partial_k\ell)h_{0,i}$. By \eqref{eq:lowsup} and the gap between
the exponents, the functions $z\cdot\nabla_\xi h_{0,1}$, $c_{\rm r}h_{0,1}$ in the norm
$|\cdot|_{w'}$, and $z\cdot\nabla_\xi h_{0,2}$, $c_{\rm r}h_{0,2}$ in the norm $|\cdot|_{w'_B}$,
are bounded by $C$, and so are
$\omega S_0$ by Lemma~\ref{lem:sources} and $(\partial_\sigma\omega)M_p$ by \eqref{eq:eL}. By the
Cauchy--Schwarz inequality they contribute at most
$Ce^{1/2}$. The function $w'_B$ does not depend on
$\sigma$, and the core part of $W'_B$ has compact support. So $|\partial_\sigma W'_B|\le CW'_B$, and
the
resulting term $Ce$ is at most $Ce^{1/2}$, since $e\le C$. This proves \eqref{eq:leafen}.

The first bound in \eqref{eq:leaftail} is \eqref{eq:lowsup}. On $|z|\le\rho$ we have
$1\le C\rho^{|\gamma|}\br z^\gamma$, and on $|z|>\rho$ we have
$w'^2\le e^{-2c'\rho^2}w^2$ and $w'^2_B\le e^{-2c'\rho^2}w_{B,N-1}^2$, where $c'>0$ is the smaller
one
of the two gaps between the exponents.
This implies the second bound.
\end{proof}

\begin{theo}[Relaxation of the leaves]\label{thm:relax}
Let $0<q'<q-\kappa/T_0$. For every $\xi$ and $\sigma\in[-1/T_0,0)$, with $s=s(\sigma,\xi)$,
\begin{equation}\label{eq:relax}
\big\|e^{q'|z|^2}g(\sigma,\xi,\cdot)\big\|_{L^2_z}\le C\bar\eta\,e^{-c\,s^{\beta_\gamma}}
+C\,\frac{(1+s)^{|\gamma|\beta_\gamma/2}}{\varrho_0(\xi)\,t_*^{|\gamma|-1}},
\end{equation}
where $t_*=t_*(\sigma,\xi)\in[T_0,t]$ is the time at which the clock is equal to $s/2$. The
constants depend on the constants of the
data except $\eta$, on $q$, $N$, $\gamma$, $b$ and on the gap $q-\kappa/T_0-q'$. We have
$t_*\ge5^{-1/(|\gamma|-2)}t$ if $\gamma<-2$, and
$t_*\ge T_0^{4/5}t^{1/5}$ if $\gamma=-2$. In particular the left side and
$\|g(\sigma,\xi,\cdot)\|_{L^1_z}$ tend to $0$ as
$\sigma\to0$, uniformly on $\{\varrho_0\ge c_0\}$ for every $c_0>0$.
\end{theo}
\begin{proof}
Since the norm increases with $q'$, we may replace $q'$ by $\max\{q',q_-\}$. By \eqref{eq:exps}
and \eqref{eq:T0} we have $q-\kappa/T_0-q_-\ge s_*$, so the new gap is at least the minimum of
$s_*$ and the original gap. We use $s$ as the variable at fixed $\xi$, and write
$\phi=1/r$. By \eqref{eq:leafen}, $\partial_se+c\,d\le C\phi e^{1/2}$. With \eqref{eq:leaftail},
$\lambda=c\rho^{-|\gamma|}$ for a smaller $c$,
and Young's inequality,
\[
\partial_se\le-2\lambda e+C\lambda e^{-2c'\rho^2}\bar\eta^2+C\phi e^{1/2}\le-\lambda e
+C\lambda e^{-2c'\rho^2}\bar\eta^2+C\lambda^{-1}\phi^2 .
\]
For a given final value $s$ of the clock we take $\rho^2=(1+s)^{\beta_\gamma}$, fixed, and
integrate over $[s/2,s]$. Since
$e\le C\bar\eta^2$ at the clock $s/2$,
\[
e(s)\le C\bar\eta^2\big(e^{-\lambda s/2}+e^{-2c'\rho^2}\big)+C\lambda^{-2}\sup_{[s/2,s]}\phi^2 .
\]
Since $1-|\gamma|\beta_\gamma/2=\beta_\gamma$, we have $\lambda s\ge
cs(1+s)^{-|\gamma|\beta_\gamma/2}\ge cs^{\beta_\gamma}-C$. Moreover
$\phi\le2/(\varrho_0t_*^{|\gamma|-1})$ on $[s/2,s]$, and
$|g|_{w'}\le Ce^{1/2}+Ce^{-c_hL^2}$ since
$g=h_{0,1}+h_{0,2}-M^{\rm e}$ and $w'\le w'_B$. By \eqref{eq:L} the last term is at most
$Ct^{-(|\gamma|-1)}$, which is at most $C\varrho_+$ times the last term in \eqref{eq:relax}. This
proves \eqref{eq:relax}. By the
definition of $t_*$ and $\frac12\varrho_0\le\varrho\le2\varrho_0$,
\[
\int_{t_*}^t\tau^{|\gamma|-3}\rd\tau\le4\int_{T_0}^{t_*}\tau^{|\gamma|-3}\rd\tau .
\]
For $\gamma<-2$ this implies $t^{|\gamma|-2}\le5t_*^{|\gamma|-2}$, and for $\gamma=-2$ it implies
$\log(t/t_*)\le4\log(t_*/T_0)$, that is
$t\le t_*^5T_0^{-4}$. Finally $s\le2\varrho_0\int_{T_0}^t\tau^{|\gamma|-3}\rd\tau$ is at most
$C\varrho_+t^{|\gamma|-2}$ for $\gamma<-2$ and
$2\varrho_+\log(t/T_0)$ for $\gamma=-2$. Since $|\gamma|\beta_\gamma/2<1$, the last term of
\eqref{eq:relax} tends to $0$. By the
Cauchy--Schwarz inequality $\|g\|_{L^1_z}$ is at most $C$ times the left side of
\eqref{eq:relax}. For $\varrho_0\ge c_0$ the
convergence is uniform, since $s\ge\frac12c_0\int_{T_0}^t\tau^{|\gamma|-3}\rd\tau$.
\end{proof}

\begin{cor}[Scattering to a thermalized profile]\label{cor:scat}
Assume moreover $\int\varrho_0\rd\xi<\infty$, and let $\varrho_\infty=e^{\ell_\infty}$,
$p_\infty=(u_\infty,\theta_\infty)$ be the limits of Corollary~\ref{cor:parconv}. Then, as
$t\to\infty$,
\[
\big\|f(t,x,v)-\varrho_\infty(v)M_{p_\infty(v)}(x-tv)\big\|_{L^1_{x,v}}\to0 .
\]
\end{cor}
\begin{proof}
The change $x=t\xi$, $v=\xi-z/t$ has Jacobian of absolute value $1$, and $x-tv=z$. Let
$\Psi(\xi,z)=\varrho_\infty(\xi)M_{p_\infty(\xi)}(z)\in L^1$. By Corollary~\ref{cor:parconv},
Theorem~\ref{thm:relax} and $F=\varrho(M_p+g)$,
$\|F(\sigma,\xi,\cdot)-\Psi(\xi,\cdot)\|_{L^1_z}\to0$
for every $\xi$, and it is at most $C\varrho_0(\xi)$. By dominated convergence
$\|F-\Psi\|_{L^1_{\xi,z}}\to0$. In the variables $(\xi,z)$ the function in the statement is
$\Psi(\xi-z/t,z)$, and $\|\Psi(\xi-z/t,z)-\Psi(\xi,z)\|_{L^1_{\xi,z}}\to0$ by the continuity
of translations in $L^1_\xi$ for almost every $z$ and dominated convergence in $z$. This
completes the proof.
\end{proof}

\begin{remark}\label{rem:relax}
The first term of \eqref{eq:relax} is the relaxation of the data in the clock of the leaf,
and the second one bounds the response to the
source $S_0$ and to the transport of $g$. The bound is not uniform in $\xi$ if $\varrho_0\to0$ at
infinity. For general data the convergence is not uniform, since $g$ changes only by a small amount
as long as the clock is small, see Theorem~\ref{thm:L1rate}(ii). A sharper form of the second
term is contained in
Theorem~\ref{thm:relax2}.
\end{remark}

\subsection{Existence for data at a large time}\label{sec:exist}
The constants $\kappa$, $r_0$, $R_A$ and the exponents are those of Theorem~\ref{thm:apriori},
with $\eta_0$ and $T_*$ changed as in
Subsection~\ref{sec:relax}, and $K$, $\varrho_+$ are the constants of (H1), (H2) there. For the data
$F_0$ with mass $\varrho_0$ these conditions
hold at $\sigma_0=-1/T_0$. In particular $|\nabla\log\varrho_0|\le K$ and
$\varrho_0\le\varrho_+$. Let
\[
|f|_\sigma=\sup_{\xi,z}\varrho_0(\xi)^{-1}\br z^4w(\sigma,z)|f(\xi,z)| .
\]

\subsubsection{Local existence}
A function $F\ge0$ on $[\sigma_a,\sigma_b]$ is called a \emph{mild solution} if
$\sup_\sigma|F(\sigma)|_\sigma<\infty$ and
\eqref{eq:leaf} holds in the integrated form along the characteristics $\xi(s)=\xi+(\sigma-s)z$,
for almost every $(\xi,z)$. For
measurable functions the suprema are essential suprema. On an interval $[\sigma_a,0)$ these
conditions are required on $[\sigma_a,\sigma_1]$ for every $\sigma_1<0$.

\begin{lem}\label{lem:loc}
Let $\sigma_*\in[\sigma_0,0)$, $A\ge1$, and let $F_*\ge0$ satisfy $|F_*|_{\sigma_*}\le A$. There
is $\tau>0$, depending only on $A$, $\varrho_+$, $K$, $\gamma$, $b$ and on a positive lower bound
of $|\sigma_*|$, such that \eqref{eq:leaf} has a mild solution on $[\sigma_*,\sigma_*+\tau]$ with
$F(\sigma_*)=F_*$ and $|F(\sigma)|_\sigma\le2A$. If $F_*>0$, then $F>0$. If
$|\partial^\alpha F_*|_{\sigma_*}<\infty$ for every $\alpha$, then
$\sup_\sigma|\partial^\alpha F(\sigma)|_\sigma<\infty$ for every $\alpha$, and
$\partial^\alpha F$, $\partial_\sigma\partial^\alpha F$ are continuous in $(\sigma,\xi)$ for
almost every $z$. This regularity holds on every interval $[\sigma_*,\sigma_1]$, $\sigma_1<0$, on
which there is a mild solution with $F(\sigma_*)=F_*$.
\end{lem}
\begin{proof}
Let $\nu[F]=b_1\Phi*F$. By Lemma~\ref{lem:ptw}, applied at fixed $\xi$ with $w_*=w(\sigma,\cdot)$,
\begin{equation}\label{eq:locbil}
|Q^\pm(f_1,f_2)|_\sigma\le C_Q\varrho_+|f_1|_\sigma|f_2|_\sigma .
\end{equation}
Along a characteristic, $\frac{\rd}{\rd s}\log\big(\varrho_0(\xi(s))^{-1}w(s,z)\big)\le
K|z|-\kappa|z|^2\le K/4$, since $\kappa\ge
K$. We define $F^0(\sigma,\xi,z)=F_*(\xi+(\sigma-\sigma_*)z,z)$
and $F^{n+1}$ by
\[
(\partial_\sigma-z\cdot\nabla_\xi)F^{n+1}+\hat\nu\,\nu[F^n]F^{n+1}=\hat\nu\,Q^+(F^n,F^n),\qquad
F^{n+1}(\sigma_*)=F_* .
\]
These are linear equations along the characteristics and $F^{n+1}\ge0$. Let $\tau\le|\sigma_*|/2$
and $\bar\nu=\sup_{[\sigma_*,\sigma_*+\tau]}\hat\nu$. If $|F^n|_\sigma\le2A$, then
$|F^{n+1}|_\sigma\le e^{K\tau/4}(A+4C_Q\varrho_+\bar\nu\tau A^2)\le2A$ for $\tau$ small,
depending on the quantities of the statement. The difference $\delta^n=F^{n+1}-F^n$ satisfies
\[
(\partial_\sigma-z\cdot\nabla_\xi)\delta^n+\hat\nu\nu[F^n]\delta^n=\hat\nu\big(Q^+(F^n,F^n)-
Q^+(F^{n-1},F^{n-1})-\nu[\delta^{n-1}]F^n\big),
\]
so $\sup_\sigma|\delta^n|_\sigma\le C\varrho_+\bar\nu\tau A\sup_\sigma|\delta^{n-1}|_\sigma$, and
for $\tau$ small this is a contraction. The limit $F$ is a mild solution. Along characteristics
$F\ge F_*\exp(-\int\hat\nu\nu[F])$, which implies the positivity.

For the derivatives, $\partial^\alpha$ commutes with the transport and
$\partial^\alpha Q(F^n,F^n)$ is given by the Leibniz rule. The terms with $\alpha$ derivatives on
one factor are bounded by $C\varrho_+\bar\nu A$ times $|\partial^\alpha F^n|$ or
$|\partial^\alpha F^{n+1}|$, with $C$ independent of $\alpha$, and the other terms contain only
lower orders. By induction on $|\alpha|$, $\sup_{n,\sigma}|\partial^\alpha F^n|_\sigma<\infty$ on
the same interval, if $\tau$ is small independently of $\alpha$. So $\partial^\alpha F$ is
bounded and Lipschitz in $\xi$ for every $\alpha$, and the equation implies the continuity in
$\sigma$ and that of $\partial_\sigma\partial^\alpha F$. Finally, let $F$ be a mild solution on
$[\sigma_*,\sigma_1]$ with $|F|_\sigma\le A'$. We apply the
first part with $A'$ in place of $A$ at the times $\sigma_*+j\tau$, $j=0,1,\ldots$, with one
$\tau$ for all $j$ and all $\alpha$. By the uniqueness in Lemma~\ref{lem:stab}, whose proof does
not use the present lemma, the solutions obtained are equal to $F$. This proves the last claim
after finitely many steps.
\end{proof}

\begin{lem}[Stability and uniqueness]\label{lem:stab}
Let $F$, $\tilde F$ be mild solutions on $[\sigma_0,\sigma_1]$, $\sigma_1<0$, with
$|F|_\sigma,|\tilde F|_\sigma\le A$. For every cell $c$ the function
$y_c(\sigma)=\iint\chi_c^2\varrho_0^{-2}w^2|F-\tilde F|^2\rd z\rd\xi$ satisfies
$y_c(\sigma)\le e^{C_{\sigma_1}(\sigma-\sigma_0)}y_c(\sigma_0)$, where $C_{\sigma_1}$ depends on
$A$, $\varrho_+$, $\kappa$, $\gamma$, $b$, $q_-$ and $\sigma_1$. The same holds on
$[\sigma_*,\sigma_1]$ for every initial time
$\sigma_*\in[\sigma_0,\sigma_1)$. In particular a mild solution is determined by its initial
value.
\end{lem}
\begin{proof}
Let $\delta=F-\tilde F$. Then $(\partial_\sigma-z\cdot\nabla_\xi)\delta=\hat\nu(Q(F,\delta)+
Q(\delta,\tilde F))$. By Proposition~\ref{prop:tri} with $z_0=0$ and
$\mathsf W=w^2$, at fixed $\xi$,
\[
\Big|\int\big(Q(F,\delta)+Q(\delta,\tilde F)\big)\delta\,w^2\rd z\Big|\le CA\varrho_0(\xi)
\|w\delta\|_{L^2_z}^2 .
\]
The transport produces $\iint\delta^2w^2\,(-z\cdot\nabla_\xi)(\chi_c^2\varrho_0^{-2})$, with
$|z\cdot\nabla_\xi(\chi_c^2\varrho_0^{-2})|\le2|z|(1/r_0+K)\chi_c^2\varrho_0^{-2}\le
\kappa(1+|z|^2)\chi_c^2\varrho_0^{-2}$, and $\partial_\sigma
w^2=-2\kappa|z|^2w^2$. Since $\delta^2w^2
\varrho_0^{-2}\le C\br z^{-8}$, all integrals converge. For mild solutions the identity is obtained
by integrating $|\delta|^2$ along the characteristics and changing variables in $\xi$. We obtain
$y_c'\le(CA\varrho_+\hat\nu+\kappa)y_c$, and $\hat\nu$ is bounded on $[\sigma_0,\sigma_1]$.
\end{proof}

\subsubsection{The splitting of a smooth solution}
\begin{lem}\label{lem:regok}
Let $F>0$ be a mild solution on $[\sigma_0,\sigma_1]$, $\sigma_1<0$, with $F(\sigma_0)=F_0$ and
$\sup_\sigma|\partial^\alpha F|_\sigma<\infty$ for every $\alpha$. Suppose that there is $c>0$
with $\theta\ge c$, $\varrho\ge c\varrho_0$ and $q\sup\theta<\frac12$ on $[\sigma_0,\sigma_1]$.

(i) There is a maximal interval $I\subset[\sigma_0,\sigma_1]$ containing $\sigma_0$ on which the
system \eqref{eq:f1}, \eqref{eq:f2} with
$f_1(\sigma_0)=F_0-(\varrho\,\omega M_p)(\sigma_0)$, $f_2(\sigma_0)=0$ has a solution with
$|f_1|_\sigma+|f_2|_\sigma$ bounded on compact subintervals. We have
$F=\varrho\,\omega M_p+f_1+f_2$ and $f_2=0$ for $|z|\ge L(\sigma)$, and
$|\partial^\alpha f_1|_\sigma+|\partial^\alpha f_2|_\sigma$ is bounded on
compact subintervals of $I$ for every $\alpha$.
If $|f_1|_\sigma+|f_2|_\sigma$ is bounded on $I$, then $I=[\sigma_0,\sigma_1]$.

(ii) On every compact subinterval of $I$ the solution is regular in the sense of
Subsection~\ref{sec:apriori}.
\end{lem}
\begin{proof}
In this proof $C$ may depend on the solution and on the interval, on which $\hat\nu$ is bounded.

(i) The derivatives $\partial^\alpha$ of the moments $\int(1,z,|z|^2)F\rd z$ and their
derivatives in $\sigma$ are bounded by
$C_\alpha\varrho_0$. So $\nabla^k\bar p$ ($k\ge1$), $u$, $\theta$, $\ell-\ell_0$ are bounded and
Lipschitz in $\sigma$ in the norm of $L^\infty_\xi$.
By $q\theta<\frac12$ the functions $\varrho M_p$, $(\partial_\sigma-z\cdot\nabla_\xi)(\varrho M_p)$
and their derivatives in $\xi$ are bounded in
the norm $|\cdot|_\sigma$. The multipliers $\omega$, $\partial_\sigma\omega$ and $\ind_{|z|\le R_A}$
are bounded and do not depend on $\xi$. By Lemma~\ref{lem:ptw} with the weight $w$ the right sides
of \eqref{eq:f1}, \eqref{eq:f2}
are bounded in the norm $|\cdot|_\sigma$ by $C(1+n+n^2)$ with $n=|f_1|_\sigma+|f_2|_\sigma$, and
they are locally
Lipschitz in this norm. As in the proof of
Lemma~\ref{lem:loc} the system is solved by contraction on intervals whose length depends only on
$n$ at the initial time, and two solutions in this class with the same initial values are equal,
so the maximal interval $I$ is well defined. The
derivatives of order $|\alpha|$ in $\xi$ satisfy linear equations of the same type, whose
coefficients contain only $f_1$, $f_2$ and the
parameters, up to terms with derivatives of $f_1$, $f_2$ of lower order. As in
Lemma~\ref{lem:loc} they are bounded by induction on $|\alpha|$ on the same intervals.
The proof of Lemma~\ref{lem:fsum} uses no relation between $(\varrho,p)$ and the sum
$\tilde F=\varrho\,\omega M_p+f_1+f_2$. So $f_2=0$ for $|z|\ge L(\sigma)$, and $\tilde F$ satisfies
\eqref{eq:leaf} in the integrated form, with $\tilde F(\sigma_0)=F_0$ and $|\tilde F|_\sigma$
bounded
on compact subintervals. The proof of Lemma~\ref{lem:stab} does not use the sign of the solutions,
and
it implies $\tilde F=F$.

(ii) No derivative in $z$ occurs in Sections~\ref{sec:opleaf}, \ref{sec:apr} and in
Subsection~\ref{sec:relax}, so it is sufficient
that the functions are measurable in $z$ and
smooth in $\xi$ for almost every $z$. By (i), $\br z^4w|h_{\alpha,i}|\le C_\alpha$, and by
the equations $\br z^3w|\partial_\sigma h_{\alpha,i}|\le
C_\alpha$, $i=1,2$. The functions $h_{\alpha,2}$ and $\varphi_\alpha$ vanish for $|z|\ge
L(\sigma_1)$, and on $|z|\le L(\sigma_1)$ the strong weights and their derivatives in $\sigma$ and
$\xi$ are bounded by $C$. So all weights in the cell
energies, on the support of the functions in them, are bounded by $C\chi_c^2w^2$. In
$D^A_\alpha$ we write $\tilde h_\alpha=\varphi_\alpha-\tilde m_\alpha$, where $\tilde m_\alpha$ is
$M_p$ times a polynomial in $z$ with coefficients which are bounded for every $\alpha$. It does not
vanish for $|z|\ge L$, but $\tilde m_\alpha^2W\le Ce^{-c|z|^2}$, since $\varsigma_A<\frac12$. So
the integral of $D^A_\alpha$ converges. The
integrands and their first derivatives are at most $C\chi_c^2\br z^{-5}$, also after
multiplication by $|z|^2$ in the case of the integrands without derivatives and by $|z|$ in the
case of the derivatives in $\xi$. This is integrable on $\R^6$ and justifies the differentiation
of the energies and the integrations by parts in $\xi$. The energies and $n_c$ are Lipschitz in
$\sigma$, uniformly in $c$, and the dissipations and $d_c^{(1)}$ are
bounded, so $X_k$, $Y$, $Z_k$, $V_B$ are continuous.

For $\mathfrak M_1$, let $\sigma_0\le\sigma'<\sigma\le\sigma_1$. We apply \eqref{eq:Ych} between
$\sigma'$ and $\sigma$. Its right side is bounded by $C$, by
Lemma~\ref{lem:ptw}, and $c_{\rm r}-\kappa|z|^2\le C$. Hence the
supremum $\mathsf S_\beta(\sigma)$ of
$\br z^4w|h_{\beta,1}|$ over all $\xi,z$ and all times up to
$\sigma$ satisfies
$\mathsf S_\beta(\sigma)\le e^{C(\sigma-\sigma')}\mathsf S_\beta(\sigma')+C(\sigma-\sigma')$.
Since $\mathsf S_\beta$ is bounded and nondecreasing, this gives
$0\le\mathsf S_\beta(\sigma)-\mathsf S_\beta(\sigma')\le C'(\sigma-\sigma')$
on this interval. In particular, $\mathsf S_\beta$ is continuous. The same argument applies to
$\mathfrak M_2$, since the derivative of $\log w_B$ along the characteristics is bounded on
$|z|\le L(\sigma_1)$.
\end{proof}

\begin{prop}[Global regular solutions]\label{prop:globreg}
Let $F_0$ be as in Theorem~\ref{thm:apriori} with $T_0\ge T_*$, $\eta\le\eta_0$, and suppose
$|\partial^\alpha F_0|_{\sigma_0}<\infty$ for every $\alpha$. Then \eqref{eq:leaf} has a unique
mild solution on $[-1/T_0,0)$ with
$F(-1/T_0)=F_0$ (unique among the mild solutions on the intervals $[-1/T_0,\sigma_1]$,
$\sigma_1<0$), it is regular on these intervals, and
all conclusions of Theorem~\ref{thm:apriori}, Corollary~\ref{cor:parconv},
Theorem~\ref{thm:relax} and, if $\int\varrho_0<\infty$,
Corollary~\ref{cor:scat} hold.
\end{prop}
\begin{proof}
Let $\sigma_{\max}\le0$ be the supremum of the numbers $\sigma_1<0$ such that there are a mild
solution $F$ on $[\sigma_0,\sigma_1]$, which is smooth
in $\xi$ by Lemma~\ref{lem:loc}, with $\varrho\ge\frac14\varrho_0$, $\theta\ge\frac12\theta_-$,
$q\sup_\xi\theta<\frac12$ on this interval, and functions
$f_1$, $f_2$ as in Lemma~\ref{lem:regok} on the whole interval. By Lemmas~\ref{lem:loc} and
\ref{lem:regok} and since the moments of $F/\varrho_0$ are Lipschitz in $\sigma$,
$\sigma_{\max}>\sigma_0$. By Lemma~\ref{lem:regok}(ii) Theorem~\ref{thm:apriori} applies on every
$[\sigma_0,\sigma_1]$, $\sigma_1<\sigma_{\max}$. So (H1), (H2) and
\eqref{eq:apr} hold there, and $\frac12\varrho_0\le\varrho\le2\varrho_0$. Hence
\[
|F(\sigma)|_\sigma\le2\big(\sup\br z^4wM_p+\mathfrak M\big)\le
A,\qquad|f_1|_\sigma+|f_2|_\sigma\le2\mathfrak M\le A
\]
with $A$ independent of $\sigma$. Suppose $\sigma_{\max}<0$. By Lemma~\ref{lem:loc} with an
initial time close to $\sigma_{\max}$ the solution $F$ extends
beyond $\sigma_{\max}$, since $\tau$ does not depend on the initial time. By the last claim of
Lemma~\ref{lem:loc} the derivatives of $F$ in $\xi$ are bounded on the longer interval, including
a neighborhood of $\sigma_{\max}$. So the moments of
$F/\varrho_0$ are Lipschitz in $\sigma$ there, and the conditions on $\varrho$,
$\theta$ hold on a slightly longer interval, since (H1) and $\varrho\ge\frac12\varrho_0$ hold up
to $\sigma_{\max}$. Since $|f_1|_\sigma+|f_2|_\sigma\le A$ for $\sigma<\sigma_{\max}$, the
functions $f_1$, $f_2$ extend as well, by
Lemma~\ref{lem:regok}(i). This is a
contradiction, so $\sigma_{\max}=0$. The uniqueness is Lemma~\ref{lem:stab}.
\end{proof}

\subsubsection{Approximation of well-prepared data}
\begin{lem}\label{lem:approx}
There is $\eta_1\in(0,1]$, depending only on $N$, $\theta_\pm$, $U$, $\varrho_+$, $K$, $q$, such
that the following holds. Let $F_0$ be well-prepared with these constants and $\eta\le\eta_1$.
There are $\epsilon_0>0$, depending on the same quantities, and functions $F_0^\epsilon>0$,
$0<\epsilon\le\epsilon_0$, with
$|\partial^\alpha F^\epsilon_0|_{\sigma_0}<\infty$ for
every $\alpha$, which are well-prepared with constants $\theta_\pm\pm C(\eta+\epsilon)$, $U+1$,
$2\varrho_+$, $C$, $C(\eta+\epsilon)$ and the same exponent $q$, where $C$ depends only on the
constants of $F_0$
except $\eta$, and on $N$, $q$. Moreover
$\iint\chi_c^2\varrho_0^{-2}w(\sigma_0)^2|F^\epsilon_0-F_0|^2\to0$ as $\epsilon\to0$, for every
cell $c$.
\end{lem}
\begin{proof}
Let $\rho_\epsilon(y)=\epsilon^{-3}\rho(y/\epsilon)$ be a standard mollifier on $\R^3$ and
$\phi_\epsilon(z)=\phi(\epsilon z)$, with a smooth $\phi$, $0\le\phi\le1$, $\phi=1$ on $|z|\le1$,
$\phi=0$ on $|z|\ge2$. We put
\[
F_0^\epsilon=\rho_\epsilon*_\xi\big[(1-\phi_\epsilon)\varrho_0M_{p_0}
+\phi_\epsilon\,(\rho_{\epsilon^2}*_zF_0)\big]>0 .
\]
On $|z|\le2/\epsilon$, $|y|\le\epsilon^2$ we have $w(z)\le e^{C\epsilon}w(z-y)$ and
$\br z\le2\br{z-y}$. So the operator $f\mapsto\phi_\epsilon(\rho_{\epsilon^2}*_zf)$ is bounded,
uniformly in $\epsilon$, in the norms $\|wf\|_{L^2_z}$ and $\|\br\cdot^4wf\|_{L^\infty}$. Since
$|\nabla\log\varrho_0|\le K$, the
convolution in $\xi$ is bounded in these norms divided by $\varrho_0$, after taking the supremum
in $\xi$. All derivatives in $\xi$ fall on $\rho_\epsilon$, and
$\|\br\cdot^4wM_{p_0}\|_{L^\infty}\le C$, so
$|\partial^\alpha F_0^\epsilon|_{\sigma_0}\le C(\epsilon,\alpha)$.

With $h_0=\varrho_0g_0$ we have $F_0^\epsilon=\varrho_0M_{p_0}+H^\epsilon$, where
\[
H^\epsilon=\rho_\epsilon*_\xi\big[\phi_\epsilon(\rho_{\epsilon^2}*_zh_0)\big]
+\rho_\epsilon*_\xi\big[\phi_\epsilon(\rho_{\epsilon^2}*_z(\varrho_0M_{p_0})-\varrho_0M_{p_0})\big]
+\big(\rho_\epsilon*_\xi(\varrho_0M_{p_0})-\varrho_0M_{p_0}\big).
\]
We use the two norms of (W3), applied to $\varrho_0^{-1}\partial^\alpha H^\epsilon$, the first
one for $|\alpha|\le N$ and the pointwise one for $|\alpha|\le N_1$. For
$|\alpha|\le N-1$ the first term is at most $C\eta$, the second is at most $C\epsilon^2$ by the
mean value theorem in
$z$, and the third is at most $C\epsilon$, since the derivatives of $\varrho_0M_{p_0}$ in $\xi$
up to order $N$ are bounded by $C\varrho_0e^{-q|z|^2}\br z^{-4}$ by (W2) and $q\theta_+<\frac12$.
For $|\alpha|=N$ all terms are at most $C$ in the first norm. Integrating against $1,z,|z|^2$ we
see that
the parameters $\bar p^\epsilon$ of $F_0^\epsilon$ satisfy
$|\partial^\alpha(\bar p^\epsilon-\bar p_0)|\le
C(\eta+\epsilon)$ for $|\alpha|\le N-1$ and $\le
C$ for $|\alpha|=N$. Here $\varrho^\epsilon$ and $\varrho_0$ are
comparable if $\eta_1$, $\epsilon_0$ are small, and we decrease $\eta_1$, $\epsilon_0$ so that the
conditions $\theta_->0$ and $q<\frac1{4\theta_+}$ of
Definition~\ref{def:wp} also hold with $\theta_\pm\pm C(\eta_1+\epsilon_0)$. Since
$h^\epsilon=F_0^\epsilon-\varrho^\epsilon M_{p^\epsilon}=H^\epsilon
+(\varrho_0M_{p_0}-\varrho^\epsilon M_{p^\epsilon})$, the micro
part has the bounds stated in the lemma.

For the convergence we fix $\xi$. By the uniform boundedness of the operators and the density
of continuous functions with compact support,
$\phi_\epsilon(\rho_{\epsilon^2}*_zh_0(\xi,\cdot))\to
h_0(\xi,\cdot)$ in $L^2_z(w^2)$. The function $\xi\mapsto wh_0(\xi,\cdot)\in L^2_z$ is locally
Lipschitz by (W3), so the convolution in $\xi$ changes it by $O(\epsilon\varrho_0)$. The other
two terms of $H^\epsilon$ are $O(\epsilon\varrho_0)$. The claim follows by dominated convergence
in $\xi$ with the
weight $\chi_c^2$.
\end{proof}

\subsubsection{Proof of Theorem~\ref{thm:main}}
\begin{proof}
Let $F_0^\epsilon$ be the data of Lemma~\ref{lem:approx}, with $\eta_*\le\eta_1$. We apply
Theorem~\ref{thm:apriori} and Proposition~\ref{prop:globreg} with
the fixed constants $\theta_\pm\pm C(\eta_1+\epsilon_0)$, $U+1$, $2\varrho_+$, $C$ in place of
those of $F_0$. For $\eta_*$ and $\epsilon$ small the data
$F_0^\epsilon$ satisfy their hypotheses with $C(\eta+\epsilon)$ in place of $\eta$. The constants
$\kappa$, $r_0$ and the exponents are the same for all
$\epsilon$, and we put $C_\kappa=\kappa$. Let $F^\epsilon$ be the solutions of
Proposition~\ref{prop:globreg}. Since $w\le w_{B,k}$ and
$h_\alpha=h_{\alpha,1}+h_{\alpha,2}-c^{\rm e}_\alpha$, and since $c_\alpha^{\rm e}$ is bounded by
\eqref{eq:ce} and $\mathsf e_0\le1/T_0$, the bounds in (i) hold for $F^\epsilon$ with
$\bar\eta+\epsilon$ in place of $\bar\eta$, and
$|F^\epsilon|_\sigma\le A$ on $[-1/T_0,0)$,
uniformly in $\epsilon$. In this proof $|\cdot|_\sigma$ is defined with the mass $\varrho_0$ of
$F_0$ for all $\epsilon$, which is possible since the initial masses $\varrho_0^\epsilon$ and
$\varrho_0$ are comparable. The proof of Lemma~\ref{lem:stab} uses only the bounds
$|\nabla\log\varrho_0|\le K$ and $\varrho_0\le\varrho_+$ with the constants of (H1), (H2). Both
hold here, since we may assume that the constant $C$ of Lemma~\ref{lem:approx} is not smaller than
the constant $K$ of $F_0$. So Lemma~\ref{lem:stab} applies to two functions of the family.

\emph{The limit.} By Lemmas~\ref{lem:stab} and \ref{lem:approx}, $F^\epsilon$ is a Cauchy family
in $L^2(\chi_c^2\varrho_0^{-2}w^2\rd z\rd\xi)$, uniformly on
$[\sigma_0,\sigma_1]$ for every $\sigma_1<0$. Let $F$ be the limit. At every fixed $\sigma$ a
subsequence converges almost everywhere, so $|F(\sigma)|_\sigma\le A$. By Lemma~\ref{lem:sob}(i)
and (H1), (H2) the functions $\varrho_0^{-1}w\partial^\alpha F^\epsilon$, $|\alpha|\le N_1+1$, are
bounded in $L^2_z$, uniformly in $\xi$. By the
Gagliardo--Nirenberg inequality for functions of $\xi$ with values in $L^2_z$,
\begin{equation}\label{eq:convxi}
\sup_{|\xi|\le L}\|w\partial^\alpha(F^\epsilon-F)(\sigma,\xi,\cdot)\|_{L^2_z}\to0
\qquad(|\alpha|\le N_1,\ L<\infty),
\end{equation}
uniformly on $[\sigma_0,\sigma_1]$. For statements about every leaf we always take this
representative of $F$, continuous in $\xi$ with values in $L^2_z$. In particular
$\bar p^\epsilon\to\bar p$ in $C^{N_1}_{\rm loc}$. By
\eqref{eq:locbil} and Proposition~\ref{prop:tri}, tested with functions
supported in a compact set, $Q(F^\epsilon,F^\epsilon)\to Q(F,F)$ in the sense of distributions.
Since $F$ and $Q(F,F)$ are bounded on compact sets, $F$ is a mild
solution. The positivity follows as in Lemma~\ref{lem:loc}, and the uniqueness is
Lemma~\ref{lem:stab}. At fixed $\sigma$ the functions
$\partial^\alpha(F^\epsilon-\varrho^\epsilon M_{p^\epsilon})$ converge in the sense of
distributions and $(\varrho^\epsilon)^{-1}$ converges locally uniformly. So for $|\alpha|\le N-1$
the functions $h_\alpha$ of $F^\epsilon$ converge weakly in $L^2(\chi_c^2w^2\rd z\rd\xi)$ to
$h_\alpha$. The same argument applies to $\nabla^k\bar p^\epsilon$, $k\le N$, in
$L^2(\mathcal Q)$. Hence the bounds in (i), (H1) and (H2) pass to the limit by weak lower
semicontinuity and, for the pointwise bounds, by almost everywhere
convergence. This proves (i). By the proof of Corollary~\ref{cor:parconv},
$|\nabla^k(\bar p^\epsilon(\sigma)-\bar p^\epsilon(\sigma'))|\le C|\sigma-\sigma'|$ for $k\le N_1$,
where $\ell^\epsilon$ occurs only in the difference if $k=0$. This passes to the limit and
implies (ii).

\emph{Relaxation.} We fix $\xi$ and $\sigma$. By \eqref{eq:convxi} the initial masses
$\varrho^\epsilon_0(\xi)$, the clocks $s^\epsilon$, the times $t^\epsilon_*$ (the clocks are
strictly increasing) and, since $w'\le w$, the norms $|g^\epsilon(\sigma,\xi,\cdot)|_{w'}$
converge. So \eqref{eq:relax} for $F^\epsilon$, where $\bar\eta$ is replaced by
$C(\eta+\epsilon)+1/T_0$ and the
other constants do not depend on $\epsilon$, passes to the limit.
The last claim follows as in the proof of
Corollary~\ref{cor:scat}, which uses only (ii), \eqref{eq:relax} and $|F|_\sigma\le A$.
\end{proof}

\subsection{Data of small amplitude at \texorpdfstring{$t=0$}{t=0}}\label{sec:t0}
We derive well-prepared data at the time $T_0$ from the data in Subsection~\ref{ssec:datat0},
and we prove Theorem~\ref{thm:t0}. In this subsection $C$ depends only on the constants in (E1),
(E2) except $\eta_0$, and on $N$, $\gamma$, $\|b\|_\infty$.

\subsubsection{The solution on $[0,T_0]$}
A mild solution of \eqref{eq:Boltz} on an interval of times is a measurable function $f\ge0$ which
satisfies \eqref{eq:Boltz} in the integrated form along the characteristics $x+sv$, for almost
every $(x,v)$. In the variables $(\sigma,\xi,z)$ this is the notion of
Subsection~\ref{sec:exist}, since
$v$ and $z=x-tv$ are constant along the characteristics.
Let $y=x-tv$, $Y=\nabla_v+t\nabla_x$ and
\[
|f|_{(t)}=\sup_{x,v}m(v)^{-1}\br y^4e^{q|y|^2}|f(x,v)| .
\]
In this subsection $Y$ denotes this operator, and not the norm of Subsection~\ref{sec:hier}.

\begin{lem}\label{lem:early}
(i) $Y$ commutes with $\partial_t+v\cdot\nabla_x$, and $Y^\alpha Q(f,f)=\sum_{\beta\le\alpha}
\binom\alpha\beta Q(Y^\beta f,Y^{\alpha-\beta}f)$.

(ii) For $t\ge0$,
\[
|Q^\pm(f_1,f_2)|_{(t)}\le C\vartheta(t)|f_1|_{(t)}|f_2|_{(t)},\qquad
\vartheta(t)=\min\{1,t^{-(3+\gamma)}\} .
\]

(iii) Let $\Theta(T)=\int_0^T\vartheta\rd t$, which is at most $C(1+T^{|\gamma|-2})$ if
$\gamma<-2$ and $1+\log T$ if $\gamma=-2$, $T\ge1$. If $\varepsilon\Theta(T_0)\le c_1$, with
$c_1$ depending on the
quantities on which $C$ depends, and $T_0\ge1$, then \eqref{eq:Boltz} has a mild solution on
$[0,T_0]$ with data \eqref{eq:data0} and $\sup_t|f(t)|_{(t)}<\infty$, which is unique in this
class. It is positive, the functions $Y^\alpha f$, $|\alpha|\le N$, are continuous, and
\begin{equation}\label{eq:early}
|Y^\alpha(f-f_{\rm free})(t)|_{(t)}\le C\varepsilon^2\Theta(T_0),\qquad f_{\rm free}(t,x,v)=
f_0(x-tv,v),\quad|\alpha|\le N .
\end{equation}
\end{lem}
\begin{proof}
(i) $[Y,\partial_t+v\cdot\nabla_x]=\nabla_x-\nabla_x=0$. At fixed $t$, $Y_j$ is the derivative
along the translations $(x,v)\mapsto(x+the_j,v+he_j)$, that is $\partial_{v_j}$ at fixed
$y=x-tv$. The operators $Q^\pm$ commute with these translations, since they are local in $x$ and
commute with translations in $v$. So $Y$ acts on $Q^\pm$ by the Leibniz rule. The derivatives
$\nabla_xf$ and $\nabla_vf$ need not exist separately, and in this subsection $Y^\alpha f$
denotes the derivative along
the translations. The differentiation under the integral is justified by the bounds of (ii) and
the domination in the proof of (iii).

(ii) We may assume $|f_1|_{(t)}=|f_2|_{(t)}=1$. We fix $t$, $x$ and write $y'=x-tv'$,
$y'_*=x-tv'_*$, $y_*=x-tv_*$. By conservation of momentum and energy,
$|y|^2+|y_*|^2=|y'|^2+|y'_*|^2$ and $|v|^2\le|v'|^2+|v'_*|^2$. So
$e^{q|y|^2}\le e^{q|y'|^2}e^{q|y'_*|^2}$, one of $|y'|$, $|y'_*|$ is at least $|y|/\sqrt2$, and
one of $|v'|$, $|v'_*|$ is at least $|v|/\sqrt2$. Hence, by (E1),
\begin{equation}\label{eq:mm}
m(v')m(v'_*)\le Cm(v)\big(\br{v'}^{-P}+\br{v'_*}^{-P}\big),\qquad
\br{y'}^{-4}\br{y'_*}^{-4}\le4\br y^{-4}\big(\br{y'}^{-4}+\br{y'_*}^{-4}\big).
\end{equation}

\emph{The bound by $1$.} We drop the last factor in the second inequality. The gain part of
$m^{-1}\br y^4e^{q|y|^2}Q$ is at most $C\iint B(\br{v'}^{-P}+\br{v'_*}^{-P})\rd\sigma\rd v_*\le
C\Phi*\br\cdot^{-P}(v)$, by Lemma~\ref{lem:cov} and the change $\sigma\mapsto-\sigma$ as in the
proof of Lemma~\ref{lem:ptw}. This convolution is at most its value at $v=0$, since both factors
are radial and decreasing, and this value is finite, since $\gamma>-3$ and $P+|\gamma|>3$ (recall
$P>1$ and $|\gamma|\ge2$).
For the loss part we use $|f_1(v_*)|\le C\br{v_*}^{-P}$ and the same bound.

\emph{The bound by $t^{-(3+\gamma)}$, $t>0$.} We drop the last factor in the first inequality of
\eqref{eq:mm}. At fixed $x$ the change $v_*\mapsto y_*$ has $\rd v_*=t^{-3}\rd y_*$ and
$|v-v_*|^\gamma=t^{-\gamma}|y-y_*|^\gamma$, and it maps the collision transformation of $(v,v_*)$
into that of $(y,y_*)$, with $\sigma$ replaced by $-\sigma$ and the same angle $\theta$. Hence
the gain part is at most $Ct^{-(3+\gamma)}$ times
$\iint B(y-y_*,\sigma)(\br{y'}^{-4}+\br{y'_*}^{-4})\rd\sigma\rd y_*
\le C\br y^\gamma$, as in the proof of Lemma~\ref{lem:ptw}. The loss part is treated in
the same way with Lemma~\ref{lem:conv}.

(iii) The bound of $\Theta$ follows from $-(3+\gamma)=|\gamma|-3\ge-1$. Along the characteristics
$y$ and $v$ are constant, so $|\cdot|_{(t)}$ is invariant under free transport, and by
(E1), (E2) and $q<\frac1{2\theta_+}$ we have
$|Y^\alpha f_{\rm free}(t)|_{(t)}=|\partial_v^\alpha f_0|_{(0)}
\le C\varepsilon$ for $|\alpha|\le N$. We use the iteration in the proof of Lemma~\ref{lem:loc},
now with $f^0=f_{\rm free}$, the loss term $\nu[f^n]f^{n+1}$ and Duhamel's formula on $[0,T_0]$.
Since $\nu[f^n]\le C\vartheta|f^n|_{(t)}$ is integrable in $t$ together with its derivatives
$Y^\alpha$, the explicit formula for $f^{n+1}$ shows that $\sup_t|Y^\alpha f^{n+1}|_{(t)}<\infty$
for $|\alpha|\le N$, so these norms may be absorbed below. By (i), (ii), if
$|Y^\alpha f^n|_{(t)}\le2C\varepsilon$ for $|\alpha|\le N$, then
\[
\max_{|\alpha|\le N}\sup_{t\le T_0}|Y^\alpha(f^{n+1}-f_{\rm free})|_{(t)}\le
C'\varepsilon\,\Theta(T_0)\Big(\varepsilon+\max_{|\alpha|\le N}\sup_{t\le T_0}|Y^\alpha
f^{n+1}|_{(t)}\Big).
\]
If $C'\varepsilon\Theta(T_0)\le\frac12$, it follows that the left side is at most
$C''\varepsilon^2\Theta(T_0)$, and the bound $2C\varepsilon$ is reproduced if $c_1$ is small. The
differences contract in the norm
$\sup_t\max_{|\alpha|\le N}|Y^\alpha\cdot|_{(t)}$ with the factor
$C\varepsilon\Theta(T_0)\le\frac12$. The
iterates and their derivatives $Y^\alpha$ are continuous by dominated convergence: for $v$ in a
bounded set and $w=v-v_*$, one of $|v'|$, $|v'_*|$ is at least $|w|/2$, so the integrands in the
variables $(w,\sigma)$ are at most $C|w|^\gamma\br w^{-P}$, which is integrable. So the limit
has this property, and \eqref{eq:early} follows. Positivity holds as in
Lemma~\ref{lem:loc}. The difference of two solutions with finite norm satisfies a linear
inequality with the integrable factor $\vartheta$, which implies the uniqueness.
\end{proof}

\subsubsection{The leaves at the time $T_0$}
\begin{prop}\label{prop:wpT0}
Let $q<\frac1{4\theta_+}$ and $0<q_0<q$. There are $C$, $T_1$ and $\eta_1>0$, depending only on the
constants in (E1), (E2) except $\eta_0$, on $N$, $\gamma$, $\|b\|_\infty$, $q$ and $q_0$, such
that, if
\[
\bar\eta_0:=\eta_0+\frac1{T_0}+\varepsilon\,\Theta(T_0)\le\eta_1,\qquad T_0\ge
T_1,\qquad\varepsilon\le1,
\]
then the solution $f$ of Lemma~\ref{lem:early} exists on $[0,T_0]$ and
$F_0(\xi,z)=f(T_0,T_0\xi,\xi-z/T_0)$ is well-prepared in the sense of
Definition~\ref{def:wp}, with constants $\theta_\pm\pm C\bar\eta_0$, $U+1$,
$\varrho_+=2C_m\varepsilon$, $C$,
the exponent $q_0$, and $\eta=C\bar\eta_0$.
\end{prop}
\begin{proof}
We take $T_1\ge1$ and $\eta_1\le\min\{1,c_1\}$, so Lemma~\ref{lem:early} applies, and $\eta_1$ so
small that $C\eta_1\le\frac12$ and that
the conditions $\theta_->0$ and $q_0<\frac1{4\theta_+}$ also hold with
$\theta_\pm\pm C\eta_1$. This is possible since they hold with strict inequalities, and since $C$
does not depend on $\eta_1$. The first condition implies the bounds $\varrho_0\le2C_m\varepsilon$
and $|u|\le U+1$ below.
At fixed $z$, $\partial_\xi=T_0\nabla_x+\nabla_v=Y$, and $y=T_0\xi-T_0(\xi-z/T_0)=z$. So
$\partial^\alpha_\xi F_0=(Y^\alpha f)(T_0,T_0\xi,\xi-z/T_0)$. Let
$\hat\varrho(\xi)=\varepsilon m(\xi)$ and
$\Psi(\xi,z)=\hat\varrho(\xi)M_{p_0(\xi)}(z)$. With $\xi'=\xi-z/T_0$ we have
\[
F_0(\xi,z)=\Psi(\xi,z)+H,\qquad H=\big[\Psi(\xi',z)-\Psi(\xi,z)\big]+\varepsilon
m(\xi')g_0(z,\xi') +(f-f_{\rm free})(T_0,T_0\xi,\xi') .
\]
By (E1), $m(\xi')\le e^{K|z|/T_0}m(\xi)$, and $e^{K|z|}e^{-q|z|^2}\le Ce^{-\bar q|z|^2}$ with
$\bar q=\frac12(q+q_0)>q_0$. We estimate $\partial^\alpha_\xi H$ at fixed $z$. By \eqref{eq:early}
the last term is at most $C\hat\varrho(\xi)\varepsilon\Theta(T_0)\br z^{-4}e^{-\bar q|z|^2}$ for
$|\alpha|\le N$. By (E2) the second is at most $C\hat\varrho\eta_0\br z^{-4}e^{-\bar q|z|^2}$ for
$|\alpha|\le N-1$, and
at most $C\hat\varrho\br z^{-4}e^{-\bar q|z|^2}$ for $|\alpha|=N$. By (E1) and
$q<\frac1{2\theta_+}$, $|\nabla_\xi^k\Psi|\le C\hat\varrho\br z^{-5}e^{-q|z|^2}$ for $k\le N$, so
by the mean value theorem the first
term is at most $CT_0^{-1}\hat\varrho\br z^{-4}e^{-\bar q|z|^2}$ for $|\alpha|\le N-1$, and at most
$C\hat\varrho\br z^{-4}e^{-\bar q|z|^2}$ for $|\alpha|=N$.

Therefore $\hat\varrho^{-1}\partial^\alpha H$ is bounded by $C\bar\eta_0$ in both norms of (W3)
for $|\alpha|\le N-1$, and by $C$ for $|\alpha|=N$. As in the proof of Lemma~\ref{lem:approx} the
mass $\varrho_0$ of $F_0$ satisfies $|\varrho_0/\hat\varrho-1|\le C\bar\eta_0$, the parameters of
$F_0$ differ from $(\log\hat\varrho,u_0,\theta_0)$ by $C\bar\eta_0$ with their derivatives of
order at most $N-1$, and
their derivatives of order $N$ are bounded by $C$. The micro part of $F_0$ is
$H+\Psi-\varrho_0M_{p(F_0)}$ and has the bounds (W3) with $\eta=C\bar\eta_0$. The continuity of
the derivatives follows from Lemma~\ref{lem:early}(iii).
\end{proof}

\subsubsection{Proof of Theorem~\ref{thm:t0}}
\begin{proof}
Since (E2) becomes weaker if $q$ decreases, with the same $K$ and $\eta_0$, and since $q$ does not
occur in the conclusions, we may replace $q$ by $\min\{q,\frac1{8\theta_+}\}$ and assume
$q<\frac1{4\theta_+}$. We put $q_0=\frac12q$. By
Proposition~\ref{prop:wpT0} the
constants of the well-prepared data $F_0$, except $\eta$, can be fixed independently of $T_0$ and
$\varepsilon\le1$, with $\varrho_+=2C_m$ and $\theta_\pm$ replaced by
$\theta_\pm\pm C\eta_1$. Let $T_*$, $\eta_*$, $C_\kappa$ be the constants of
Theorem~\ref{thm:main} for them and for the exponent $q_0$. We first fix
$T_0\ge\max\{T_*,T_1,4C_\kappa/q_0\}$ with $C/T_0\le\frac13\min\{\eta_*,\eta_1\}$, then
$\eta_{\rm d}$ with $C\eta_{\rm d}\le\frac13\min\{\eta_*,\eta_1\}$, and
then $\varepsilon_0\le1$ with $C\varepsilon_0\Theta(T_0)\le\frac13\min\{\eta_*,\eta_1\}$ and
$\varepsilon_0\Theta(T_0)\le c_1$. Here $C\ge1$ is the
constant of Proposition~\ref{prop:wpT0}, which does not depend on $T_0$ or $\varepsilon$. Then we
obtain the solution on $[0,T_0]$ from Lemma~\ref{lem:early} and on $[T_0,\infty)$ from
Theorem~\ref{thm:main}, with \eqref{eq:relax} for $q'=\frac12q_0$.

The solution belongs to the class in (i). On $[0,T_0]$ this is Lemma~\ref{lem:early}(iii). For
$t\ge T_0$ we have, by Theorem~\ref{thm:main}(i), (ii) and with some constant $A$,
$|f|\le A\varrho_0(\xi)\br z^{-4}e^{-q(\sigma)|z|^2}$ with $z=x-tv$, $v=\xi-z/t$ and
$q(\sigma)\ge\frac34q_0$, and $\varrho_0(\xi)\le C\varepsilon m(\xi)\le C\varepsilon
m(v)e^{K|z|}$. The last factor is absorbed
by a smaller exponent. For the uniqueness let $f$, $\tilde f$ be two
solutions of this class on $[0,T]$, both with the smaller of the two exponents, denoted by $q'$.
Lemma~\ref{lem:early}(ii) holds with $q'$ in place of $q$, so
$\delta(t)=\sup_{s\le t}|f-\tilde f|_{(s)}$ satisfies $\delta(t)\le C\int_0^t\vartheta\,\delta\rd
s$ with $C$ depending on the two solutions, and $\delta=0$ by
Gronwall's inequality.

(ii) and (iii) follow from Theorem~\ref{thm:main}, since $\varrho_0>0$ everywhere, and
$\int\varrho_0\le C\varepsilon\int m<\infty$ if $P>3$. By
Theorem~\ref{thm:main}(ii) at the time $T_0$ the limits differ from the parameters of $F_0$ by at
most $C/T_0$, and the last bound follows from
Proposition~\ref{prop:wpT0}.
\end{proof}

\subsection{Micro parts which are large in \texorpdfstring{$L^\infty$}{L-infinity} and small in
\texorpdfstring{$L^2$}{L2}}\label{sec:large}
In this subsection we prove Theorems~\ref{thm:mainA} and \ref{thm:t0A}. The $L^\infty$ norm enters
the previous subsections through the quadratic terms and through moments of
$h_\beta$. The moments are controlled by $L^2$ norms. In the quadratic terms we replace the
$L^\infty$ norm of $f_1$ by a convolution with $\Phi$, which is small by interpolation. The function
$f_2$ is small also in $L^\infty$: it has no initial value, and it is forced by $f_1$ only on
$|z|\le R_A$, where the forcing is again a convolution with $\Phi$.

\subsubsection{Interpolated collision estimates}
In this subsection $-3<\gamma\le-2$, and $m_\gamma$, $\mathsf m$ are the numbers in \eqref{eq:mgam}.

\begin{lem}\label{lem:interp}
There is $C=C(\gamma)$ such that for $\epsilon\in(0,1]$, $\psi\ge0$ and $v\in\R^3$
\[
(\Phi*\psi)(v)\le C\br v^\gamma\big(\epsilon\,\|\br\cdot^4\psi\|_{L^\infty}
+\epsilon^{-m_\gamma}\|\psi\|_{L^2}\big).
\]
\end{lem}
\begin{proof}
Let $a=\|\br\cdot^4\psi\|_{L^\infty}$, $n=\|\psi\|_{L^2}$, $\rho=1/\epsilon$ and
$r=\frac12\epsilon^{1/(3+\gamma)}\le\frac12$. For $|v-v_*|\le r$ we have $\br v\le2\br{v_*}$, so
this part of the convolution is at most $Car^{3+\gamma}\br v^{-4}\le C\epsilon a\br v^\gamma$.

Let $|v|\ge\rho$. On $\{r<|v-v_*|\le\br v/2\}$ we have $\br{v_*}\ge\br v/4$, and this part is at
most $Ca\br v^{-4}\br v^{3+\gamma}\le C\epsilon a\br v^\gamma$. On $\{|v-v_*|>\br v/2\}$ the
kernel is at
most $C\br v^\gamma$, and
\[
\|\psi\|_{L^1}\le C\rho^{3/2}n+a\int_{|v_*|>\rho}\br{v_*}^{-4}\rd v_*\le C(\epsilon^{-3/2}n
+\epsilon a).
\]
Let $|v|<\rho$. By the Cauchy--Schwarz inequality the part $|v-v_*|>r$ is at most
$\big(\int_{|w|>r}|w|^{2\gamma}\rd w\big)^{1/2}n=Cr^{\gamma+3/2}n$, since $2\gamma<-3$. Here
$r^{\gamma+3/2}=C\epsilon^{-(|\gamma|-3/2)/(3+\gamma)}$ and $1\le C\epsilon^{-3}\br v^\gamma$. This
completes the proof.
\end{proof}

For a weight $w_*=e^{q_*|z-z_0|^2}$, $q_*\ge0$, and $\epsilon\in(0,1]$ let, with
$\br z_0=\br{z-z_0}$,
\[
\Nn_\epsilon(f;w_*)=\epsilon\,\|\br\cdot_0^4w_*f\|_{L^\infty}+
\epsilon^{-\mathsf m}\|w_*f\|_{L^2} .
\]

\begin{lem}[Interpolated bilinear bounds]\label{lem:bilA}
(i) Let $w=e^{q|z|^2}$, $q\ge0$, and $a_i=\|\br\cdot^4wf_i\|_{L^\infty}$. With
$C=C(\gamma,\|b\|_\infty)$, for almost every $v$,
\[
\br v^4w(v)\big(Q^+(|f_1|,|f_2|)+Q^-(|f_1|,|f_2|)\big)(v)\le C\br
v^\gamma\big(a_2\Nn_\epsilon(f_1;w)+
a_1\Nn_\epsilon(f_2;w)\big).
\]

(ii) Let $\mathsf W=w^2=e^{2q|z-z_0|^2}$, $q\ge q_->0$. With $C=C(\gamma,\|b\|_\infty,q_-)$ and the
norm $\|\cdot\|_{\nu,\mathsf W}$ of Proposition~\ref{prop:tri},
\[
\Big|\int Q(f_1,f_2)\,h\,\mathsf W\rd z\Big|\le
C\min\big\{\Nn_\epsilon(f_1;w)\|f_2\|_{\nu,\mathsf W},\
\Nn_\epsilon(f_2;w)\|f_1\|_{\nu,\mathsf W}\big\}\|h\|_{\nu,\mathsf W} .
\]

(iii) Let $w$ be as in (i) and $|c|\le\br\cdot^{-4}w^{-1}$. For $R\ge1$ there is
$C_R=C(R,\gamma,\|b\|_\infty)$ such that for almost every $v$
\[
\ind_{|v|\le R}\,\br v^4w(v)\big(Q^+(|c|,|f|)+\Qa(f,c)\big)(v)\le C_R\br
v^\gamma\,\Nn_\epsilon(f;w).
\]
\end{lem}
\begin{proof}
(i) \emph{Gain part.} Let $\psi_i=w|f_i|$. As in the proof of Lemma~\ref{lem:ptw}, $w(v)\le
w(v')w(v'_*)$. If $|v'|\ge|v|/\sqrt2$, then $\psi_2(v')\le4a_2\br v^{-4}$, and otherwise
$\psi_1(v'_*)\le4a_1\br v^{-4}$. Hence
\[
\br v^4wQ^+(|f_1|,|f_2|)(v)\le4\iint B\big(a_2\psi_1(v'_*)+a_1\psi_2(v')\big)\rd\sigma\rd v_*\le
4c_\gamma\big(a_2\,\Phi*\psi_1+a_1\,\Phi*\psi_2\big)(v),
\]
by Lemma~\ref{lem:cov} and the change $\sigma\mapsto-\sigma$. We use
Lemma~\ref{lem:interp} and $\mathsf m\ge m_\gamma$. The loss part is at most $b_1a_2\,\Phi*\psi_1$,
since $w\ge1$.

(ii) Let $X_i=|f_i|w$, $H=|h|w$, and let $\br\cdot_0$ be as in Subsection~\ref{sec:bil}. By
Lemma~\ref{lem:interp}, translated by $z_0$,
$\Phi*X_i\le C\br\cdot_0^\gamma \Nn_\epsilon(f_i;w)$. \emph{Gain part.} As in the proof of
Proposition~\ref{prop:tri} we have to bound $\iiint BX_1(v_*)X_2(v)H(v')$. By the
Cauchy--Schwarz inequality with the weight $X_1(v_*)$ and the first bound of
Lemma~\ref{lem:cov}, it is at most
\[
\Big(b_1\int X_2^2\,(\Phi*X_1)\Big)^{1/2}\Big(c_\gamma\int H^2\,(\Phi*X_1)\Big)^{1/2}
\le C\Nn_\epsilon(f_1;w)\|f_2\|_{\nu,\mathsf W}\|h\|_{\nu,\mathsf W} .
\]
With the weight $X_2(v)$ and the second bound of Lemma~\ref{lem:cov} we obtain the other bound.
\emph{Loss part.} The integral is at most $b_1\int X_2H\,(\Phi*|f_1|)$, and $|f_1|\le X_1$, which
implies the first bound. For the second we write $|f_1|=X_1w^{-1}$ and
use the Cauchy--Schwarz inequality in $(v,v_*)$ with the measure $\Phi(v-v_*)X_2(v)\rd v\rd v_*$:
\[
\int X_2H\,(\Phi*|f_1|)\le\Big(\int X_1^2\,(\Phi*X_2)\Big)^{1/2}
\Big(\int X_2H^2\,(\Phi*w^{-2})\Big)^{1/2}.
\]
The first factor is at most $(CN'(f_2))^{1/2}\|f_1\|_{\nu,\mathsf W}$, where $N'$ is the right
side of Lemma~\ref{lem:interp} with $\epsilon^2$ in place of $\epsilon$, that is
$N'(f_2)=\epsilon^2a_2+\epsilon^{-2m_\gamma}\|wf_2\|_{L^2}$ with
$a_2=\|\br\cdot_0^4wf_2\|_{L^\infty}$.
Since $w^{-2}\le C(q_-)\br\cdot_0^{-4}$, Lemma~\ref{lem:conv} bounds the second factor by
$(Ca_2)^{1/2}\|h\|_{\nu,\mathsf W}$. Finally $(N'(f_2)a_2)^{1/2}\le\frac12(\epsilon
a_2+\epsilon^{-1}N'(f_2)) \le \Nn_\epsilon(f_2;w)$.

(iii) Let $\psi=w|f|$. Since $w|c|\le1$ and $w(v)\le w(v')w(v'_*)$, the gain terms multiplied by
$w(v)$ are at most $\iint B(\psi(v')+\psi(v'_*))\rd\sigma\rd v_*\le2c_\gamma(\Phi*\psi)(v)$, by
Lemma~\ref{lem:cov}, and $wQ^-(|f|,|c|)\le b_1\Phi*\psi$. For $|v|\le R$ the factor $\br v^4$ is at
most $C_R$, and we use Lemma~\ref{lem:interp}.
\end{proof}

\subsubsection{The a priori estimate}
We use the notation of Subsections~\ref{sec:hier}--\ref{sec:f2} for a regular solution, but we do
not assume $\mathfrak M_1\le1$. We assume $\mathfrak M_2\le1$. All norms are still assumed to be
finite. For $\epsilon\in(0,1]$ let
\[
V=Z_{N-1}+V_B,\qquad \mathfrak S_\epsilon=\epsilon\,\mathfrak M_1+\epsilon^{-\mathsf m}V .
\]
By Lemma~\ref{lem:sob}(i), for $|\beta|\le N_1$, where $N_1+2\le N-1$,
\begin{equation}\label{eq:NS}
\sup_{\sigma,\xi}\big(|h_{\beta,1}|_w+|h_{\beta,2}|_w\big)\le CV,\qquad
\sup_{\sigma,\xi}\Nn_\epsilon(h_{\beta,1};w)\le C\,\mathfrak S_\epsilon .
\end{equation}
These bounds contain only the weight $w$, which does not depend on the leaf. In the strong weights
the Sobolev embedding loses a part of the exponent, and we do not use it for the norms
$\Nn_\epsilon$ of $h_{\beta,2}$. In Subsection~\ref{sec:hier} the bound
$\mathfrak M\le1$ was used only in Lemma~\ref{lem:ext}, where $\mathfrak M_2\le1$ is sufficient, and
in the proof of Lemma~\ref{lem:sources}, for the moments of
$h_\beta$, $|\beta|\le N_1$. They are at most
$C(V+\mathsf e_0)$, so this lemma, with the bound $|\partial_\sigma\bar p|\le C$ needed in
Lemma~\ref{lem:norate}, holds if $V\le1$.

\begin{lem}\label{lem:L1int}
Let $f$ be a function of $(\sigma,\xi,z)$ and $c=h_{\beta,i}$ with $|\beta|\le N/2$,
$i\in\{1,2\}$. For every $\epsilon\in(0,1]$ and every cell $c'$
\[
d_{c'}^{(0)}[\Qa(c,f)]+d_{c'}^{(0)}[\Qa(f,c)]\le C\,(\mathfrak S_\epsilon
+\mathfrak M_2)\,d_{c'}^{(1)}[f] .
\]
\end{lem}
\begin{proof}
If $i=2$, then $|c|\le\mathfrak M_2\br z^{-4}w^{-1}$ for all $\xi$, and the claim is the first bound
in Lemma~\ref{lem:L1bil}(i). Let $i=1$.
We argue as in the proof of Lemma~\ref{lem:L1bil}(i), and we do not replace $c$ by its supremum
over all $\xi$. For the term $Q^+(c,f)$ we have there, on the
cube $\mathcal Q'-\tau v$ of side $r_0$,
\[
\|c(\cdot,v_*)f(\cdot,v)\|_{L^2(\mathcal Q'-\tau v)}\le
c_{\mathcal Q',v}(v_*)\|f(\cdot,v)\|_{L^2(\mathcal Q'-\tau v)},\qquad
c_{\mathcal Q',v}(v_*)=\sup_{\xi\in\mathcal Q'-\tau v}|c(\xi,v_*)| .
\]
For fixed $\mathcal Q'$ and $v$ it remains to bound $(\Phi*\psi)(v)$ with
$\psi(v_*)=w_1(v_*)e^{2|v_*|}c_{\mathcal Q',v}(v_*)$. By Lemma~\ref{lem:interp} at the point $v$,
and $\mathsf m\ge m_\gamma$,
\[
(\Phi*\psi)(v)\le C\br v^\gamma\big(\epsilon\|\br\cdot^4\psi\|_{L^\infty}
+\epsilon^{-\mathsf m}\|\psi\|_{L^2}\big) .
\]
Since $w_1e^{2|\cdot|}\le Cw$, the first norm is at most $C\mathfrak M_1$. By the Sobolev embedding
on $\mathcal Q'-\tau v$ at fixed $v_*$,
\[
\|\psi\|_{L^2}^2\le C\sum_{i\le2}\int_{\mathcal Q'-\tau v}\big|\nabla_\xi^ic\big|_w^2\rd\xi\le
CV^2 ,
\]
because $|\beta|+2\le N-1$. The other terms are treated in the same way. In $Q^-(f,c)$ the
supremum is taken over $\mathcal Q'-\tau z'$ at fixed $z'$, and the
convolution is evaluated at $z'$.
\end{proof}

\begin{prop}\label{prop:largeA}
Let (H1), (H2), \eqref{eq:T0} hold on $[\sigma_0,\sigma_1]$, let $V\le1$, $Y\le Y_*$,
$\int\Lambda_h\rd\sigma\le1$, and let the data satisfy (W1), (W2) with a constant $K_0$ in place
of $K$, and $\sup_\xi|h_{0,\alpha}|_w\le K_0$ for $|\alpha|\le N$. There is
$\mathfrak S_*\in(0,1]$, which depends on the same quantities as $\mathfrak M_*$, and there are
constants, which do not depend on $\epsilon$ or on $\mathfrak M_1$, such that the following holds
if $\mathfrak S_\epsilon+\mathfrak M_2\le\mathfrak S_*$ for some $\epsilon\in(0,1]$ and
$T_0\ge C_*$. Constants called $C_*$ may depend on $Y_*$, and the others do not. Let
$I_0=\max_{|\alpha|\le N-1}\sup_cE^1_\alpha(\sigma_0)^{1/2}$ and
\[
\delta'=V+X_{N-1}+\mathfrak S_\epsilon+\mathfrak M_2+\frac1{T_0}
+\int_{\sigma_0}^{\sigma_1}\Lambda_h\rd\sigma .
\]
Then
\begin{align}
V+X_{N-1}&\le C_*\Big(I_0+\frac1{T_0}\Big),\label{eq:LV}\\
\mathfrak M_1&\le C_6\big(1+\mathfrak M_1(\sigma_0)\big),\qquad
\mathfrak M_2\le C_6\Big(\mathfrak S_\epsilon+\frac{C_*}{T_0}\Big),
\label{eq:LM}\\
\sup_{\sigma,c}\big(E^A_\alpha+E^1_\alpha\big)+\sup_c\int\big(D^A_\alpha+D^1_\alpha\big)\rd\sigma
&\le C_1r_0^3K_0^2+C_*\delta'\qquad(|\alpha|\le N).\label{eq:LY}
\end{align}
\end{prop}
\begin{proof}
We follow the proofs of Propositions~\ref{prop:f1} and \ref{prop:f2}. The quantity
$\mathfrak M$ enters them through the quadratic terms and through the moments, which are bounded
by \eqref{eq:NS}. In every quadratic term one factor has order at most $N/2$. If this factor is of
type $1$, we use its norm $\Nn_\epsilon(\cdot;w)$, which is at most $C\mathfrak S_\epsilon$. If it
is
of type $2$, we use its norm $\Nn$ or $\Nn_B$ as before, which is at most $\mathfrak M_2$. So the
quadratic terms which contain only functions of type $2$, that is, all quadratic terms in the
equations of $h_{\alpha,2}$ and $\varphi_\alpha$ and in $\mathcal T_\alpha$, are estimated as in
Proposition~\ref{prop:f2}. We take $T_0\ge C_*$ so large that $\mathsf e_0\le1/T_0$.

\emph{The order $N$ of $f_1$.} By Lemma~\ref{lem:bilA}(ii) with $\mathsf W=w^2$, by
Proposition~\ref{prop:tri} if the factor of lower order is of type $2$, and by \eqref{eq:h2nu},
the quadratic terms in the inequality
for $E^1_\alpha$ are at most
\[
C\,(\mathfrak S_\epsilon+\mathfrak M_2)\sum_{\beta'\le\alpha}\big(D^1_{\beta'}
+(D^A_{\beta'}+D^1_{\beta'})^{1/2}(D^1_\alpha)^{1/2}\big),
\]
up to a term whose integral is at most $C\mathsf e_0^2$.
The part with $D^1_\alpha$ is absorbed. The exterior terms contribute at most
$C\mathsf e_0^2\mathsf J^2$ by Lemma~\ref{lem:ext}. So for $|\alpha|=N$
\begin{equation}\label{eq:LE1}
\sup_{\sigma,c}E^1_\alpha+\sup_c\int D^1_\alpha\rd\sigma\le
C_1r_0^3K_0^2+C\big(V^2+(\mathfrak S_\epsilon+\mathfrak M_2)^2Y^2+\mathsf e_0^2\mathsf J^2\big) .
\end{equation}
Since $\mathsf J=1+Y+Z+V_B$, the part $\mathsf e_0^2Z^2$ is absorbed, and
in particular $Z\le C_*$ and $\mathsf e_0\mathsf J\le C_*/T_0$.

\emph{\eqref{eq:LV}.} Let $|\alpha|\le N-1$. We have
$|h_{\beta',2}|_{\nu,w}\le|h_{\beta',2}|_{\nu,w_{B,|\beta'|}}$. So the quadratic
terms in the inequalities for $E^1_\alpha$ and $E^B_\alpha$ are at most
$C(\mathfrak S_\epsilon+\mathfrak M_2)\sum_{\beta'\le\alpha}(D^1_{\beta'}+D^B_{\beta'})$. We add the
inequality
for $E^B_\alpha$ and a large multiple of the one for $E^1_\alpha$, since the forcing of
$h_{\alpha,2}$ by $f_1$ contains $D^1_\alpha$, take the sum over $\alpha$ with weights
$\lambda_1^{|\alpha|}$, and absorb these terms. The source contributes at most
$C(1+Y+Z)T_0^{-1}V_B$ after integration, the exterior terms at most $C\mathsf e_0^2\mathsf J^2$, and
$E^B_\alpha(\sigma_0)=0$. This proves the bound of $V$. For $X_{N-1}$ we use
Lemma~\ref{lem:L1int} in place of Lemma~\ref{lem:L1bil}(i) for the quadratic terms whose factor
of higher order is of type $1$, and they are absorbed. If the factor of higher order is of type
$2$, Lemma~\ref{lem:L1bil}(ii) bounds the term by $CV^2\le CV$ after integration, where the
derivatives of the factor of lower
order have order at most $N/2+2\le N-1$. The exterior terms contribute at most
$C\mathsf e_0\mathsf J\le C_*/T_0$.

\emph{\eqref{eq:LM}.} Let $|\beta|\le N_1$. In the pointwise estimate of $h_{\beta,1}$ both factors
of a quadratic term
have order at most $N_1$. We use Lemma~\ref{lem:bilA}(i) with the weight $w$ if both are of type
$1$,
and Lemma~\ref{lem:ptw} if one of them is of type $2$. So these terms are at most
$C\nu_p(\mathfrak S_\epsilon+\mathfrak M_2)\mathfrak M_1$, and the exterior terms contribute at most
$C\mathsf e_0(1+\mathfrak M_1)$ by Lemma~\ref{lem:ext}. The
Duhamel argument for \eqref{eq:M1} implies
\[
\mathfrak M_1\le C\big(\mathfrak M_1(\sigma_0)+(\mathfrak S_\epsilon+\mathfrak M_2
+\mathsf e_0)\mathfrak M_1+\mathsf e_0\big),
\]
and the first bound follows for $\mathfrak S_*$ small. For $h_{\beta,2}$ we use \eqref{eq:duh2}.
The term $\omega K_ph_{\beta,2}$ contributes at most $\frac12\sup\br z^4w_B|h_{\beta,2}|+CV$, by
Lemma~\ref{lem:Kinf} with $q_\sharp=q$ and \eqref{eq:NS}, and the quadratic terms at most
$C\mathfrak M_2^2$. The forcing by $f_1$ is supported in $|z|\le R_A$, where $w_B\le Cw$, and
Lemma~\ref{lem:bilA}(iii) with $R=R_A$ and with $c=c_{\beta'}/C$, $|\beta'|\le N_1$, bounds it by
\[
\br z^4w_B\ind_{|z|\le R_A}\,|K[c_{\beta'}]h_{\beta-\beta',1}|\le
C\nu_p\,\Nn_\epsilon(h_{\beta-\beta',1};w)\le C\nu_p\,\mathfrak S_\epsilon .
\]
The Leibniz terms contain lower orders of $h_{\cdot,2}$, and the source contributes at most
$C(1+Y+Z)T_0^{-1}$. By induction on $|\beta|$ and since $V\le\mathfrak S_\epsilon$,
\[
\mathfrak M_2\le C\big(\mathfrak S_\epsilon+C_*T_0^{-1}+\mathfrak M_2^2\big),
\]
and the last term is absorbed since $\mathfrak M_2\le\mathfrak S_*$ and $\mathfrak S_*$ is small.

\emph{\eqref{eq:LY}.} For $E^1_\alpha$ this is \eqref{eq:LE1}, respectively the definition of
$V$. As in the proof of \eqref{eq:Xtop}, with Lemma~\ref{lem:L1int}, for $|\alpha|=N$
\[
\sup_c\int d_c^{(1)}[h_{\alpha,1}]\rd\sigma\le C_1\sup_cE^1_\alpha(\sigma_0)^{1/2}
+C\big(X_{N-1}+(\mathfrak S_\epsilon+\mathfrak M_2)
X_N+V(Z+Y)+\mathsf e_0\mathsf J\big),
\]
where the term with $X_N$ is absorbed in the maximum over $|\alpha|=N$. The same
argument for $\sup_\sigma n_c$ implies $X_N\le C_*$, and so
$X_{(\alpha)}^2\le C_1r_0^3K_0^2+C_*\delta'$.
In the estimate of family $A$ all quadratic terms are of type $2$, and nothing changes. So
\eqref{eq:EAn} holds, where $\Delta\le C_*\delta'$, and by \eqref{eq:init} it implies
\eqref{eq:LY}.
\end{proof}

\subsubsection{Proof of Theorems~\ref{thm:mainA} and \ref{thm:t0A}}
\begin{proof}[Proof of Theorem~\ref{thm:mainA}]
\emph{A priori estimate.} Let $K_0=\max\{K,1\}$ with the given constant $K$, and $\eta\le1$. The
constants, among them $K$, $K_N$ in (H2), $r_0$ and $C_\kappa=\kappa$, are chosen as in the proof
of Theorem~\ref{thm:apriori}.
They depend only on the constants in (W1), (W2) and on the $L^2$ norms of the data, and not on
$A$. We may assume $C_6\ge1$.
By \eqref{eq:LY},
$Y^2\le C_2+C_*\delta'$ with $C_2$ independent of $Y_*$. We fix $Y_*^2=4C_2$, and then
$c_4>0$ with $(2+4C_6)c_4\le\mathfrak S_*$ such that $C_*c_4$ is small, as required below for
$Y$, for (H2) and for the relaxation. These conditions contain $r_0$, $Y_*$ and the exponents,
and not $A$. The number $c_0$ is chosen after $c_4$, and $\frac1{T_0}\le c_0$ implies all lower
bounds of $T_0$. Let
\[
A'=2C_6(A+2),\qquad\epsilon=\frac{c_4}{A'},\qquad\delta_A=c_4\epsilon^{\mathsf m} .
\]
On the largest interval on which (H1), (H2), $\mathfrak M_1\le A'$, $\mathfrak M_2\le4C_6c_4$,
$V\le\delta_A$ and $Y\le Y_*$
hold we have $\mathfrak S_\epsilon\le\epsilon A'+\epsilon^{-\mathsf m}\delta_A=2c_4$, and
$\mathfrak S_\epsilon+\mathfrak M_2\le\mathfrak S_*$. At
$\sigma_0$ these conditions hold with strict inequalities for $c_0$ small, since
$\mathfrak M_1(\sigma_0)\le A+C\mathsf e_0$, $\mathfrak M_2(\sigma_0)=0$,
$V(\sigma_0)\le C(\eta+\mathsf e_0)$ and $Y(\sigma_0)^2\le C_2$, where we
increase $C_2$ if necessary. By
\eqref{eq:LM}, $\mathfrak M_1\le C_6(A+\frac32)<A'$ and
$\mathfrak M_2\le C_6(2c_4+C_*/T_0)<4C_6c_4$ for $c_0$ small. By
\eqref{eq:LV}, $V+X_{N-1}\le C_*(\eta+1/T_0)$, and $\delta_A\ge c\,A^{-\mathsf m}$ with $c$
independent of $A$, so $V<\delta_A$ if $c_0$ is small. Then
$\delta'\le(2+4C_6)c_4+C_*(\eta+1/T_0+\int\Lambda_h)$, and $Y^2\le2C_2<Y_*^2$ if $C_*c_4$ and
$c_0$ are
small. The parameters are recovered as in
Steps~3 and 4 of the proof of Theorem~\ref{thm:apriori}, with \eqref{eq:LY} in place of
\eqref{eq:EAfinal}. The term $\mathfrak S_\epsilon+\mathfrak M_2\le(2+4C_6)c_4$ in $\delta'$ does
not tend to $0$ with
$\eta$ and
$1/T_0$, but it is sufficient that $C_*r_0^{-3}c_4$ is small relative to $K_0^2$, which is one of
the conditions on $c_4$. By continuity the interval is the whole interval of existence. The proof
of Corollary~\ref{cor:parconv} uses only (H1), (H2) and the bounds of the moments of $h_\beta$,
$|\beta|\le N_1+1$, which follow from $V\le1$ by Lemma~\ref{lem:sob}(i). So the parameters
converge, with constants independent of $A$.

\emph{Existence.} Lemmas~\ref{lem:loc}, \ref{lem:stab} and \ref{lem:regok} hold for data of any
size, and the proof of Proposition~\ref{prop:globreg} applies with the a priori estimate above and
with $CA$ in place of its bound $A$. We take $c_0\le\eta_1$ with $\eta_1$ of
Lemma~\ref{lem:approx}. In its proof
the operators are bounded in the $L^2$ norm and in the pointwise norm
separately. So the data $F_0^{\epsilon'}$, where $\epsilon'$ is the parameter of the
approximation, are well-prepared in $L^2$ with the bound $CA$, with $C(\eta+\epsilon')$ in place
of $\eta$, and with a bound at the order $N$ which is independent of $A$. We apply the a priori
estimate with these fixed changed constants and take $\epsilon'$ small depending on $A$. Its
smallness condition with $CA$ in place of $A$ follows from that of the theorem after decreasing
$c_0$ by a factor
independent of $A$. The passage to the limit is that of Theorem~\ref{thm:main}.

\emph{Relaxation.} In the proof of Lemma~\ref{lem:leaf} we estimate the term $Q(h_{0,1},h_{0,1})$ by
Lemma~\ref{lem:bilA}(ii) with the weight $w'^2$. The other quadratic terms contain a factor
$h_{0,2}$, and we use its norm $\Nn$ or $\Nn_B$ as before. These terms
have the factor $C(\mathfrak S_\epsilon+\mathfrak M_2)\le C(2+4C_6)c_4$, where $C$ depends on
$q_-$ and not on
$q'\ge q_-$, and they are absorbed if $c_4$ is
small, independently of $A$. The other terms are bounded by the $L^2_z$ norms in
\eqref{eq:lowsup}, which hold since $V\le C_*\bar\eta$. So the constants in \eqref{eq:relax} do
not depend on $A$.
\end{proof}

\begin{proof}[Proof of Theorem~\ref{thm:t0A}]
In this proof $C_A$ may depend on $A$, and $m(\cdot)$ is the density in \eqref{eq:data0}, while the
exponent $\mathsf m$ occurs only in powers of $A_1$. As in the proof of Theorem~\ref{thm:t0}
we may assume $q<\frac1{4\theta_+}$, and we put $q_0=\frac12q$, $\bar q=\frac12(q+q_0)$. By (E1)
and (E2$_A$), $|\partial^\alpha_vf_0|_{(0)}\le C_A\varepsilon$ for $|\alpha|\le N$, so
Lemma~\ref{lem:early} holds
with constants depending on $A$. In Proposition~\ref{prop:wpT0} only the second term of $H$
changes.
With $\xi'=\xi-z/T_0$ and $J_\alpha(x,v)=\partial_v^\alpha(mg_0)(x,v)$ its derivative of order
$\alpha$ is $\varepsilon J_\alpha(z,\xi')$. By (E1) and (E2$_A$), it is at most
$C_A\hat\varrho(\xi)\br z^{-4}e^{-\bar q|z|^2}$ for $|\alpha|\le N$. For
$|\alpha|\le N-1$ the mean value theorem in $v$, with $m(v)\le e^{K|z|/T_0}m(\xi)$ on the segment
between $\xi$ and $\xi'$, implies
\[
|J_\alpha(z,\xi')-J_\alpha(z,\xi)|\le\frac{C_A}{T_0}\,m(\xi)\,|z|e^{K|z|}\br z^{-4}e^{-q|z|^2}
\le\frac{C_A}{T_0}\,m(\xi)\br z^{-4}e^{-\bar q|z|^2},
\]
and $\|e^{q|z|^2}J_\alpha(\cdot,\xi)\|_{L^2_z}\le\eta_0m(\xi)$. So
$\hat\varrho^{-1}\partial^\alpha H$, $|\alpha|\le N-1$, is bounded in
$L^2_z(e^{2q_0|z|^2})$ by $C\eta_0+C_A(1/T_0+\varepsilon\Theta(T_0))$, and by $C_A$ in the norm
$\|\br\cdot^4e^{q_0|z|^2}\,\cdot\,\|_{L^\infty}$. The moments of $H$ are bounded by its $L^2$
norm. As in the proof of Proposition~\ref{prop:wpT0} it follows that $F_0$ is well-prepared in
$L^2$ with a bound $A_1=C_A$, with $\eta=C_A(\eta_0+1/T_0+\varepsilon\Theta(T_0))$, and with
constants $\theta_\pm\pm C\eta_1$, $U+1$, $2C_m$, $C_A$ which do not depend on $T_0$ and
$\varepsilon$. The last one replaces $K$ and depends on $A$, because of the derivatives of order
$N$. Let $c_0$ be the constant of
Theorem~\ref{thm:mainA} for these constants. It depends on $A$, but not on $T_0$ and
$\varepsilon$. Let $C_\kappa$ be the constant of Theorem~\ref{thm:mainA} for these constants and
$q_0$, and let $C_A\ge1$ be the constant in the bound of $\eta$. We fix first
$T_0\ge4C_\kappa/q_0$ with $2C_A/T_0\le\frac13c_0A_1^{-\mathsf m}$, then $\eta_{\rm d}$ with
$C_A\eta_{\rm d}\le\frac13c_0A_1^{-\mathsf m}$, then
$\varepsilon_0$ with $C_A\varepsilon_0\Theta(T_0)\le\frac13c_0A_1^{-\mathsf m}$. So
$\eta+1/T_0\le c_0A_1^{-\mathsf m}$. In the same order we satisfy the conditions of
Lemma~\ref{lem:early} and Proposition~\ref{prop:wpT0}, whose constants depend on $A$ and not on
$T_0$ and $\varepsilon$. We conclude as in the proof of
Theorem~\ref{thm:t0}, with $q'=\frac12q_0$ and with Theorem~\ref{thm:mainA} in place of
Theorem~\ref{thm:main}.
\end{proof}

\subsection{The sharp threshold}\label{sec:threshold}
In this subsection we show that the condition $\gamma\le-2$ is necessary for the thermalization of
the leaves of small solutions. For a homogeneous dilatation, where all leaves are equal up to a
translation in $z$, this is the regime of frozen collisions in \cite{JNV20}.
We assume $-2<\gamma\le0$, except in
Lemma~\ref{lem:gainall} and Theorem~\ref{thm:threshold}, and we use \eqref{eq:Boltz} and the
notation of Subsections~\ref{ssec:datat0} and \ref{sec:t0} also for these
$\gamma$. The range $\gamma\ge-1$ is not covered by Lemma~\ref{lem:cov}, and we
first replace this lemma.

\begin{lem}\label{lem:gainall}
Let $-3<\gamma\le0$ and $P>3$. There is $C=C(\gamma,P,\|b\|_\infty)$ with
\[
\iint B(v-v_*,\sigma)\br{v'}^{-P}\br{v'_*}^{-P}\rd\sigma\rd v_*+\int\Phi(v-v_*)\br v^{-P}
\br{v_*}^{-P}\rd v_*\le C\br v^{\gamma-P},\qquad\Phi=|\cdot|^\gamma .
\]
\end{lem}
\begin{proof}
The bound of the second integral is Lemma~\ref{lem:conv}, whose proof holds for $-3<\gamma\le0$.
In the first integral we may assume, by the change $\sigma\mapsto-\sigma$ and with $\|b\|_\infty$
in place of $b$, that $|v'|\le|v'_*|$. Then
$|v'_*|^2\ge\frac12(|v|^2+|v_*|^2)$, so $\br{v'_*}^{-P}\le C\br v^{-P}(1+|v_*|/\br v)^{-P}$. If
$\gamma\le-\frac32$ we drop the last factor. Lemma~\ref{lem:cov} and Lemma~\ref{lem:conv} bound
the integral by $C\br v^{-P}(\Phi*\br\cdot^{-P})(v)\le C\br v^{\gamma-P}$. If $\gamma>-\frac32$ we
write
\[
|v-v_*|^\gamma\le|v-v_*|^{-3/2}(|v|+|v_*|)^{\gamma+3/2}\le
|v-v_*|^{-3/2}\br v^{\gamma+3/2}(1+|v_*|/\br v)^{3/2} .
\]
Since $P>\frac32$, the integral is at most
$C\br v^{\gamma+3/2-P}\iint|v-v_*|^{-3/2}\br{v'}^{-P}\rd\sigma\rd v_*$. By
Lemmas~\ref{lem:cov} and \ref{lem:conv} for the exponent $-\frac32$ this is at most
$C\br v^{\gamma-P}$.
\end{proof}

\begin{prop}[Linear scattering for $\gamma>-2$]\label{prop:linscat}
Let $-2<\gamma\le0$, $b$ bounded, $P>3$, $q>0$, and let
$f_0(x,v)=\varepsilon m(v)G_0(x,v)$ with continuous functions $m$, $G_0\ge0$ such that
\[
c_m\br v^{-P}\le m(v)\le C_m\br v^{-P},\qquad G_0(x,v)\le K\br x^{-4}e^{-q|x|^2} .
\]
There are $\varepsilon_1,C>0$, depending only on $\gamma$, $\|b\|_\infty$, $P$, $q$, $c_m$, $C_m$,
$K$, such that for $0<\varepsilon\le\varepsilon_1$ the following holds.

(i) \eqref{eq:Boltz} has a global mild solution $f\ge0$ with $f(0)=f_0$ and
$f(t,x,v)\le C\varepsilon m(v)\br{x-tv}^{-4}e^{-q|x-tv|^2}$, which is unique in the class of
functions which satisfy a bound of this form with any constant in place of $C\varepsilon$. There is
a continuous function $f_\infty$ with
\begin{equation}\label{eq:linscat}
|f(t,x+tv,v)-f_\infty(x,v)|\le C\varepsilon^2(1+t)^{-(2+\gamma)}m(v)\br x^{-4}e^{-q|x|^2},
\end{equation}
and $|f_\infty-f_0|\le C\varepsilon^2m(v)\br x^{-4}e^{-q|x|^2}$.

(ii) For every $\xi$ the leaf $z\mapsto f(t,t\xi,\xi-z/t)$ converges in $L^1$ to
$f_\infty(\cdot,\xi)$ as $t\to\infty$, and
\[
\mathsf d\big(f_\infty(\cdot,\xi)\big)\ge\varepsilon m(\xi)\big(\mathsf d(G_0(\cdot,\xi))-
C\varepsilon\big) .
\]
In particular, if $C\varepsilon<\mathsf d(G_0(\cdot,\xi))$, the limit of the leaf $\xi$ is not a
multiple of a Maxwellian.
\end{prop}
\begin{proof}
(i) We use the norm $|\cdot|_{(t)}$ of Subsection~\ref{sec:t0} and show the bound in
Lemma~\ref{lem:early}(ii), with $\vartheta=\min\{1,t^{-(3+\gamma)}\}$. Let
$|f_1|_{(t)}=|f_2|_{(t)}=1$. We have $e^{q|y|^2}\le e^{q|y'|^2}e^{q|y'_*|^2}$ for $y=x-tv$ and the
variables of the proof there. For the bound by $C$ we use
$\br{y'}^{-4}\br{y'_*}^{-4}\le C\br y^{-4}$ and Lemma~\ref{lem:gainall} in the variable $v$. For
the bound by $Ct^{-(3+\gamma)}$ we use $m(v')m(v'_*)\le Cm(v)$, the change of variables
$v_*\mapsto y_*$, and Lemma~\ref{lem:gainall} in the variable $y$ with $4$ in place of $P$. The
loss parts are treated in the same way. Since $3+\gamma>1$, $\vartheta$ is integrable on
$(0,\infty)$. So the iteration in the proof of Lemma~\ref{lem:early}(iii) without derivatives
converges on $[0,\infty)$ if $\varepsilon$ is small, it yields the solution and its uniqueness, and
$f(t,x+tv,v)$ is the sum of $f_0$ and of
$\int_0^tQ(f,f)(\tau,x+\tau v,v)\rd\tau$, where the integrand is at most
$C\varepsilon^2\vartheta(\tau)m(v)\br x^{-4}e^{-q|x|^2}$. Since
$\int_t^\infty\vartheta\rd\tau\le C(1+t)^{-(2+\gamma)}$, this proves the bounds with
$f_\infty=\lim_{t\to\infty}f(t,x+tv,v)$. The iterates are continuous as in the proof of
Lemma~\ref{lem:early}, since with $w=v-v_*$ one of $|v'|$, $|v'_*|$ is at least $|w|/2$ and
$|w|^\gamma\br w^{-P}$ is integrable. Hence $f_\infty$ is continuous as a uniform limit.

(ii) We have $f(t,t\xi,\xi-z/t)=f(t,x+tv,v)$ at $x=z$, $v=\xi-z/t$. By \eqref{eq:linscat} and the
continuity of $f_\infty$ it converges to $f_\infty(z,\xi)$ for every $z$, and it is at most
$C\varepsilon\br z^{-4}e^{-q|z|^2}$. So the convergence holds in $L^1$. By (i),
$\|f_\infty(\cdot,\xi)-\varepsilon m(\xi)G_0(\cdot,\xi)\|_{L^1}\le C\varepsilon^2m(\xi)$, and
$\mathsf d$ is Lipschitz continuous in $L^1$ with constant $1$ and homogeneous of degree one.
\end{proof}

\begin{proof}[Proof of Theorem~\ref{thm:threshold}]
(i) is Theorem~\ref{thm:t0}. (ii) The last statement of (ii) follows from
Proposition~\ref{prop:linscat} with $G_0=M_{p_0}+g_0$, since
$M_{p_0}(x)\le C\br x^{-4}e^{-q|x|^2}$. For the first one
let $m$ be any function of class $C^N$ which satisfies the conditions in (E1).
We take $\theta\in[\theta_-,\theta_+]$,
$|e|=1$, $\delta\in(0,1)$ and
\[
p_0=(0,\theta),\qquad g_0(x,v)=\delta\big(M_{e,\theta}(x)-
M_{0,\theta}(x)\big) .
\]
Since $q<\frac1{2\theta}$, (E2) holds for $\delta$ small. The function
$M_{p_0}+g_0=(1-\delta)M_{0,\theta}+\delta M_{e,\theta}$ is not a multiple of a Maxwellian, and it
does not depend on $v$. So $\mathsf d(M_{p_0}+g_0)$ is a positive constant.
\end{proof}

\begin{remark}\label{rem:threshold}
For $\gamma>-1$ the uniform convergence of $f(t,x+tv,v)$ for small data was proved by Toscani
\cite{Tos87} in another class. Proposition~\ref{prop:linscat} does not require that the leaves are
close to Maxwellians.
\end{remark}

\subsection{Homogeneous dilatations}\label{ssec:dilat}
In this subsection $-3<\gamma\le-2$. Let $A$ be a real $3\times3$ matrix with $\det(I+tA)>0$ for
$t\ge0$ and $L(t)=A(I+tA)^{-1}$. A homoenergetic solution of \eqref{eq:Boltz} is a solution of the
form $f(t,x,v)=\mathsf g(t,v-L(t)x)$, and then
\begin{equation}\label{eq:homo}
\partial_t\mathsf g-L(t)w\cdot\nabla_w\mathsf g=Q(\mathsf g,\mathsf g).
\end{equation}
James, Nota and Vel\'azquez \cite{JNV19} call the case $L(t)=\frac1tI+O(t^{-2})$ a homogeneous
dilatation. This holds if and only if $A$ is invertible. For $\gamma<-2$ they conjecture
\cite[Conjecture~4.5]{JNV19} that there is a weak solution $\mathsf g$ with
\begin{equation}\label{eq:JNV}
\mathsf g\big(t,\beta(t)^{-1/2}y\big)\to C_0e^{-|y|^2}\quad\text{in }L^2(e^{-|y|^2}\rd y),\qquad
\beta(t)=Ct^2(1+o(1))\qquad(t\to\infty)
\end{equation}
for some $C_0,C>0$, and they remark that a similar result holds for $\gamma=-2$. (We use the
numbering of the arXiv version of \cite{JNV19}.) The conjecture refers to the equation (4.56) there,
which is written in the variable $tw$. In this
variable the temperature converges to a positive constant, and the function
$\beta(t)=Ct^2(1+o(1))$ belongs to the original variable $w$. So we read the conjecture as the
statement \eqref{eq:JNV} for the equation \eqref{eq:homo}. We prove it for
the kernels considered here, and we show that the behavior is stable. If $A=aI$ with $a>0$, then
$f(t,x,v)=F(\sigma,x-t'v)$ with $t'=t+1/a$, so all leaves are equal and \eqref{eq:homo} is the
homogeneous equation in another time variable. More precisely, $\tilde G$ defined by
$\mathsf g(t,w)=\tilde G(s,(1+at)w)$ with $s=\int_0^t(1+at')^{-3-\gamma}\rd t'$ solves
$\partial_s\tilde G=Q(\tilde G,\tilde G)$, and $s\to\infty$ as $t\to\infty$ if and only if
$\gamma\le-2$. This reduction is due to Nikol'skii \cite{Nik63}. In this case the convergence for
data near a Maxwellian follows from the known
results for the homogeneous equation, for instance from \cite{KLP22} for data which do not depend
on $x$. It was proved directly
in \cite{Lee16} for an expansion which is driven by gravity.
For other matrices the
anisotropic part of $L$ is a source in the equation of the micro part. Theorem~\ref{thm:main} does
not apply directly, since the mean of the leaf $\xi=x/t$ of $f$ in the variable $x-tv$ is
$t(I-tL)\xi$ up to a bounded term, and it is not bounded in $\xi$. The
proof below uses the estimates of Section~\ref{sec:opleaf} on one leaf.

With $\sigma=-1/t$, $z=tw$ and $G(\sigma,z)=\mathsf g(t,z/t)$ the equation \eqref{eq:homo} is
equivalent to
\begin{equation}\label{eq:Gdil}
\partial_\sigma G+S(\sigma)z\cdot\nabla_zG=\hat\nu\,Q(G,G),\qquad
S(\sigma)=t(I-tL(t))=(A-\sigma I)^{-1} .
\end{equation}
Indeed $\partial_t\mathsf g=t^{-2}\partial_\sigma G+w\cdot\nabla_zG$,
$Lw\cdot\nabla_w\mathsf g=tLw\cdot\nabla_zG$ and $Q(\mathsf g,\mathsf g)=t^{-3-\gamma}Q(G,G)$. We
have $|S|\le S_0:=2|A^{-1}|$ for $t\ge2|A^{-1}|$, so the dilatation is a bounded term on the
interval $[-1/T_0,0)$. Mild solutions of \eqref{eq:Gdil}, and of \eqref{eq:homo} on
$[T_0,\infty)$, are defined as in
Subsection~\ref{sec:exist}, with the characteristics $\dot z=S(\sigma)z$ and the norm
$\|\br z^4wG\|_{L^\infty_z}$. Here $w=e^{q(\sigma)|z|^2}$, where $q(\sigma)$ is the exponent
in Step~2 of the proof below, which decreases from $q$ and is larger than $q'$. (In functions of
$z$ the letter $w$ denotes this weight, while in \eqref{eq:homo} it is the velocity variable.) On an
interval
$[0,T_0]$ the definition for \eqref{eq:homo} is the same, with the characteristics $\dot w=-L(t)w$
and a weight $\br w^4e^{\lambda(t)|w|^2}$, where $\lambda>0$ is continuous.

\begin{theo}[Homogeneous dilatations]\label{thm:dilat}
Let $-3<\gamma\le-2$, let $b$ be bounded and not identically zero, and let $A$ be invertible with
$\det(I+tA)>0$ for $t\ge0$.

(i) Let $\mathsf P\subset\R^3\times(0,\infty)$ be compact, and let $0<q'<q$ with
$4q\theta<1$ for $(u,\theta)\in\mathsf P$. There are $\eta_0>0$ and $T_*$, $C$, $c>0$, depending
only on $A$, $\mathsf P$, $q$, $q'$, $\gamma$, $b$, such that the following holds. Let $T_0\ge
T_*$, $\varrho_0>0$, $p_0\in\mathsf P$, and
\[
\mathsf g(T_0,z/T_0)=\varrho_0\big(M_{p_0}(z)+g_0(z)\big)\ge0,\qquad
\|\br z^4e^{q|z|^2}g_0\|_{L^\infty}\le\eta\le\eta_0 ,
\]
where $g_0$ has vanishing moments against $1,z,|z|^2$. Then \eqref{eq:homo} has a unique mild
solution on $[T_0,\infty)$. There are $\varrho_\infty>0$ and $p_\infty=(u_\infty,\theta_\infty)$
with $|\log(\varrho_\infty/\varrho_0)|+|p_\infty-p_0|\le C/T_0$ and, with
$\bar\eta=\eta+1/T_0$ and $s(t)=\varrho_0\int_{T_0}^t\tau^{|\gamma|-3}\rd\tau$,
\begin{equation}\label{eq:dilrate}
\varrho_0^{-1}\big\|e^{q'|z|^2}\big(\mathsf g(t,z/t)-\varrho_\infty
M_{p_\infty}(z)\big)\big\|_{L^2_z}
\le C\bar\eta e^{-cs^{\beta_\gamma}}+C\frac{(1+s)^{|\gamma|\beta_\gamma/2}}{\varrho_0\,
t_*^{|\gamma|-1}}+\frac Ct ,
\end{equation}
where $t_*\in[T_0,t]$ is the time with $s(t_*)=\frac12s(t)$. The right side tends to $0$ as
$t\to\infty$. If $u_0=0$, then $u_\infty=0$.

(ii) Let $\theta_0>0$. There are $T_0$ and $\varepsilon_0>0$, depending on $A$, $\theta_0$,
$\gamma$, $b$, such that for $0<\varepsilon\le\varepsilon_0$ the equation \eqref{eq:homo} with
\begin{equation}\label{eq:dildata}
\mathsf g(0,w)=\varepsilon M_{0,\theta_0}\big((A+T_0^{-1}I)^{-1}w\big)
\end{equation}
has a mild solution on $[0,\infty)$, and there are $\varrho_\infty,\theta_\infty>0$ with
$\mathsf g(t,z/t)\to\varrho_\infty M_{0,\theta_\infty}(z)$ in $L^2(e^{2q'|z|^2}\rd z)$ for some
$q'>0$.
\end{theo}

\begin{cor}\label{cor:JNV}
For $-3<\gamma<-2$ and kernels $|v-v_*|^\gamma b(\cos\theta)$ with $b$ bounded and not identically
zero, Conjecture~4.5 of \cite{JNV19}, in the form \eqref{eq:JNV}, holds for every matrix $A$ in the
case of a homogeneous dilatation. In the variable $z=tw$ the solution converges to
$\varrho_\infty M_{0,\theta_\infty}$. The same statement holds for $\gamma=-2$.
\end{cor}
\begin{proof}
Let $\mathsf g$ be the solution of Theorem~\ref{thm:dilat}(ii) and $\beta(t)=t^2/(2\theta_\infty)$.
Then $\mathsf g(t,\beta(t)^{-1/2}y)=\mathsf g(t,z/t)$ with $z=(2\theta_\infty)^{1/2}y$, which
converges to $C_0e^{-|y|^2}$ with $C_0=\varrho_\infty(2\pi\theta_\infty)^{-3/2}$ in $L^2$ with a
growing Gaussian weight, in particular in $L^2(e^{-|y|^2}\rd y)$. The solution is bounded by
$C_T\br w^{-4}e^{-c_T|w|^2}$ on $[0,T]$. So the collision integral converges absolutely against
bounded test functions, $t\mapsto\mathsf g(t,\cdot)$ is continuous in $L^1$, and the mild form
implies the weak form of \eqref{eq:homo}. In \cite[Definition~3.1]{JNV19} the equation is written
for $\tilde{\mathsf g}=\mathsf g\exp\int_0^t\operatorname{tr}L$, whose mass is constant, in the time
$\tau=\log(1+t)$, with the matrix $(1+t)L$ and with the factor
$\mu=(1+t)\exp(-\int_0^t\operatorname{tr}L)$ in front of the collision operator. These coefficients
satisfy the conditions (3.4), (3.5) there, and $\tilde{\mathsf g}$ is a weak solution in the sense
of this definition.
\end{proof}

\begin{proof}[Proof of Theorem~\ref{thm:dilat}(i)]
We write $G=\varrho(M_p+g)$, where $\varrho$, $p=(u,\theta)$ are the moments of $G$ as in
\eqref{eq:reldef}, $r=\hat\nu\varrho$ and $\Sigma=\int(z-u)\otimes(z-u)g\rd z$, so
$\operatorname{tr}\Sigma=0$. The constants $C$, $c$ depend on the quantities named in (i), and not
on $\varrho_0$, $T_0$ and the interval.

\emph{Step 1: equations.} We multiply \eqref{eq:Gdil} by $1$, $z$, $|z-u|^2$ and integrate by
parts. This implies
\begin{equation}\label{eq:dilmom}
\partial_\sigma\log\varrho=\operatorname{tr}S,\qquad\partial_\sigma u=Su,\qquad
\partial_\sigma\theta=\tfrac23\big(\theta\operatorname{tr}S+S:\Sigma\big).
\end{equation}
With $x=(z-u)/\theta^{1/2}$ and $S^\circ=S-\frac13(\operatorname{tr}S)I$, the micro part satisfies
\begin{gather}
\partial_\sigma g+Sz\cdot\nabla_zg+(\operatorname{tr}S)g=r\big(L_pg+Q(g,g)\big)-H,\notag\\
H=\varrho^{-1}(\partial_\sigma+Sz\cdot\nabla_z)(\varrho M_p)
=M_p\Big(-S^\circ x\cdot x+\frac{S:\Sigma}{3\theta}(|x|^2-3)\Big).\label{eq:dilH}
\end{gather}
The formula for $H$ follows from \eqref{eq:dilmom} and
$\nabla_z\log M_p=-(z-u)/\theta$. There is no transport in $\xi$, and all leaves have the same
temperature, so we do not cut off the gain terms. We put $g=g_1+g_2$ with
$g_1=g_0$, $g_2=0$ at $\sigma_0=-1/T_0$ and
\begin{align*}
\partial_\sigma g_1+Sz\cdot\nabla_zg_1+(\operatorname{tr}S)g_1&=r\big(Bg_1+Q(g_1,g_1)+Q(g_1,g_2)
+Q(g_2,g_1)\big),\\
\partial_\sigma g_2+Sz\cdot\nabla_zg_2+(\operatorname{tr}S)g_2&=r\big(L_pg_2+\ind_{|z|\le
R_A}K_pg_1+Q(g_2,g_2)\big)-H .
\end{align*}

\emph{Step 2: weights and norms.} Let $U=\sup_{\mathsf P}|u|+1$. We choose $\delta\in(0,\frac14)$,
depending on $\mathsf P$ and $q$, with $4q(1+\delta)\theta<1$ for $(u,\theta)\in\mathsf P$. Since
$\mathsf P$ is compact, there are finitely many $\theta_i$ with $(u_i,\theta_i)\in\mathsf P$ for
some $u_i$, such that every $(u,\theta)\in\mathsf P$ satisfies
$|\theta-\theta_i|\le\frac\delta2\theta_i$ for some $i$. We take
such an $i$ for $p_0$ and put $\theta_\pm=(1\pm\delta)\theta_i$. Then $\theta_+<2\theta_-$ and
$4q\theta_+<1$. For every $i$ we fix exponents $q_-<q_1<q$ as in \eqref{eq:exps} with the given $q$
and with
$q_-<q'$ (we may decrease $q_-$), and one strong exponent $q_B$ which does not depend on $\theta$,
with $\frac1{4\theta_-}<q_B<\frac1{2\theta_+}$. By the remark after \eqref{eq:exps} the results of
Section~\ref{sec:opleaf} hold for $w_B=e^{q_B|z|^2}$. So the constants of
Section~\ref{sec:opleaf}, among them $R_A$,
$A_B$ and $R_B$, take only finitely many values, and they depend only on the quantities named in
(i). Let $q(\sigma)=q-\kappa(\sigma-\sigma_0)$, and in the same way for $q_B$, with
$\kappa=4S_0(q_B+1)$. For $T_0$ large these inequalities hold on $[\sigma_0,0)$ with fixed gaps, and
$q'<q(\sigma)$. Along $\dot z=Sz$ we have
\begin{equation}\label{eq:dilw}
\frac{\rd}{\rd\sigma}\big(q(\sigma)|z|^2\big)\le-\kappa|z|^2+2qS_0|z|^2\le-\tfrac\kappa2|z|^2,
\qquad\Big|\frac{\rd}{\rd\sigma}\log\br z^4\Big|\le4S_0 ,
\end{equation}
and the first bound holds for $q_B$. Let
\[
\mathfrak M_1=\sup_\sigma\|\br z^4wg_1\|_{L^\infty},\quad
\mathfrak M_2=\sup_\sigma\|\br z^4w_Bg_2\|_{L^\infty},\quad
\mathfrak M=\mathfrak M_1+\mathfrak M_2,\quad
e=\Lambda|g_1|_w^2+\int g_2^2W_B\rd z,
\]
with the weight $W_B$ of \eqref{eq:weights} and a constant $\Lambda\ge1$. We consider an interval
$[\sigma_0,\sigma_1]$, $\sigma_1<0$, on which $|u|\le U$, $\theta_-\le\theta\le\theta_+$ and
$\mathfrak M\le\delta_1$, where $\delta_1\le1$ is a small constant. By \eqref{eq:dilmom} the
derivatives of $\log\varrho$ and $p$ are bounded by $C$, and by the choice of the exponents
$|H|\le C\br z^{-4}w_B^{-1}$.

\emph{Step 3: energy.} We have
\begin{equation}\label{eq:dilen}
\partial_\sigma e+c\,r\,d\le Ce+Ce^{1/2},\qquad d=|g_1|_{\nu,w}^2+|g_2|_{\nu,w_B}^2 .
\end{equation}
The terms with the factor $r$ are treated as in the proof of Lemma~\ref{lem:leaf}. By
Proposition~\ref{prop:B} the operator $B$ contributes at most $-c\,r|g_1|_{\nu,w}^2$. By
Proposition~\ref{prop:twozone}(ii), and since $P_pg_2=-P_pg_1$, the operator $L_p$ contributes at
most $-c\,r|g_2|_{\nu,w_B}^2+C\,r|g_1|_{\nu,w}^2$. The forcing $\ind_{|z|\le R_A}K_pg_1$ is bounded
by $C\,r|g_1|_{\nu,w}|g_2|_{\nu,w_B}$. The quadratic terms are bounded by $C\delta_1r\,d$ by
Proposition~\ref{prop:tri} and Lemma~\ref{lem:twozone}. We choose $\Lambda$ large and then
$\delta_1$ small. For the terms without $r$ we integrate along the characteristics, which have
the Jacobian $\exp\int\operatorname{tr}S$. By \eqref{eq:dilw} the weight $w^2$ decreases along
them, and so does $w_B^2$. The part $A_B\omega_{R_B}^2M_p^{-1}$ of $W_B$ has compact support and
its derivative is bounded by $CW_B$. So these terms contribute at most $Ce$, and $H$ contributes
at most $Ce^{1/2}$.
This proves \eqref{eq:dilen}. The interval has length at most $1/T_0$ and
$e(\sigma_0)\le C\eta^2$, hence $e\le C\bar\eta^2$. For mild solutions the identity is
obtained by differentiating the integrand along the characteristics, and no derivative in $z$ is
needed.

\emph{Step 4: pointwise bounds.} Let $a_1=\br z^4w|g_1|$ along a characteristic. By
\eqref{eq:dilw}, Proposition~\ref{prop:B}, Lemma~\ref{lem:ptw} and $w\le w_B$,
\[
\partial_\sigma a_1\le Ca_1-r\nu_pa_1+r\nu_p\big(\tfrac12\mathfrak M_1+C\mathfrak M\,\mathfrak M_1
\big).
\]
So $\mathfrak M_1\le e^{C/T_0}\big(\eta+(\frac12+C\delta_1)\mathfrak M_1\big)$, and
$\mathfrak M_1\le4\eta$ for $\delta_1$ small and $T_0$ large. For $a_2=\br z^4w_B|g_2|$ we use
Lemma~\ref{lem:Kinf} with the exponent $q_B$ for $g_2$ and with $q$ for $g_1$, where
$\br z^4w_B\le C\br z^\gamma$ on $|z|\le R_A$, and obtain
\[
\partial_\sigma a_2\le Ca_2-r\nu_pa_2+r\nu_p\Big(\tfrac14\mathfrak M_2+C\sup_\sigma
e^{1/2}+C\mathfrak M_1+C\mathfrak M_2^2\Big)+C .
\]
Therefore $\mathfrak M_2\le C\bar\eta$ for $\delta_1$ small and $T_0$ large. For $\eta_0$ and
$1/T_*$ small we have $\mathfrak M\le\frac12\delta_1$ and, by \eqref{eq:dilmom}, $p$ remains in a
neighborhood of $p_0$ of size $C/T_0$. So the assumptions of Step~2 hold with better constants.

\emph{Step 5: existence.} By Lemma~\ref{lem:ptw} the collision operator is bounded in the norm
$\|\br z^4w\,\cdot\,\|_{L^\infty_z}$, and by \eqref{eq:dilw} the characteristics increase this norm
at most by the factor $e^{C(\sigma-\sigma')}$. So the iteration of Lemma~\ref{lem:loc} yields a
local mild solution $G\ge0$ of \eqref{eq:Gdil}. The difference $h$ of two mild solutions with the
same initial value satisfies
$\partial_\sigma\int w^2h^2\rd z\le C_{\sigma_1}\int w^2h^2\rd z$ on
$[\sigma_0,\sigma_1]$, by Proposition~\ref{prop:tri} and \eqref{eq:dilw} as in the proof of
Lemma~\ref{lem:stab}, so the solution is unique. It is continued
as long as this norm is bounded. The
functions $g_1$, $g_2$ are obtained as in Lemma~\ref{lem:regok}(i) by contraction, with the norms
$\|\br z^4wg_1\|_{L^\infty}$ and $\|\br z^4w_Bg_2\|_{L^\infty}$, since $w\le w_B$ and $w_B\le Cw$ on
$|z|\le R_A$, and
$g_1+g_2=g$ by uniqueness. Here $g_2$ has no compact support, and the continuity in $\sigma$ is
seen as follows. The norms $\|\br z^4wg_1\|_{L^\infty}$ and $\|\br z^4w_Bg_2\|_{L^\infty}$ are
bounded on $[\sigma_0,\sigma_1]$. So the integrand of $e$ is at most $C\br z^{-8}$, and its
derivative along the characteristics is at most $C\br z^{-6}$. Hence $e$ is Lipschitz. By
\eqref{eq:dilw} the suprema up to the time $\sigma$ satisfy the inequality for $\mathsf S_\beta$ in
the proof of Lemma~\ref{lem:regok}(ii), and they are continuous. By Step~4 and a
continuity argument the solution exists on $[-1/T_0,0)$ and satisfies the bounds of Steps~3 and 4.
By \eqref{eq:dilmom} the limits $\varrho_\infty$, $p_\infty$ exist, with
\begin{equation}\label{eq:dillim}
|\log(\varrho(\sigma)/\varrho_\infty)|+|p(\sigma)-p_\infty|\le C|\sigma|=C/t ,
\end{equation}
and $\partial_\sigma u=Su$ implies $u\equiv0$ if $u_0=0$.

\emph{Step 6: relaxation.} We use the constant exponent $q'$ in place of $q(\sigma)$, and a
constant exponent
$q'_B$ with $\frac1{4\theta_-}<q'_B<\inf_\sigma q_B(\sigma)$ in place of $q_B$. Let $e'$ and $d'$
be the corresponding functions. The terms with the factor $r$ are treated as in Step~3. The
remaining terms are, after an integration by parts, at most
\[
C\int\br z^2\big(g_1^2e^{2q'|z|^2}+g_2^2e^{2q'_B|z|^2}\big)\rd z+C(e')^{1/2}\le C(e')^{1/2},
\]
by the Cauchy--Schwarz inequality, the gaps between the exponents and Step~4. So
$\partial_\sigma e'+c\,r\,d'\le C(e')^{1/2}$, which is \eqref{eq:leafen}, and \eqref{eq:leaftail}
follows as there. The proof of Theorem~\ref{thm:relax} uses only these two inequalities and a bound
of $g$ by the energy, which is here $\|e^{q'|z|^2}g\|_{L^2_z}\le C(e')^{1/2}$, since
$g=g_1+g_2$. The
quotient $\varrho/\varrho_0$ is between $\frac12$ and $2$ for $T_0$ large. So \eqref{eq:leafen}
holds with
$\hat\nu\varrho_0$ in place of $r$, and we may use the clock $s$ defined with $\varrho_0$. We
obtain the first two terms in \eqref{eq:dilrate} as a bound of $\|e^{q'|z|^2}g\|_{L^2_z}$, and
the second one tends to $0$. With \eqref{eq:dillim} this proves \eqref{eq:dilrate}.
\end{proof}

\begin{proof}[Proof of Theorem~\ref{thm:dilat}(ii)]
Let $\mu(t)$ be the smallest eigenvalue of the symmetric part of $L(t)$ and
$\lambda(t)=\lambda_0\exp(2\int_0^t\mu)$ with $\lambda_0=(8\theta_0)^{-1}(|A|+1)^{-2}$. Since
$|L(t)-\frac1tI|\le C_At^{-2}$ for $t\ge1$, we have $\lambda(t)\ge c_A\lambda_0t^2$ for $t\ge1$ with
$c_A\in(0,1]$. We apply (i) with
$\mathsf P=\{0\}\times[\frac12\theta_0,2\theta_0]$ and
$q=\min\{c_A\lambda_0,(16\theta_0)^{-1}\}$, $q'=q/2$, and fix $T_0\ge\max\{T_*,1\}$. The function
$\mathsf g_{\rm f}(t,w)=\mathsf g(0,(I+tA)w)$ solves \eqref{eq:homo} without the collision term,
and $\mathsf g_{\rm f}(T_0,z/T_0)=\varepsilon M_{0,\theta_0}(z)$ by \eqref{eq:dildata}. Along the
characteristics $\dot w=-L(t)w$ the function $\lambda(t)|w|^2$ is nonincreasing. Since
$|(A+T_0^{-1}I)^{-1}w|\ge(|A|+1)^{-1}|w|$, the norm
\[
\|\mathsf g\|_{(t)}=\|\br w^4e^{\lambda(t)|w|^2}\mathsf g(t,\cdot)\|_{L^\infty_w}
\]
of $\mathsf g_{\rm f}$ is at most $C(T_0)\varepsilon$ on $[0,T_0]$. By Lemma~\ref{lem:ptw} the
collision operator is bounded in this norm, with a constant independent of $\lambda(t)$. For
$\varepsilon\le\varepsilon_0(T_0)$ the iteration of Lemma~\ref{lem:loc} converges on $[0,T_0]$, and
the solution satisfies $\mathsf g\ge0$ and
\[
\|\mathsf g-\mathsf g_{\rm f}\|_{(t)}\le C(T_0)\varepsilon^2\qquad(0\le t\le T_0).
\]
The initial value and all iterates are even in $w$. So $\mathsf g$ is even, and its mean velocity
vanishes. Since $\lambda(T_0)|w|^2\ge q|z|^2$ for $z=T_0w$, we obtain
$\mathsf g(T_0,z/T_0)=\varepsilon(M_{0,\theta_0}+O(C(T_0)\varepsilon\br z^{-4}e^{-q|z|^2}))$. Its
moments differ from those of $\varepsilon M_{0,\theta_0}$ by $C(T_0)\varepsilon^2$. So the
assumptions of (i) hold with $\varrho_0=\varepsilon(1+O(C(T_0)\varepsilon))$,
$p_0=(0,\theta_0+O(C(T_0)\varepsilon))$ and
$\eta=C(T_0)\varepsilon$, which is at most $\eta_0$ for $\varepsilon_0$ small. The claim follows
from (i).
\end{proof}

\begin{remark}\label{rem:dilat}
(1) For $A=aI$ the source $H$ vanishes, since $S^\circ=0$ and $\operatorname{tr}\Sigma=0$. In this
case $\mathsf g(t,w)=\varrho M_{0,\theta}((1+at)w)$ is an exact solution, so the statement of the
conjecture is trivial for this solution. For data near a Maxwellian see also \cite{Lee16} and the
beginning of this subsection. In \cite{JNV19} the convergence for the homogeneous dilatation is
attributed to \cite{Nik63,Nik65}. The paper \cite{Nik63} treats the case $A=aI$ by the reduction to
the homogeneous equation, and it takes the convergence for that equation from the kinetic theory of
gases. If $A$ is not a multiple of $I$, the symmetric part of $S^\circ(\sigma)$ does not vanish
identically in $\sigma$, since $\partial_\sigma S=S^2$. Then $H\ne0$ for $g=0$, and the functions
$\varrho M_p$ are not solutions of \eqref{eq:Gdil}.

(2) Theorem~\ref{thm:dilat} concerns solutions near a Maxwellian and kernels with cut-off. The
conjecture of \cite{JNV19} is stated for general homogeneous kernels, and it claims the existence of
one solution with \eqref{eq:JNV}. For every $-3<\gamma\le-2$ we treat large data in
Theorem~\ref{h:thm:dil}. We do not consider $\gamma\le-3$ or kernels without cut-off.
\end{remark}

\section{Optimal rates and general profiles}\label{sec:rates}

In this section we prove the results of Subsections~\ref{ssec:resrates} and
\ref{ssec:resgeneral}. In Subsections~\ref{ssec:flow}--\ref{ssec:lower} let $-3<\gamma\le-2$, let
$F$ be a solution as in Subsection~\ref{ssec:resrates}, and for a number $q'$ let
$|f|_{q'}=\|e^{q'|z|^2}f\|_{L^2_z}$. In Subsections~\ref{ssec:flow}--\ref{ssec:profile} we fix
$\xi$, use the clock $s=s(\sigma,\xi)$ as the time and put $\phi=1/r$, so that
$\int\phi\rd s=\int\rd\sigma\le1/T_0$. The constants do not depend on $\xi$, unless we say so.
They depend on the gaps between the exponents.

\subsection{The linear flow on a leaf}\label{ssec:flow}
For functions $g_1$, $f$ of $z$ let $\mathcal T_{g_1}f=\frac12(Q(g_1,f)+Q(f,g_1))$ and
$\mathcal L=L_p+\mathcal T_g$. By Theorem~\ref{thm:main}(i) and the Sobolev embedding in $\xi$, as
in Lemma~\ref{lem:sob}(i), applied to $h_\beta$,
\begin{equation}\label{eq:gder}
\sup_{\sigma,\xi}|h_\beta|_{q_\infty}\le C\bar\eta\qquad(|\beta|\le N_1+1),
\end{equation}
since $N_1+3\le N-1$. By Lemma~\ref{lem:hier}(iii) with $\alpha=0$ we have
\begin{equation}\label{eq:gclock}
\partial_sg=\mathcal Lg+\phi\,\mathsf E,\qquad \mathsf E=z\cdot\nabla_\xi g+c_{\rm r}g-S_0 ,
\end{equation}
in $L^2(e^{2q'|z|^2}\rd z)$ for every $q'<q_\infty$. Indeed, by \eqref{eq:convxi} the functions
$F$ and $\nabla_\xi F$ are continuous in $(\sigma,\xi)$ with values in
$L^2(e^{2q_\infty|z|^2}\rd z)$, since this holds for the regular solutions $F^\epsilon$ in the proof
of Theorem~\ref{thm:main}. By Lemma~\ref{lem:bilA}(ii) and the pointwise bound of $F$ the
function $Q(F,F)$ is continuous with
values in $L^2(e^{2q'|z|^2}\rd z)$. So \eqref{eq:leaf} holds in this space at every $\xi$, $F$ is
continuously differentiable in $\sigma$, and the computation in the proof of Lemma~\ref{lem:hier}
applies. Here $|\mathsf E|_{q'}\le C$ by
\eqref{eq:gder} and Lemma~\ref{lem:sources}. Since $g$, $L_pg$ and $\mathcal T_gg=Q(g,g)$ have
vanishing moments against $1,z,|z|^2$, so has $\mathsf E$. By Proposition~\ref{prop:tri},
where we take the supremum over $h$, the operators $\mathcal L(s)$ are bounded in
$L^2(e^{2q'|z|^2}\rd z)$ for $q_-\le q'<q_\infty$, uniformly in $s$. So the equation
$\partial_sf=\mathcal Lf$ has an evolution operator $U(s,s')$, $s\ge s'\ge0$, in this space. It
preserves the vanishing of the moments.

\begin{lem}[Decay of the linear flow]\label{lem:flow}
Let $q_-\le q_2<q_1<q_\infty$, where $q_1$ is not the number in \eqref{eq:exps}. There are $c,C>0$
such that for all $s\ge s'\ge0$ and all $f$ with vanishing moments against $1,z,|z|^2$
\[
|U(s,s')f|_{q_2}\le Ce^{-c(s-s')^{\beta_\gamma}}|f|_{q_1} .
\]
The same holds for the semigroup $e^{sL_{p_1}}$ with fixed parameters $p_1=(u_1,\theta_1)$,
$|u_1|\le U$, $\theta_-\le\theta_1\le\theta_+$.
\end{lem}
\begin{proof}
First let $F$ be one of the regular solutions $F^\epsilon$ in the proof of
Theorem~\ref{thm:main}, for which $g=h_{0,1}+h_{0,2}-M^{\rm e}$ with the functions of
Lemma~\ref{lem:split}. We write $U(s,s')f=f_1+f_2$ with $f_1(s')=f$, $f_2(s')=0$ and
\begin{align*}
\partial_sf_1&=Bf_1+\mathcal T_gf_1+\mathcal T_{h_{0,1}-M^{\rm e}}f_2,\\
\partial_sf_2&=L_pf_2+\ind_{|z|\le R_A}K_pf_1+\mathcal T_{h_{0,2}}f_2 .
\end{align*}
The sum of the right sides is $\mathcal L(f_1+f_2)$, and $P_pf_2=-P_pf_1$, since $f_1+f_2$ has
vanishing moments. By Proposition~\ref{prop:tri} and since $\ind_{|z|\le R_A}$ has compact support,
all operators on the right are bounded, uniformly in $s$, if $f_1$ is measured in
$|\cdot|_{q_i}$ and $f_2$ in $|\cdot|_{q_B^{(i)}}$, with the exponents below. So the linear system
has a unique solution, and its sum is $U(s,s')f$. The leaf $\xi$ is fixed. As in
Subsection~\ref{sec:relax} we use strong exponents which do not depend on $\sigma$. Let
\[
q_B^{(i)}=\frac{\varsigma^{(i)}}{\theta(\sigma_0,\xi)}\quad(i=1,2),\qquad
\tfrac14<\varsigma^{(2)}<\varsigma^{(1)}<\varsigma_{N-1} ,
\]
where $\varsigma^{(1)}$, $\varsigma^{(2)}$ depend only on the exponents in \eqref{eq:exps}. For
$T_0\ge T_*$ we have
$\frac1{4\theta}<q_B^{(2)}<q_B^{(1)}<q_{B,N-1}$ on the whole interval with fixed gaps, and the
results
of Section~\ref{sec:opleaf} hold for these exponents by the remark after \eqref{eq:exps}. We
let $W_B^{(i)}$ be the
weights $W_B$ in \eqref{eq:weights} for these exponents. For $i=1,2$ let
\[
e_i=\Lambda|f_1|_{q_i}^2+\int f_2^2W_B^{(i)}\rd z ,\qquad
d_i=|f_1|^2_{\nu,q_i}+|f_2|^2_{\nu,q_B^{(i)}},
\]
where $|f|_{\nu,q'}=|\br z^{\gamma/2}f|_{q'}$. As in the proof of Lemma~\ref{lem:leaf}, the
principal terms contribute at most $-3c\,d_i$ to $\partial_se_i$ if $\Lambda$ is large. By
Proposition~\ref{prop:tri} and Lemma~\ref{lem:twozone} the terms with $\mathcal T$ contribute at
most $C\Lambda(\mathfrak M+\mathsf e_0)d_i$, since $h_{0,1}$ is bounded by $\mathfrak M$ and
$M^{\rm e}$ by $C\mathsf e_0$ in the norm $\Nn$
with the weight $w$, and $h_{0,2}$ by $\mathfrak M$ with the weight $w_B$. They are absorbed for
$\bar\eta$ small,
where the smallness does not depend on $q_1$, $q_2$.
Finally $|\partial_\sigma W_B^{(i)}|\le CW_B^{(i)}$, since only the core part, which has compact
support, depends on $\sigma$. So
\[
\partial_se_i+2c\,d_i\le C\phi e_i .
\]
Since $\int\phi\rd s\le1$, we have $e_1(s)\le Ce_1(s')\le C|f|_{q_1}^2$. As in
\eqref{eq:leaftail}, $e_2\le C\rho^{|\gamma|}d_2+Ce^{-2c'\rho^2}e_1$ for $\rho\ge1$, and with
$\lambda=c\rho^{-|\gamma|}$ for a smaller $c$
\[
\partial_se_2\le(C\phi-2\lambda)e_2+C\lambda e^{-2c'\rho^2}|f|_{q_1}^2 .
\]
For given $s$ we take $\rho^2=(1+s-s')^{\beta_\gamma}$ and integrate over $[s',s]$. We obtain
$e_2(s)\le C(e^{-2\lambda(s-s')}+e^{-2c'\rho^2})|f|_{q_1}^2$, and
$\lambda(s-s')\ge c(s-s')^{\beta_\gamma}-C$ as in the proof of Theorem~\ref{thm:relax}. This proves
the claim for $F^\epsilon$. The proof for the semigroup is the same, with the exponents
$\varsigma^{(i)}/\theta_1$, $\mathcal T=0$ and
$\phi=0$.

Let $F$ be the solution of Theorem~\ref{thm:main}. We compare the equations in the variable
$\sigma$, that is $\partial_\sigma f=r\mathcal Lf$. On $[\sigma_0,\sigma_1]$, $\sigma_1<0$, we
have $r^\epsilon\to r$, $p^\epsilon\to p$, and $|g^\epsilon-g|_{q'}\to0$ for
$q'<q_\infty$, uniformly, by \eqref{eq:convxi}. By Proposition~\ref{prop:tri} the operators
$L_{p^\epsilon}-L_p$ tend to $0$ in the norm of the bounded operators in
$L^2(e^{2q'|z|^2}\rd z)$. By Lemma~\ref{lem:bilA}(ii),
$|\mathcal T_{g^\epsilon-g}f|_{q'}\le C\Nn_\delta(g^\epsilon-g;e^{q'|z|^2})|f|_{q'}$ for every
$\delta\in(0,1]$, and $\Nn_\delta(g^\epsilon-g;e^{q'|z|^2})\le
C\delta+\delta^{-\mathsf m}|g^\epsilon-g|_{q'}$. So these
operators tend to $0$ as well. Hence $U^\epsilon(\cdot,\cdot)f\to U(\cdot,\cdot)f$ in
$L^2(e^{2q_2|z|^2}\rd z)$ at fixed values of $\sigma$. The clocks converge as well, and the bound
passes to the limit.
\end{proof}

\subsection{The rate of relaxation}\label{ssec:relrate}
\begin{proof}[Proof of Theorem~\ref{thm:relax2}]
We may assume $q'\ge q_-$. Let $q'<q_1<q_\infty$. By \eqref{eq:gclock},
\[
g(s)=U(s,0)g(0)+\int_0^sU(s,s')\phi(s')\mathsf E(s')\rd s' .
\]
By Lemma~\ref{lem:flow} the first term is at most $C\bar\eta e^{-cs^{\beta_\gamma}}$. The part of
the integral over $[0,s/2]$ is at most
$Ce^{-c(s/2)^{\beta_\gamma}}\int\phi\rd s'\le C\bar\eta e^{-c's^{\beta_\gamma}}$. The part
over $[s/2,s]$ is at most $C\sup_{[s/2,s]}\phi\int_0^\infty e^{-c\tau^{\beta_\gamma}}\rd\tau$, and
$\phi\le2/(\varrho_0t_*^{|\gamma|-1})$ on $[s/2,s]$.
\end{proof}

\subsection{The first-order profile}\label{ssec:profile}
\begin{proof}[Proof of Theorem~\ref{thm:profile}]
(i) \emph{Existence and uniqueness.} The moments of $S_\infty$ vanish, and $S_\infty$ belongs to
the spaces in (i), since $q_\infty<\frac1{4\theta_+}$. By Lemma~\ref{lem:flow} the integral
$\mathcal A_\infty=\int_0^\infty e^{\tau L_{p_\infty}}S_\infty\rd\tau$ converges in these spaces,
and $L_{p_\infty}\mathcal A_\infty=\int_0^\infty\partial_\tau(e^{\tau
L_{p_\infty}}S_\infty)\rd\tau=
-S_\infty$. If $L_{p_\infty}f=0$ and $f$ has vanishing moments, then
$f=e^{\tau L_{p_\infty}}f\to0$, so $f=0$.

\emph{The limit of $\mathsf E$.} In the rest of the proof the constants may depend on $\xi$. We
show $|\mathsf E-S_\infty|_{q'}\to0$ for every $q'<q_\infty$. By Theorem~\ref{thm:relax2},
$g\to0$ in the norm $|\cdot|_{q'}$, uniformly in a neighborhood of $\xi$, on which $\varrho_0$
has a positive lower bound. Since the derivatives of $g$ in $\xi$ of order at most $2$ are
bounded by \eqref{eq:gder}, $\nabla_\xi g\to0$ in this norm by interpolation. So
$z\cdot\nabla_\xi g+c_{\rm r}g\to0$, where we use a larger exponent, and $\Sigma$, $\mathsf q$ and
their first derivatives tend to $0$. By
Theorem~\ref{thm:main}(ii), $\bar p$ and $\nabla\bar p$ converge. It remains to compute
$S_0=(\partial_\sigma-z\cdot\nabla_\xi-c_{\rm r})M_p$ if
$\Sigma$, $\mathsf q$ and their derivatives are replaced by $0$ in
\eqref{eq:ell}--\eqref{eq:theta}. With $y=z-u$ we have
\begin{align*}
\frac{S_0}{M_p}&=\frac{y\cdot(\nabla\theta+\theta\nabla\ell)}\theta
+\Big(\frac{|y|^2}{2\theta^2}-\frac3{2\theta}\Big)\frac23\theta\nabla\cdot u
-\frac{y\otimes y:\nabla u}\theta\\
&\quad-\Big(\frac{|y|^2}{2\theta^2}-\frac3{2\theta}\Big)y\cdot\nabla\theta-y\cdot\nabla\ell
+\nabla\cdot u\\
&=-\frac1\theta\Big(y\otimes y-\frac13|y|^2I\Big):\nabla u
-\Big(\frac{|y|^2}{2\theta}-\frac52\Big)\frac{y\cdot\nabla\theta}\theta .
\end{align*}
This proves the claim, since $\mathsf E$ contains $-S_0$.

\emph{Convergence.} Let $h^*=g-\phi\mathcal A_\infty$. By \eqref{eq:gclock} and
$L_{p_\infty}\mathcal A_\infty=-S_\infty$ we have $\partial_sh^*=\mathcal Lh^*+\phi\mathsf R$ with
\[
\mathsf R=\mathsf E-S_\infty-\frac{\partial_s\phi}\phi\mathcal A_\infty
+(L_p-L_{p_\infty})\mathcal A_\infty+\mathcal T_g\mathcal A_\infty .
\]
All terms have vanishing moments. We show $|\mathsf R|_{q_1}\to0$ for $q'<q_1<q_\infty$. For the
first difference this was shown. Since
$\hat\nu=t^{|\gamma|-1}$ and $\partial_\sigma t=t^2$,
\[
\frac{\partial_s\phi}\phi=-\phi\,\partial_\sigma\log(\hat\nu\varrho)=-\phi\big((|\gamma|-1)t+
\partial_\sigma\ell\big)=O(t^{2-|\gamma|})\to0 .
\]
The third term tends to $0$ by Proposition~\ref{prop:tri}, since $p\to p_\infty$. By
Lemma~\ref{lem:bilA}(ii) the last one is at most
$C\Nn_\delta(g;e^{q_1|z|^2})|\mathcal A_\infty|_{q_1}\le
C(\delta+\delta^{-\mathsf m}|g|_{q_1})$ for every $\delta\in(0,1]$, and it tends to $0$ since
$|g|_{q_1}\to0$. By Lemma~\ref{lem:flow}
\[
|h^*(s)|_{q'}\le Ce^{-c(s/2)^{\beta_\gamma}}|h^*(s/2)|_{q_1}+C\sup_{[s/2,s]}\phi\,
\sup_{[s/2,s]}|\mathsf R|_{q_1} .
\]
Here $|h^*(s/2)|_{q_1}\le C$. Since $\gamma<-2$, $s$ is comparable to $t^{|\gamma|-2}$, so
$e^{-c(s/2)^{\beta_\gamma}}=o(\phi(s))$, and $\sup_{[s/2,s]}\phi\le C\phi(s)$ since
$t_*\ge ct$. Hence $|h^*(s)|_{q'}=o(\phi(s))$. As $\phi(s)=t^{-(|\gamma|-1)}\varrho^{-1}$ and
$\varrho\to\varrho_\infty$, this is \eqref{eq:profile}.

(ii) By \eqref{eq:profile} and the Cauchy--Schwarz inequality,
$t^{|\gamma|-1}\|g\|_{L^1_z}\to\varrho_\infty^{-1}\|\mathcal A_\infty\|_{L^1_z}$. We have
$\mathcal A_\infty=0$ if and only if $S_\infty=0$. The components of $y\otimes y-\frac13|y|^2I$
and of $(\frac{|y|^2}{2\theta_\infty}-\frac52)y$ are orthogonal to each other in
$L^2(M_{p_\infty}\rd z)$, so $S_\infty=0$ if and only if the two expressions in (ii) vanish.

(iii) Suppose that both expressions vanish for all $\xi$. Then $\theta_\infty$ is constant, and
$u_\infty$ is a conformal Killing field on $\R^3$. Since $u_\infty$ is of class $C^{N_1}$,
$N_1\ge3$, its third derivatives vanish, so it is a polynomial of degree at most
two, and since $u_\infty$ is bounded, it is constant. The set in question is open, since
$\nabla p_\infty$ is continuous.
\end{proof}

\begin{remark}\label{rem:profile}
(1) The function $\mathcal A_\infty$ is the first correction in the Chapman--Enskog expansion, with
the limits of the strain and of the temperature gradient on the leaf. The distance in (ii) is the
distance to the Maxwellian with the parameters of the leaf at the time $t$. The parameters
themselves converge with the rate $1/t$, which is slower.

(2) For $\gamma=-2$ the clock grows like $\log t$, and the first term in \eqref{eq:relax2}, which
comes from the data, may be larger than $1/t$. Moreover $\phi^{-1}\partial_s\phi$ tends to
$-\varrho_\infty^{-1}$ and not to $0$, so $\mathcal A_\infty$ would have to satisfy another
equation. So we do not expect \eqref{eq:profile} for
$\gamma=-2$ and general data, see Theorem~\ref{thm:lower}.
\end{remark}

\subsection{The rate of scattering}\label{ssec:scatrate}
\begin{proof}[Proof of Theorem~\ref{thm:L1rate}]
(i) By Proposition~\ref{prop:wpT0} and Theorem~\ref{thm:t0}, $\varrho_0(\xi)$, $\varrho$ and
$\varrho_\infty$ are comparable to $\varepsilon m(\xi)$, hence to $\varepsilon\br\xi^{-P}$. For
$t\le T_0$ we have $\mathcal R(t)\le C\varepsilon$ and $\Theta(t)\le C$, which implies the claim.
Let $t\ge T_0$. With $\Psi=\varrho_\infty M_{p_\infty}$ we have, as in the proof of
Corollary~\ref{cor:scat},
\[
\mathcal R(t)\le\int\varrho\|g\|_{L^1_z}\rd\xi+\iint|\varrho M_p-\Psi|\rd z\rd\xi
+\iint|\Psi(\xi,z)-\Psi(\xi-\tfrac zt,z)|\rd z\rd\xi .
\]
By Theorem~\ref{thm:main}(ii) the second term is at most $Ct^{-1}\int\varrho_0\le C\varepsilon/t$.
Since $|\nabla\bar p_\infty|\le C$, the third term has the same bound. This is
sufficient, since $\frac{P-3}P(|\gamma|-2)<1$.

Let $\mathsf T=\int_{T_0}^t\tau^{|\gamma|-3}\rd\tau$ and
$\mathsf y=\varepsilon\mathsf T\br\xi^{-P}$. Then
$c\mathsf y\le s\le C\mathsf y$. By Theorem~\ref{thm:relax2} and the Cauchy--Schwarz inequality,
$\|g\|_{L^1_z}\le
Ce^{-c\mathsf y^{\beta_\gamma}}+C\ind_{\mathsf y\ge1}/(\varrho_0t_*^{|\gamma|-1})$, where
for $\mathsf y<1$ we use only $\|g\|_{L^1_z}\le C$. The second term contributes at most
\[
C\int_{\{\mathsf y\ge1\}}t_*(\sigma,\xi)^{1-|\gamma|}\rd\xi\le
C(\varepsilon\mathsf T)^{3/P}
\ind_{\varepsilon\mathsf T\ge1}\,\sup_\xi t_*^{-(|\gamma|-1)}
\le C\varepsilon\,\mathsf T\sup_\xi t_*^{-(|\gamma|-1)} .
\]
By the bounds of $t_*$ in Theorem~\ref{thm:relax} this is at most $C\varepsilon/t$ for
$\gamma<-2$ and at most $C\varepsilon t^{-1/5}(1+\log t)$ for $\gamma=-2$, which is sufficient. The
first term contributes at most
\[
C\varepsilon\int\br\xi^{-P}\exp\big(-c(\varepsilon\mathsf T\br\xi^{-P})^{\beta_\gamma}\big)\rd\xi
\le C\varepsilon(1+\varepsilon\mathsf T)^{-\frac{P-3}P} .
\]
For $\varepsilon\mathsf T\le1$ this is clear, since $P>3$. For $\varepsilon\mathsf T\ge1$ the part
$|\xi|\le1$ is at most $C\varepsilon e^{-c(\varepsilon\mathsf T)^{\beta_\gamma}}$, and for
$|\xi|\ge1$ we substitute $|\xi|=(\varepsilon\mathsf T/a)^{1/P}$ and use
$\int_0^\infty a^{\frac{P-3}P-1}e^{-ca^{\beta_\gamma}}\rd a<\infty$. Finally
$\Theta(t)\le C(1+\mathsf T)$ and $\varepsilon\le1$, so
$1+\varepsilon\Theta(t)\le C(1+\varepsilon\mathsf T)$.

(ii) Let $f^\#(t,x,v)=f(t,x+tv,v)$. We show that with some $\bar q>0$
\begin{equation}\label{eq:sharpdiff}
|f^\#(t,x,v)-f_0(x,v)|\le C\varepsilon m(v)\big(\varepsilon+\varepsilon m(v)\Theta(t)\big)
\br x^{-4}e^{-\bar q|x|^2}\qquad(t\ge0).
\end{equation}
We have $\partial_tf^\#=Q(f,f)(t,x+tv,v)$. On $[0,T_0]$ the right side is at most
$C\varepsilon^2\vartheta(t)m(v)\br x^{-4}e^{-q|x|^2}$ by Lemma~\ref{lem:early}. For $t\ge T_0$ and
$z=x$, $\xi=v+z/t$ we have $Q(f,f)(t,x+tv,v)=t^{-(3+\gamma)}Q(F,F)(\xi,z)$. By
Theorem~\ref{thm:main}(i), $F\le C\varrho_0(\xi)\br z^{-4}e^{-2\bar q|z|^2}$ with some $\bar
q\in(0,q]$, where $C$ and $\bar q$ do not depend on $\varepsilon$, and by
Lemma~\ref{lem:ptw}
\[
|Q(F,F)|\le C\varrho_0(\xi)^2\br z^{-4}e^{-2\bar q|z|^2}\le C\varepsilon^2m(v)^2
\br z^{-4}e^{-\bar q|z|^2} ,
\]
since $\varrho_0(\xi)\le C\varepsilon m(\xi)\le C\varepsilon m(v)e^{K|z|/t}$.
The integration in $t$ implies
\eqref{eq:sharpdiff}.

At fixed $v$ the scattering state is $\varrho_\infty(v)M_{p_\infty(v)}(x)$ in the variables of
$f^\#$. So for $|v|\ge R_1$ the integral in $x$ of $|f^\#-\varrho_\infty M_{p_\infty}|$ is at least
$\varepsilon m(v)\big(d_1-C(\varepsilon+\varepsilon m(v)\Theta(t))\big)$. Let
$\varepsilon_2\le d_1/(4C)$. On the set $\{|v|\ge R_1,\ \varepsilon m(v)\Theta(t)\le d_1/(4C)\}$
this is at least $\frac12d_1\varepsilon m(v)$. The set contains
$\{\br v\ge C'(1+\varepsilon\Theta(t))^{1/P}\}$, and the integral of $\br v^{-P}$ over the latter
is at least $c(1+\varepsilon\Theta(t))^{-(P-3)/P}$. This proves the first bound.

For the second one we use $F(\sigma,\xi,z)=f^\#(t,z,\xi-z/t)$ and the continuity of
$\xi\mapsto F(\sigma,\xi,\cdot)\in L^1_z$. By \eqref{eq:sharpdiff} and the
bounds of $\nabla_vf_0$ which follow from (E1), (E2), for $t\ge T_0$,
\[
\|F(\sigma,\xi,\cdot)-f_0(\cdot,\xi)\|_{L^1_z}\le C\varepsilon m(\xi)\Big(\varepsilon+\frac1t
+\varepsilon m(\xi)\Theta(t)\Big) .
\]
For $\varepsilon\le\varepsilon_2$, $t\ge t_1$ and $|\xi|$ large, depending on $t$, the right side
is at most $\frac12d_1\varepsilon m(\xi)$, where we decrease $\varepsilon_2$. Hence
$\|F(\sigma,\xi,\cdot)-\varrho M_p\|_{L^1_z}\ge\frac12d_1\varepsilon m(\xi)$, and we divide by
$\varrho\le C\varepsilon m(\xi)$.
\end{proof}

\subsection{The thermalization front}\label{ssec:front}
\begin{proof}[Proof of Theorem~\ref{thm:front}]
\emph{Step 1: the equation at fixed $v$.} Besides $\|\cdot\|_X$ we use the weaker norm
$\|\psi\|_{X'}=\sup_x\br x^4e^{\bar q|x|^2}|\psi(x)|$. Let
\[
\varphi(t,x,v)=\frac{f^\#(t,x,v)}{\varepsilon m(v)},\qquad s(t,v)=\varepsilon m(v)\Theta(t) .
\]
By Lemma~\ref{lem:early} for $t\le T_0$ and by the proof of \eqref{eq:sharpdiff} for $t\ge T_0$
there are $\bar q\in(0,q/8]$ and $C$ with
\begin{equation}\label{eq:phibd}
0\le\varphi(t,x,v)\le C\br x^{-4}e^{-2\bar q|x|^2}\qquad(t\ge0),
\end{equation}
where we decrease $\bar q$ to absorb the factor $e^{K|x|/t}$, $t\ge T_0$. The function $\varphi$ is
continuous, since the data are continuous and since on short intervals of time $f^\#$ is the uniform
limit of the iterates in Lemmas~\ref{lem:early} and \ref{lem:loc}, which are continuous by dominated
convergence. In the collision integral at the point
$(t,x+tv,v)$ we use the variables $x_*=x+t(v-v_*)$ and $-\sigma$ in place of $v_*$ and $\sigma$.
With $x'$, $x'_*$ defined by $x$, $x_*$, $\sigma$ as $v'$, $v'_*$ by $v$, $v_*$, $\sigma$, and
with
\[
v_a=v+\frac{x-x_a}t,\qquad\mu_a=\frac{m(v_a)}{m(v)},\qquad x_a\in\{x_*,x',x'_*\},
\]
we obtain $\partial_t\varphi=\varepsilon m(v)t^{-(3+\gamma)}\mathcal A$ for $t>0$, where
\[
\mathcal A(t,x,v)=\iint B(x-x_*,\sigma)\big(\mu'\varphi(t,x',v')\,\mu'_*\varphi(t,x'_*,v'_*)
-\varphi(t,x,v)\,\mu_*\varphi(t,x_*,v_*)\big)\rd\sigma\rd x_* .
\]
For continuity at $t>0$ we integrate in $x-x_*$ and $\sigma$, so that the argument of
$b$ is fixed. Now the continuity of $\varphi$, \eqref{eq:phibd}, \eqref{eq:mubd} below
and dominated convergence give the continuity of $\mathcal A$. Thus the equation holds
at every $(x,v)$.
For $t\ge1$ we have $\Theta'(t)=t^{-(3+\gamma)}$, so
$\partial_t\varphi=\partial_ts(t,v)\,\mathcal A$. By (E1), $\mu_a\le e^{K|x-x_a|/t}$. Since
$|x'|^2+|x'_*|^2=|x|^2+|x_*|^2$, for every $\delta>0$ and $t\ge\delta$
\begin{equation}\label{eq:mubd}
\mu'\mu'_*+\mu_*\le2e^{4K(|x|+|x_*|)/t}\le C_\delta e^{\frac{\bar q}2(|x|^2+|x_*|^2)} .
\end{equation}

\emph{Step 2: the time $T_0$.} We show that $\|\varphi(T_0,\cdot,v)-G_*\|_{X'}\to0$ as
$|v|\to\infty$. By (E3) and the bounds in (E1), (E2) this holds for
$\varphi(0,\cdot,v)=M_{p_0(v)}+g_0(\cdot,v)$, since the convergence is locally uniform and
$\bar q<q$. By Lemma~\ref{lem:early}(ii) the collisions on $[0,\delta]$ change $\varphi$ by at most
$C\varepsilon\delta$ in $X'$. For $t\in[\delta,T_0]$ we have $\|\mathcal A\|_{X'}\le C_\delta$ by
\eqref{eq:phibd}, \eqref{eq:mubd} and Lemma~\ref{lem:ptw}, so the collisions on $[\delta,T_0]$
contribute at most $C_\delta\varepsilon m(v)T_0$, which tends to $0$. As $\delta$ is
arbitrary, the claim follows. In particular $0\le G_*\le C\br x^{-4}e^{-2\bar q|x|^2}$.

\emph{Step 3: comparison with \eqref{eq:homG}.} By Lemma~\ref{lem:ptw}, $Q$ is a bounded bilinear
map in $X$. So \eqref{eq:homG} has a unique maximal solution $G\in C^1([0,S_*);X)$. Let $0<S<S_*$,
and let $\kappa>0$ with $(1+\kappa)S<S_*$. On $[0,(1+\kappa)S]$ the norms of $G$ and $\partial_sG$
in $X$ are bounded, and these bounds remain valid if $\kappa$ decreases.

For $t\ge T_0$ and $s(t,v)\le(1+\kappa)S$ let
$\delta(t,v)=\|\varphi(t,\cdot,v)-G(s(t,v))\|_{X'}$, and let
\[
\lambda_\rho(\tau)=\sup\{\delta(t,v):\ |v|\ge\rho,\ t\ge T_0,\ s(t,v)\le\tau\},\qquad
\lambda(\tau)=\lim_{\rho\to\infty}\lambda_\rho(\tau).
\]
We set $\lambda_\rho(0)=\lambda(0)=0$ for the empty set. These functions are bounded
by a constant $C$, which may depend on $S$, and nondecreasing in $\tau$,
and $\lambda_\rho$ is nonincreasing in $\rho$. Let $R\ge1$, $|v|\ge\rho$, $t\ge T_0$ and
$s(t,v)\le S$. The constants $C$ below do not depend on $R$, $\rho$ and $\kappa$. We write the
difference $\mathcal A(t,x,v)-Q(G,G)(s(t,v),x)$ as one integral over $x_*$, $\sigma$ and split it
into the parts
with $\max\{|x|,|x_*|\}\le R$ and $>R$. In the first part $|x_a|\le2R$ and
$|v_a-v|\le3R/T_0\le3R$. We denote by $o_\rho(1)$ a quantity which tends to $0$ as
$\rho\to\infty$ for fixed $R$ and $S$. By (E3),
\[
\sup_{|w|\le3R}\Big|\frac{m(v+w)}{m(v)}-1\Big|\le o_\rho(1) .
\]
So $s(t,v_a)=\mu_as(t,v)=(1+o_\rho(1))s(t,v)$, which is at most $(1+\kappa)S$ for $\rho$ large,
and by the Lipschitz continuity of $G$,
\[
|\varphi(t,x_a,v_a)-G(s(t,v),x_a)|\le\big(\delta(t,v_a)+o_\rho(1)\big)\br{x_a}^{-4}
e^{-\bar q|x_a|^2} .
\]
We put $\omega=o_\rho(1)+\sup_{|w|\le3R}\delta(t,v+w)$. Hence the difference of the integrands in
the first part is at most $C\omega B$ times the sum of
$\br{x'}^{-4}\br{x'_*}^{-4}e^{-\bar q(|x'|^2+|x'_*|^2)}$ and of the corresponding expression with
$x$, $x_*$. In the second part
\eqref{eq:phibd}, \eqref{eq:mubd} and the bound of $G$ in $X$ imply the same bound with
$\omega=e^{-\bar qR^2/2}$. By Lemma~\ref{lem:ptw}
\[
\|\mathcal A(t,\cdot,v)-Q(G,G)(s(t,v))\|_{X'}\le C\Big(o_\rho(1)+e^{-\bar qR^2/2}
+\sup_{|w|\le3R}\delta(t,v+w)\Big).
\]
We integrate $\partial_t(\varphi-G(s(t,v)))=\partial_ts\,(\mathcal A-Q(G,G))$ over $[T_0,t]$, use
$s$ as the variable, and use Step 2 and $s(T_0,v)\to0$ for the initial value. If
$s(t,v)=s'$, then $s(t,v+w)\le(1+\kappa)s'$ for $\rho$ large. So for $\tau\le S$
\[
\lambda_\rho(\tau)\le o_\rho(1)+Ce^{-\bar qR^2/2}+C\int_0^\tau
\lambda_{\rho-3R}\big((1+\kappa)s'\big)\rd s' .
\]
Here we let first $\rho\to\infty$, for fixed $\kappa$ and $R$, and then $\kappa\to0$ and
$R\to\infty$. Since the monotone function $\lambda$ is
continuous almost everywhere, we obtain $\lambda(\tau)\le C\int_0^\tau\lambda\rd s'$ on $[0,S]$.
Hence $\lambda=0$ on $[0,S]$.

For $s\in[0,S]$ and $|v|$ large there is $t=t(v)\ge T_0$ with $s(t,v)=\max\{s,s(T_0,v)\}$, since
$\Theta$ is unbounded for $\gamma\le-2$. So $G(s)=\lim_{|v|\to\infty}\varphi(t(v),\cdot,v)$ in $X'$,
and \eqref{eq:phibd} bounds $G(s)$ in $X$ by a constant which does not depend on $S$. Hence
$S_*=\infty$, and $G$ is bounded in $X$.

\emph{Step 4: \eqref{eq:front}.} We have
\[
\frac{F(\sigma,\xi,z)}{\varepsilon m(\xi)}=\frac{m(\xi-z/t)}{m(\xi)}\,\varphi(t,z,\xi-z/t) .
\]
For $|z|\le R$ the right side differs from $G(\varepsilon m(\xi)\Theta(t),z)$ by a quantity which
tends to $0$ uniformly on the set in \eqref{eq:front} as $\rho\to\infty$, by $\lambda=0$ for some
$S'>S$ in place of $S$. The integrals over $|z|\ge R$ are small for $R$ large, by \eqref{eq:phibd}
and $m(\xi-z/t)\le e^{K|z|/T_0}m(\xi)$. This proves \eqref{eq:front}.

\emph{Step 5: the limit of the parameters and the decay of $\Phi_*$.} Let $s>0$ be fixed, and let
$|\xi|\to\infty$ with $t=t(\xi)$ such that $\varepsilon m(\xi)\Theta(t)=s$. Then $t\to\infty$. The
convergence in Step 4 holds also with the weight $\br z^2$ in $L^1$. So the mass, the mean velocity
and the temperature of the leaf converge: $\varrho/(\varepsilon m(\xi))\to\varrho_*$ and
$p(\sigma,\xi)\to\hat p$, since the
moments of $G(s)$ are those of $G_*$. Consequently
$\|\varrho g(\sigma,\xi,\cdot)\|_{L^1_z}/(\varepsilon m(\xi))\to\Phi_*(s)$. In
Theorem~\ref{thm:relax2} the clock of the leaf is at least $cs$ for $|\xi|$ large, and
$\varrho_0(\xi)t_*^{|\gamma|-1}\ge
c\,\varepsilon m(\xi)t_*^{|\gamma|-1}\to\infty$, because the part of $\varepsilon m(\xi)\Theta$ up
to the time $t_*$ is at least $cs$ and $\Theta(t_*)\le Ct_*^{|\gamma|-2}(1+\log t_*)$. Hence
$\Phi_*(s)\le Ce^{-cs^{\beta_\gamma}}$. For $s\le1$ this is clear.

\emph{Step 6: \eqref{eq:frontlim}.} By the proof of Theorem~\ref{thm:L1rate}(i) and the reverse
triangle inequality
\[
\mathcal R(t)=\int\varrho\|g\|_{L^1_z}\rd\xi+O(\varepsilon/t) .
\]
Let $\mathsf L=(c_0\varepsilon\Theta(t))^{1/P}$ and $\xi=\mathsf Ly$. For every $y\ne0$ we have
$\mathsf L^Pm(\mathsf Ly)\to c_0|y|^{-P}$ and
$\varepsilon m(\mathsf Ly)\Theta(t)\to|y|^{-P}$ as $t\to\infty$. By Step 5, with \eqref{eq:front}
on a neighborhood of $s=|y|^{-P}$,
\[
\varepsilon^{-1}\mathsf L^P\,\varrho\|g\|_{L^1_z}\big|_{\xi=\mathsf Ly}\to
c_0|y|^{-P}\Phi_*(|y|^{-P}) .
\]
By the proof of Theorem~\ref{thm:L1rate}(i), $\varrho\|g\|_{L^1_z}$ is at most
$C\varepsilon\br\xi^{-P}\exp(-c(\varepsilon\Theta(t)\br\xi^{-P})^{\beta_\gamma})$ for $t$ large,
where $\Theta(t)\le2\int_{T_0}^t\tau^{|\gamma|-3}\rd\tau$, plus a term whose
integral over $\xi$ is at most $C\varepsilon t^{-1/5}(1+\log t)$, respectively $C\varepsilon/t$ if
$\gamma<-2$. After multiplication with
$\varepsilon^{-1}\mathsf L^{P-3}$ the integral of the second term tends to $0$, as
$(|\gamma|-2)\frac{P-3}P<1$. After the substitution the first one is at most
$C|y|^{-P}\exp(-c|y|^{-P\beta_\gamma})$ for $|y|\ge1/\mathsf L$. For $|y|\le1/\mathsf L$ it is at
most $C\mathsf L^Pe^{-c\mathsf L^{P\beta_\gamma}}$, and the integral over this set tends to $0$.
Since $P>3$,
the bound is integrable. We apply dominated convergence to the minimum of the function and of this
bound. The rest is at most the second term, whose contribution tends to $0$. Hence
\[
\varepsilon^{-1}\mathsf L^{P-3}\mathcal R(t)\to c_0\int_{\R^3}|y|^{-P}\Phi_*(|y|^{-P})\rd y
=\frac{4\pi c_0}P\int_0^\infty s^{-3/P}\Phi_*(s)\rd s ,
\]
where $s=|y|^{-P}$. The last integral is finite by the decay of $\Phi_*$ and since $P>3$.
We divide by $c_0^{(P-3)/P}$ and obtain \eqref{eq:frontlim}. The equation
\eqref{eq:homG} does not contain $\varepsilon$, so neither does $\Lambda_*$. If $G_*$ is a multiple
of
a Maxwellian, then $G$ is constant and $\Phi_*=0$. Otherwise $\Phi_*(0)>0$, and $\Phi_*$ is
continuous, so $\Lambda_*>0$.
\end{proof}

\begin{remark}\label{rem:front}
(1) The leaves with $|\xi|\ll(\varepsilon\Theta(t))^{1/P}$ are thermalized at the time $t$, and
those with $|\xi|\gg(\varepsilon\Theta(t))^{1/P}$ have the profile of the data. By
\eqref{eq:front} the transition between the two regimes is described by the homogeneous Boltzmann
equation with the
initial value $G_*$, in the clock $s=c_0\varepsilon|\xi|^{-P}\Theta(t)$. The front is at
$|\xi|\sim(\varepsilon t^{|\gamma|-2})^{1/P}$ if $\gamma<-2$, and at
$|\xi|\sim(\varepsilon\log t)^{1/P}$ if $\gamma=-2$.

(2) Under (E3) the hypothesis of Theorem~\ref{thm:L1rate}(ii) holds if and only if $G_*$ is not a
multiple of a Maxwellian. If $G_*$ is such a multiple, then \eqref{eq:frontlim} implies that
$\mathcal R(t)$ is of smaller order than the bound in \eqref{eq:L1up} as $t\to\infty$.
\end{remark}

\subsection{Lower bounds for the relaxation of a leaf}\label{ssec:lower}
\begin{proof}[Proof of Theorem~\ref{thm:lower}]
The gain term is nonnegative, and $\nu[F]=b_1\Phi*F$. So along the characteristics, for almost every
$(\xi,z)$,
\begin{equation}\label{eq:lossbd}
F(\sigma,\xi,z)\ge F_0\big(\xi+(\sigma-\sigma_0)z,z\big)\exp\Big(-\int_{\sigma_0}^\sigma\hat\nu
(\sigma')\,\nu[F]\big(\sigma',\xi+(\sigma-\sigma')z,z\big)\rd\sigma'\Big) .
\end{equation}
By Theorem~\ref{thm:main}(i), $F(\sigma',\xi',\cdot)\le C\varrho(\sigma',\xi')\br\cdot^{-4}$, so
Lemma~\ref{lem:conv} implies $\nu[F](\sigma',\xi',z)\le C\varrho(\sigma',\xi')\br z^\gamma$. Let
$t'=-1/\sigma'$ and $|z|\ge1$.
We
have
$0\le\sigma-\sigma'\le1/t'$. For $t'\ge|z|$ the points $\xi$ and $\xi+(\sigma-\sigma')z$ have
distance at most $1$, so $\varrho(\sigma',\xi+(\sigma-\sigma')z)\le C\varrho(\sigma',\xi)$. This
part of the integral in \eqref{eq:lossbd} is at most $C\br z^\gamma s$. For $t'\le|z|$ we use
$\varrho\le C\varrho_+$. This part is at most
\[
C\varrho_+\br z^\gamma\int_1^{|z|}(t')^{|\gamma|-3}\rd t'\le C\br z^{\gamma+|\gamma|-2}(1+\log|z|)
\le C .
\]
Moreover $\varrho_0(\xi+(\sigma-\sigma_0)z)\ge e^{-K|z|/T_0}\varrho_0(\xi)$ and
$\varrho(\sigma,\xi)\le C\varrho_0(\xi)$.
Since $\varrho$ and $s$ are continuous in $\xi$, and $\xi\mapsto F(\sigma,\xi,\cdot)$ is
continuous with values in $L^2_z$, it follows for every $\xi$ and almost every
$z\in\Gamma$, $|z|\ge R_1$, that
\begin{equation}\label{eq:lowpt}
\varrho^{-1}F(\sigma,\xi,z)\ge c\exp\big(-q_1|z|^2-C|z|-Cs\br z^\gamma\big) .
\end{equation}
Now let $\xi$ be as in the statement, $A\ge1$, $\rho^2=A(1+s)^{\beta_\gamma}$ and $z\in\Gamma$ with
$\rho\le|z|\le\rho+1$. Since $1-\frac{|\gamma|}2\beta_\gamma=\beta_\gamma$, we have
$s\br z^\gamma\le A^{-|\gamma|/2}(1+s)^{\beta_\gamma}\le(1+s)^{\beta_\gamma}$. With
$\theta=\theta(\sigma,\xi)$ and
$q_1\le\frac{1-\epsilon}{2\theta}$ the quotient of $M_p(z)$ and of the right side of
\eqref{eq:lowpt} is at most
\[
C\exp\Big(-\frac{\epsilon}{2\theta}\rho^2+C\rho+C(1+s)^{\beta_\gamma}\Big)
\le C\exp\Big(-\big(cA-CA^{1/2}-C\big)(1+s)^{\beta_\gamma}\Big) ,
\]
where $c$ depends on $\epsilon$. For $A$ large, depending on $\epsilon$, $R_1$ and the other
constants, this is at most $\frac12$ and $\rho\ge R_1$. So on this set
\[
\varrho^{-1}F-M_p\ge\tfrac12\varrho^{-1}F\ge ce^{-C(1+s)^{\beta_\gamma}} ,
\]
and since the measure of the set is bounded from below, \eqref{eq:lower} follows.

Let $\gamma=-2$. Then $\beta_\gamma=\frac12$ and $s=\int_{T_0}^t\varrho(\tau,\xi)\tau^{-1}\rd\tau$
is comparable to $\varrho_0(\xi)\log(t/T_0)$, so \eqref{eq:lower} implies the first bound in
\eqref{eq:twosided}. The second one follows from Theorem~\ref{thm:relax2}, since the last term in
\eqref{eq:relax2} is at most $C\varrho_0(\xi)^{-1}t^{-1/5}$, which is at most
$C_\xi e^{-c(\varrho_0(\xi)\log t)^{1/2}}$, and since
$(\log t)^{1/2}\le(\log(t/T_0))^{1/2}+(\log T_0)^{1/2}$.
\end{proof}

\begin{remark}\label{rem:lower}
(1) For $\gamma=-2$ the leaves in Theorem~\ref{thm:lower} approach the Maxwellians more slowly than
any negative power of $t$, and the second term in \eqref{eq:relax2}, which is at most
$C_\xi t^{-1/5}$, is negligible. In particular $t\|g\|_{L^1_z}\to\infty$, so for $\gamma=-2$ there
is no analogue of Theorem~\ref{thm:profile} for these data.
For $\gamma<-2$ the first term in \eqref{eq:relax2} is
negligible on a fixed leaf as $t\to\infty$, and \eqref{eq:lower} shows that its exponent is sharp in
the range of times in which it is larger than the second one.

(2) The proof uses only the loss term. It applies to \eqref{eq:homG}, since $G$ is bounded in $X$
and therefore $\nu[G(s)]\le C\br\cdot^\gamma$ for all $s$: if
$G_*(x)\ge c_1e^{-q_1|x|^2}$ for $x\in\Gamma$, $|x|\ge R_1$, with $2q_1$ smaller than the inverse
temperature of $G_*$, then $\Phi_*(s)\ge ce^{-Cs^{\beta_\gamma}}$ in Theorem~\ref{thm:front}.
\end{remark}

\subsection{General profiles: reduction to the homogeneous equation}\label{sec:reduction}
\begin{proof}[Proof of Theorem~\ref{thm:reduction}]
\emph{Step 1: preparation.} Let $\varphi=f^\#/(\varepsilon m)$ and $s(t,v)=\varepsilon
m(v)\Theta(t)$, which is at most $S$ for $t\le t_\varepsilon(S)$ and all $v$. The norm $|f|_{(t)}$
of Subsection~\ref{sec:t0} with $q'$ in place of $q$ is
$\varepsilon\sup_v\|\varphi(t,\cdot,v)\|_{q'}$. By Lemma~\ref{lem:early}(ii), whose proof uses
only the bounds of $m$ and $P>1$, the maps $(f_1,f_2)\mapsto Q^\pm(f_1,f_2)$ are bounded in this
norm, uniformly in $t$. So the iteration in the proof of Lemma~\ref{lem:early}(iii), without
derivatives, yields a solution $f\ge0$ in this class on an interval of time whose length depends
only on a bound of the norm at the initial time. By the Gronwall lemma it is unique. Hence it can
be continued as long as
\[
E(t)=\sup_v\delta(t,v),\qquad\delta(t,v)=\big\|\varphi(t,\cdot,v)-G_v(s(t,v))\big\|_{q'} ,
\]
is bounded, since $\|G_v(s)\|_{q'}\le A$. The functions $\varphi(t,\cdot,\cdot)$ are continuous,
as uniform limits on compact sets of continuous iterates. By Lemma~\ref{lem:early}(ii) and the
bound of $\partial_sG_v$ in $X_{q_*}$, both $\varphi(t,\cdot,v)$ and $G_v(s(t,v))$ are locally
Lipschitz in $t$ with values in $X_{q'}$, uniformly in $v$, so $E$ is continuous in $t$. For the
uniqueness in the class of the theorem we apply the Gronwall lemma in the norm with
$\min\{q',q''\}$ in place of $q'$. Since $E(0)=0$, it is sufficient to prove the bound
\eqref{eq:reduction} on every interval $[0,t_1]$, $t_1\le t_\varepsilon(S)$, on which $E\le1$,
with a constant $C$ which does not depend on $t_1$. In the following $C$ may depend on $S$ and
$A$.

For $t\le1$ we have $\|\varphi(t,\cdot,v)-G_0(\cdot,v)\|_{q'}\le C\varepsilon$ by
Lemma~\ref{lem:early}(ii), and $\|G_v(s(t,v))-G_0(\cdot,v)\|_{q'}\le C\varepsilon$, since
$\partial_sG_v$ is bounded in $X_{q_*}$ and $s(t,v)\le C\varepsilon$. So $E(t)\le C\varepsilon$
for $t\le1$.

By the Lipschitz bound of $G_0$ in $v$, the boundedness of $Q$ in $X_{q_*}$ and the Gronwall
lemma,
\begin{equation}\label{eq:Gvlip}
\|G_v(s)-G_{v'}(s')\|_{q_*}\le C\big(|v-v'|+|s-s'|\big)\qquad(s,s'\in[0,S]).
\end{equation}

\emph{Step 2: the equation for $t\ge1$.} With the notation in Step 1 of the proof of
Theorem~\ref{thm:front} we have $\partial_t\varphi=\varepsilon m(v)t^{-(3+\gamma)}\mathcal A$, and
$\partial_tG_v(s(t,v))=\varepsilon m(v)t^{-(3+\gamma)}Q(G_v,G_v)(s(t,v))$. For
$x_a\in\{x,x_*,x',x'_*\}$ let $v_a=v+(x-x_a)/t$, $\mu_a=m(v_a)/m(v)$,
\[
\varphi_a=\varphi(t,x_a,v_a),\qquad\Gamma_a=G_{v_a}(s(t,v_a))(x_a),\qquad
G_a=G_v(s(t,v))(x_a) .
\]
Then
\begin{align*}
m(v)\big(\mathcal A-Q(G_v,G_v)\big)&=\iint B(x-x_*,\sigma)\big(\mathcal D'-\mathcal D\big)
\rd\sigma\rd x_* ,\\
\mathcal D'&=m(v)\mu'\mu'_*\big(\varphi'\varphi'_*-\Gamma'\Gamma'_*\big)
+m(v)\big(\mu'\mu'_*\Gamma'\Gamma'_*-G'G'_*\big),
\end{align*}
and $\mathcal D$ is the corresponding expression with $x$, $x_*$ in place of $x'$, $x'_*$, where
$v_a=v$ and $\mu_a=1$ for $x_a=x$.

\emph{The first part of $\mathcal D'$.} The velocities $v'$, $v'_*$, that is $v_a$ for $x_a=x'$,
$x'_*$, are the velocities after a collision of $v$ and $v_*$. So $|v'|^2+|v'_*|^2=|v|^2+|v_*|^2$,
and one of $|v'|$, $|v'_*|$ is at least $|v|/\sqrt2$. Hence
\[
m(v)\mu'\mu'_*=\frac{m(v')m(v'_*)}{m(v)}\le C,\qquad m(v)\mu_*=m(v_*)\le C .
\]
Since $E\le1$ and $|\Gamma_a|\le A\br{x_a}^{-4}e^{-q'|x_a|^2}$,
\[
|\varphi'\varphi'_*-\Gamma'\Gamma'_*|\le CE(t)\br{x'}^{-4}\br{x'_*}^{-4}
e^{-q'(|x'|^2+|x'_*|^2)} .
\]
The first part of $\mathcal D$ has the same bound with $x$, $x_*$.

\emph{The second part.} We have $|v_a-v|\le C(|x|+|x_*|)/t$, since
$|x'|^2+|x'_*|^2=|x|^2+|x_*|^2$. So $|\log\mu_a|\le C(|x|+|x_*|)/t$,
$|\mu_a-1|\le|\log\mu_a|e^{|\log\mu_a|}$ and $|s(t,v_a)-s(t,v)|=s(t,v)|\mu_a-1|\le S|\mu_a-1|$.
Both clocks are at most $S$. With \eqref{eq:Gvlip}, for $t\ge1$,
\begin{align*}
m(v)\big|\mu'\mu'_*\Gamma'\Gamma'_*-G'G'_*\big|
&\le\frac Ct\,e^{C(|x|+|x_*|)}\br{x'}^{-4}\br{x'_*}^{-4}e^{-q_*(|x'|^2+|x'_*|^2)}\\
&\le\frac{C}t\,\br{x'}^{-4}\br{x'_*}^{-4}e^{-q'(|x'|^2+|x'_*|^2)} ,
\end{align*}
where we use $q'<q_*$ and once more the conservation of $|x|^2+|x_*|^2$. The second part of
$\mathcal D$ is treated in the same way.

\emph{Step 3: conclusion.} By Lemma~\ref{lem:ptw} with $q_*$ there replaced by $q'$,
\[
m(v)\big\|\mathcal A-Q(G_v,G_v)(s(t,v))\big\|_{q'}\le C\Big(E(t)+\frac1t\Big)\qquad(1\le t\le t_1).
\]
We integrate in $t$ and take the supremum over $v$. Since $\Theta'(t)=t^{|\gamma|-3}$ for $t\ge1$,
\[
E(t)\le C\varepsilon+C\varepsilon\int_1^t\tau^{|\gamma|-4}\rd\tau+
C\varepsilon\int_1^t\Theta'(\tau)E(\tau)\rd\tau .
\]
The first integral is bounded since $|\gamma|<3$, and $\varepsilon\Theta(t)\le S/\bar m$. By the
Gronwall lemma $E(t)\le C\varepsilon$ on $[0,t_1]$ with a constant which depends on $S$. For
$\varepsilon\le\varepsilon_S$ this is at most $\frac12$, so the interval with $E\le1$ is
$[0,t_\varepsilon(S)]$.
\end{proof}

\begin{cor}\label{cor:reduction}
Suppose that for every $S>0$ the hypothesis of Theorem~\ref{thm:reduction} holds with some
$A=A(S)$, and that $\int G_0(x,v)\rd x>0$ for all $v$. For $\xi\in\R^3$ let $\varrho_\xi$, $p_\xi$
be the mass and the mean velocity and temperature of the function $x\mapsto G_0(x,\xi)$. Let
$f_\varepsilon$ be the solution of Theorem~\ref{thm:reduction}, which by the uniqueness does not
depend on $S$, and let $F$ be its leaf function. We denote by $(\varrho,p)$ the parameters of $F$,
which are defined where $\varrho>0$.

(i) For $s>0$ let $t=t(\varepsilon,s,\xi)$ be the time with $\varepsilon m(\xi)\Theta(t)=s$. Then,
locally uniformly in $\xi$ and in $s\in(0,\infty)$,
\[
\frac{F(-1/t,\xi,\cdot)}{\varepsilon m(\xi)}\to G_\xi(s)\quad\text{in }L^1,\qquad
\varrho^{-1}F-M_p\to\varrho_\xi^{-1}G_\xi(s)-M_{p_\xi}\quad\text{in }L^1\qquad(\varepsilon\to0).
\]
In particular $\varrho>0$ at these points for $\varepsilon$ small.

(ii) For every $\xi$ the following two statements are equivalent.
\begin{itemize}
\item[(a)] The solution $G_\xi$ of the homogeneous equation converges in $L^1$ to the Maxwellian
with the same moments, that is, $\|G_\xi(s)-\varrho_\xi M_{p_\xi}\|_{L^1}\to0$ as $s\to\infty$.
\item[(b)] The leaf $\xi$ thermalizes for small amplitude in the following sense:
\[
\lim_{s\to\infty}\ \lim_{\varepsilon\to0}\
\big\|\varrho^{-1}F-M_p\big\|_{L^1_z}\Big|_{t=t(\varepsilon,s,\xi)}=0 .
\]
\end{itemize}
\end{cor}
\begin{proof}
(i) We have $F(-1/t,\xi,z)/(\varepsilon m(\xi))=\frac{m(\xi-z/t)}{m(\xi)}\varphi(t,z,\xi-z/t)$.
For $\xi$ and $s$ in compact sets we take $S=\sup s\,\bar m/m(\xi)$, so that $t\le
t_\varepsilon(S)$. By \eqref{eq:reduction}, \eqref{eq:Gvlip} and the bound of $\nabla\log m$ the
right side differs from $G_\xi(s)(z)$ by at most $C(\varepsilon+\frac1t)e^{C|z|/t}\br
z^{-4}e^{-q'|z|^2}\br z$, and $t\to\infty$ uniformly as $\varepsilon\to0$. This implies the
convergence in $L^1$ with the weight $\br z^2$. So the moments of the leaf against $1$, $z$,
$|z|^2$, divided by $\varepsilon m(\xi)$, converge to those of $G_\xi(s)$. These are the moments
of $G_0(\cdot,\xi)$, since $Q(G_\xi,G_\xi)$ has vanishing moments. By the assumptions on $G_0$ the
functions $\varrho_\xi$, $p_\xi$ are continuous in $\xi$. Moreover $\varrho_\xi>0$, and the
temperature is positive since $G_0(\cdot,\xi)$ is a function which is not $0$. So for $\xi$ in a
compact set $\varrho_\xi$ and the temperature are bounded from below by positive constants. Hence
$\varrho>0$ for $\varepsilon$ small, $p\to p_\xi$, and the second convergence follows.

(ii) By (i) the inner limit in (b) exists and is equal to $\varrho_\xi^{-1}\|G_\xi(s)-\varrho_\xi
M_{p_\xi}\|_{L^1}$.
\end{proof}

\begin{remark}\label{rem:reduction}
(1) The mechanism is the following. For small $\varepsilon$ a clock of order one requires a large
time $t$, and at this time only molecules whose velocities differ by $O(1/t)$ collide. So the
leaves decouple, although they are far from equilibrium.

(2) For $S$ small, depending on $K$, $\gamma$ and $b$, the hypothesis of
Theorem~\ref{thm:reduction} holds for all data of the form \eqref{eq:gendata}, since
$\|G_0(\cdot,v)\|_{q_*}\le K$ and since the constant in Lemma~\ref{lem:ptw} does not depend on the
exponent. For the data in Subsection~\ref{ssec:datat0} it holds for every $S$ and some $q_*>0$, if
$\eta_0$ is small. Indeed, for fixed $v$ the function $F_0(\xi,z)=G_0(z,v)$, which does not depend
on $\xi$, is well-prepared with $\eta=C\eta_0$, if we decrease $q$. By the uniqueness the solution
in Theorem~\ref{thm:main} with these data does not depend on $\xi$. So it is equal to $G_v$ in the
clock $\int_{T_0}^t\tau^{|\gamma|-3}\rd\tau$, which is unbounded, and it is bounded in $X_{q_*}$
uniformly in $v$ for $q_*$ small. For $\gamma$ close to $-2$ and smooth profiles this holds for
every $S$ by Theorem~\ref{h:thm:B2}. For general profiles and a fixed $\gamma\in(-3,-2)$ we do
not know
whether the solutions of \eqref{eq:Gv} exist for all $s$ in a space $X_{q_*}$.

(3) The order of the limits in (b) cannot be changed in our proof. Theorem~\ref{thm:reduction}
describes the leaves up to a fixed value of the clock, and it contains no statement for fixed
$\varepsilon$ and $t\to\infty$.
\end{remark}

\subsection{Thermalization for profiles in the basin of the Maxwellians}\label{sec:basin}
In this subsection we prove Theorem~\ref{thm:basin} and Corollary~\ref{cor:basin}. If $m$ decays,
the leaves reach the neighborhood of the Maxwellians at different times, and there is no time at
which the solution is well-prepared. We replace the leaves whose clock is less than a large number
$S$ by Maxwellians. The new function solves \eqref{eq:leaf} with a source which is small in
$L^1_\sigma$, and the estimates of Subsection~\ref{sec:large} apply to it.

\emph{Notation.} In this subsection $s=s(\sigma,\xi)=\varepsilon m(\xi)\Theta(t)$, and
$\mathsf r=\varepsilon m\hat\nu=\partial_\sigma s$ for $t\ge1$. We may increase $\theta_+$ and
decrease $\theta_-$ slightly. We fix
$q_b<\min\{\frac12q_*,\frac1{4\theta_+}\}$ and $0<q_E<q_b$, and $w=e^{q(\sigma)|z|^2}$ with
$q(\sigma)=q_E-\kappa(\sigma-\sigma_0)$ is the weight of the previous subsections for the exponent
$q_E$. The constant $\kappa$ and the side $r_0$ of the cells are those of Theorem~\ref{thm:mainA}
for the constants $\theta_\pm$, $U$, $\varrho_+$, and a constant $K$ which depends on the $K_k$,
$k\le N+2$. They do not depend on the number $S$ below, and we may assume $K_1r_0\le\frac12$.
Constants $C$ do not depend on $S$ and $\varepsilon$, constants $C(S)$ do not depend on
$\varepsilon$, and $\mathsf k$ denotes a number which depends only on $N$. We write
$M^{\rm st}(\xi,z)=\varepsilon m(\xi)\varrho_\xi M_{p_\xi}(z)$ and $\hat G(\sigma,\xi,z)=\varepsilon
m(\xi)G_\xi(s(\sigma,\xi))(z)$.

\subsubsection{The homogeneous solutions}
\begin{lem}\label{lem:Gdecay}
Let (B1), (B2) hold and $y_\alpha(v,s)=\partial_v^\alpha(G_v(s)-\varrho_vM_{p_v})$. For
$|\alpha|\le N+1$ there are $c,C>0$ with
\[
\|e^{q_b|x|^2}y_\alpha(v,s)\|_{L^2_x}\le Ce^{-cs^{\beta_\gamma}},\qquad
\|\partial_v^\alpha G_v(s)\|_{q_b}\le C\qquad(s\ge0,\ v\in\R^3).
\]
Consequently, for $|\alpha|\le N+1$ and $\hat h_\alpha=(\varepsilon
m)^{-1}\partial_\xi^\alpha(\hat G-M^{\rm st})$,
\begin{equation}\label{eq:hatdecay}
|\hat h_\alpha|_{q_b}\le C(1+s)^{\mathsf k}e^{-cs^{\beta_\gamma}},\qquad
\|(\varepsilon m)^{-1}\partial_\xi^\alpha\hat G\|_{q_b}\le C(1+s)^{\mathsf k} .
\end{equation}
\end{lem}
\begin{proof}
\emph{Order $0$.} By (B1), $\varrho_v\le C$ and $|u_v|\le C$. By (B2) a subsequence of $G_v(s)$
converges almost everywhere to $\varrho_vM_{p_v}$ as $s\to\infty$. So
$\|\varrho_vM_{p_v}\|_{q_*}\le A_0$ and $\|y_0\|_{q_*}\le2A_0$. By (B2), $2q_b\le q_*$ and
$\|e^{q_b|x|^2}y_0\|_{L^2}^2\le\|y_0\|_{q_*}\|y_0\|_{L^1}$, the norm in $L^2$ tends to $0$
uniformly in $v$, while the pointwise norm stays bounded. For $s_1$ large the function $G_v(s_1)$,
considered as a leaf function which does not depend on $\xi$, is well-prepared in $L^2$ with a
bound $A$ and $\eta\le\frac12c_0A^{-\mathsf m}$. If the datum vanishes somewhere,
we apply Theorem~\ref{thm:mainA} first to
$(1-\epsilon)G_v(s_1)+\epsilon\varrho_vM_{p_v}$. The moments are unchanged and
the micro part is multiplied by $1-\epsilon$. The estimates pass to $G_v$ as
$\epsilon\to0$ on each bounded clock interval by continuous dependence in $X_{q_*}$,
since $G_v$ is bounded there by (B2). In the estimate with initial time $T_0$ we let
$T_0\to\infty$ at a fixed value of the clock. Then the last term in \eqref{eq:relax} tends to $0$,
and we obtain the first bound for $\alpha=0$. We use here an exponent between $q_b$ and
$\min\{\frac12q_*,\frac1{4\theta_+}\}$ for the data, so that the bound holds with $q_b$.
In the induction below we may likewise use any intermediate exponent for the lower orders.

\emph{Order $|\alpha|\ge1$.} The derivatives exist and are bounded in $X_{q_*}$ for bounded $s$,
since the equation is an ordinary differential equation with a bounded bilinear map. The moments
of $G_v(s)$ do not depend on $s$, so $y_\alpha$ has vanishing moments. We differentiate
$\partial_sG_v=Q(G_v,G_v)$ and subtract $\partial_v^\alpha
Q(\varrho_vM_{p_v},\varrho_vM_{p_v})=0$. With $h=y_0$,
\[
\partial_sy_\alpha=\varrho_vL_{p_v}y_\alpha+Q(h,y_\alpha)+Q(y_\alpha,h)+J_\alpha ,
\]
where $J_\alpha$ is a sum of terms $Q(\partial_v^\beta G_v,y_{\alpha'})$,
$Q(y_{\alpha'},\partial_v^\beta G_v)$, $Q(\partial_v^\beta(\varrho_vM_{p_v}),y_{\alpha'})$ and
$Q(y_{\alpha'},\partial_v^\beta(\varrho_vM_{p_v}))$ with $|\alpha'|<|\alpha|$,
$|\beta|\le|\alpha|$, where $|\beta|<|\alpha|$ in the terms with $G_v$. It has vanishing moments.
By induction and Proposition~\ref{prop:tri}, $|J_\alpha|_{q_b}\le Ce^{-cs^{\beta_\gamma}}$. We
claim that for $s\ge s'\ge s_1$ the evolution operator $U_v(s,s')$ of the linear part satisfies
the bound of Lemma~\ref{lem:flow}, with $c$, $C$ independent of $v$, if $s_1$ is large. Then
Duhamel's formula on $[s_1,s]$, split at $s/2$, implies the first bound, since $y_\alpha(v,s_1)$
is bounded in $X_{q_*}$ uniformly in $v$.

\emph{Proof of the claim.} The proof of Lemma~\ref{lem:flow} uses that $\mathfrak M$ is small,
which is not true here. As above we consider $G_v$ from the clock $s_1$ on as a leaf function
which does not depend on $\xi$. Its initial value is bounded in the norm of $X_{q_*}$, so the
approximation of the data is not needed. The mass is the positive constant $\varrho_v$,
so the splitting applies also to this nonnegative solution, as observed before
Theorem~\ref{thm:apriori}. By the proof of Proposition~\ref{prop:globreg} we
have $h=h_1+h_2-\varrho_vM^{\rm e}$, where $h_i$ is the product of $\varrho_v$ and the function
$h_{0,i}$ of
Lemma~\ref{lem:split}. Let $h_1^{\rm e}=h_1-\varrho_vM^{\rm e}$. By the a priori estimate in the
proof of Theorem~\ref{thm:mainA}, by \eqref{eq:ce} and since
$\epsilon^{-\mathsf m}\mathsf e_0\le1$ for $T_0$ large,
\[
\Nn_\epsilon(h_1^{\rm e};w)\le C(\mathfrak S_\epsilon+\mathsf e_0)\le Cc_4,\qquad
\sup\br x^4w_B|h_2|\le C\mathfrak M_2\le Cc_4,\qquad\epsilon=\frac{c_4}{A'} .
\]
Here $C$ does not depend on $A$ and $v$. We
write $U_v(s,s')f=f_1+f_2$ with $f_1(s')=f$, $f_2(s')=0$ and
\begin{align*}
\partial_sf_1&=\varrho_vBf_1+2\mathcal T_{h_1^{\rm e}+h_2}f_1+2\mathcal T_{h_1^{\rm e}}f_2,\\
\partial_sf_2&=\varrho_v\big(L_{p_v}f_2+\ind_{|x|\le R_A}K_{p_v}f_1\big)+2\mathcal T_{h_2}f_2 ,
\end{align*}
and define $e_i$, $d_i$ as in the proof of Lemma~\ref{lem:flow}, with the exponents
$\varsigma^{(i)}/\theta_v$. The principal terms contribute at
most $-3c\,d_i$ to $\partial_se_i$, with $c>0$ independent of $A$ and $v$, since
$c_m\le\varrho_v\le C$. We estimate the terms with $h_1^{\rm e}$ by Lemma~\ref{lem:bilA}(ii) with
the weight
$e^{2q_i|x|^2}$ and with $\Nn_\epsilon$ on $h_1^{\rm e}$, and the terms with $h_2$ by
Proposition~\ref{prop:tri} with this weight or by Lemma~\ref{lem:twozone} with $W_B^{(i)}$. They
contribute at most $C\Lambda c_4d_i$. They are absorbed if $c_4$ is small, which is one more
condition on $c_4$ and does not depend on $A$. So the size of $h$ in $L^\infty$ enters only
through $\epsilon$, that is through the choice of $s_1$. Since $p_v$ does not depend on $s$, there
is no term with $\phi$, and $\partial_se_i+2c\,d_i\le0$. The rest of the proof of
Lemma~\ref{lem:flow} applies without change, and this proves the claim.

For the second bound we write the equation in the form
$\partial_sy_\alpha+\varrho_v\nu_{p_v}y_\alpha=\ldots$ and use $\int e^{-\nu(s-s')}\nu\rd s'\le1$.
The term $K_{p_v}y_\alpha$ is bounded by Lemma~\ref{lem:Kinf} with small $\epsilon$ and the first
bound, and $J_\alpha$ by Lemma~\ref{lem:ptw} and induction. By Lemma~\ref{lem:bilA}(i) and
$\|h\|_{q_b}\le C$, the terms with $h$ are at most
\[
C\br x^{\gamma-4}e^{-q_b|x|^2}\Big(\big(\epsilon+\epsilon^{-\mathsf m}
\|e^{q_b|x|^2}h\|_{L^2}\big)\|y_\alpha\|_{q_b}+\epsilon^{-\mathsf m}
\|e^{q_b|x|^2}y_\alpha\|_{L^2}\Big) .
\]
We choose first $\epsilon$ small and then $s_2$ such that the factor of $\|y_\alpha\|_{q_b}$ is
small for $s\ge s_2$. The supremum of $\|y_\alpha\|_{q_b}$ over $[s_2,s]$ is then absorbed, and
for $s\le s_2$ the bound is already known.

For \eqref{eq:hatdecay} we differentiate $G_\xi(s(\sigma,\xi))$. This generates derivatives
$\partial_s^jG_\xi$, which by the equation are multilinear in $G_\xi$ and vanish if $G_\xi$ is
replaced by the Maxwellian, and factors $\partial^\beta s=\varepsilon\Theta\partial^\beta m$,
which are at most $Cs$.
\end{proof}

\subsubsection{The leaves which have not entered}
Let $S\ge4$, let $T_0$ be the time with $\varepsilon\bar m\Theta(T_0)=1$, and $\sigma_0=-1/T_0$.
We have $T_0\to\infty$ as $\varepsilon\to0$, and all clocks are at most $1$ at the time $T_0$. By
Theorem~\ref{thm:reduction} the solution exists on $[0,T_0]$. The proof of that theorem also
applies to the derivatives $\partial_v^\alpha$, $|\alpha|\le N$, which commute with the equation
of $f^\#$, by induction on $|\alpha|$. The difference of $\partial_v^\alpha f^\#$ and
$\partial_v^\alpha(\varepsilon mG_v(\varepsilon m\Theta))$ satisfies the inequality in Step~3 of
that proof, which is now linear in this difference and contains the lower orders as a source. In
the comparison of the velocities $v_a$ with $v$ we use the derivatives of $G_v$ of order at most
$N+1$, which are bounded by Lemma~\ref{lem:Gdecay}. Moreover
$F(\sigma_0,\xi,z)=f^\#(T_0,z,\xi-z/T_0)$, so $\partial_\xi$ at fixed $z$ is $\partial_v$ at fixed
$x$ in these variables. We apply the comparison with $q_b<q'<q_*$. The gap $q'-q_b$
absorbs the factor $|z|e^{K_1|z|/T_0}$ from the shift $z/T_0$ and the ratio of the
two values of $m$. Hence
\begin{equation}\label{eq:DT0}
\big|\partial_\xi^\alpha(F-\hat G)(\sigma_0,\xi,z)\big|\le C\Big(\varepsilon+\frac1{T_0}\Big)
\varepsilon m(\xi)\br z^{-4}e^{-q_b|z|^2}\qquad(|\alpha|\le N).
\end{equation}
Let $D=F-\hat G$, $d_\alpha=(\varepsilon m)^{-1}\partial_\xi^\alpha D$ and $F_\alpha=(\varepsilon
m)^{-1}\partial_\xi^\alpha F$. Since $\partial_\sigma\hat G=\hat\nu Q(\hat G,\hat G)$,
\begin{equation}\label{eq:Deq}
(\partial_\sigma-z\cdot\nabla_\xi)D=\hat\nu\big(Q(D,\hat G)+Q(\hat G,D)+Q(D,D)\big)+
z\cdot\nabla_\xi\hat G .
\end{equation}

\begin{lem}\label{lem:unentered}
Let $F$ be the nonnegative continuation of the solution above on $[\sigma_0,\sigma_1]$,
smooth in $\xi$, with $F(\sigma_0,\xi,z)=f^\#(T_0,z,\xi-z/T_0)$, so that \eqref{eq:DT0}
holds. Suppose that with constants $A_1$, $A_2$
\begin{gather*}
\sup_{\sigma,\xi,z}\br z^4w|F_\beta|\le A_1\ (|\beta|\le N_1),\\
\sup_c\int_{\sigma_0}^{\sigma_1}\!\!\int\chi_c^2\,\ind_{S+1\le s\le 4S}\int|z|^2w^2|F_\alpha|^2\rd
z\rd\xi\rd\sigma\le A_2^2\ (|\alpha|\le N).
\end{gather*}
For every $\delta>0$ there is $\varepsilon_1>0$, depending on $\delta$, $S$, $A_1$, $A_2$, such
that for $\varepsilon\le\varepsilon_1$
\[
\sup_{\sigma,c}\int\chi_c^2\ind_{s\le S+1}|d_\alpha|_w^2\rd\xi\le\delta^2\ (|\alpha|\le N),\qquad
\sup_{\sigma,z}\,\sup_{\xi:\,s\le S+1}\br z^4w|d_\beta|\le1\ (|\beta|\le N_1).
\]
The same bounds hold for $s\le3S+1$ in place of $s\le S+1$.
\end{lem}
\begin{proof}
Since $3S+2\le4S$, the last claim follows from the first ones if we replace $S$ by $3S$ in the
proof. For $s\ge1$ we have $\mathsf r/s=t^{|\gamma|-1}/\Theta(t)\ge ct/(1+\log t)$. Let
$z_0=c'T_0/(1+\log T_0)$ with $c'$ depending on $S$, so small that
\begin{equation}\label{eq:z0}
\mathsf r\ge2(S+2)K_1|z|\qquad\text{if }1\le s\le S+2\text{ and }|z|\le z_0 .
\end{equation}

\emph{The energies.} Let $\omega(s)=e^{-\Lambda s}\omega_2(s)$, where $\omega_2$ is smooth and
nonincreasing, $\omega_2=1$ for $s\le S+1$ and $\omega_2=0$ for $s\ge S+2$, and let
$\mathcal E=\sum_{|\alpha|\le N}\int\chi_c^2\omega^2|d_\alpha|_w^2\rd\xi$. We have
\[
(\partial_\sigma-z\cdot\nabla_\xi)\omega(s)^2=2\omega\omega'(s)\big(\mathsf r-s\,z\cdot\nabla\log
m\big),\qquad\omega'=-\Lambda\omega+e^{-\Lambda s}\omega_2' .
\]
The part $-\Lambda\omega$ contributes $-2\Lambda\mathsf r\omega^2$ and an error of at most
$2\Lambda(S+2)K_1|z|\omega^2\le(C(S,\Lambda)+\frac\kappa4|z|^2)\omega^2$. The part with
$\omega_2'\le0$ is nonpositive if $|z|\le z_0$, by \eqref{eq:z0}, and vanishes for $s\le S+1$. For
$|z|\ge z_0$ it is at most
\[
C(S)|z|\ind_{S+1\le s\le S+2}\le\frac{C(S)}{z_0}|z|^2\ind_{S+1\le s\le S+2} .
\]
By assumption and \eqref{eq:hatdecay} its integral in $\sigma$ against $\chi_c^2|d_\alpha|^2w^2$
is at most $C(S)z_0^{-1}(A_2^2+1)$. The terms in which $z\cdot\nabla_\xi$ acts on $\chi_c^2$ or on
$\varepsilon m$ are at most $C|z|$ and are absorbed by the derivative $-2\kappa|z|^2$ of the
weight, up to a constant, as in the proof of Lemma~\ref{lem:norate}.

The collision terms in the equation of $d_\alpha$ are $\mathsf r$ times sums of $Q(d_\beta,\hat
G_{\alpha-\beta})$, $Q(\hat G_{\alpha-\beta},d_\beta)$ and $Q(d_\beta,d_{\alpha-\beta})$, where
$\hat G_\beta=(\varepsilon m)^{-1}\partial^\beta\hat G$. For $s\le S+2$ the functions $\hat
G_\beta$ are bounded pointwise by \eqref{eq:hatdecay}. In the last sum one factor has order at
most $N/2\le N_1$, and it is bounded pointwise by $A_1+C(S)$. By Proposition~\ref{prop:tri} with
the weight $w^2$ these terms contribute at most
$C(S,A_1)\int\chi_c^2\mathsf r\,\omega^2\sum_\beta|d_\beta|_w^2\rd\xi$. We choose $\Lambda$ larger
than this constant, so that they are absorbed. The source in \eqref{eq:Deq} contains derivatives
of $\hat G$ of order at most $N+1$ and contributes at most $C(S)\mathcal E^{1/2}$. Hence
\[
\sup_\sigma\mathcal E\le C(S,\Lambda)\Big(\varepsilon^2+\frac1{T_0}+\frac{1+A_2^2}{z_0}\Big),
\]
where we use \eqref{eq:DT0} at $\sigma_0$ and that the length of the interval is at most $1/T_0$.
The right side tends to $0$ as $\varepsilon\to0$, and $\omega\ge e^{-\Lambda(S+1)}$ for $s\le
S+1$.

\emph{The pointwise bound.} Let $|\beta|\le N_1$. We follow the characteristic
$\xi(\sigma')=\xi+(\sigma-\sigma')z$ backwards from a point with $s\le S+2$, until it reaches
$\sigma_0$ or leaves the set $\{s\le S+2\}$. Let $y=\br z^4we^{-\Lambda s}|d_\beta|$ on it, and
let $\mathcal M$ be the supremum of $\max_{|\beta|\le N_1}\br z^4we^{-\Lambda s}|d_\beta|$ over
$\{s\le S+2\}$. By Lemma~\ref{lem:ptw},
\[
y'\le\big(-\Lambda\mathsf r+\Lambda(S+2)K_1|z|+K_1|z|-\kappa|z|^2\big)y
+C(S,A_1)\,\mathsf r\,\mathcal M+C(S) .
\]
The terms linear in $|z|$ are at most $\frac\kappa2|z|^2+C(S,\Lambda)$, and $C(S,\Lambda)/T_0\le1$
for $\varepsilon$ small. So the integral of the second term is at most
$C(S,A_1)\Lambda^{-1}\mathcal M$, which we make smaller than $\frac12\mathcal M$ and, below, as
small as we need by the choice of $\Lambda$. At a point where the characteristic leaves the set,
$y\le e^{-\Lambda(S+2)}(A_1+C(S))$. Hence
\[
\mathcal M\le C\Big(\frac{C(S)}{T_0}+C(S)\varepsilon+e^{-\Lambda(S+2)}(A_1+C(S))\Big) .
\]
If the characteristic starts at a point with $s\le S+1$ and leaves the set at the time $\sigma'$,
then $s$ is equal to $S+2$ at the earlier time $\sigma'$. The function $\Theta$ is smaller at this
time, so $\log m$ changes by at least $\log\frac{S+2}{S+1}$ between the two points. Hence
$K_1|z|(\sigma-\sigma')\ge c(S)$, and since $\sigma-\sigma'\le1/T_0$ also $|z|\ge c(S)T_0$. The
factor $e^{-\frac\kappa2|z|^2(\sigma-\sigma')}\le e^{-c(S)T_0}$ multiplies the boundary value. So
for $s\le S+1$
\[
\br z^4w|d_\beta|\le Ce^{\Lambda(S+1)}\Big(\frac{C(S)}{T_0}+C(S)\varepsilon+e^{-c(S)T_0}(A_1+C(S))
+\mathcal M\Big) .
\]
Here $e^{\Lambda(S+1)}\mathcal M\le Ce^{-\Lambda}(A_1+C(S))$ plus terms which tend to $0$ as
$\varepsilon\to0$ for fixed $\Lambda$. We take $\Lambda$ large, depending on $S$ and $A_1$, and
then $\varepsilon$ small.
\end{proof}

\subsubsection{The modified function}
Let $\zeta(\sigma,\xi)=\zeta_0(s)$ with a smooth nondecreasing function $\zeta_0$, $\zeta_0=0$ for
$s\le S$, $\zeta_0=1$ for $s\ge S+1$. Let $D_0=\partial_\sigma-z\cdot\nabla_\xi$ and
\[
H=F-M^{\rm st},\qquad\tilde F=M^{\rm st}+\zeta H=(1-\zeta)M^{\rm st}+\zeta F .
\]
So $\tilde F=F$ for $s\ge S+1$, and $\tilde F$ is a Maxwellian for $s\le S$. Let $(\varrho,p)$ be
the parameters of $\tilde F$.

\begin{lem}\label{lem:modif}
Under the assumptions of Lemma~\ref{lem:unentered}, for every $\delta\in(0,1]$ and
$\varepsilon\le\varepsilon_1(\delta,S,A_1,A_2)$ the following holds.

(i) $D_0\tilde F=\hat\nu Q(\tilde F,\tilde F)+\mathcal S_1+\mathcal S_2$ with
\begin{align*}
\mathcal S_1&=(D_0\zeta)H+\hat\nu\zeta(1-\zeta)Q(H,H)-\mathcal P,\\
\mathcal S_2&=-(1-\zeta)\,z\cdot\nabla_\xi M^{\rm st}+\mathcal P,
\end{align*}
where $\mathcal P(\sigma,\xi,\cdot)\in M_p\,{\rm span}\{1,z_i,|z|^2\}$ has the same moments as
$(D_0\zeta)H$. The functions $\mathcal S_1$ and $\mathcal P$ vanish unless $S\le s\le S+1$, and
$\mathcal S_1$ has vanishing moments.

(ii) Let $\eta_S=e^{-cS^{\beta_\gamma}}$ with a sufficiently small $c>0$. For $|\alpha|\le N$
\begin{align*}
\sup_c\int\Big(\int\chi_c^2\big|(\varepsilon m)^{-1}\partial^\alpha\mathcal S_1\big|_w^2
\rd\xi\Big)^{1/2}\rd\sigma&\le C\eta_S+C(S)\delta,\\
\sup_c\int\Big(\int\chi_c^2\big|(\varepsilon
m)^{-1}\partial^\alpha\mathcal S_2\big|_{\varsigma''/\theta_\xi}^2
\rd\xi\Big)^{1/2}\rd\sigma&\le C(S)\delta\qquad\text{for every }\varsigma''<\tfrac12,
\end{align*}
where $\theta_\xi$ is the temperature in $p_\xi$, and $C(S)$ and $\varepsilon_1$ in the second bound
depend also on $\varsigma''$. For $|\beta|\le N_1$ and along every
characteristic $\xi(\sigma')=\xi+(\sigma-\sigma')z$
\[
\int_{\sigma_0}^\sigma e^{-\frac\kappa2|z|^2(\sigma-\sigma')}\br z^4w(\sigma',z)
\big|(\varepsilon m)^{-1}\partial^\beta\mathcal S_1\big|(\sigma',\xi(\sigma'),z)\rd\sigma'
\le CS^{\mathsf k} .
\]

(iii) For $s\le S+1$ the parameters of $F$ and of $\tilde F$, with $\ell$ replaced by
$\log(\varrho/(\varepsilon m))$, differ from $(\log\varrho_\xi,p_\xi)$ by at most $C(S)\delta$ in
$L^\infty$, together with their derivatives of order at most $N-2$, and with the derivatives of
order at most $N$ in $L^2$ on cubes of side $r_0$.
\end{lem}
\begin{proof}
(i) We have $D_0\tilde F=(1-\zeta)D_0M^{\rm st}+\zeta\hat\nu Q(F,F)+(D_0\zeta)H$. Since
$Q(M^{\rm st},M^{\rm st})=0$, with $\mathsf LH=Q(M^{\rm st},H)+Q(H,M^{\rm st})$ we have
$Q(F,F)=\mathsf LH+Q(H,H)$ and $Q(\tilde F,\tilde F)=\zeta\mathsf LH+\zeta^2Q(H,H)$. This implies
(i).

(iii) The moments of $\hat G$ are those of $M^{\rm st}$, since the moments of $G_\xi(s)$ do not
depend on $s$. So the moments of $H$ against $1,z,|z|^2$ are those of $D$. By
Lemma~\ref{lem:unentered}, their derivatives of order at most $N$, divided by $\varepsilon m$, are
$O(\delta)$ in $L^2$ on cubes for $s\le S+1$. The derivatives of $\zeta$ in $\xi$ are at most
$CS^{\mathsf k}$. On a cube of side $r_0$ the function $\log s$ varies by at most
$\sqrt3K_1r_0\le\frac{\sqrt3}2$. So on a cube which intersects the set $\{s\le S+1\}$ we have
$s\le e^{\sqrt3/2}(S+1)\le3S$, by $S\ge4$, and the bounds of Lemma~\ref{lem:unentered} hold on the
whole cube. Hence the Sobolev embedding on cubes is available. We use this below without further
mention. The claim follows, since the parameters are smooth functions of the moments.

(ii) \emph{Integrals over the band.} At fixed $\xi$ we have $\int\mathsf r\,\ind_{S\le s\le
S+1}\rd\sigma\le1$, with equality if the interval covers the band. Let $\mathcal Q$
be a cube of side $r_0$ of a lattice, with center
$y_{\mathcal Q}$, which intersects the band at the time $\sigma$. Since $K_1r_0\le\frac12$, on
$\mathcal Q$ the functions $s$ and $\mathsf r$ are comparable, up to a factor $e$, to their values
at $y_{\mathcal Q}$. So $e^{-1}S\le s(\sigma,y_{\mathcal Q})\le e(S+1)$, and the integral of
$\mathsf r(\sigma,y_{\mathcal Q})$ over these times is at most $CS$. We apply this to every cube
and use that $\sum_{\mathcal Q}\sup_{\mathcal Q}\chi_c$ is bounded. This implies, for every
$a\ge0$,
\begin{equation}\label{eq:bandint}
\int\Big(\int\chi_c^2\,\mathsf r^2\ind_{S\le s\le S+1}a^2\rd\xi\Big)^{1/2}\rd\sigma\le CS\,
\sup_{\sigma,c'}\Big(\int\chi_{c'}^2\ind_{S\le s\le S+1}a^2\rd\xi\Big)^{1/2}.
\end{equation}

\emph{The function $\mathcal S_1$.} We have $D_0\zeta=\zeta_0'(s)(\mathsf r-s\,z\cdot\nabla\log
m)$ and $H=(\hat G-M^{\rm st})+D$. By \eqref{eq:hatdecay} and Lemma~\ref{lem:unentered},
\begin{equation}\label{eq:Hband}
\Big(\int\chi_c^2\ind_{S\le s\le S+1}\big|(\varepsilon m)^{-1}\partial^\alpha H\big|_w^2\rd\xi
\Big)^{1/2}\le CS^{\mathsf k}e^{-cS^{\beta_\gamma}}+\delta .
\end{equation}
Derivatives of $\zeta_0'(s)\mathsf r$ in $\xi$ are at most $CS^{\mathsf k}\mathsf r$. By
\eqref{eq:bandint} the part of $(D_0\zeta)H$ with $\mathsf r$ is bounded as claimed, where powers
of $S$ are absorbed by decreasing $c$. The part with $z\cdot\nabla\log m$ has no rate. For $\hat
G-M^{\rm st}$ the factor $|z|$ is absorbed by the larger exponent $q_b$, and the integral over the
interval is at most $C(S)/T_0$. For $D$ the energy estimate in the proof of
Lemma~\ref{lem:unentered} also bounds $\int\!\int\chi_c^2\ind_{s\le
S+1}\int\kappa|z|^2w^2|d_\alpha|^2$, if we use only half of the derivative of the weight, and the
Cauchy--Schwarz inequality in $\sigma$ implies the bound $C(S)\delta T_0^{-1/2}$. In
$\hat\nu\zeta(1-\zeta)Q(H,H)$ the factor of lower order is bounded pointwise by $CS^{\mathsf k}$,
by \eqref{eq:hatdecay} and $|d_\beta|\le1$. By Proposition~\ref{prop:tri} and duality
$|Q(f_1,f_2)|_w\le C\Nn(f_1)|f_2|_w$, and \eqref{eq:Hband}, \eqref{eq:bandint} imply the claim.
The moments of $(D_0\zeta)H$ which contain $\mathsf r$ are $\mathsf r\zeta_0'$ times moments of
$D$, and the others have no rate. So $\mathcal P$ is at most $C(S)\delta$ in the second norm for
$\varepsilon$ small, since by (iii) the temperature in $M_p$ is so close to $\theta_\xi$ that
$\varsigma''/\theta_\xi<1/(2\theta)$ with a fixed gap. The same holds for $\mathcal S_2$, whose
first term has no rate and is $M_{p_\xi}$ times a polynomial.

\emph{The pointwise bound.} By \eqref{eq:hatdecay} and Lemmas~\ref{lem:unentered} and
\ref{lem:ptw} the integrand is at most
\[
CS^{\mathsf k}e^{-\frac\kappa2|z|^2(\sigma-\sigma')}\ind_{S\le s\le S+1}(\mathsf r+|z|) .
\]
The part with $|z|$ has a bounded integral. For the other part let $t_z$ be the smallest time $t\ge
T_0$ with $c't/(1+\log t)\ge|z|$, where $c'$ is the constant in the definition of $z_0$. For
$t'\ge t_z$ the condition \eqref{eq:z0} holds, so in the band $s$ is increasing along the
characteristic with derivative at least $\frac12\mathsf r$, and
$\int\mathsf r\,\ind\rd\sigma'\le2$. For $T_0\le t'<t_z$ we have
\[
\mathsf r\le C(S)t'\le C(S)|z|(1+\log|z|)\qquad\text{and}\qquad|z|\ge z_0 ,
\]
so this part of the integral is at most
$C(S)|z|^{-1}(1+\log|z|)\le1$ for $\varepsilon$ small.
\end{proof}

\subsubsection{The estimate with a source}
We now apply the method of Subsections~\ref{sec:hier}--\ref{sec:large} to $\tilde F$. The source has
two effects. It enters the estimates of $f_1$, $f_2$ as a function which is integrable in
$\sigma$. And the parameters $p$ change with the rate $C(S)\delta\,\mathsf r$ in the band. The
exponents of the strong weights depend on $\theta$, so their derivatives along the transport would
contain $C(S)\delta\,\mathsf r|z|^2$ in the band. On the ball $|z|\le L$, where $L^2\ge
T_0^{1/2}$, the
integral of this term is not bounded uniformly in $T_0$. For the same reason
the core part $M_p^{-1}$ of $W$ cannot be used in its original form. We build all strong weights
with
the parameters which the leaf has when its clock reaches $S+1$.

\begin{lem}\label{lem:pW}
Under the assumptions of Lemma~\ref{lem:modif}, let $\sigma_e(\xi)$ be the time with
$s(\sigma_e(\xi),\xi)=S+1$, let $p_F$ be the parameters of
$F$ and
\[
p^W(\sigma,\xi)=p_F\big(\max\{\sigma,\min\{\sigma_e(\xi),\sigma_1\}\},\xi\big).
\]
Then $p^W=p$ for $s\ge S+1$, $|p^W-p|\le C(S)\delta$ for $s\le S+1$, and $|\partial_\sigma
p^W|+|\nabla_\xi p^W|\le C$ almost everywhere, if the moments of $F$ and $\nabla_\xi F$ satisfy
the bounds in Lemma~\ref{lem:sources} for $s\ge S+1$.
\end{lem}
\begin{proof}
The first two claims follow from the definition of $\tilde F$ and Lemma~\ref{lem:modif}(iii). For
$\sigma<\min\{\sigma_e,\sigma_1\}$ the function $p^W$ does not depend on $\sigma$, and otherwise
it is $p_F$, which solves \eqref{eq:u}, \eqref{eq:theta} without source. So $|\partial_\sigma
p^W|\le C$. We have $\nabla\sigma_e=-(\partial_\sigma s)^{-1}\nabla_\xi
s=-\frac{S+1}{\mathsf r}\nabla\log m$ at $\sigma_e$. Thus
$|\nabla\sigma_e|\le C(1+\log T_0)/T_0$. When the sampling time is $\sigma_e$,
differentiation in $\xi$ gives also the term
$(\partial_\sigma p_F)(\sigma_e,\xi)\nabla\sigma_e$. To estimate it we need
no information after entry. At $s=S+1$ the moments through order three of
$F/(\varepsilon m)$ and of its first derivatives in $\xi$ are bounded by $C(S)$,
by Lemmas~\ref{lem:Gdecay} and \ref{lem:unentered} and the embedding on cubes
used in Lemma~\ref{lem:modif}(iii). The mass of this quotient is bounded below.
The moment equations of $F$ therefore give $|\partial_\sigma p_F|\le C(S)$
there, and the extra term is at most one for $T_0$ large depending on $S$.
The derivative at fixed time is bounded by Lemma~\ref{lem:modif}(iii) up to
entry and by the assumption afterwards.
\end{proof}

Let $\theta^W$ be the temperature in $p^W$. In this subsection the strong weights are
\begin{equation}\label{eq:WpW}
\begin{gathered}
w_A=e^{\varsigma_A|z|^2/\theta^W},\qquad w_{B,k}=e^{\varsigma_k|z|^2/\theta^W},\\
W=\omega_R^2M_{p^W}^{-1}+\chi_R^2w_A^2,\qquad
W_{B,k}=A_B\,\omega_{R_B}^2M_{p^W}^{-1}+w_{B,k}^2 .
\end{gathered}
\end{equation}
Since $|\theta^W-\theta|\le C(S)\delta$, for $\delta$ small depending on $S$ the exponents satisfy
\[
\frac1{4\theta}<\frac{\varsigma_A}{\theta^W}<\frac{\varsigma_A}{\theta^W}+b_0<
\frac{\varsigma_{N-1}}{\theta^W}<\dots<\frac{\varsigma_0}{\theta^W}<\frac1{2\theta}
\]
with gaps which do not depend on $S$. By the remark after \eqref{eq:exps},
Lemmas~\ref{lem:twozone}, \ref{lem:extK} and \ref{lem:Kinf}
hold for these weights. In Proposition~\ref{prop:twozone} and in Lemma~\ref{lem:macro} the core
$M_p^{-1}$ of the weight and the parameters $p$ belong together. So we use these results with
$p^W$ in place of $p$, that is for $L_{p^W}$ and $P_{p^W}$. By
Lemma~\ref{lem:pW} the
derivatives of $p^W$ in $\sigma$ and $\xi$ are bounded by a constant which does not depend on $S$,
so \eqref{eq:Dw} and the second part of Lemma~\ref{lem:norate} hold for the weights
\eqref{eq:WpW}.

Two results of Section~\ref{sec:apr} need an additional argument. In the proof of
Lemma~\ref{lem:sob}(i) we used bounds of $\nabla^2\theta$. The function $\theta^W$ is only Lipschitz
in $\xi$, since $\nabla_\xi p^W$ can jump at $\sigma=\sigma_e(\xi)$. We therefore replace the
embedding of $H^2(\mathcal Q;L^2_z)$ by those of $W^{1,6}(\mathcal Q;L^2_z)$ in $L^\infty$ and of
$H^1(\mathcal Q;L^2_z)$ in $L^6$. We have
\[
|\nabla_\xi(w_{B,k}h_{\beta,2})|\le w_{B,k}|\nabla_\xi h_{\beta,2}|
+C(1+|z|)^2w_{B,k}|h_{\beta,2}| ,
\]
and to bound the two functions on the right in $L^6(\mathcal Q;L^2_z)$ we apply the second embedding
to $w_{B,k}\nabla_\xi h_{\beta,2}$ and to $(1+|z|)^2w_{B,k}h_{\beta,2}$. So at most one derivative
falls on each weight, and the same terms $C(1+|z|)^{2n}w_{B,k}|h_{\beta',2}|$ with
$|\beta'|+n\le|\beta|+2$ occur as before. Hence Lemma~\ref{lem:sob} holds for the weights
\eqref{eq:WpW}, with constants which do not depend on $S$. In the proof of Lemma~\ref{lem:ext} we
take $w_\flat=M_{p^W}^{-1/2}$ and $\mathsf W=M_{p^W}^{-1}$, so that
$\|\cdot\|_{\nu,M_{p^W}^{-1}}\le C\|\cdot\|_\nu$ with a constant which does not depend on $R$. We
have $q_E<\frac1{4\theta^W}$ with a fixed gap. The rest of that proof and \eqref{eq:ce}
are unchanged. In Lemma~\ref{lem:sources} we use only the parts of $\partial_\sigma\bar p$,
$G_\alpha$ and $S_\alpha$ obtained from the equations without source. We estimate the
additional terms separately below.

\begin{prop}\label{prop:source}
There are $c_0>0$, $\mathsf m$ and constants $C$, which do not depend on $S$, such that the
following holds. Let the assumptions of Lemma~\ref{lem:unentered} hold on $[\sigma_0,\sigma_1]$,
and let
\[
A=S^{\mathsf k},\qquad\eta=\eta_S+C(S)\delta+\frac1{T_0},\qquad\eta\le c_0A^{-\mathsf m} .
\]
Then for $\varepsilon\le\varepsilon_1(\delta,S,A_1,A_2)$ the function $\tilde F$ satisfies (H1),
(H2) and, with the norms of Subsection~\ref{ssec:norms} for the weights \eqref{eq:WpW},
\[
V+X_{N-1}\le C\eta,\qquad\mathfrak M_1\le CA,\qquad\mathfrak M_2\le1,\qquad Y+Z+X_N\le C .
\]
Moreover $\sup_c\int\!\int\chi_c^2\int|z|^2w^2|h_\alpha|^2\rd z\rd\xi\rd\sigma\le C$ for
$|\alpha|\le N$.
\end{prop}
\begin{proof}
The function $\tilde F\ge0$ is smooth in $\xi$. In the continuity argument of
Theorem~\ref{thm:mainA} we impose also
\[
 \tfrac12\le\frac{\varrho(\sigma',\xi)}{\varepsilon m(\xi)\varrho_\xi}\le2
 \qquad(\sigma_0\le\sigma'\le\sigma,\ \xi\in\R^3).
\]
The quotient is one initially, since $\tilde F(\sigma_0)=M^{\rm st}$. Its continuity in
time, uniformly in $\xi$ on compact time intervals, follows by taking moments of
$(\varepsilon m)^{-1}\tilde F$, using the bounds of $F_\beta$ and the equation of $F$.
Thus on the interval under consideration $\varrho$ is comparable to $\varepsilon m$.
This suffices for the use of the relative variables, as observed before
Theorem~\ref{thm:apriori}.

We keep $F$ and $\sigma_1$ fixed as $\sigma$ varies. For $s\le S+1$ the value of $p_F$
used in $p^W$ is taken at a clock at most $S+1$, even if the sampling time is later
than $\sigma$. Lemma~\ref{lem:modif}(iii) bounds the parameters there. For $s\ge S+1$
we use the bounds on $[\sigma_0,\sigma]$ itself. Thus Lemma~\ref{lem:pW} applies on
this interval. We write $\tilde F=\varrho\,\omega M_p+f_1+f_2$, where $f_1$, $f_2$
are defined by \eqref{eq:f1}, \eqref{eq:f2} with
\[
f_1(\sigma_0)=\varrho(1-\omega)M_p,\qquad f_2(\sigma_0)=0 ,
\]
and $\mathcal S_1+(1-\omega)\mathcal S_2$ is added to the right side of \eqref{eq:f1}
and $\omega\mathcal S_2$ to that of \eqref{eq:f2}. We have $\tilde F(\sigma_0)=M^{\rm st}$, and
$f_2$ vanishes for $|z|\ge L$ as in Lemma~\ref{lem:fsum}. We follow the proof of
Proposition~\ref{prop:largeA} and of
Theorem~\ref{thm:mainA} and describe the changes.

\emph{Qualitative properties of $f_1$, $f_2$.} We extend Lemma~\ref{lem:regok}, with $\varepsilon
m$ in place of $\varrho_0$ in the norms. In this paragraph $C$ and $C_\alpha$ may depend on the
solution, $\varepsilon$ and $\sigma_1$. The function $F$ is bounded with all derivatives
$\partial^\alpha$ in the norm $|\cdot|_\sigma$ by Lemma~\ref{lem:loc}, and so is $\tilde F$. At
the time $\sigma_0$ this follows from (B1), since the derivatives $\partial_v^\alpha f^\#$ of
every order satisfy linear equations of the same type on $[0,T_0]$. The function $\mathcal S_2$ is
a sum of Gaussians times polynomials in $z$ with smooth coefficients, and $q_E\sup\theta<\frac12$. So
$\mathcal S_2$ and its derivatives in $\xi$ are bounded in the norm $|\cdot|_\sigma$. Because
of the term $(z\cdot\nabla_\xi\zeta)H$ the preceding bounds do not control
$\mathcal S_1$ in the norm $|\cdot|_\sigma$. We have only
\[
(\varepsilon m)^{-1}|\partial^\alpha\mathcal S_1|\le C_\alpha\br z^{-3}w^{-1} .
\]
This is sufficient. Along a characteristic the weight $w$ has the rate $-\kappa|z|^2$, so on an
interval of length $\tau\le1$ the source $\partial^\alpha\mathcal S_1$ contributes at most
\[
C_\alpha\int_0^\tau\br z e^{-\frac\kappa2|z|^2\tau'}\rd\tau'\le C_\alpha\tau^{1/2}
\]
to $|\partial^\alpha f_1|_\sigma$, uniformly in $z$. The contraction in the proof of
Lemma~\ref{lem:regok}(i) and the induction on $|\alpha|$ apply with this term. The sum
$\varrho\,\omega M_p+f_1+f_2$ and $\tilde F$ are solutions of \eqref{eq:leaf} with the same source
$\mathcal S_1+\mathcal S_2$ and the same initial value. The source cancels in the equation of their
difference, and as in the proof of Lemma~\ref{lem:regok}(i) they are equal. In the proof of
Lemma~\ref{lem:regok}(ii) the bounds of $h_{\alpha,i}$ and of $\br
z^3w|\partial_\sigma h_{\alpha,i}|$ still hold, and the weights \eqref{eq:WpW} are Lipschitz on
$|z|\le L(\sigma_1)$. So
the energies can be differentiated and the integrations by parts are justified. In the inequality
for $\mathsf S_\beta$ the last term becomes $C(\sigma-\sigma')^{1/2}$, and $\mathfrak M_1$,
$\mathfrak M_2$ are still continuous. As in Proposition~\ref{prop:globreg}, the bounds
below allow us to continue the splitting as long as the conditions of the continuity
argument hold.

\emph{The parameters.} They satisfy \eqref{eq:ell}--\eqref{eq:theta} with an additional term
$\mathfrak n$, which is linear in the moments of $\varrho^{-1}\mathcal S_2$ with coefficients
depending on $p$. By Lemma~\ref{lem:modif}(ii)
\begin{equation}\label{eq:frakn}
\sup_c\int\Big(\int\chi_c^2|\partial^\alpha\mathfrak n|^2\rd\xi\Big)^{1/2}\rd\sigma\le C\eta\quad
(|\alpha|\le N),\qquad|\partial^\beta\mathfrak n|\le C(S)\big(\delta\,\mathsf r\,\ind_{S\le s\le
S+1}+1\big) \quad(|\beta|\le N_1),
\end{equation}
and $\mathfrak n=0$ for $s\ge S+1$. In particular $\int|\partial^\beta\mathfrak n|\rd\sigma\le
C(S)(\delta+1/T_0)$ at fixed $\xi$ for $|\beta|\le1$. With $\mathfrak n_\ell$ the
component of $\mathfrak n$ in the equation of $\ell$, the coefficient in the relative
equations is now
\[
 c_{\rm r}^{\rm src}=-D_0\ell=(z-u)\cdot\nabla_\xi\ell-\nabla_\xi\cdot u-\mathfrak n_\ell .
\]
We write again $c_{\rm r}$ for this coefficient. The additional term is at most
$|\mathfrak n|$ in absolute value and need not be bounded uniformly in time.
To remove it we replace $\chi_c^2$ in all energies by
$\chi_c^2e^{-E}$, where $E=C_0\int_{\sigma_0}^\sigma(|\mathfrak n|^2+T_0^{-2})^{1/2}\rd\sigma'$ at
fixed $\xi$ and $C_0=2$, so that $\partial_\sigma E\ge2|\mathfrak n|$.
Since $E+|\nabla_\xi E|\le1$ for $\varepsilon$ and
$C(S)\delta$ small, this changes the energies by a bounded factor, and the term with
$z\cdot\nabla_\xi E$ is treated as the one with $\nabla\chi_c^2$.

\emph{The additional term along the characteristics.} For a cube $\mathcal Q$ of
Lemma~\ref{lem:clock}, or a single point, put $\tau=\sigma'-\sigma_0$ and
\[
 B_{\mathcal Q,z}(\sigma')=\sup_{y\in\mathcal Q}
 |\mathfrak n(\sigma',y-\tau z)|,\qquad
 A_{\mathcal Q,z}=(B_{\mathcal Q,z}-\tfrac\kappa4|z|^2)_+ .
\]
We claim that, uniformly in $\mathcal Q,z$,
\[
 \int_{\sigma_0}^{\sigma} A_{\mathcal Q,z}\rd\sigma'\le
 D,\qquad D=C(S)(\delta+1/T_0).
\]
Let $t_z$ be as at the end of the proof of Lemma~\ref{lem:modif}, with $c'$ decreased
if necessary, and put $z_0=c'T_0/(1+\log T_0)$ with this same $c'$.
For $t'=-1/\sigma'<t_z$ we have $|z|\ge z_0$ and, in the band,
$\mathsf r\le C(S)t'\le C(S)|z|(1+\log|z|)$. By \eqref{eq:frakn},
$B_{\mathcal Q,z}\le\kappa|z|^2/4$ there for $\varepsilon$ small, including the
contribution from outside the band.

For $t'\ge t_z$ write $s_c,\mathsf r_c$ for $s,\mathsf r$ at
$(\sigma',y_{\mathcal Q}-\tau z)$, where $y_{\mathcal Q}$ is the center.
If the translated cube meets the band, then $S/e\le s_c\le e(S+1)$ and
$\mathsf r\le e\mathsf r_c$ on the cube, since $K_1r_0\le1/2$. Throughout this enlarged
band
\[
 \frac{\rd s_c}{\rd\sigma'}=\mathsf r_c-s_c\,z\cdot\nabla\log m
 \ge\tfrac12\mathsf r_c ,
\]
by $\mathsf r_c/s_c\ge ct'/(1+\log t')$. Thus the band is crossed at most once and
the integral of $\mathsf r_c$ over it is at most $2e(S+1)$. Now \eqref{eq:frakn}
proves the claim. On the support of $f_2$ only this latter estimate is needed:
$|z|\le L(\sigma')\le c't'/(1+\log t')$ for $T_0$ large. There we can integrate
$B_{\mathcal Q,z}$ itself.

In Lemma~\ref{lem:clock} we multiply the inequality for $w_1b_{\mathcal Q}[f]$ by
\[
 I_{\mathcal Q,z}(\sigma')=
 \exp\Big(-\int_{\sigma_0}^{\sigma'} A_{\mathcal Q,z}(u)\rd u\Big)
\]
before integrating in $z$ and summing over the cubes. Its derivative removes
$A_{\mathcal Q,z}$, and $3\kappa|z|^2/4$ of the damping remains to treat the term
linear in $|z|$. Since $e^{-D}\le I_{\mathcal Q,z}\le1$, the comparison between
two cubes and velocities in the estimate of $K_p$ costs at most $e^D$. We take
$D$ so small that $e^D\le3/2$, and choose the tail bound in that lemma with this
factor. The resulting norms are equivalent to the original ones with fixed constants.

For a single characteristic and any subinterval $J$ we have
\[
 \int_J(c_{\rm r}-\kappa|z|^2)\rd\sigma'
 \le C|J|+D-\tfrac\kappa2|z|^2|J| ,
\]
since the part of $c_{\rm r}$ without $\mathfrak n$ is at most $C(1+|z|)$.
In particular we can keep half the Gaussian damping in \eqref{eq:duh}.
For $T_0$ large and $D$ small the factor $\exp(C/T_0+D)$ is at most $2$,
so the absorption in \eqref{eq:duh} is unchanged. For \eqref{eq:duh2} we use
the bound of the integral of $B_{\mathcal Q,z}$ on the support of $f_2$ and
$\int\Lambda_h\rd\sigma'\to0$.

\emph{The function $f_1$.} The equation of $h_{\alpha,1}$ has the additional terms
$\varrho^{-1}\partial^\alpha\mathcal S_1$ and $(1-\omega)\varrho^{-1}\partial^\alpha\mathcal S_2$.
The second one is supported in $|z|\ge\frac34L$ and is a Gaussian times a polynomial. As in the
proof of Lemma~\ref{lem:modif}, and since $(1+\mathsf r)e^{-c_hL^2}\le C\mathsf e_0$ by
\eqref{eq:eL}, it is at most $C(S)\mathsf e_0$ in all norms below, for $|\alpha|=N$ in $L^2$ on
cubes.
This is at most $1/T_0$ for $\varepsilon$ small. The first one is estimated as follows. In the
energy inequality it contributes at most
\[
2\int(E^1_\alpha)^{1/2}
\Big(\int\chi_c^2|\varrho^{-1}\partial^\alpha\mathcal S_1|_w^2\rd\xi\Big)^{1/2}
\rd\sigma\le\tfrac12\sup_\sigma E^1_\alpha+C\eta^2 .
\]
In Lemma~\ref{lem:clock} it contributes $\int
n_c[\varrho^{-1}\partial^\alpha\mathcal S_1]\rd\sigma$. By the covering argument in the proof of
that lemma and $w_1e^{4|z|}\le Cw\br z^{-2}$ this is at most $C\eta$. In the pointwise estimate
\eqref{eq:duh} the preceding bound with $J=[\sigma',\sigma]$ leaves the factor
$e^{-\kappa|z|^2(\sigma-\sigma')/2}$. Hence the last estimate of
Lemma~\ref{lem:modif}(ii) gives $CS^{\mathsf k}$. So the contributions of
$\mathcal S_1$ take the place of $I_0$ and $\mathfrak M_1(\sigma_0)$, with $I_0\le C\eta$ and
$\mathfrak M_1(\sigma_0)\le CA$. The pointwise estimate is used only for $|\beta|\le N_1$.
For $|\alpha|=N$ we use only the energy and clock estimates, in which the source integrals
are at most $C\eta$. The initial values
$h_{\alpha,1}(\sigma_0)=c^{\rm e}_\alpha$ are at most $C\mathsf e_0\le C\eta$ for all
$|\alpha|\le N$. In Lemma~\ref{lem:norate}, including the term with $\nabla_\xi E$,
the terms linear in $|z|$ cost at most $(\kappa+1)|z|$. Since
$(\kappa+1)|z|-\kappa|z|^2\le(\kappa+1)^2/(4\kappa)$, half of the damping from
$w^2$ remains. This bounds also the space-time integral of
$\chi_c^2\kappa|z|^2w^2|h_{\alpha,1}|^2$.

\emph{The functions $h_{\alpha,2}$, $|\alpha|\le N-1$.} There are the additional terms
$\omega\varrho^{-1}\partial^\alpha\mathcal S_2$ and, in $\omega S_\alpha$, the terms in which
$\partial_\sigma\bar p$ is replaced by $\mathfrak n$. By Lemma~\ref{lem:modif}(ii) and
\eqref{eq:frakn} their $L^1_\sigma$ norms in the space of $E^B_\alpha$ are at most
$C\eta$ for $|\alpha|\le N-1$. For $|\alpha|\le N_1$ we also take the supremum
in $\xi$ on each cube before integrating in $\sigma$, using the Sobolev embedding
on the coefficients, since $N_1+2\le N$. A characteristic
meets at most $C(1+|z|)$ cubes, since the interval has length at most $1/T_0\le r_0$. The factor
$1+|z|$ is absorbed, since the terms are Maxwellians times polynomials, and we obtain the bound
$C\eta$ also in the pointwise norm. Here we use Lemma~\ref{lem:modif}(ii) with
$\varsigma_0<\varsigma''<\frac12$, and that $|\theta^W-\theta_\xi|\le C(S)\delta$ for $s\le S+1$. In
the
principal term we write $L_p=L_{p^W}+(L_p-L_{p^W})$. For $L_{p^W}$ and the weight $W_{B,k}$ we use
Proposition~\ref{prop:twozone}(ii). The values of $L_p-L_{p^W}$, which are described below,
contribute at
most $C(S)\delta\,r|h_{\alpha,2}|_{\nu,w_{B,k}}^2$, and
$|P_{p^W}h_{\alpha,2}|\le|P_ph_{\alpha,2}|+C(S)\delta|h_{\alpha,2}|_{\nu,w_{B,k}}$. For $\delta$
small
these terms are absorbed. So \eqref{eq:LV} and the bounds of $\mathfrak M_1$, $\mathfrak M_2$ in
the proof of Proposition~\ref{prop:largeA} hold in the form
\[
V+X_{N-1}\le C\eta,\qquad\mathfrak M_1\le CA,\qquad\mathfrak M_2\le C_6\mathfrak S_\epsilon+C\eta ,
\]
once $\mathfrak S_\epsilon+\mathfrak M_2\le\mathfrak S_*$ and $Y\le Y_*$.

\emph{The functions $\varphi_\alpha$, $|\alpha|\le N$.} The
additional sources, $\omega\varrho^{-1}\partial^\alpha\mathcal S_2$ and the terms with $\mathfrak n$
in $\omega G_\alpha$, contribute at most $C\eta\sup_\sigma(E^A_\alpha)^{1/2}$ after integration,
since the
product of a Maxwellian, a polynomial and $W^{1/2}$ is bounded in $L^2_z$, uniformly in $R$. For
$s\ge S+1$ the proof of Step~3 of Proposition~\ref{prop:f2} is unchanged. Let $s\le S+1$. We
decompose $\varphi_\alpha=\tilde h^W_\alpha+\tilde m^W_\alpha$ with $\tilde
m^W_\alpha=P_{p^W}\varphi_\alpha$, and use $\tilde h^W_\alpha$ in the dissipation. Since
$L_p(M_pP_1\cdot\partial^\alpha\bar p)=0$,
\[
L_ph_{\alpha,2}=L_p\varphi_\alpha+L_pm^{\rm e}_\alpha=L_{p^W}\tilde h^W_\alpha
+(L_p-L_{p^W})\varphi_\alpha+L_pm^{\rm e}_\alpha .
\]
Here $L_{p^W}$ is paired with $\varphi_\alpha W$ as in Step~3(a), and the term with
$m^{\rm e}_\alpha$ is a cutoff term as there. The operator $L_p-L_{p^W}$
is $f\mapsto Q(M_p-M_{p^W},f)+Q(f,M_p-M_{p^W})$. Its values have vanishing moments, and
$\Nn_+(M_p-M_{p^W})\le C(S)\delta$ by Lemma~\ref{lem:pW}. By Lemmas~\ref{lem:twozone} and
\ref{lem:macro} its contribution is at most
\[
C(S)\delta\,r\big(\|\tilde h^W_\alpha\|_\nu+|\tilde a^W_\alpha|\big)\big(\|\tilde h^W_\alpha\|_\nu+
e^{-cR^2}|\tilde a^W_\alpha|\big)\le\epsilon r\|\tilde h^W_\alpha\|_\nu^2+
C_\epsilon(S)\delta^2r|\tilde a_\alpha^W|^2 ,
\]
if $\delta$ is small depending on $S$, $\epsilon$, and $\varepsilon$ is small, since $e^{-cR^2}\le
CT_0^{-c'}\le\delta$ by the choice of $R$. The last term has the full rate, but it occurs only for
$s\le S+1$, where the integral of $r\le C\mathsf r$ in $\sigma$ at fixed $\xi$ is at most
$C(S+1)$. As in the proof of \eqref{eq:bandint}, now for the square of the norm, its integral is
at most $C(S)\delta^2Y^2$. The same argument applies to the terms with $P_p$ in place of $P_{p^W}$
in the other steps, since $\|P_pf-P_{p^W}f\|_\nu\le C(S)\delta|f|_{\nu,w}$. For $f=\varphi_\alpha$
this adds $C(S)\delta|\tilde a^W_\alpha|$ to the right side of \eqref{eq:h2nu}, and this term is
treated in the same way. The pairing in Step~3(d) is bounded by Lemma~\ref{lem:cross}, where the
parameters in the weight play no role. Lemma~\ref{lem:equiv} holds with $p^W$, since $p^W-p$ is
small. So \eqref{eq:LY} holds with $\delta'$ increased by $C\eta$. At $\sigma_0$ we have
$\varphi_\alpha=\omega M_pP_1\cdot\partial^\alpha\bar p$, and
$E^A_\alpha(\sigma_0)\le
C_1r_0^3K_0^2$ with $K_0$ depending only on the $K_k$, $k\le N$, since
$\varsigma_A/\theta^W<1/(2\theta)$ with a fixed gap.

\emph{Conclusion.} We choose the constants as in the proof of Theorem~\ref{thm:mainA},
increasing $C_6$ first to account for the bound $CA$ above. We take $c_0$ small enough
that $C\eta\le C_6c_4$ in the estimate of $\mathfrak M_2$. With
$\mathfrak S_\epsilon\le2c_4$ this gives $\mathfrak M_2\le3C_6c_4<4C_6c_4$.
To improve the additional condition on the mass, fix $\xi$. Up to the clock $S+1$
we use Lemma~\ref{lem:modif}(iii). If the leaf reaches this clock, we integrate
\eqref{eq:ell} from $\sigma_e(\xi)$ onwards. There $\mathfrak n=0$ and
$|\partial_\sigma\ell|\le C$, and the remaining interval has length at most $1/T_0$.
Thus throughout the interval of the continuity argument
\[
 \left|\log\frac{\varrho}{\varepsilon m\varrho_\xi}\right|
 +|p-p_\xi|\le C(S)\delta+C/T_0<\log(3/2),
\]
where for $p$ we used \eqref{eq:u} and \eqref{eq:theta} in the same way. For fixed
$S$ we first take $\delta$ small and then $\varepsilon$ small. This strictly improves
the mass bounds and gives (H1) with room to spare. We recover (H2) from the energies
as in Steps~3 and 4 of Theorem~\ref{thm:apriori}. Hence the estimates hold up to
$\sigma_1$. We have $h_\alpha=h_{\alpha,1}+h_{\alpha,2}-c^{\rm e}_\alpha$. The last claim of the
proposition was shown for $h_{\alpha,1}$. For $h_{\alpha,2}$ it follows from the bound of
$\varphi_\alpha$, the inequality $|z|^2w^2\le CW$ and the length of the interval, and for
$c^{\rm e}_\alpha$ from the bound of $c_\alpha$ in $L^2$ on cubes, since $M_p$ is small in the
weight $w$ on $|z|\ge\frac34L$.
\end{proof}

\subsubsection{Proof of the theorem and of the corollary}
\begin{proof}[Proof of Theorem~\ref{thm:basin}]
\emph{Choice of the constants.} We fix $S$ so large that $\eta_S\le\frac12c_0A^{-\mathsf m}$ with
$A=S^{\mathsf k}$, which is possible since $\eta_S$ decays faster than every power of $S$. By
Proposition~\ref{prop:source}, \eqref{eq:hatdecay} and Lemma~\ref{lem:unentered} there is a
constant $C_7=C_7(S)$ such that, if the assumptions of Lemma~\ref{lem:unentered} hold with some
$A_1$, $A_2$ and if $\varepsilon$ is small depending on them,
\[
\br z^4w|F_\beta|\le C_7\quad(|\beta|\le N_1),\qquad
\sup_c\int\!\int\chi_c^2\ind_{S+1\le s\le 4S}\int|z|^2w^2|F_\alpha|^2\rd z\rd\xi\rd\sigma\le
C_7^2\quad(|\alpha|\le N) .
\]
For $s\ge S+1$ we use here that $F=\tilde F$ and $\partial^\alpha F=\varrho
h_\alpha+\partial^\alpha(\varrho M_p)$, and for $s\le S+1$ that $F_\beta=\hat G_\beta+d_\beta$. We
put $A_1=A_2=2C_7$, choose $\delta$ such that $C(S)\delta\le\frac14c_0A^{-\mathsf m}$, and then
$\varepsilon_0$.

\emph{Continuation.} By (B1) and \eqref{eq:gendata} the solution at $T_0$ is smooth in $\xi$. By
Lemma~\ref{lem:loc}, with $\varepsilon m$ in place of $\varrho_0$, it can be continued as a
solution which is smooth in $\xi$ as long as $\sup\br z^4w|F|/(\varepsilon m)$ is bounded. The two
quantities above are continuous in the end point $\sigma_1$ of the interval, and at
$\sigma_1=\sigma_0$ the first one is at most $C_7$ and the second one is zero. So the bounds with
$2C_7$ hold on the whole interval of existence, and this interval is $[\sigma_0,0)$. On bounded
intervals of $t$ the solution belongs to the class of Theorem~\ref{thm:t0}(i), since $m(\xi)\le
C\br{z/t}^Pm(\xi-z/t)$ and the polynomial is absorbed by a smaller exponent. The uniqueness in
this class is proved as in Theorem~\ref{thm:t0}(i).

\emph{Thermalization.} Every leaf reaches the clock $S+1$, since $\Theta$ is unbounded. Let $\xi$
be fixed. For $\sigma\ge\sigma_e(\xi)$ the function $g$ of $\tilde F$ at $\xi$ satisfies the
equation without source, with the bounds of Proposition~\ref{prop:source}. We use here
$\mathfrak S_\epsilon+\mathfrak M_2\le(2+4C_6)c_4$ from the continuity argument in its
proof, with $c_4$ small as in the relaxation step of Theorem~\ref{thm:mainA}. The proof of
Theorem~\ref{thm:relax}, in the form used for Theorem~\ref{thm:mainA}, considers a fixed $\xi$ and
uses the transport term only through these bounds. With the initial time $\sigma_e(\xi)$ and the
strong exponent
$q_B'=\varsigma_A/\theta(\sigma_e(\xi),\xi)$ it
implies $\|g(\sigma,\xi,\cdot)\|_{L^1_z}\to0$. For $\sigma\ge\sigma_e(\xi)$ also
$|\partial_\sigma\bar p|\le C$, so the parameters converge. By Lemma~\ref{lem:modif}(iii) and
since the length of the interval is at most $1/T_0$, the limits satisfy
$|\log(\varrho_\infty/(\varepsilon m\varrho_\xi))|+|p_\infty-p_\xi|\le C(S)\delta+C/T_0$. Here
$\delta$ may be taken as small as we like for $\varepsilon\to0$. The last claim follows as
Corollary~\ref{cor:scat} by dominated convergence, since $F\le C(S)\varepsilon m(\xi)\br
z^{-4}w^{-1}$ and $m$ is integrable for $P>3$.
\end{proof}

\begin{proof}[Proof of Corollary~\ref{cor:basin}]
Let (a) hold. Then (B2) holds with $\varpi(s)=\sup_{s'\ge
s}\sup_v\|G_v(s')-\varrho_vM_{p_v}\|_{L^1}$. For every sufficiently large $S$
and every sufficiently small $\delta>0$ depending on $S$, the bound of $V$ in
Proposition~\ref{prop:source} holds for $\varepsilon$ small, so by Lemma~\ref{lem:sob}(i)
and the Cauchy--Schwarz inequality
\[
\sup\big\{\|\varrho^{-1}F(\sigma,\xi,\cdot)-M_p\|_{L^1_z}:\ s(\sigma,\xi)\ge S+1\big\}\le
C\Big(\eta_S+C(S)\delta+\frac1{T_0}\Big).
\]
As $\varepsilon\to0$ and then $\delta\to0$ the upper limit is at most $C\eta_S$, which tends to
$0$ as $S\to\infty$. This is (b). Conversely, let (b) hold. By Corollary~\ref{cor:reduction}(i),
for every $v$ and $s>0$ the number $\varrho_v^{-1}\|G_v(s)-\varrho_vM_{p_v}\|_{L^1}$ is the limit
as $\varepsilon\to0$ of $\|\varrho^{-1}F-M_p\|_{L^1_z}$ at $\xi=v$ and the time with $\varepsilon
m(v)\Theta(t)=s$. So it is at most the upper limit in (b), which does not depend on $v$ and tends
to $0$. Since $\varrho_v\le C$, (a) follows.
\end{proof}

\begin{remark}\label{rem:basin}
(1) Theorem~\ref{thm:basin} contains no assumption on the distance of $G_0(\cdot,v)$ to a
Maxwellian. The remaining assumptions are the bound of the homogeneous solutions and their
convergence, both uniform in $v$. The temperatures of the profiles may be different, and only their
bounds enter. For smooth profiles the uniform integral convergence holds for the solutions of
Theorem~\ref{h:thm:fixed}. For $\gamma$ close to $-2$ we obtain both bounds of (B2) in
Subsection~\ref{sec:gamma2}. The pointwise bound is open for general profiles at a fixed
$\gamma\in(-3,-2)$. If $b>0$ almost everywhere, the two properties are reduced to a bound of
single solutions in
Theorem~\ref{h:thm:single}.

(2) If the hypotheses in (B2) are satisfied by a compact set of profiles in $X_{q}$, they are
satisfied with a smaller $q_*$ in a neighborhood of this set in $X_q$, by the continuous
dependence on bounded intervals of $s$ and by Theorem~\ref{thm:mainA}. So the set of admissible
profiles is open in this sense.
\end{remark}

\subsection{The homogeneous equation with large data}\label{sec:gamma2}
We first construct the solution of Theorem~\ref{h:thm:fixed}(i). We keep the radial factor
bounded until we have obtained estimates independent of this bound and of the maximum of the
solution. The dissipation of the Fisher information gives two controls. The first is a bound
on a difference of logarithmic gradients and the second a bound on a difference of the densities
themselves. Both will be used at small relative velocities. At large velocities we use the
angular average of the gain terms. At the end we return to the maximum and prove
Theorems~\ref{h:thm:main}, \ref{h:thm:B2} and the criterion of Theorem~\ref{h:thm:fixed}(ii).

\subsubsection{Notation and preliminaries}
The notation of this subsection is independent of the other parts of the paper. Let
$-3<\gamma\le-2$, $a=|\gamma|$, $\Phi(w)=|w|^{-a}$, $\Phi_2(w)=|w|^{-2}$, $u=v-v_*$ and
$b_1=\int b\rd\sigma'$. We consider in $\R^3$
\begin{equation}\label{h:eq:B}
\begin{gathered}
\partial_sG=Q(G,G)=Q^+(G,G)-\nu_GG,\qquad \nu_G=b_1\Phi*G,\\
Q(G,G)(v)=\iint\frac{b(\cos\theta)}{|u|^a}(G'G'_*-GG_*)\rd\sigma'\rd v_*,
\end{gathered}
\end{equation}
where $v'=\frac12(v+v_*+|u|\sigma')$, $v'_*=\frac12(v+v_*-|u|\sigma')$ and
$\cos\theta=\sigma'\cdot u/|u|$. By Lemma~\ref{lem:cov} and by $\sigma'\to-\sigma'$, for
$\phi\ge0$
\begin{equation}\label{h:eq:covb}
\iint\frac b{|u|^a}\,\phi(v')\rd\sigma'\rd v_*\le c_\gamma(\Phi*\phi)(v),\qquad
\iint\frac b{|u|^a}\,\phi(v')\rd\sigma'\rd v\le c_\gamma(\Phi*\phi)(v_*),
\end{equation}
and the same bounds hold with $v'_*$ in place of $v'$. We write
\[
X(s)=\|G(s)\|_{L^\infty},\qquad\Lambda(s)=\|\Phi*G(s)\|_{L^\infty},\qquad
\|f\|_N=\sup_v\br v^N|f(v)|\quad(N\ge8).
\]
Let $0\le b\le b_+$ and $b_1>0$. We may take the even part of $b$, since this does not change
$Q(G,G)$ or $b_1,b_2$. For $G>0$ in $C^1$ let
\begin{gather*}
\psi=\nabla\log G,\qquad \varphi=\psi+v,\qquad \delta=G-M,\qquad M=(2\pi)^{-3/2}e^{-|v|^2/2},\\
i(G)=\int G|\psi|^2,\qquad I_k(G)=\int\br v^kG|\psi|^2,\qquad
\mathsf M_k(G)=\int\br v^kG,\qquad J(G)=\int G|\varphi|^2 .
\end{gather*}
For $G\ge0$ in $C^1$ we have $\nabla G=0$ on $\{G=0\}$, and $G|\psi|^2$ is understood as
$|\nabla G|^2/G$ on $\{G>0\}$ and $0$ elsewhere. For normalized $G$,
\begin{equation}\label{h:eq:J}
J(G)=i(G)+2\int v\cdot\nabla G+\int|v|^2G=i(G)-3 .
\end{equation}
We use $J_w=\int wG|\varphi|^2$ for a weight $w$, so $J=J_1$ and
$\mathcal J_\lambda=J_{\exp(\lambda|v|^2)}$. At a zero of $G$ we use the square in the
definition of $\mathcal J_\lambda$. Let $\mathcal C=\mathcal C(K,q)$ be the set of normalized
nonnegative data in $C^2$ satisfying \eqref{h:eq:data}.

Use $r=|u|$, $\sigma=u/r$, $z=(v+v_*)/2$. We have
\begin{equation}\label{h:eq:SX}
v=z+\tfrac r2\sigma,\quad v_*=z-\tfrac r2\sigma,\quad
\rd\mu:=\rd\sigma'\rd v_*\rd v=r^2\rd\sigma'\rd\sigma\rd r\rd z,\quad
\cos\theta=\sigma\cdot\sigma'.
\end{equation}
A prime replaces $\sigma$ by $\sigma'$. We use the two exchanges of particles and of the two
pairs, that is $(\sigma,\sigma')\mapsto(-\sigma,-\sigma')$ and
$(\sigma,\sigma')\mapsto(\sigma',\sigma)$.

\begin{lem}\label{h:lem:hardy}
$\sup_v(\Phi_2*f^2)(v)\le4\|\nabla f\|_{L^2}^2$ for $f\in H^1$. In particular, if
$G\ge0$ is in $C^1\cap L^1$ with $i(G)<\infty$,
\begin{equation}\label{h:eq:HS}
\|\Phi_2*G\|_{L^\infty}\le i(G),\qquad\|G\|_{L^3}\le C\,i(G),\qquad
\|\nabla\sqrt G\|_{L^2}^2=\tfrac14i(G) .
\end{equation}
\end{lem}
\begin{proof}
The first claim is Hardy's inequality in $\R^3$ with center $v$. To see that
$\nabla\sqrt G=\frac12\sqrt G\,\psi$ also when $G$ vanishes, use
$\sqrt{G+\epsilon}-\sqrt\epsilon$. These functions converge in $L^2$, and their gradients
converge in $L^2$ by domination by $|\nabla G|/(2\sqrt G)$ on $\{G>0\}$ and zero elsewhere.
Apply the first claim and Sobolev's inequality to $\sqrt G$.
\end{proof}

\begin{lem}\label{h:lem:data}
If $G\in C^2$, $G\ge0$ and $H(v)=\sup_{|w-v|\le1}(|\nabla G|+|\nabla^2G|)(w)$, then
$|\nabla G|^2\le2GH$. So $I_{2m}(G_0)\le C(m,K,q)$ for $G_0\in\mathcal C$. Moreover
$I_{2m}(G_1+G_2)\le I_{2m}(G_1)+I_{2m}(G_2)$.
\end{lem}
\begin{proof}
Let $g=|\nabla G(v)|>0$ and $e=\nabla G(v)/g$. For $0\le t\le1$ we have
$0\le G(v-te)\le G(v)-tg+\frac12t^2H$. We take $t=g/H\le1$. The second claim follows from
\eqref{h:eq:data}, and the last one from the convexity and homogeneity of $(x,p)\mapsto|p|^2/x$.
\end{proof}

Let $\mathcal P_N$ be the set of normalized $G_0\in C^1$ with
$c\br v^{-N}\le G_0\le C\br v^{-N}$ and $|\nabla G_0|\le C\br v^{-N}$ for some $c,C>0$.

\begin{lem}[Local theory]\label{h:lem:wp}
(i) For $0\le G_0\in L^1\cap L^\infty$ there is a unique maximal solution
$G\in C^1([0,T_*);L^1\cap L^\infty)$ of \eqref{h:eq:B}. We have $G\ge0$, the mass is conserved, and
$X(s)\to\infty$ as $s\to T_*$ if $T_*<\infty$.

(ii) If $\|G_0\|_N<\infty$, $N\ge8$, then $G\in C^1([0,T_*);\{\|\cdot\|_N<\infty\})$, momentum and
energy are conserved, and
\begin{equation}\label{h:eq:Ngrow}
\|G(s)\|_N\le\|G_0\|_N\exp\Big(C_N\int_0^s\Lambda\rd\tau\Big)\qquad(s<T_*).
\end{equation}

(iii) If $G_0\in C^1$ and $\|G_0\|_N+\|\nabla G_0\|_N<\infty$, then $G(s)\in C^1$ for $s<T_*$, and
$\|G\|_N+\|\nabla G\|_N$ is bounded on compact subintervals of $[0,T_*)$. If
$G_0\in\mathcal P_N$, then $G(s)\in\mathcal P_N$ for $s<T_*$, with constants $C$, $c^{-1}$ which are
bounded on compact subintervals of $[0,T_*)$. There $\psi$ is bounded.
\end{lem}
\begin{proof}
(i) By \eqref{h:eq:covb}, $|Q^+(f,g)|\le c_\gamma\|f\|_{L^\infty}\Phi*|g|$, and
$\Phi*|g|\le C(\|g\|_{L^\infty}+\|g\|_{L^1})$. So $Q$ is a bounded bilinear map of
$L^1\cap L^\infty$, and \eqref{h:eq:B} is an ordinary differential equation with a locally Lipschitz
right side. For $\lambda$ large the Picard iteration of
$\partial_sG+\lambda G=Q^+(G,G)+(\lambda-\nu_G)G$ preserves the sign on a short interval whose
length depends only on the norm. So $G\ge0$, the mass is conserved, and the length of the
interval depends only on $X$ and the mass.

(ii) Since $|v|^2\le|v'|^2+|v'_*|^2$, we have $\br v^N\le C(\br{v'}^N+\br{v'_*}^N)$. By
\eqref{h:eq:covb},
\begin{equation}\label{h:eq:bil}
\|Q^\pm(f,g)\|_N\le C\big(\|f\|_N\sup\Phi*|g|+\|g\|_N\sup\Phi*|f|\big)\le C\|f\|_N\|g\|_N .
\end{equation}
So there is a local solution in this space, which coincides with $G$. The bound
\eqref{h:eq:Ngrow} follows from \eqref{h:eq:bil} with $f=g=G$, and it shows that the solution in
this space exists on $[0,T_*)$. The conservation laws follow from $N>5$.

(iii) The lower bound follows from $\partial_sG\ge-\nu_GG$. We have
$\nabla Q(G,G)=Q(\nabla G,G)+Q(G,\nabla G)$, so by \eqref{h:eq:bil} the equation for $\nabla G$ is
linear with bounded coefficients in $\|\cdot\|_N$. More precisely, $Q$ is locally Lipschitz in the
Banach space of all $f\in C^1$ with $\|f\|_N+\|\nabla f\|_N<\infty$, so there is a local solution in
this space. It coincides with $G$, and by the linear equation for $\nabla G$ it exists on
$[0,T_*)$. The bounds for $G$ and $\nabla G$ imply that $\psi$ is bounded.
\end{proof}

\emph{Approximation.} For $G_0\in\mathcal C$ let $G_n$ be the solution with the radial
regularization
\begin{equation}\label{h:eq:bcond}
B_n=b(\sigma\cdot\sigma')\alpha_n(r),\qquad \alpha_n(r)=(r^2+n^{-2})^{-a/2},\qquad
\br r^{-a}\le\alpha_n\le r^{-a},\qquad |r\alpha_n'|\le a\alpha_n .
\end{equation}
The corresponding operators are denoted by $Q_n,Q_n^\pm$. For fixed $n$ they are bounded
bilinear maps from $L^1\times L^1$ to $L^1$. As in Lemma~\ref{h:lem:wp} positivity is
preserved, and mass conservation gives global existence. For fixed $v,r,\theta$ the direction
of $v_*'-v$ is uniform when the pair of directions is rotated uniformly, and its length is
$r\cos(\theta/2)$. On $\theta\le\pi/2$ the change of radius has bounded volume factor.
By evenness we obtain
\[
\|Q_n^+(G,G)\|_{L^\infty}\le C n^a\|G\|_{L^1}\|G\|_{L^\infty}.
\]
Thus the bounds of Lemma~\ref{h:lem:wp}(ii),(iii) hold on every compact interval for the
regularized problem. In particular all polynomial moments of $G_n$ are finite there. We shall
use the weak form
\[
\frac{\rd}{\rd s}\int wG\rd v=\tfrac12\iiint B_n F\Delta w\rd\mu,\qquad
 F=GG_*,\qquad \Delta w=w'+w_*'-w-w_* ,
\]
where $w$ is independent of time. This also proves conservation of momentum and energy.

For differentiating the information it is convenient to have a lower bound. On $[0,T]$, with
$n$ fixed, use first the initial value
\[
 (1-\epsilon)G_0+\epsilon p_N,\qquad
 p_N=c_N\big(1+|v|^2/(N-5)\big)^{-N/2},\qquad \int p_N\rd v=1 .
\]
An integration by parts gives $\int |v|^2p_N\rd v=3$. The solution $G$ with these data stays
in $\mathcal P_N$ since $G\ge\epsilon e^{-b_1n^a T}p_N$. Both $G$ and $\nabla G$ and their time
derivatives have upper bounds of order $\br v^{-N}$, and $\psi$ is bounded on this interval.
For any finite list of polynomial weights choose $N$ large enough, and then $\epsilon$ small
enough. Lemma~\ref{h:lem:data} bounds the initial moments and the weighted Fisher information
in terms of the data and the weights. By \eqref{h:eq:bil} the solutions converge to $G_n$ as
$\epsilon\to0$, uniformly on $[0,T]$ in $\|\cdot\|_N$ and in $L^1$ with any polynomial weight
of order less than $N-3$. The square roots converge in $L^2$. Local weak compactness of their
gradients and lower semicontinuity pass upper bounds for the weighted squares to $G_n$.

Until we return to the bounded solution, the constants of the a priori estimates depend only
on $K,q,b_+,b_2$ and the indicated parameters, uniformly in $2\le a<3$, $n$ and $T$. In the
differential estimates $G$ denotes the positive auxiliary solution just introduced.

\subsubsection{The Fisher information in lifted variables}\label{h:sec:lift}
At fixed $z,r$ we view $F$ as an even function of $\sigma$. Set
\[
 A=\varphi+\varphi_*,\qquad Y=\varphi-\varphi_*,\qquad
 C_r=\sigma\cdot Y,\qquad L_r=\sigma\times Y,\qquad
 \widehat\varphi'=\tfrac12(A'+C_r'\sigma-\sigma\times L_r').
\]
We use the difference of the three derivatives in these coordinates,
\begin{equation}\label{h:eq:Ddef}
 \Xi^2=|A-A'|^2+|C_r-C_r'|^2+|L_r-L_r'|^2,\qquad
 \mathcal B=\iiint B_n(F+F')\Xi^2\rd\mu .
\end{equation}
Since $Y=C_r\sigma-\sigma\times L_r$ and $|Y'|^2=|C_r'|^2+|L_r'|^2$, we have
$|\widehat\varphi'|\le|\varphi'|+|\varphi_*'|$ and $|\varphi-\widehat\varphi'|\le\Xi$.

\begin{lem}\label{h:lem:id}
For a fixed weight $w=w(v)$ of polynomial growth, with $N$ sufficiently large,
\begin{equation}\label{h:eq:id}
\begin{aligned}
 \frac{\rd}{\rd s}J_w={}&
 \iiint B_n w\big\{F'(2\varphi\cdot\widehat\varphi'-|\varphi|^2)-F|\varphi|^2\big\}\rd\mu\\
 &+2\iiint b\alpha_n'(r)w(\varphi\cdot\sigma)(F'-F)\rd\mu .
\end{aligned}
\end{equation}
\end{lem}
\begin{proof}
Differentiation gives the integral against $w$ of
$2\varphi\cdot(\nabla_v+v)Q_n(G,G)-|\varphi|^2 Q_n(G,G)$. Write $F=MM_*\,D$ and pull the
factor $MM_*=M'M_*'$ outside the angular integral. The term $vQ_n$ cancels its derivative.
At fixed $v_*$ we have
\[
 \nabla_v=\tfrac12\nabla_z+\sigma\partial_r-r^{-1}\sigma\times\mathcal L,\qquad
 \mathcal L=\sigma\times\nabla_{S^2}.
\]
Each component of $\mathcal L$ commutes with convolution on the sphere, by a simultaneous
rotation of both directions. The derivatives $\nabla_z,\partial_r,\mathcal L$ of $\log D$
are $A,C_r/2,rL_r/2$, respectively. Applying them under the angular integral therefore gives
$\widehat\varphi'$ on the gain side and $\varphi$ on the loss side. Differentiating the radial
factor gives the second line. The factor $r$ in $\mathcal L\log D$ cancels $r^{-1}$.
For fixed $n,N,\epsilon,T$ the radial factor and its derivative are bounded and
$|\varphi|+|\widehat\varphi'|\le C(1+|v|+|v_*|)$. For bounded $v$ the differentiated
angular integral is dominated by $C\br{v_*}^{1-N}$ since at least one outgoing speed is at
least $|v_*|/\sqrt2$. For the full integral with $w=O(\br v^k)$ use pair exchange on the
terms with $F'$. It suffices that $N>k+5$.
\end{proof}

In dimension three \cite[Proposition~7.11]{ISV26} gives $\Lambda_b\ge1$ for the constant in
\cite[(1.4)]{ISV26}. We need $4\Lambda_b>a^2$ with a uniform margin. The following estimate
gives $\Lambda_b\ge7/3$ at every angle.

\begin{lem}\label{h:lem:sphere}
Let $U$ be positive, even and of class $C^1$ on $S^2$. Put
$\ell(x)=x\times\nabla_{S^2}\log U(x)$ and $\mathfrak a=28/3$. For every nonnegative integrable
angular kernel,
\begin{equation}\label{h:eq:sphere}
 \iint b(x\cdot y)(U(x)+U(y))|\ell(x)-\ell(y)|^2\rd x\rd y
 \ge\mathfrak a\iint b(x\cdot y)\frac{(U(x)-U(y))^2}{U(x)+U(y)}\rd x\rd y .
\end{equation}
Both measures are surface area measures. The inequality holds also for the uniform mean at
each prescribed angle.
\end{lem}
\begin{proof}
\emph{Reduction to a great circle.} Since $U$ and $\ell$ are even we may fix an angle
$0<\theta\le\pi/2$. Let $x(t)$ be a uniformly oriented great circle of speed one with unit normal
$n$ and $x'=n\times x$. For $x=x(t)$, $y=x(t+\theta)$ this gives the uniform mean on pairs of
directions with $x\cdot y=\cos\theta$. Along $n$ we have
$\ell(x)\cdot n=(\log U(x(t)))'$. In the plane of the circle the components of $\ell(x),\ell(y)$
are parallel to $n\times x,n\times y$ respectively. Projecting their difference onto $y$ bounds
its squared length from below by $\sin^2\theta$ times the squared length of the first component.
Projection onto $x$ gives the same bound with the second one. Multiply these bounds by $U(x)$ and
$U(y)$ respectively and add. At a fixed endpoint the mean of a squared tangent component is
half the squared norm, so the planar contribution is at least
\[
 \sin^2\theta\int_{S^2} U|\nabla_{S^2}\log U|^2\frac{\rd x}{4\pi}.
\]
This is the mean over circles of $8\sin^2\theta\int |u'|^2$, with $u(t)=\sqrt{U(x(t))}$.
Here and below integrals in $t$ denote averages over a period, unless otherwise stated.

The function $u$ is positive and $\pi$-periodic. Put $v(t)=u(t+\theta)$ and $E=\int |u'|^2$.
Including the component along $n$, it suffices to show
\[
 D_\parallel+8\sin^2\theta\,E\ge
 \mathfrak a\int\frac{(u^2-v^2)^2}{u^2+v^2},\qquad
 D_\parallel=\int (u^2+v^2)|2u'/u-2v'/v|^2 .
\]

\emph{The case $\cos\theta\le63/100$.}
Write $u=r\cos\varphi$, $v=r\sin\varphi$ and $Z=(u^2-v^2)/(u^2+v^2)^{1/2}=r\cos(2\varphi)$.
Then
\[
 D_\parallel=16\int\frac{r^2\varphi'^2}{\sin^2(2\varphi)},\qquad
 2E=\int(r'^2+r^2\varphi'^2).
\]
Since $|Z'|^2\le r'^2+4r^2\varphi'^2$, the left side is at least
$4\sin^2\theta\int Z'^2$.
The factor $(u+v)/(u^2+v^2)^{1/2}$ lies in $[1,\sqrt2]$. Taking $\lambda=2/(1+1/\sqrt2)$ gives
\[
 |Z-\lambda(u-v)|\le (3-2\sqrt2)|Z|.
\]
As $\int(u-v)=0$, the squared mean of $Z$ is at most $(3-2\sqrt2)^2\int Z^2$.
The periodic Poincar\'e inequality now gives a factor $16\sin^2\theta(1-(3-2\sqrt2)^2)>\mathfrak a$
in front of $\int Z^2$.
Here $\sin^2\theta\ge1-(63/100)^2$ and $(3-2\sqrt2)^2<3/100$.

\emph{The case $\cos\theta\ge63/100$.}
Write $s=\sin\theta$ and set
\[
 h=(u+v)/2,\quad d=(v-u)/2,\quad y=d/h,\qquad
 W(y)=\frac{1+y^2}{(1-y^2)^2},\qquad A=\int h^2 W(y)y'^2 .
\]
Then $|y|<1$, $D_\parallel=32A$ and the integral on the right is
$8\int d^2/(1+y^2)$. It suffices to prove
\[
 A+\tfrac14 s^2 E\ge \tfrac73\int d^2 .
\]
Write $H=\int h'^2$, $L=\int d'^2$ and $B_0=\int h'd$. Then $E=H+L$ and
\[
 4B_0^2\le AH,\qquad A\ge L-H .
\]
For the first bound, let $c=(\int h^{-2})^{-1}$. The function
$h(t)\exp(i c\int_0^t h(\tau)^{-2}\rd\tau)$, with the integral in the exponent unnormalized, is
antiperiodic under a shift by $\pi$. Its lowest squared frequency is one. Hence
\[
 \int h^2-c\le H,\qquad
 4 B_0^2=\left|\int (h^2-c)y'\right|^2
 \le A\int (h^2-c)^2/h^2=A\left(\int h^2-c\right).
\]
Here we used $W\ge1$ and integration by parts. For the second bound use $d'=yh'+hy'$ and
$y^2+W(y)^{-1}\le1$ to get $d'^2\le h'^2+h^2 W(y)y'^2$, then integrate.

Take $\delta=3s^2/32$ and $\tau=11s/40$. By these two estimates,
\[
 (1-\delta)A\ge4\tau B_0-\frac{\tau^2}{1-\delta}H,\qquad
 \delta A\ge\delta(L-H).
\]
Since $s^2\le1-(63/100)^2$, we have $5/8-121/[400(1-\delta)]\ge3/10$. Thus
\[
 A+\tfrac14 s^2 E\ge \tfrac3{40}s^2H+\tfrac{11}{10}s B_0+\tfrac{11}{32}s^2 L .
\]
On the mode $e^{2int}$ the multipliers of $h'$ and $d$ relative to $u$ are
$2in e^{in\theta}\cos(n\theta)$ and $i e^{in\theta}\sin(n\theta)$.
Modes with $\sin(n\theta)=0$ contribute nothing to $\int d^2$. For the other modes, Parseval and
symmetry reduce the proof to showing, for integers $n\ge1$,
\[
 P(z,q)=\tfrac3{10}z^2+\tfrac{11}5 z+\tfrac{11}8 q^2\ge\tfrac73,\qquad
 q=n\sin\theta,\quad z=q\cot(n\theta).
\]

\emph{The integer frequencies.}
For $n=1$, $z=\cos\theta$ and $q^2=1-z^2$. The quadratic
$11/8+11z/5-43z^2/40$ is concave. Its values at $63/100$ and $1$ are
$7/3+1199/1200000$ and $5/2$, respectively.
For $q^2\ge14/3$, completing the square gives $P\ge77/12-121/30>7/3$.
We may therefore take $n\ge2$ and $q^2<14/3$. For fixed $q$, the function $n\theta=n\arcsin(q/n)$
decreases with $n$ since $\arcsin x$ is convex on $[0,1]$ and vanishes at zero.

For $q^2\le2$, use $n\theta\le2\arcsin(q/2)\le\pi/2$ to obtain
\[
 z\ge\frac{1-q^2/2}{\sqrt{1-q^2/4}}\ge1-q^2/2,\qquad
 P\ge\tfrac52-\tfrac1{40}q^2+\tfrac3{40}q^4>\tfrac73 .
\]
For $2<q^2<14/3$ we need only consider $z<0$. If $n=2$ then $z=(2-q^2)/(2\cos\theta)$, so
$q^2\ge2-5z/4$.
If $n\ge3$ put $x=\sqrt{1-q^2/9}>\sqrt{13/27}$. By $n\theta\le3\arcsin(q/3)<\pi$ and the
triple-angle identity,
\[
 z\ge \frac{3x(4x^2-3)}{4x^2-1}
    =\frac{4x}{3(4x^2-1)}\left(\tfrac94-q^2\right).
\]
The positive factor is at most one since $12x^2-3>4x$ already at $x=\sqrt{13/27}$ and the difference
is increasing. Thus $z<0$ implies $q^2\ge9/4-z$.
Inserting these bounds in $P$ gives respectively
\[
 P\ge\tfrac3{10}z^2+\tfrac{77}{160}z+\tfrac{11}4\quad(n=2),\qquad
 P\ge\tfrac3{10}z^2+\tfrac{33}{40}z+\tfrac{99}{32}\quad(n\ge3).
\]
Both quadratics exceed $7/3$ by completing the square. This proves the scalar
inequality on each circle. Averaging over the orientations and using the planar
contribution estimated above gives \eqref{h:eq:sphere} at the prescribed angle.
\end{proof}

For the normalization of the angular constant, let
$Kh(x)=\int b(x\cdot y)(h(y)-h(x))\rd y$. Since $\mathcal L$ commutes with $K$,
$\frac12 K|\mathcal Lh|^2-\mathcal Lh\cdot\mathcal LKh$ is half the integral of
$b|\mathcal Lh(y)-\mathcal Lh(x)|^2$ in $y$. For $h=\log U$ integration against $U(x)\rd x$
gives one quarter of the left side of \eqref{h:eq:sphere}, as in \cite[Lemma~B.2]{ISV26}.

In his work on propagation of chaos for very soft potentials, Tabary \cite[Theorem~1.9]{Tab26}
requires a uniform gap in the angular inequality for a sequence of bounded kernels $b_k$.
For any sequence as in (15) of \cite{Tab26}, Lemma~\ref{h:lem:sphere} gives
$\Lambda_{b_k}\ge7/3$ in the normalization of (14) there. Hence
$|\gamma|/(2\sqrt{\Lambda_{b_k}})\le\sqrt{27/28}<1$ uniformly in $k$ for
$-3<\gamma\le-2$, which gives (16) of \cite{Tab26}.

For clarity, the same comparison holds for nonnegative even $U\in C^1(S^2)$
of finite Fisher information, with $\ell=0$ on $\{U=0\}$. Apply the inequality
to $U+\epsilon$. The new logarithmic derivative is $\lambda_x\ell(x)$,
$\lambda_x=U(x)/(U(x)+\epsilon)$. On $U(x)\ge U(y)$ write its difference as
$\lambda_y(\ell(x)-\ell(y))+(\lambda_x-\lambda_y)\ell(x)$. Since
$(U(x)+U(y)+2\epsilon)\lambda_x^2\le2U(x)$, the weighted square is bounded by
$4U(x)(|\ell(x)-\ell(y)|^2+|\ell(x)|^2)$. This is integrable against $b_k$
if the original left side is finite, since $b_k$ is bounded and
$\int U|\ell|^2<\infty$. We use symmetry and dominated convergence,
taking the quotient on the right to be zero where both values vanish.

The comparison of the dissipation of the Fisher information with a Landau entropy production
is given in \cite[Proposition~24.3, (24.7)]{Vil25}. In \eqref{h:eq:DL} we retain all three terms
of $\Xi^2$ in $\mathcal B$. We shall use them to estimate the errors due to the weights at
small relative speeds.

\begin{prop}\label{h:prop:unw}
Let $\mu_0=(1-3/\sqrt{\mathfrak a})/8>0$. We have
\begin{equation}\label{h:eq:DL}
 \frac{\rd}{\rd s}J\le-\mu_0\mathcal B,\qquad
 \mathcal B\ge\tfrac12 b_2D_L,\qquad
 D_L=\iint GG_*\br u^{-a}|\Pi_u(\varphi-\varphi_*)|^2\rd v_*\rd v ,
\end{equation}
where $\Pi_u=I-\sigma\otimes\sigma$. More generally put
$\mathcal B_\omega=\iiint B_n\omega(F+F')\Xi^2\rd\mu$ for a nonnegative measurable
$\omega=\omega(z,r)$ of polynomial growth, taking $N$ sufficiently large. Inserting $\omega$ in the
two integrals on the right of \eqref{h:eq:id} for $w=1$ gives
an upper bound $-\mu_0\mathcal B_\omega$ for their sum, and
\begin{equation}\label{h:eq:projection}
 \iiint B_n\omega\big\{r^{-2}(\sqrt F-\sqrt{F'})^2+
 F|\Pi_u(\varphi-\varphi_*)|^2\big\}\rd\mu\le C\mathcal B_\omega .
\end{equation}
\end{prop}
\begin{proof}
In \eqref{h:eq:id} take $w=1$. Average first over the exchange of particles and then over
the exchange of the pairs. The mixed products of logarithmic gradients give the scalar
products $A\cdot A'$, $C_r C_r'$ and $L_r\cdot L_r'$, since
$Y\cdot(C_r'\sigma-\sigma\times L_r')=C_r C_r'+L_r\cdot L_r'$. Thus
\begin{equation}\label{h:eq:identity}
 J'=-\tfrac18\mathcal B+
 \tfrac12\iiint b\alpha_n'(r)(C_r-C_r')(F'-F)\rd\mu .
\end{equation}
At fixed $z,r$ we have $\sigma\times\nabla_{S^2}\log F=rL_r/2$. By
Lemma~\ref{h:lem:sphere},
\begin{equation}\label{h:eq:difference}
 \iint b\frac{(F-F')^2}{F+F'}\rd\sigma\rd\sigma'
 \le\frac{r^2}{4\mathfrak a}
 \iint b(F+F')|L_r-L_r'|^2\rd\sigma\rd\sigma' .
\end{equation}
Use $|r\alpha_n'|\le a\alpha_n$, the Cauchy--Schwarz inequality and
$2xy\le x^2+y^2$ for the norms of the two differences of $C_r$ and $L_r$. The last term
of \eqref{h:eq:identity} is at most $a\mathcal B/(8\sqrt{\mathfrak a})$ in absolute value.
These calculations apply also with the factor $\omega$.

Since $\sigma'\cdot L_r'=0$, projection onto $\sigma'$ gives
\[
 \int b|L_r-L_r'|^2\rd\sigma'\ge\int b|\sigma'\cdot L_r|^2\rd\sigma'
 =\tfrac12 b_2|L_r|^2=\tfrac12 b_2|\Pi_u(\varphi-\varphi_*)|^2 .
\]
This proves the second bound in \eqref{h:eq:DL}. With
$(\sqrt F-\sqrt{F'})^2\le(F-F')^2/(F+F')$ and \eqref{h:eq:difference} it proves
\eqref{h:eq:projection} as well. By truncation this last estimate holds for any nonnegative
measurable $\omega(z,r)$.
\end{proof}
In particular \eqref{h:eq:J}, Lemmas~\ref{h:lem:data} and \ref{h:lem:hardy} give
\[
 i(G(s))+\|G(s)\|_{L^3}+\|\Phi_2*G(s)\|_{L^\infty}
 +\int_0^s\mathcal B(\tau)\rd\tau\le C .
\]

\subsubsection{Coercivity of the dissipation}\label{h:sec:coer}
\begin{prop}\label{h:prop:coer}
Let $G>0$ be normalized, of class $C^1$, with $i(G)\le i_0$, $\mathsf M_7(G)<\infty$ and enough
decay for the integrations by parts below. Then
\begin{equation}\label{h:eq:coer}
\int G\br v^{-5}|\varphi|^2\rd v\le C(i_0)\,\mathsf M_7(G)\,D_L(G).
\end{equation}
\end{prop}
\begin{proof}
Let $T=\int Gv\otimes v$, with eigenbasis $e_1,e_2,e_3$ and eigenvalues $\tau_i$, $\sum\tau_i=3$,
and $\omega(v,v_*)=u\times(\varphi-\varphi_*)$, so $|\omega|=|u||\Pi_u(\varphi-\varphi_*)|$. We have
$\int G\varphi=0$, $\int v_iG\varphi=Te_i-e_i$, $\int G\,v\times\varphi=0$ and
$\int v_iG\,v\times\varphi=\int v_iv\times\nabla G=0$. Expanding the product we obtain
\[
\int G_*v_{*i}\,\omega\rd v_*=-v\times(Te_i-e_i)-Te_i\times\varphi
=e_i\times\big((\tau_i-1)v-\tau_i\varphi\big).
\]
Let $g_i$ be the modulus of the left side. For $j\ne i$ it follows that
\begin{equation}\label{h:eq:gi}
\big|\varphi_j-(1-\tau_i^{-1})v_j\big|\le\tau_i^{-1}g_i ,\quad
g_i^2\le\int G_*|v_*|^2|u|^2\br u^a\rd v_*\int G_*\frac{|\Pi_u(\varphi-\varphi_*)|^2}{\br u^a}\rd
v_* .
\end{equation}
The first factor in this last bound is at most $C\br v^{2+a}\mathsf M_{4+a}\le C\br v^5\mathsf M_7$,
so
$\int G\br v^{-5}g_i^2\le C\mathsf M_7D_L$. From
$1=-\int v_i\partial_iG\le\tau_i^{1/2}i_0^{1/2}$ we have $\tau_i^{-1}\le i_0$.

For $j$ given let $i\neq i'$ be the two other indices. By \eqref{h:eq:gi},
$|\tau_i^{-1}-\tau_{i'}^{-1}||v_j|\le i_0(g_i+g_{i'})$, so
$|\tau_i^{-1}-\tau_{i'}^{-1}|^2\int G\br v^{-5}v_j^2\le C(i_0)\mathsf M_7D_L$. The marginal
$\rho_j$ of $G$ in $v_j$ satisfies $\sup\rho_j\le\int|\rho_j'|\le i_0^{1/2}$. So the mass of
$\{|v_j|\le\frac18i_0^{-1/2}\}$ is at most $\frac14$, and the mass of $\{|v|^2\ge6\}$ is at most
$\frac12$. Hence $\int G\br v^{-5}v_j^2\ge c(i_0)>0$. It follows that all differences of the
numbers $\tau_i^{-1}$ are at most $E$, $E^2=C(i_0)\mathsf M_7D_L$. Since $\sum\tau_i=3$, the number
$1$ lies between the smallest and the largest $\tau_i^{-1}$, so $|1-\tau_i^{-1}|\le E$. By
\eqref{h:eq:gi}, $|\varphi_j|\le i_0g_i+E|v_j|$, and we integrate the square against
$G\br v^{-5}$. This implies \eqref{h:eq:coer}.
\end{proof}

\subsubsection{Moments}\label{h:sec:mom}
\begin{lem}\label{h:lem:mom}
For every even integer $k\ge4$, taking $N>k+5$ and then $\epsilon$ sufficiently small, we have
\begin{equation}\label{h:eq:moment}
 \frac{\rd}{\rd s}\mathsf M_k+c_k\mathsf M_{k-a}
 \le C_k+C_k\mathcal B\mathsf M_k,\qquad
 \mathsf M_k(s)\le C_k(1+s).
\end{equation}
\end{lem}
\begin{proof}
Put $w=\br v^k$. For some $d_k>0$,
\begin{equation}\label{h:eq:pov}
 \int b\big(\br{v'}^k+\br{v_*'}^k\big)\rd\sigma'
 \le (b_1-d_k)\br v^k+C_k\br{v_*}^k.
\end{equation}
Indeed, $|v'|\le|v|\cos(\theta/2)+2|v_*|$ and the analogous bound for $|v_*'|$ holds with
$\sin(\theta/2)$. Use $(x+y)^k\le(1+\eta)x^k+C_{k,\eta}y^k$ for $x,y\ge0$ and small $\eta$,
and $1-\cos^k(\theta/2)-\sin^k(\theta/2)\ge\frac12\sin^2\theta$. Moreover one can take
$b_1-d_k$ arbitrarily small for all sufficiently large $k$, since the integral of
$b(\cos^k(\theta/2)+\sin^k(\theta/2))$ is at most $Cb_+/k$.

On $|v|\ge R$, $|v_*|\le\eta |v|$ the integral of $b\Delta w$ is at most $-d_kw/2$, for
$\eta$ small and then $R$ large. Here $r\ge1$ and $\alpha_n\ge c\br v^{-a}$.
The ball in $v_*$ has mass at least $1/2$ by the energy bound. This region and its symmetric
one contribute at most $-c_k\mathsf M_{k-a}+C_k$ to the derivative. In the rest of $r\ge1$
take $|v|\ge |v_*|$. Taylor expansion about $z$ gives
$|\Delta w|\le C_k r^2\br v^{k-2}$. Since $|v|\le R$ or $|v_*|\ge\eta |v|$, the energy bound
and $r^{2-a}\le1$ give a contribution at most $C_k\mathsf M_{k-4}$.

The set $r<1$ is invariant under exchange of the pairs. Replace $F$ by $(F-F')/2$ in the
integral of $B_n F\Delta w$ there. By \eqref{h:eq:projection} and the Cauchy--Schwarz inequality,
\[
 \left|\iiint_{r<1} B_nF\Delta w\rd\mu\right|
 \le C\mathcal B^{1/2}\left(\iiint_{r<1}B_n r^2 F|\Delta w|^2\rd\mu\right)^{1/2}
 \le C_k\mathcal B^{1/2}\mathsf M_{k-2}.
\]
In the last step use the same Taylor estimate, $r^{6-a}\le1$ and the comparability of
$\br v,\br{v_*}$. Since $\mathsf M_{k-2}^2\le\mathsf M_k\mathsf M_{k-4}$, this is at most
$C_k\mathcal B\mathsf M_k+C_k\mathsf M_{k-4}$. Absorb $\mathsf M_{k-4}$ using $k-a\ge k-3$.
The bound of $\int_0^s\mathcal B$ and Gronwall's inequality prove \eqref{h:eq:moment}.
\end{proof}

\subsubsection{Weighted Fisher information}\label{h:sec:wF}
For $m\ge4$, $j\ge1$ an integer and $0\le\lambda\le1/8$, put
\begin{equation}\label{h:eq:weights}
 E=E_{j,\lambda}=(1+\lambda|v|^2/j)^j,\qquad
 w=\br v^m E,\qquad W=w\nu_0,\qquad \nu_0=\br v^{-a}.
\end{equation}
The estimates below are uniform in $j,\lambda$. Write
\[
 L=(1+|v|^2+|v_*|^2)^{1/2},\qquad
 w_0=\min_{\omega\in S^2}w(z+r\omega/2),\qquad d=w-w_0,\qquad
 U_\kappa=\{r\le\kappa L^{-16}\}
\]
with $0<\kappa<1/10$. The function $w_0$ and the set $U_\kappa$ depend only on $z,r$.
The reason for subtracting the minimum is that it leaves a nonnegative weight, small when
$r$ is small, and on the minimum we have the full dissipation of Proposition~\ref{h:prop:unw}.

\begin{lem}\label{h:lem:tiny}
For every $\eta>0$ there is $\kappa>0$ depending only on $m,\eta$ and the bounds of the data
and the kernel such that the part of \eqref{h:eq:id} on $U_\kappa$ satisfies
\begin{equation}\label{h:eq:tiny}
 (J_w')_{U_\kappa}\le-\tfrac12\mu_0 S+\eta J_W,\qquad
 S=\iiint_{U_\kappa}B_n w_0(F+F')\Xi^2\rd\mu .
\end{equation}
\end{lem}
\begin{proof}
All triple integrals in this proof are restricted to $U_\kappa$. There the four velocity
brackets are comparable to $L$. Since $|\nabla\log w|\le C_m\br v$, the four weights are
comparable to $w_0$ and $0\le d\le C_m rLw_0$. With $D_F=|\sqrt F-\sqrt{F'}|$,
\eqref{h:eq:projection} gives
\[
 \iiint B_n w_0\big\{r^{-2}D_F^2+F|\Pi_u(\varphi-\varphi_*)|^2\big\}\rd\mu\le C S .
\]
The term of $w_0$ in \eqref{h:eq:id} is at most $-\mu_0 S$. For the term of $d$ write the
braces in the first line as
\[
 (F'-F)|\varphi|^2+2F'\varphi\cdot(\widehat\varphi'-\varphi).
\]

\emph{The two terms with differences of first order.}
Using $|\varphi-\widehat\varphi'|\le\Xi$, the term of $2F'$ and the term of $\alpha_n'$ in
\eqref{h:eq:id}, both with the weight $d$, are bounded in absolute value by
$\xi S+C_{m,\xi}I_1$ for any $\xi>0$, where
\[
 I_1=\iiint B_n w_0 r^2L^2(F+F')|\varphi|^2\rd\mu
 \le C\kappa^2 S+C\kappa J_W .
\]
Indeed, for the radial derivative use $|r\alpha_n'|\le3\alpha_n$ and
$|F'-F|=(\sqrt F+\sqrt{F'})D_F$ before the Cauchy--Schwarz inequality. For the part of $I_1$
with $F'$ use $|\varphi|^2\le C(\Xi^2+|\varphi'|^2+|\varphi_*'|^2)$ and exchange the pairs,
then the particles. For the term with $F$ use $r^{4-a}L^2\le\kappa L^{-14}$,
$w_0 L^{-14}\le W$ and $\sup_v\int r^{-2}G_*\rd v_*\le i(G)$.

\emph{The term with the square of one logarithmic gradient.}
In the term with $(F'-F)|\varphi|^2$ keep only $F'>F$. Use the same estimate of
$|\varphi|^2$ and the two exchanges. The upper bound is $C_m\kappa S+C_m I_2$, with
\[
 I_2=\iiint_{F'\le F} B_n w_0 r L D_F\sqrt F\,|\varphi|^2\rd\mu .
\]
Take $\tau=\tau_0\br v^{-5}$ with $0<\tau_0<1/2$. We distinguish three regions.

(i) If $|\Pi_u\varphi|<\tau|\varphi|$, then at fixed $v$ the direction $\sigma$ lies in two
caps of total area at most $C\tau^2$. We claim that
\[
 \int_{\{|\Pi_u\varphi|<\tau|\varphi|\}}r^{-2}G_*\rd v_*\le C\tau i(G).
\]
At fixed $r$ the integral of $G(v-r\sigma)$ on the caps is at most $C\tau$ times the squared
$H^1(S^2)$ norm of $\sqrt{G(v-r\sigma)}$, by H\"older's inequality and
$H^1(S^2)\subset L^4(S^2)$. Integrate in $\rd r$. Hardy's inequality controls the term of
order zero. The spherical derivative gives a factor $r$, so the other term is bounded by
$C\int|\nabla\sqrt G|^2$. This proves the claim. As $D_F\le\sqrt F$ on the domain of $I_2$,
$r^{1-a}\le r^{-2}$ and $L\tau w_0\le C\tau_0 W$, the contribution is at most $C\tau_0 J_W$.

(ii) If $|\Pi_u\varphi|\ge\tau|\varphi|$ and $|\varphi_*|\le\tau|\varphi|/2$, then
$|\Pi_u(\varphi-\varphi_*)|\ge\tau|\varphi|/2$. Since $rL\tau^{-2}\le\kappa\tau_0^{-2}$,
this part is at most $C\kappa\tau_0^{-2} S$ by \eqref{h:eq:projection}.

(iii) In the remaining region $|\varphi|^2\le 2\tau^{-1}|\varphi||\varphi_*|$. Apply
\eqref{h:eq:projection} to the factor $D_F/r$ and use the Cauchy--Schwarz inequality. This
part contributes at most
\[
 \xi S+C_\xi\iiint B_n w_0 r^4 L^2\tau^{-2}F|\varphi|^2|\varphi_*|^2\rd\mu
 \le\xi S+C_\xi\kappa\tau_0^{-2}J_W J .
\]
In fact $r^{4-a}L^2\tau^{-2}\le\kappa\tau_0^{-2}L^{-4}$, and $L^{-4}w_0\le W$. Now $J$
is bounded, and we take $\xi$, $\tau_0$, $\kappa$ small in this order.
\end{proof}

\emph{The complement of $U_\kappa$.} Let $O=U_\kappa^c$. On $O$ use
Proposition~\ref{h:prop:unw} with $w_0$. For $d$ use
$2\varphi\cdot\widehat\varphi'-|\varphi|^2
=|\widehat\varphi'|^2-|\varphi-\widehat\varphi'|^2$. Bound the first square by
$2(|\varphi'|^2+|\varphi_*'|^2)$ and exchange the pairs and the particles. As $w_0\ge1$,
Lemma~\ref{h:lem:tiny} gives
\begin{equation}\label{h:eq:split}
\begin{aligned}
 J_w'&\le-\tfrac12\mu_0\mathcal B+\eta J_W-\mathcal N
       +\int G|\varphi|^2 H_w\rd v+\mathcal R,\\
 \mathcal N&=\iiint_O B_n d F'|\varphi-\widehat\varphi'|^2\rd\mu,\qquad
 H_w=\iint_O B_n G_*[2(d'+d_*')-d]\rd\sigma'\rd v_*,\\
 \mathcal R&=2\iiint_O b\alpha_n'(r)d(\varphi\cdot\sigma)(F'-F)\rd\mu .
\end{aligned}
\end{equation}
We use the elementary bounds
\begin{equation}\label{h:eq:offtiny}
 \alpha_n\le C_\kappa L^{48},\qquad |\alpha_n'|\le C_\kappa L^{64}
 \qquad\text{on } O .
\end{equation}

\begin{prop}\label{h:prop:wF}
For all sufficiently large even integers $m$,
\begin{equation}\label{h:eq:rough}
 J_{\br v^m}(G(s))\le C_m(1+s)^3 .
\end{equation}
The power of $1+s$ is independent of $m$.
\end{prop}
\begin{proof}
Take $\lambda=0$ in \eqref{h:eq:weights}. In $H_w$ on $\br{v_*}\ge\br v/3$ we have
$L\le C\br{v_*}$. By \eqref{h:eq:offtiny} and Lemma~\ref{h:lem:mom} the positive contribution
is at most $C_{m,\kappa}(1+s)$. On $\br{v_*}<\br v/3$ we have $r$ comparable to $\br v$ and
the pair belongs to $O$. Since $d\ge w-w_*$, choose $m$ in \eqref{h:eq:pov} so that
$2(b_1-d_m)\le b_1/2$. The angular integral of $b[2(d'+d_*')-d]$ is then at most
$-b_1w/2+C_m w_*$. For large $|v|$ the inner ball has mass at least $1/2$. Thus
\[
 H_w\le-c_0W+C_{m,\kappa}(1+s),\qquad
 \int G|\varphi|^2H_w\rd v\le -c_0J_W+C_{m,\kappa}(1+s),
\]
where $c_0>0$ is independent of $\kappa$. This allows us to fix $\eta<c_0/4$ before choosing
$\kappa$.

For $\mathcal R$ use $d/r\le C_m L^{m-1}$, and for the part with $F'$ use
$|\varphi|\le\Xi+|\varphi'|+|\varphi_*'|$. Bound the term of $\Xi$ by the Cauchy--Schwarz
inequality and exchange the pairs in the other two. We get
\begin{align*}
 |\mathcal R|&\le\tfrac14\mu_0\mathcal B+
 C_m\iiint_O B_n L^{2m} F(1+|\varphi|+|\varphi_*|)\rd\mu\\
 &\le\tfrac14\mu_0\mathcal B+C_{m,\kappa}(1+s)^2 .
\end{align*}
For the last bound use \eqref{h:eq:offtiny}, $L\le\br v\br{v_*}$ and
$\int\br v^l G|\varphi|\rd v\le J^{1/2}\mathsf M_{2l}^{1/2}$. Integration of
\eqref{h:eq:split} proves \eqref{h:eq:rough}.
\end{proof}

\subsubsection{Decay of the relative Fisher information}\label{h:sec:decay}
\begin{prop}\label{h:prop:decay}
For every $k,l\ge0$,
\begin{equation}\label{h:eq:poly}
 J(G_n(s))+\|\br v^k(G_n(s)-M)\|_{L^1\cap L^2}\le C_{k,l}(1+s)^{-l}.
\end{equation}
In particular $\sup_{s,n}\mathsf M_k(G_n(s))<\infty$.
\end{prop}
\begin{proof}
Put $P=\sqrt G-\sqrt M$. By the Gaussian Poincar\'e inequality applied to $\sqrt{G/M}$ we have
$1-(\int\sqrt{GM})^2\le J/4$. Thus $\|P\|_{L^2}^2\le J/2$. Expanding the square of
$2\nabla P+vP=\sqrt G\,\varphi$ and integrating by parts gives
\begin{equation}\label{h:eq:sq}
 4\|\nabla P\|_{L^2}^2+\|vP\|_{L^2}^2=J+6\|P\|_{L^2}^2\le4J .
\end{equation}
Since $\delta=P(\sqrt G+\sqrt M)$, this implies $\|\delta\|_{L^1\cap L^3}\le C\sqrt J$ by
\eqref{h:eq:HS}.

Interpolate $\mathsf M_2$ and $\mathsf M_{22}$ to obtain
$\mathsf M_7\le C(1+s)^{1/4}$. By \eqref{h:eq:DL} and Proposition~\ref{h:prop:coer},
$J'\le-c(1+s)^{-1/4}J_{\br v^{-5}}$. Split $J$ at $\br v=(1+s)^{1/10}$ and apply
Proposition~\ref{h:prop:wF} on the exterior. We obtain
\begin{equation}\label{h:eq:polysplit}
 J'\le-c(1+s)^{-3/4}\big(J-C_m(1+s)^{3-m/10}\big).
\end{equation}
Given $l>0$, take $m>10(l+3)$ sufficiently large and even. For all sufficiently large $s$,
$C_l(1+s)^{-l}$ is a supersolution if $C_l$ is large, since
$l(1+s)^{-1/4}\le c/2$ there. Enlarge $C_l$ to cover the initial interval. Let
$\epsilon\to0$ for fixed $n,T$. Interpolating the bound for $\|\delta\|_{L^1}$ with
\eqref{h:eq:moment} gives every polynomial rate for $\|\br v^k\delta\|_{L^1}$. Finally
$\|\br v^k\delta\|_{L^2}\le\|\br v^{4k}\delta\|_{L^1}^{1/4}\|\delta\|_{L^3}^{3/4}$, which
proves \eqref{h:eq:poly}.
\end{proof}

\begin{lem}\label{h:lem:exp}
There exists $\bar q>0$ depending only on the bounds of the data and the kernel with
\begin{equation}\label{h:eq:gm}
 \sup_{n,s}\int e^{\bar q|v|^2}G_n(s,v)\rd v\le C .
\end{equation}
\end{lem}
\begin{proof}
Here $G=G_n$. Set $m=4$, $w=\br v^4 E$ as in \eqref{h:eq:weights} and
$Z(s,\lambda)=\int wG\rd v$. Take $A_0>4\sup_{n,s}\mathsf M_4(G_n(s))$, which is possible
by Proposition~\ref{h:prop:decay}. We estimate the derivative at fixed $\lambda$ as long as
$Z\le A_0$ and $0\le\lambda\le\lambda_1$, where $\lambda_1\le1/8$ will be decreased.
For each fixed $k,l\ge0$ we have
\begin{equation}\label{h:eq:small}
 \|\br v^k E^{1/16}\delta\|_{L^{32/17}}
 \le \|E\delta\|_{L^1}^{1/16}\|\br v^{16k/15}\delta\|_{L^2}^{15/16}
 \le C_{A_0,k,l}(1+s)^{-l}.
\end{equation}
We use this small fraction of the weight also for dilatations below.

\emph{The part $r<1$.} Taylor expansion at $z$ gives
\[
 |\Delta w|\le C r^2\br v^6 E E_*^{1/16}.
\]
Indeed $|\nabla^2 w(y)|\le C\br y^6 E(y)$ and the ball with center $z$ and radius $r/2$
lies in $|y|\le |v|+1$. The function $h(x)=j\log(1+\lambda x/j)$ is concave, increasing and
vanishes at zero. So $h(x+y)-h(x)\le yh'(x)\le yh(x)/x$ for $x,y>0$, and
$h(2x)\le2h(x)$. For $|v|$ sufficiently large, $|v_*|^2\ge |v|^2/2$ and
$2|v|+1\le |v|^2/32$. Therefore
$h((|v|+1)^2)-h(|v|^2)\le h(|v|^2)/32\le h(|v_*|^2)/16$.
At bounded velocities the claim holds by increasing $C$.

In the weak form subtract the integral of $MM_*\Delta w$, which is zero by exchange of the
pairs. Write $F-MM_*=G\delta_*+\delta M_*$ and exchange the particles in the second term.
On $r<1$ we can put two powers of $\br v$ on $\br{v_*}$. Since
$\|\ind_{r<1}r^{2-a}\|_{L^{32/15}(\rd u)}\le C$, the absolute value of this part is at most
\[
 C\left(\int w(G+M)\rd v\right)\|\br v^2 E^{1/16}\delta\|_{L^{32/17}}
 \le C_{A_0,l}(1+s)^{-l}.
\]

\emph{The part $r\ge1$.} Use $F-MM_*=\delta M_*+M\delta_*+\delta\delta_*$. The linear part
is $\int\delta g\rd v$, where
\[
 g(v)=\iint_{r\ge1} B_n M_*\,\Delta w\rd\sigma'\rd v_*,
 \qquad |g|\le Cw,\qquad g\le-c\nu_0w+C_R\ind_{|v|\le R}.
\]
To see the last two estimates, $E',E_*'\le EE_*$ by energy conservation. By
\eqref{h:eq:pov},
\[
 \int b\Delta w\rd\sigma'\le
 \big[-d_4+(b_1-d_4)(E_*-1)\big]w+C E w_* .
\]
For large $|v|$ take first $|v_*|\le|v|/2$. Here $\alpha_n$ is comparable to $\nu_0$ and
$E_*-1\le\lambda |v_*|^2e^{\lambda|v_*|^2}$. Choose $\lambda_1$ small enough that,
after integration against $\alpha_n M_*$ over $|v_*|\le|v|/2$, the contribution of
$(b_1-d_4)(E_*-1)w$ is at most half that of $d_4w$.
The last term is $O(\br v^{-4})$ relative to $\nu_0 w$. On the rest use $\alpha_n\le1$
and the Gaussian tail of $M_*$. The absolute bound follows from
$|\Delta w|\le C w w_*$. Since the negative part $\delta_-$ is at most $M$, interpolation
between \eqref{h:eq:poly} and this Gaussian bound gives
$\int w\delta_-\rd v\le C_l(1+s)^{-l}$. Thus the linear part is at most
$-c\int\nu_0w|\delta|\rd v+C_l(1+s)^{-l}$.

The quadratic part is bounded in absolute value by
\[
 C\int\nu_0 w|\delta|\rd v\int\br v^a E|\delta|\rd v .
\]
Indeed on $|v|\ge|v_*|$, $|\Delta w|\le CwE_*$ and $r\ge1$ implies
$r^{-a}\le C\nu_0(v)\br{v_*}^a$. The second integral is arbitrarily small at late times,
using $4-a\ge1$ and $Z\le A_0$ on the tail and \eqref{h:eq:poly} in a fixed ball. Hence, for
some $S_0,C_0$ independent of $j,n,\lambda$,
\[
 \partial_s Z(s,\lambda)\le
 \begin{cases}
 C_0 & (0\le s\le S_0),\\
 C_0(1+s)^{-2} & (s\ge S_0).
 \end{cases}
\]
The early bound follows from $|\Delta w|\le Cww_*$ on $r\ge1$ and the estimate on $r<1$.

\emph{The exponent.} Choose $S\ge S_0$ with $C_0/(1+S)< A_0/4$. Take
$0<\lambda(0)\le\lambda_1$ so small that $Z(0,\lambda(0))\le A_0/3$ by \eqref{h:eq:data},
uniformly in $j$. For $s\le S$ let $\lambda(s)=\lambda(0)e^{-L_0s}$, and for $s>S$ keep
$\lambda$ fixed. The binomial expansion gives $\lambda\partial_\lambda Z\ge Z-\mathsf M_4$.
For $L_0>4C_0/A_0$ the derivative along this choice is negative at $Z=A_0/2$ up to $S$.
Thereafter the integral of the upper bound is less than $A_0/4$. Thus $Z<3A_0/4$ at all
times. Let $j\to\infty$ to obtain \eqref{h:eq:gm} with $\bar q=\lambda(S)$.
\end{proof}

\begin{prop}\label{h:prop:expb}
There are a large even $m$, $\lambda_0>0$ and $C_1,c_1>0$, independent of $j$, such that the
collision contribution to the derivative for the weights \eqref{h:eq:weights} satisfies
\begin{equation}\label{h:eq:lyap}
 \frac{\rd}{\rd s}(J_w+C_1 J)+c_1 J_W\le0\qquad(0\le\lambda\le\lambda_0).
\end{equation}
The inequality holds for the positive auxiliary solutions on every prescribed interval
$[0,T]$, with $N$ sufficiently large and $\epsilon$ sufficiently small for $n,j,T$ fixed.
\end{prop}
\begin{proof}
\emph{Choice of weights.} We shall use a finite number of estimates
$\int\br v^l E^k G\rd v\le C_{l,k}$ for nonnegative $l,k$. First bound $\int E G$ by
\eqref{h:eq:gm}, taking $\lambda_0\le\bar q$. Choose $m$ large using this bound. This fixes
the other powers $l,k$ needed below. Decrease $\lambda_0$ so that
$\br v^l E^k\le C_{l,k}e^{\bar q|v|^2}$ for each of them. These estimates hold first for
$G_n$. For fixed $n,j,T$ take $N>\max\{D+3,m+2j+5\}$, where $D$ is the largest degree
of the polynomial weights used for the moments. For $\epsilon$ sufficiently small the
bounds hold with twice the constants for the auxiliary solutions by continuous dependence.
Only finitely many polynomial moments are transferred for each $j$. No exponential
moment of the auxiliary solutions is used. For the initial information,
Lemma~\ref{h:lem:data} gives
$|\nabla G_0|^2/G_0\le 2H\le C_{K,q} e^{-q|v|^2/2}$ on the positive set. Decrease
$\lambda_0$ to have $\lambda_0<q/2$ and take $\epsilon$ so small that
$\epsilon J_w(p_N)\le1$ at $\lambda_0$. Convexity of the weighted information now gives
$J_w(G(0))\le C$ uniformly in $j$.

\emph{The term with $H_w$.} Let $E_L=(1+\lambda L^2/j)^j\le e^\lambda EE_*$. On the ball
with center $z$ and radius $r/2$ estimate the values of $w$ and its gradient to get
\[
 0\le d,d_*,d',d_*'\le C_m\min\{rL^{m+1},L^m\}E_L .
\]
On $\br{v_*}\ge\br v/3$ we have $L\le C\br{v_*}$ and $E_L\le C E_*^{k_0}$ for a fixed
integer $k_0$, by the binomial inequality. By \eqref{h:eq:offtiny} this part of $H_w$ is
bounded above by a constant depending on $m,\kappa$. On $\br{v_*}<\br v/3$, $\alpha_n$ is
comparable to $\nu_0$. For any small $\zeta>0$ choose $m>5$ in \eqref{h:eq:pov} so large that
\[
 \int b(w'+w_*')\rd\sigma'\le\zeta w E_*+C_{m,\zeta} E w_* .
\]
Use $d\ge w-w_*$ and $\int_{\br{v_*}<\br v/3}G_*\rd v_*\ge1/2$ at large speeds. Choose
$\zeta$ according to the given bound for $\int E_*G_*\rd v_*$. Relative to $W$, the term of
$E w_*$ after integration is $O(\br v^{-m})$. We obtain $H_w\le-c_0W+C_{m,\kappa}$ and
\begin{equation}\label{h:eq:mainH}
 \int G|\varphi|^2 H_w\rd v\le -c_0J_W+C_{m,\kappa}J,\qquad
 J\le\xi J_W+C_\xi\mathcal B\quad(\xi>0).
\end{equation}
Here $c_0>0$ is independent of $\kappa$. The second inequality follows on a fixed ball from
\eqref{h:eq:DL}, \eqref{h:eq:coer} and the uniform seventh moment, and on its complement from
$W\ge\br v^{m-a}$ by taking the ball large.

\emph{The radial derivative for $r<L/10$.} Let $\mathcal U=O\cap\{r<L/10\}$ and
$H=L^{m+1}E_L$. All four velocity brackets are comparable to $L$ on this set, which is invariant
under both exchanges. In $|F'-F|=(\sqrt F+\sqrt{F'})D_F$ use
$|\varphi|\le\Xi+|\varphi'|+|\varphi_*'|$ on the term with $\sqrt{F'}$. By the Cauchy--Schwarz
inequality for the part of $\Xi$ and the exchanges for the other parts,
\begin{align*}
 |\mathcal R_{\mathcal U}|&\le\tfrac14\mu_0\mathcal B+
 C\iiint_{\mathcal U}B_n H^2 D_F^2\rd\mu+
 C\iiint_{\mathcal U}B_n H|\varphi|\sqrt F D_F\rd\mu\\
 &\le\tfrac14\mu_0\mathcal B+CJ.
\end{align*}
For the last line use $MM_*=M'M_*'$ to write, with $P=\sqrt G-\sqrt M$,
\[
 D_F\le |P|\sqrt{G_*}+\sqrt M|P_*|
           +|P'|\sqrt{G_*'}+\sqrt{M'}|P_*'|.
\]
After the appropriate exchanges we may put $\alpha_n H^2$ entirely on the particle opposite
to $P$. There it is at most $C_\kappa\br{v_*}^l E_*^k$ for fixed powers $l,k$ by
\eqref{h:eq:offtiny}. Thus the first integral is at most $C\|P\|_{L^2}^2\le CJ$.
Likewise $\iiint_{\mathcal U} B_nF|\varphi|^2\rd\mu\le CJ$, which gives the second bound.

\emph{The radial derivative for $r\ge L/10$.} On $\mathcal V=\{r\ge L/10\}$ we have
$\alpha_n\le CL^{-a}$. Use
\[
 |\varphi|(\sqrt F+\sqrt{F'})
 \le|\varphi|\sqrt F+|\widehat\varphi'|\sqrt{F'}
     +|\varphi-\widehat\varphi'|\sqrt{F'} .
\]
For the last term we have retained the square in $\mathcal N$. For the other two,
\[
 \iiint_{\mathcal V} B_n d(F|\varphi|^2+F'|\widehat\varphi'|^2)\rd\mu\le C J_W .
\]
In fact $|\widehat\varphi'|\le|\varphi'|+|\varphi_*'|$ and after either exchange the weight
including $\alpha_n$ is at most $C L^{m-a}EE_*\le C W W_*$. Thus, for any $\xi>0$,
\begin{equation}\label{h:eq:rfar}
\begin{aligned}
 |\mathcal R_{\mathcal V}|&\le\tfrac12\mathcal N+\xi J_W+
 C_\xi\iiint_{\mathcal V}B_n d\,r^{-2}D_F^2\rd\mu\\
 &\le\tfrac12\mathcal N+\xi J_W+C_\xi\int W\br v^{-2}P^2\rd v .
\end{aligned}
\end{equation}
For the last step use the preceding bound of $D_F$ by the four terms with $P$ and
$L^{m-a-2}EE_*\le W\br v^{-2}W_*\br{v_*}^{-2}$, since $m-a-2>0$.

\emph{Conclusion.} Expansion of the square and integration by parts give
\[
 J_W=\int W\big(4|\nabla P|^2+
 (|v|^2-6-2v\cdot\nabla\log W)P^2\big)\rd v .
\]
We have $v\cdot\nabla\log W\le m+2\lambda |v|^2$ and $\|P\|_{L^2}^2\le J/2\le J_W/2$.
Use the positive coefficient of $|v|^2$ outside a large ball and the unweighted bound inside.
Splitting again on a larger ball for the second estimate, we find
\[
 \int W(|\nabla P|^2+\br v^2P^2)\rd v\le C J_W,\qquad
 \int W\br v^{-2}P^2\rd v\le \xi' J_W+C_{\xi'}J\quad(\xi'>0).
\]
Choose $\eta<c_0/8$ in Lemma~\ref{h:lem:tiny} and fix $\kappa$ accordingly. Take $\xi$ and
then $\xi'$ sufficiently small in \eqref{h:eq:rfar}. By \eqref{h:eq:split} and
\eqref{h:eq:mainH} we have $J_w'+(c_0/2)J_W\le CJ$. Apply the second estimate of
\eqref{h:eq:mainH} with a new small parameter and add a large multiple of \eqref{h:eq:DL}.
This proves \eqref{h:eq:lyap}.
\end{proof}

\subsubsection{The Gaussian rate and the global solution}\label{h:sec:global}
\begin{proof}[Proof of Theorem~\ref{h:thm:fixed}\textup{(i)}]
\emph{The rate.} First apply \eqref{h:eq:lyap} at $\lambda_0$ to bound
$J_{\br v^m E_{j,\lambda_0}}$ uniformly. Apply it again at $\lambda_0/2$ and let
$Y=J_{\br v^m E_{j,\lambda_0/2}}+C_1J$. For $s\le T$ put $R=(1+s)^{1/(2+a)}$ and take
$j\ge\lambda_0(1+T)^{\beta_\gamma}$. The ratio of the two weights is nonincreasing in $|v|$,
and $\lambda_0R^2/j\le1$, so
\[
 \sup_{|v|\ge R}\frac{E_{j,\lambda_0/2}}{E_{j,\lambda_0}}\le e^{-\lambda_0 R^2/4}.
\]
Inside the ball $\nu_0\ge cR^{-a}$. Since $J\le J_{\br v^m E_{j,\lambda_0/2}}$,
\begin{equation}\label{h:eq:rateode}
 Y'+c(1+s)^{\beta_\gamma-1}Y\le
 C(1+s)^{\beta_\gamma-1}e^{-\lambda_0(1+s)^{\beta_\gamma}/4}.
\end{equation}
Change the time to $(1+s)^{\beta_\gamma}$ to obtain $Y(s)\le C e^{-cs^{\beta_\gamma}}$,
uniformly since $2/5\le\beta_\gamma\le1/2$. For fixed $n,j,T$ let $\epsilon\to0$, then
$j\to\infty$. The bounds of the preceding proof for $P=\sqrt G-\sqrt M$ and its gradient
and lower semicontinuity give, for $0<2\lambda\le\lambda_0/2$,
\begin{equation}\label{h:eq:weightedH}
 \mathcal J_\lambda(G_n(s))+
 \big\|e^{\lambda|v|^2}(\sqrt{G_n(s)}-\sqrt M)\big\|_{H^1}^2\le C e^{-cs^{\beta_\gamma}} .
\end{equation}
Here and below we decrease the exponent and $c$ if necessary. By Sobolev's inequality,
factorization of $G_n-M$ as a difference of squares and the product rule,
\[
 \|e^{\lambda|v|^2}(G_n-M)\|_{L^1\cap L^3}
 +\|e^{\lambda|v|^2}\nabla(G_n-M)\|_{L^{3/2}}\le Ce^{-cs^{\beta_\gamma}} .
\]

\emph{Cancellation at small relative velocities.} Put $\delta=G_n-M$. For $r\le1$ and
fixed $\sigma,\sigma'$ we claim that for $\lambda'>0$ sufficiently small,
\begin{equation}\label{h:eq:cancel}
 \int e^{\lambda'|v|^2}|G_n'G_{n,*}'-G_n G_{n,*}|\rd z
 \le C r e^{-cs^{\beta_\gamma}} .
\end{equation}
Subtract $MM_*=M'M_*'$ in both products. In the difference of the two values of
$\delta G_{n,*}+M\delta_*$, change one translated factor at a time. Each translation has
length at most $r$. Integrate the derivative along its segment and use H\"older's inequality
in $z$ with the differentiated factor in $L^{3/2}$ and the other one in $L^3$. All arguments
are within distance two of $v$, so we can place the smaller weight on either factor by
taking $0<\lambda'\le\lambda/2$. One factor in each term is $\delta$ or a derivative of
$\delta$. This proves \eqref{h:eq:cancel}. The segment estimate is the translation inequality
in $W^{1,3/2}$ and remains valid after passage to the limit.

By \eqref{h:eq:SX}, after multiplication by the kernel the part $r<h\le1$ of the integral
in all collision variables is at most
$Ce^{-cs^{\beta_\gamma}}\int_0^h r^{3-a}\rd r\le Ch e^{-cs^{\beta_\gamma}}$. For $r\ge1$
use $\alpha_n\le1$, the two exchanges and $|v|^2\le|v'|^2+|v_*'|^2$ in the same difference
from $MM_*$. The weighted $L^1$ estimates give the bound $Ce^{-cs^{\beta_\gamma}}$. This
proves the asserted estimate of $\partial_s G_n$ with constants independent of $a,n$.

\emph{The limit.} At each time the bound of $\sqrt{G_n}$ in $H^1$ and the mass tail estimate
give strong compactness of the square roots in $L^2$. The densities are equicontinuous in
$L^1$ by the derivative estimate. By the Arzel\`a--Ascoli theorem and a diagonal argument a
subsequence converges to $G$ in $C([0,T];L^1)$ for every $T$, and by interpolation also in
$C([0,T];L^2)$. The estimate \eqref{h:eq:gm} passes all the conserved moments to the limit.
Lower semicontinuity gives \eqref{h:eq:weightedH} at each time for $G$, so
\eqref{h:eq:cancel} holds for $G$ as well.

On $r\ge h$ the convergence $\alpha_n\to r^{-a}$ is uniform. The bounded-kernel bilinear
estimate in $L^1$ gives convergence of these parts of $Q_n(G_n,G_n)$ in $C([0,T];L^1)$.
Letting $h\downarrow0$ and using \eqref{h:eq:cancel} proves convergence there to $Q(G,G)$.
The integral equation gives $G\in C^1([0,\infty);L^1)$ and the bound of $\partial_sG$
follows by lower semicontinuity. For fixed $a<3$ gain and loss separately are continuous
in $L^1$. Indeed the part $r<1$ of either bilinear map has $L^1$ norm at most
$C_a\|f\|_{L^2}\|g\|_{L^2}$, by pair exchange for gain and integration in $u$.

\emph{Identification on $[0,T_*)$.} For fixed $a<3$ the fields $Q_n$ and $Q$ have a common
Lipschitz bound on bounded sets of $L^1\cap L^\infty$ by \eqref{h:eq:covb}. On such sets their
parts on $r<h$ are bounded in this space by $C_a h^{3-a}$. For the supremum use the product
of the two suprema and for the integral use the pair exchange. On $r\ge h$ the ratio
$\alpha_n/r^{-a}$ tends uniformly to $1$. For $S<T_*$ stop at the first exit of $G_n$
from the ball in $L^1\cap L^\infty$ of radius
$1+\sup_{[0,S]}\|G_{\rm b}\|_{L^1\cap L^\infty}$. Uniform convergence of the fields on this
ball and Gronwall's inequality give convergence to $G_{\rm b}$ up to the stopping time, hence
exclude an exit before $S$ for large $n$. Thus $G=G_{\rm b}$ on $[0,T_*)$. Taking the smallest
of the positive weight exponents and decay constants proves (i).
\end{proof}

There is also a time-uniform form of the $L^1$ estimate. At almost every $v$ take the
representative obtained by integrating $\partial_sG$ in time. Its limit is $M(v)$ by the
$L^1$ convergence and integrability of the derivative. Thus
\[
 \int e^{\lambda|v|^2}\sup_{\tau\ge s}|G(\tau,v)-M(v)|\rd v
 \le\int_s^\infty\|e^{\lambda|v|^2}\partial_\tau G\|_{L^1}\rd\tau
 \le C e^{-cs^{\beta_\gamma}} .
\]

The relative entropy has the same upper bound. Indeed
$G\log(G/M)-G+M$ is at most $M-G$ on $\{G\le M\}$ and at most
$(G-M)\log(G/M)$ on $\{G>M\}$. Thus
\[
 0\le\int G\log(G/M)\rd v
 \le C\int |G-M|(\br v^2+G)\rd v\le C e^{-cs^{\beta_\gamma}}
\]
by mass conservation, the weighted $L^1$ estimate and the $L^2$ bounds.

\subsubsection{Continuation and Gaussian bounds}\label{h:sec:cont}
In this subsection $b$ is bounded and $-3<\gamma\le-2$. For measurable $f$ let
$\|f\|_q$ be the norm of $\mathcal X_q$, $q>0$. (It is not to be confused with $\|f\|_N$.) Let
$\Phi_{\rm n}=\Phi\ind_{|w|<1}$, and let $\varrho=\int G_0$.

\begin{lem}\label{h:lem:cont}
Let $0\le G_0\in\mathcal X_q$, $q>0$, $\|G_0\|_q\le K$, $G_0\ne0$.

(i) For $s<T_*$ we have $X(s)\le X(0)\exp\big(c_\gamma\int_0^s\Lambda\big)$. If $T_*<\infty$, then
$\int_0^{T_*}\Lambda\rd s=\infty$.

(ii) There are $q_0\in(0,\min\{q,1\}]$, depending on $q$, $K$, $\varrho$, and $C_3$, depending on
$\gamma$, $b$, such that for $s<T_*$
\[
\int G(s)e^{q_1(s)|v|^2}\rd v\le2\varrho,\qquad
q_1(s)=q_0\exp\Big(-C_3(1+\varrho)\int_0^s(1+\Lambda)\Big).
\]

(iii) Let $S<T_*$ and $\int_0^S\Lambda\le L$. There are $q'>0$ and $C$, depending only on $\gamma$,
$b$, $q$, $K$, $\varrho$, $S$, $L$, with $\|G(s)\|_{q'}\le C$ for $s\le S$.
\end{lem}
\begin{proof}
(i) By \eqref{h:eq:covb}, $Q^+(G,G)\le c_\gamma X\Lambda$, and the loss term is nonpositive.

(ii) Let $q_0$ be such that $\int G_0(e^{q_0|v|^2}-1)<\varrho$. For $m\ge1$ let
$\phi=\exp(q_1(s)\min\{|v|^2,m\})$ and $y(s)=\int G\phi\rd v$. The weight is bounded, so
\[
y'\le-\frac{|q_1'|}{q_1}\int G\phi\log\phi\rd v+
\iiint\frac b{|u|^a}GG_*\phi(v')\rd\sigma'\rd v_*\rd v .
\]
By Jensen's inequality for $x\log x$ the first integral is at least $y\log(y/\varrho)$. We claim
that the second term is at most $C_2(1+\Lambda)(y+y^2)$. By conservation of energy
\begin{equation}\label{h:eq:submult}
\phi(v')\le\phi(v)\phi(v_*) .
\end{equation}
The part $|u|\ge1$ is at most $b_1y^2$. Let $|u|<1$. We have $|v'-v|\le|u|$. If
$|v|^2\ge m$ then $\phi(v')\le\phi(v)$, and if $q_1|v||u|\le1$ then
$\phi(v')\le e^3\phi(v)$. The contribution of these sets is at most $e^3b_1\Lambda y$. In the
remaining set we have $|v|^2<m$ and $|v|>1/q_1\ge1$, so $|u|^{-a}\le(q_1|v|)^a\le|v|^a$. Moreover
$|v_*|\ge|v|-1$ and $\phi(v_*)\ge e^{q_1(|v|-1)^2}$, so
\[
\frac{\phi(v')}{\phi(v)\phi(v_*)}\le e^{q_1((|v|+1)^2-|v|^2-(|v|-1)^2)}=e^{q_1(4|v|-|v|^2)} .
\]
For $|v|\ge8$ this is at most $e^{-q_1|v|^2/2}\le e^{-|v|/2}$, since $q_1|v|>1$, and for $|v|<8$ it
is at most $e^{32}$. So the contribution of this set is at most $Cy^2$, which proves the claim.

We have $y(0)<2\varrho$. At the first time with $y=2\varrho$ we would have
\[
0\le y'\le-2\varrho\log2\,C_3(1+\varrho)(1+\Lambda)+C_2(1+\Lambda)(2\varrho+4\varrho^2)<0
\]
if $C_3\log2>2C_2$. Hence $y<2\varrho$, and we let $m\to\infty$.

(iii) Let $\bar q=q_0\exp(-C_3(1+\varrho)(S+L))\le q_1(S)$, $0<\vartheta<\frac{3-a}3$,
$q_2=\vartheta\bar q$,
$\mathsf w=\exp(q_2\min\{|v|^2,m\})$ and $\omega=\mathsf wG$. By conservation of energy
$\mathsf w(v)\le\mathsf w(v')\mathsf w(v'_*)$. So \eqref{h:eq:covb} implies
\[
\mathsf wQ^+(G,G)\le\iint\frac b{|u|^a}\,\omega(v')\omega(v'_*)\rd\sigma'\rd v_*
\le c_\gamma\|\omega\|_{L^\infty}\|\Phi*\omega\|_{L^\infty}.
\]
Since $\omega\le X^{1-\vartheta}(e^{\bar q|v|^2}G)^\vartheta$, H\"older's inequality and (ii) imply
\begin{equation}\label{h:eq:Phipsi}
\|\Phi*\omega\|_{L^\infty}\le\|\Phi_{\rm n}\|_{L^{1/(1-\vartheta)}}
X^{1-\vartheta}(2\varrho)^\vartheta+2\varrho ,
\end{equation}
where the norm of $\Phi_{\rm n}$ is finite since $a<3(1-\vartheta)$. By (i) the right side is
bounded on $[0,S]$, so $\frac{\rd^+}{\rd s}\|\omega\|_{L^\infty}\le C\|\omega\|_{L^\infty}$,
uniformly in $m$. We take $q'=q_2/2$.
\end{proof}

We return to $G_0\in\mathcal C$ and write $G$ for $G_{\rm b}$ on $[0,T_*)$.
Constants in the next two statements can depend on $a$, locally uniformly in $[2,3)$.

\begin{lem}\label{h:lem:Y}
Let $Y(s)=1+\|\delta(s)\|_{L^\infty}$. For $s<T_*$ we have
\begin{equation}\label{h:eq:Yode}
 \frac{\rd^+Y}{\rd s}\le C Y\|\Phi*|\delta|\|_{L^\infty}
 \le C e^{-cs^{\beta_\gamma}}Y^{a-1}.
\end{equation}
\end{lem}
\begin{proof}
Put $\widehat N=G+M$. Since $Q(M,M)=0$,
\begin{equation}\label{h:eq:delta}
 \partial_s\delta=\tfrac12\iint \frac b{|u|^a}
 \big[\delta'\widehat N_*'+\widehat N'\delta_*'
          -\delta\widehat N_*-\widehat N\delta_*\big]\rd\sigma'\rd v_* .
\end{equation}
The term $-\nu_{\widehat N}\delta/2$ has a good sign. Use $\widehat N\le 2M+|\delta|$ and
\eqref{h:eq:covb} to obtain the first bound, for example by integrating with the factor of
this loss term. By Lemma~\ref{h:lem:hardy} and \eqref{h:eq:weightedH} for the limit,
\[
 H_2=\|\Phi_2*|\delta|\|_{L^\infty}
 \le 4\|\nabla(\sqrt G-\sqrt M)\|_{L^2}\|\nabla(\sqrt G+\sqrt M)\|_{L^2}
 \le C e^{-cs^{\beta_\gamma}} .
\]
For $H_2>0$ split the convolution at $r_0=H_2/Y$. We find
$\|\Phi*|\delta|\|_{L^\infty}\le C(r_0^{3-a}Y+r_0^{2-a}H_2)
\le CH_2^{3-a}Y^{a-2}$. The case $H_2=0$ is immediate.
\end{proof}

\begin{prop}\label{h:prop:gauss}
If $\sup_{s<T_*}X(s)\le \bar X$, then $T_*=\infty$ and \eqref{h:eq:mainG} holds with
constants depending also on $\bar X$.
\end{prop}
\begin{proof}
Lemma~\ref{h:lem:wp} gives $T_*=\infty$. Let $p>3/(3-a)$ and choose $\alpha>0$ so small
that $p\alpha\le\lambda$ in Theorem~\ref{h:thm:fixed}(i) and $\alpha<\min\{1/2,q\}$.
For $w=\exp(\alpha\min\{|v|^2,j\})$ let $V_j=\|w\delta\|_{L^\infty}$. By interpolation
and H\"older's inequality on $r<1$,
\begin{equation}\label{h:eq:phiw}
 \|\Phi*(w|\delta|)\|_{L^\infty}\le C\|w\delta\|_{L^1\cap L^p}
 \le C e^{-cs^{\beta_\gamma}} .
\end{equation}
Indeed $\|w\delta\|_{L^p}^p\le \|\delta\|_{L^\infty}^{p-1}
\|e^{\lambda|v|^2}\delta\|_{L^1}$. In \eqref{h:eq:delta} use $w\le w'w_*'$, discard the
principal loss as above and apply \eqref{h:eq:covb}. We get
\[
 V_j(s)\le V_j(0)+C\int_0^s(1+V_j)\|\Phi*(w|\delta|)\|_{L^\infty}\rd\tau .
\]
Gronwall's inequality gives a bound independent of $j,s$. Let $j\to\infty$ and take
$q_*=\alpha/2$. For $a$ in a compact subinterval of $[2,3)$ we can use the same $p,\alpha$.
\end{proof}

\subsubsection{The maximum and the family of profiles}\label{h:sec:exp}
\begin{proof}[Proof of Theorem~\ref{h:thm:main}]
Fix $a_1=5/2$. For $a\in[2,a_1]$ and $G_0\in\mathcal C$ the coefficient on the right of
\eqref{h:eq:Yode} is bounded by $C(1+s)^{-2}$ with $C$ depending only on $b_+,b_2,K,q$.
We integrate the inequality for $\int_1^Yy^{1-a}\rd y$ and obtain
\[
\int_1^{Y(s)}y^{1-a}\rd y\le\int_1^{Y(0)}y^{1-a}\rd y+C\int_0^s\frac{\rd\tau}{(1+\tau)^2}\le C'
\qquad(s<T_*).
\]
Here $C'$ depends only on the same quantities. For $a=2$ this gives $Y\le e^{C'}$.
For $a>2$ the left
side is $\frac1{a-2}(1-Y(s)^{2-a})$. If $(a-2)C'\le\frac12$, then
\[
Y(s)^{a-2}\le\frac1{1-(a-2)C'}\le e^{2(a-2)C'},\qquad\text{so}\qquad Y(s)\le e^{2C'} .
\]
We define $\gamma_0$ by $|\gamma_0|-2=\min\{a_1-2,\frac1{2C'}\}$. For $\gamma_0<\gamma\le-2$ we
have $X\le e^{2C'}+1$ on $[0,T_*)$, so $T_*=\infty$, and \eqref{h:eq:mainG}, \eqref{h:eq:mainL1}
follow from Proposition~\ref{h:prop:gauss} and Theorem~\ref{h:thm:fixed}(i). We decrease $q_*$
to have the same exponent in the two estimates. Uniqueness follows from
Lemma~\ref{h:lem:wp}(i), since the solutions in the class of the theorem are bounded in
$L^1\cap L^\infty$ on bounded intervals.
\end{proof}

\begin{proof}[Proof of Theorem~\ref{h:thm:fixed}\textup{(ii)}]
Clearly (a) implies (b). Suppose $a>2$. Integrating \eqref{h:eq:Yode} from any $s_0<T_*$ yields
\[
 Y(s)^{2-a}\ge Y(s_0)^{2-a}-(a-2)C\int_{s_0}^{\infty}e^{-c\tau^{\beta_\gamma}}\rd\tau
 \qquad(s_0\le s<T_*).
\]
Under (b), along a sequence $s_0\to\infty$ the first term is at least a negative power of
$1+s_0$ times a positive constant. The subtracted term is smaller than every such power.
Fix $s_0$ for which the right side is positive. Then $Y$ is bounded on $[s_0,\infty)$ and
also on $[0,s_0]$ by local existence. Proposition~\ref{h:prop:gauss} proves (a).
For $a=2$ use Theorem~\ref{h:thm:main}.
\end{proof}

\begin{proof}[Proof of Theorem~\ref{h:thm:B2}]
Apply Theorem~\ref{h:thm:fixed}(i) to the normalized data
\[
 \widetilde G_v(0,y)=\theta_v^{3/2}\varrho_v^{-1}G_0(u_v+\sqrt{\theta_v}\,y,v).
\]
By (B1) the masses and temperatures stay in fixed compact subsets of $(0,\infty)$ and the
means are bounded. The derivative bounds thus give \eqref{h:eq:data} with constants independent
of $v,\gamma$. Undoing the normalization gives the global solutions
\begin{equation}\label{h:eq:scal}
 H_v(s,x)=\varrho_v\theta_v^{-3/2}\widetilde G_v\big(\varrho_v\theta_v^{\gamma/2}s,
 \theta_v^{-1/2}(x-u_v)\big).
\end{equation}
The scaling follows from the quadratic dependence on the density and the homogeneity of
$|u|^\gamma\rd v_*$. Since the factors of $s$ are bounded above and below by positive constants,
$\sup_v\|H_v(s)-\varrho_v M_{p_v}\|_{L^1}\le Ce^{-cs^{\beta_\gamma}}$ for $-3<\gamma\le-2$.

For any fixed $0<q_*\le q$, $H_v$ agrees with the maximal solution $G_v$ in $X_{q_*}$ on the
latter's interval of existence by the inclusion $X_{q_*}\subset L^1\cap L^\infty$ and
Theorem~\ref{h:thm:fixed}(i). In the range of Theorem~\ref{h:thm:main} let $q_{\rm n}$ be
its Gaussian exponent for the normalized family. Fix
$0<q_*\le\min\{q,q_{\rm n}/(2\theta_+)\}$. Since $|x|^2\le2U^2+2\theta_+|y|^2$ for
$x=u_v+\sqrt{\theta_v}\,y$, \eqref{h:eq:mainG} gives a uniform bound of $G_v$ in $X_{q_*}$
on its maximal interval. The local theory in this space gives global existence. Thus (B2)
holds. The remaining conclusions follow from Theorem~\ref{thm:basin} and
Corollary~\ref{cor:basin}.
\end{proof}

\begin{remark}\label{h:rem:lim}
For $a>2$ the coefficient in \eqref{h:eq:Yode} is integrable but need not have small integral
on a bounded interval. If $T_*=\infty$ and the pointwise Gaussian bound fails, the right side
of the last lower bound for $Y(s)^{2-a}$ must be nonpositive at every $s_0$. In particular
$\liminf_{s\to\infty}s^{-\beta_\gamma}\log Y(s)>0$ in this case. The integral bounds do not
exclude this growth or a finite $T_*$. The differentiability assumption in \eqref{h:eq:data}
is used at the initial time to control the weighted information.
\end{remark}

\subsection{Homogeneous dilatations with large data}\label{sec:dillarge}
In this subsection we prove Theorem~\ref{h:thm:dil}. We use the notation of
Subsection~\ref{sec:gamma2}, and $|\cdot|$ is the operator norm for matrices. As in
Subsection~\ref{ssec:dilat} the letter $A$ denotes the matrix in $L(t)$. The dilatation becomes
a linear drift whose norm is integrable in the clock. The term it produces in the estimate of
the relative Fisher information is of order the square root of that information. We estimate
it first in polynomial weights and then in Gaussian weights. Constants in the integral estimates
depend only on $b_+,b_2,K,q,A$. In particular no positive lower bound of $\varrho_0$ is needed.

\subsubsection{The equation with a drift}
Let $z=(1+t)w$, $G(t,z)=\mathsf g(t,z/(1+t))$ and $S_1(t)=(1+t)^{-1}I-L(t)$. The equation
\eqref{eq:homo} is equivalent to
\begin{equation}\label{h:eq:G1}
\partial_tG+S_1(t)z\cdot\nabla_zG=(1+t)^{a-3}Q(G,G),\qquad G(0)=\mathsf g_0 .
\end{equation}
The matrix $L$ is bounded on $[0,1]$. For $t>0$ we have $L(t)=\frac1t(I-(I+tA)^{-1})$, and $A$ is
invertible, so
\begin{equation}\label{h:eq:S1}
|S_1(t)|\le C(1+t)^{-2}\qquad(t\ge0).
\end{equation}
Let $R(t)=(1+t)(I+tA)^{-1}$. Then $R'=S_1R$, $R(0)=I$ and $R,R^{-1}$ are bounded on
$[0,\infty)$. The function
$\mathcal H(t,x)=G(t,R(t)x)=\mathsf g(t,(I+tA)^{-1}x)$ solves
\[
 \partial_t\mathcal H=(1+t)^{a-3}Q_t(\mathcal H,\mathcal H),\qquad
 Q_t(f,g)=Q(f\circ R^{-1},g\circ R^{-1})\circ R .
\]
This is the equation along the characteristics. The linear changes of variables preserve the
bounds of Lemma~\ref{h:lem:wp} up to fixed factors. The mass of $\mathcal H$ is $\varrho_0$. Picard
iteration in the integral equation gives a unique maximal bounded solution on $[0,t_*)$,
nonnegative, with $\|G(t)\|_{L^\infty}$ unbounded if $t_*<\infty$. For the data of the theorem one
can iterate
in continuous functions of $(t,x)$ with finite norms $\|\cdot\|_N$ for the functions and their
first derivatives. Differentiation by common translations and continuation as in
Lemma~\ref{h:lem:wp} propagate these norms on compact subintervals. Uniqueness among bounded
solutions with bounded $L^1$ norm on compact intervals follows by Gronwall's inequality.

For the construction on all of $[0,\infty)$ replace $Q$ by $Q_n$ in \eqref{h:eq:G1},
in the variable $z$, before pulling back by $R$. This gives a global solution, by conservation
of the mass of $\mathcal H$ and the estimates following \eqref{h:eq:bcond}. We use also the positive
auxiliary solutions of that paragraph, adding the algebraic tail in normalized variables
and restoring the original mass, mean and temperature. For $n$ fixed they approximate the
regularized solutions on every compact interval in the indicated polynomial norms. The
positive lower bound follows along the characteristics from the bounded frequency. Thus the
calculations below apply first to these solutions.

Let $\varrho$, $u$, $\theta$ be the mass, the mean and the temperature of $G(t)$, and let
\begin{equation}\label{h:eq:normG}
G(t,z)=\varrho\,\theta^{-3/2}\,\widetilde G\big(s,\theta^{-1/2}(z-u)\big),\qquad
s(t)=\int_0^t(1+\tau)^{a-3}\varrho\,\theta^{-a/2}\rd\tau .
\end{equation}
Then $\widetilde G(s)$ is normalized. Let
$\mathsf T=\int y\otimes y\,\widetilde G\rd y$, so $\operatorname{tr}\mathsf T=3$ and
$|S_1:\mathsf T|\le3|S_1|$.
\begin{lem}\label{h:lem:drift}
(i) We have $\varrho'=\varrho\operatorname{tr}S_1$, $u'=S_1u$ and
$\theta'=\frac23(S_1:\mathsf T)\theta$. The quotients $\varrho/\varrho_0$, $\varrho_0/\varrho$ and
$\theta$, $\theta^{-1}$ are bounded by $C$ throughout the interval of existence, and so is
$|u|$. On a global interval
$\varrho$, $u$, $\theta$ converge for $t\to\infty$ with the rate $C/t$, and the limits of $\varrho$
and $\theta$ are positive.

(ii) For the original kernel the normalized density satisfies
\begin{equation}\label{h:eq:drift}
\partial_s\widetilde G+\nabla_y\cdot\big(\mathsf E(s)y\,\widetilde G\big)=
Q(\widetilde G,\widetilde G),\qquad \mathsf E\,\frac{\rd s}{\rd t}=S_1-\tfrac13(S_1:\mathsf T)I .
\end{equation}

For the regularization above the right side is replaced by the collision operator with
radial factor $(r^2+1/(n^2\theta))^{-a/2}$.

(iii) Let $\mathsf e=|\mathsf E|$. Over the range of the clock,
\begin{equation}\label{h:eq:clockdrift}
 s(t)\asymp\varrho_0\mathcal T(t),\qquad \int\mathsf e\rd s\le C,\qquad
 \mathsf e(s(t))\le\frac{C}{\varrho_0(1+t)^{a-1}},\qquad
 \mathsf e(s)\le C s^{-2}\quad(s>0).
\end{equation}
\end{lem}
\begin{proof}
(i) We integrate \eqref{h:eq:G1} against $1$, $z$ and $|z-u|^2$. The collision operator does not
contribute. We have $\int\big(S_1z\cdot\nabla G\big)\phi=-\int G\,(S_1z\cdot\nabla\phi+
\phi\operatorname{tr}S_1)$, which implies the three equations. By \eqref{h:eq:dildata},
$\varrho_0^{-1}\mathsf g_0$ is bounded by $K$ and has mass $1$, so
$\theta(0)\ge c$, and $|u(0)|,\theta(0)\le C$. Now
$\varrho=\varrho_0\det R$, $u=Ru(0)$ and $|(\log\theta)'|\le2|S_1|$. Use \eqref{h:eq:S1}.

(ii) Let $y=\theta^{-1/2}(z-u)$. Along $\dot z=S_1z$ we have
$\dot y=\theta^{-1/2}S_1(z-u)-\frac{\theta'}{2\theta}y=\mathsf E\frac{\rd s}{\rd t}y$. The
logarithmic derivative of $\varrho\theta^{-3/2}$ is
$\operatorname{tr}S_1-S_1:\mathsf T=\frac{\rd s}{\rd t}\operatorname{tr}\mathsf E$. Since $Q$ is
quadratic and $|u|^{-a}\rd v_*$ is homogeneous of degree $3-a$, the right side of \eqref{h:eq:G1} is
$(1+t)^{a-3}\varrho^2\theta^{-3/2}\theta^{-a/2}Q(\widetilde G,\widetilde G)$. This implies
\eqref{h:eq:drift}. In the regularized case factor $\theta^{-a/2}$ out of
$(\theta r^2+n^{-2})^{-a/2}$ to obtain the stated radial factor.

(iii) By (i), $s'(t)$ is comparable to $\varrho_0(1+t)^{a-3}$. Now
$\mathsf e(s(t))s'(t)\le 2|S_1(t)|$ gives the next two bounds. For the last one use
$\mathcal T(t)\le 2(1+t)^{(a-1)/2}$ and $\varrho_0\le K$.
\end{proof}

For the original datum $\mathsf g_0$, (i) and \eqref{h:eq:dildata} give \eqref{h:eq:data} for
$\widetilde G(0)$ with constants depending only on $K,q$. For the auxiliary data we use only
the finitely many bounds on the initial moments and the weighted Fisher information chosen as in
Subsection~\ref{sec:gamma2}. Temporarily write $G,v$ for $\widetilde G,y$. The clock is unbounded
on a global interval since $a\ge2$. For the regularized solutions all the bounds in
\eqref{h:eq:bcond} are unchanged, with a fixed factor in the lower bound. The dependence of the
radial factor on time has no effect on \eqref{h:eq:id}, which uses only its derivative in $r$.
For fixed $n$, convergence of the auxiliary solutions implies convergence of their parameters
and clocks, uniformly on compact time intervals. In particular we may work on a fixed clock
interval by taking a slightly larger interval of physical time.

\subsubsection{The drift in the estimates}
For the drift alone the characteristics satisfy $\dot v=\mathsf Ev$. The derivatives of
$\psi$ and $\varphi$ along them are $-\mathsf E^T\psi$ and
$-\mathsf E^T\varphi+(\mathsf E+\mathsf E^T)v$, respectively. The drift and the possible
time dependence of $w$ therefore contribute to $J_w'$ the term
\begin{equation}\label{h:eq:dfun}
 \int G\big[(\partial_s w+\mathsf Ev\cdot\nabla w)|\varphi|^2
       +2w\varphi\cdot(-\mathsf E^T\varphi+(\mathsf E+\mathsf E^T)v)\big]\rd v .
\end{equation}
One can differentiate along the characteristics, where the space derivative of the collision
term is continuous, as in the proof of Lemma~\ref{h:lem:id}.

\begin{prop}\label{h:prop:dildecay}
Let $G$ be the normalized density obtained from \eqref{h:eq:G1} with $Q_n$ and initial datum
$\mathsf g_0$, without the auxiliary tail. Uniformly in $n$, for each fixed $k\ge0$,
\begin{equation}\label{h:eq:dilpoly}
 \sqrt J+\|\delta\|_{L^1\cap L^3}\le C(1+s)^{-5/4},\qquad
 \|\br v^k\delta\|_{L^1\cap L^2}\le C_k(1+s)^{-6/5}.
\end{equation}
The Gaussian moment estimate \eqref{h:eq:gm} holds as well, possibly with a smaller $\bar q$.
\end{prop}
\begin{proof}
\emph{Moments and Fisher information.} For $w=1$ the integral \eqref{h:eq:dfun} is bounded
by $C\mathsf e(J+\sqrt J)$, since $\int |v|^2G=3$. Hence
\[
 J'\le-\mu_0\mathcal B+C\mathsf e(J+\sqrt J),\qquad
 J(s)+\int_0^s\mathcal B\rd\tau\le C
\]
by \eqref{h:eq:clockdrift} and Gronwall's inequality. Lemma~\ref{h:lem:hardy} and
Proposition~\ref{h:prop:coer} apply at each time. The new term in \eqref{h:eq:moment} is at most
$k\mathsf e\mathsf M_k$, giving again $\mathsf M_k\le C_k(1+s)$. For $w=\br v^m$ the term
\eqref{h:eq:dfun} is at most $C_m\mathsf e(J_w+\mathsf M_{m+2})$. The proof of
Proposition~\ref{h:prop:wF} and Gronwall's inequality thus give \eqref{h:eq:rough} with
the same power of $1+s$.

\emph{Polynomial decay.} Repeating the splitting in \eqref{h:eq:polysplit}, using the bound
on $J$ and then absorbing the term of $\sqrt J$, gives for $s\ge1$
\begin{align*}
 J'&\le-c(1+s)^{-3/4}J+C_m(1+s)^{9/4-m/10}+C\mathsf e\sqrt J\\
 &\le-\tfrac c2(1+s)^{-3/4}J+C_m(1+s)^{9/4-m/10}+C(1+s)^{-13/4},
\end{align*}
by \eqref{h:eq:clockdrift}. For $m$ sufficiently large, $C(1+s)^{-5/2}$ is a supersolution
at late times for a large constant $C$. Apply \eqref{h:eq:sq} to obtain the first bound of
\eqref{h:eq:dilpoly}. Interpolate with the linear bounds for arbitrarily high moments for the
weighted $L^1$ estimate. More precisely, for $k>0$ the power is at most
$-5/4+9k/(4l)$ using $\mathsf M_l$, so take $l\ge45k$. Interpolate the bound with weight
$\br v^{4k}$ with the unweighted $L^3$ estimate for the weighted $L^2$ norm. We pass first
from the positive auxiliary solutions to the regularized ones, as before. In particular all
fixed moments are bounded uniformly in time.

\emph{Gaussian moment.} Repeat the proof of Lemma~\ref{h:lem:exp} with two changes.
First, \eqref{h:eq:small} has right side $C_{A_0,k}(1+s)^{-9/8}$ by \eqref{h:eq:dilpoly}.
For the negative part $\delta_-$ use $\delta_-\le M$ and
\[
 \int \br v^4 E\delta_-\rd v
 \le\left(\int\br v^4|\delta|\rd v\right)^{19/20}
 \left(\int\br v^4 e^{20\lambda |v|^2} M\rd v\right)^{1/20}
 \le C(1+s)^{-9/8}
\]
after taking $\lambda_1$ small. The quadratic term is absorbed in the same way, so the upper
bound for the collision contribution to $Z'$ is integrable at late times.

Second, take $-(\log\lambda)'=20\mathsf e+L_0\ind_{s\le S}$. Of the first term,
$2\mathsf e$ compensates the drift on $E$, and the polynomial factor contributes at most
$4\mathsf e Z$. Whenever $Z\ge A_0/2$, $\lambda\partial_\lambda Z\ge Z-\mathsf M_4\ge Z/2$,
so the remaining $18\mathsf e$ absorbs this term. Choose $S$ large to make the integrated
late error smaller than $A_0/4$ and then $L_0$ large to cover early times. On every interval
where $Z\ge A_0/2$ the same comparison as before gives $Z<3A_0/4$. The exponent is bounded
away from zero by \eqref{h:eq:clockdrift}. Letting $j\to\infty$ proves the assertion.
\end{proof}

\subsubsection{Gaussian bounds and conclusion}
\begin{proof}[Proof of Theorem~\ref{h:thm:dil}]
\emph{Step 1 (the weighted information).}
Take $m$ large and $\lambda$ small as in Proposition~\ref{h:prop:expb}, with the moment bound
of Proposition~\ref{h:prop:dildecay}. For $w=\br v^m E_{j,\lambda(s)}$ write
$Y=J_w+C_1J$. The proof of \eqref{h:eq:lyap} applies at each time to the collision contribution.
If $\lambda'=-2\mathsf e\lambda-h(s)$ with $h\ge0$, then
\begin{equation}\label{h:eq:dilY}
 Y'+c_1 J_{w\nu_0}+ h\int wG|\varphi|^2
              \frac{|v|^2}{1+\lambda |v|^2/j}\rd v
 \le C\mathsf e(Y+\sqrt Y).
\end{equation}
In fact the first term of $\lambda'$ compensates the drift on the exponential factor, and
$\int wG|v|^2\rd v$ is uniformly bounded in \eqref{h:eq:dfun}. As in
Proposition~\ref{h:prop:expb} the estimates hold on the positive auxiliary solutions on every
fixed interval with $N$ large and then $\epsilon$ small. First take $h=0$. By
\eqref{h:eq:clockdrift}, $Y\le C$ and $\lambda$ has a uniform positive lower bound.

\emph{Step 2 (the rate).} Fix $t\ge1$ and put $s_1=s(t_h)$, $s_2=s(t)$,
$l=s_2-s_1$. Since $s'$ is comparable to $\varrho_0\mathcal T'$, $l$ is comparable to
$\varrho_0\mathcal T(t)$. On $[s_1,s_2]$ start a new exponent at half the preceding lower bound
and take
\[
 h(\tau)=\epsilon_1\big((1+l)^{-1}+(1+s_2-\tau)^{-4/3}\big).
\]
Its integral is at most $4\epsilon_1$, so by the integrating factor for $\lambda$ we can fix
$\epsilon_1>0$ small enough for $\lambda$ to remain bounded away from zero. The first term
of $h$ will give decay over the whole interval and the second controls the contribution of
the drift near $s_2$. With $\beta=a/(2+a)=1-\beta_\gamma$ and $j\ge C(1+l)^{\beta_\gamma}$,
\[
 \br v^{-a}+\frac{h|v|^2}{1+\lambda |v|^2/j}\ge c h^\beta .
\]
Use the first term for $|v|\le h^{-1/(2+a)}$ and the monotonicity of the second one in
$|v|$ above that radius, with $j\ge c h^{-\beta_\gamma}$. Since $J_w\ge J$ we have
$(\sqrt Y)'+ch^\beta\sqrt Y\le C\mathsf e(1+\sqrt Y)$. At zeros apply the argument first
to $\sqrt{Y+\varepsilon}$ and let $\varepsilon\to0$. For $0\le d\le l$,
\[
 \int_{s_2-d}^{s_2} h^\beta\rd\tau
 \ge c d(1+l)^{-\beta}+c(1+d)^{1/5}-C ,
\]
since $4\beta/3\le4/5$. The initial term is at most $Ce^{-cl^{\beta_\gamma}}$ and the kernel
for the drift is bounded by $C\exp(-cd^{1/5})$. The factor due to
$C\int\mathsf e\rd s$ is bounded. Use the supremum of $\mathsf e$ on $[s_1,s_2]$ from
\eqref{h:eq:clockdrift} and the uniform bound on $Y$. Let first $\epsilon\to0$ and then
$j\to\infty$ as in \eqref{h:eq:weightedH}. The expansion of the weighted square and Sobolev's
inequality give, at $s=s_2$ and for a fixed $\lambda_*>0$,
\begin{equation}\label{h:eq:dilroot}
 \|e^{\lambda_*|v|^2}(\sqrt G-\sqrt M)\|_{H^1}
 +\|e^{\lambda_*|v|^2}(G-M)\|_{L^1\cap L^3}
 \le Ce^{-cl^{\beta_\gamma}}
 +C\min\left\{1,\frac1{\varrho_0(1+t_h)^{a-1}}\right\}.
\end{equation}

\emph{Step 3 (the limit).} Return to the function $G$ of \eqref{h:eq:G1} and pull it back
by $R(t)$. On compact time intervals the bounds on the parameters, the $H^1$ bound on the
square roots and the mass tail estimate give strong compactness in $L^1$ of the densities
at each time. The translation argument of \eqref{h:eq:cancel}, now applied directly to the
products of two densities and using the uniform bounds of Step~1, gives a uniform $L^1$ bound
of the derivative along the characteristics. A subsequence converges in $C_tL^1$ on compact
intervals. On $r<h$ in the variable $z$ the same cancellation gives a bound $Ch$ and on
$r\ge h$ the bounded-kernel bilinear estimate gives convergence of the collision terms. The
linear changes of variables are strongly continuous on $L^1$ and bounded uniformly in $t$.
Thus we obtain the equation of $\mathcal H$ in $C_t^1L^1$. As in the proof of
Theorem~\ref{h:thm:fixed}(i) gain and loss separately are continuous for fixed $a<3$, and
local stability gives agreement with the maximal bounded solution on $[0,t_*)$.

The Gaussian moment and the strong convergence give convergence of the parameters and clocks
uniformly on compact intervals. The inverse clocks converge there as well, by the bounds on
$s'$ for a fixed datum of positive mass. The limit satisfies \eqref{h:eq:drift} in
distributions, and \eqref{h:eq:dilpoly} and \eqref{h:eq:dilroot} by lower semicontinuity.
For $c_t=t/(1+t)$ the parameters of $H_t$ in the theorem are
\[
 \varrho_t=c_t^3\varrho=\frac{\varrho_0}{\det(A+t^{-1}I)},\qquad
 u_t=c_tu=(A+t^{-1}I)^{-1}u(0),\qquad \theta_t=c_t^2\theta .
\]
In particular $\varrho_t/\varrho_0,\theta_t$ lie in fixed compact subsets of $(0,\infty)$
for $t\ge1$. Apply \eqref{h:eq:normG} and \eqref{h:eq:dilroot}, decreasing the Gaussian
exponent for the bounded translations and dilations. This proves the estimate of (i).
Lemma~\ref{h:lem:drift}(i) gives the convergence of the parameters with the stated rate.
The corresponding Maxwellians vary by $O(\varrho_0/t)$ in the same norm, with a possibly
smaller exponent. Interpolation gives \eqref{h:eq:dillim}. For zero initial mean take
$\beta(t)=t^2/(2\theta_\infty)$ in \eqref{eq:JNV}.

For comparison with \eqref{eq:dilrate}, fix $T_0\ge1$. The mass there is now
$m_0=\varrho_{T_0}$, comparable to $\varrho_0$, and its clock is
$s_0(t)=m_0\int_{T_0}^t\tau^{a-3}\rd\tau\le2m_0\mathcal T(t)$.
The half time $t_*$ in that estimate satisfies $t_*\le T_0(1+t_h)$. Indeed for $\nu=a-2>0$
we have $2t_*^\nu=t^\nu+T_0^\nu$ and $2(1+t_h)^\nu=(1+t)^\nu+1$.
For $a=2$ the two times satisfy $t_*=\sqrt{tT_0}$ and $1+t_h=\sqrt{1+t}$.
Interpolation of the bound in (i), with the term $C/t$ added, gives \eqref{eq:dilrate}
with $\bar\eta$ replaced by one and constants allowed to depend on $T_0$.

\emph{Step 4 (bounded solutions).} On the interval of the bounded solution return to the
normalized density, denoted again by $G$. Then
\[
 \partial_s\delta+\mathsf Ev\cdot\nabla\delta=Q(G,G)
 -(\operatorname{tr}\mathsf E)\delta-\nabla\cdot(\mathsf Ev M).
\]
Let $Y=1+\|\delta\|_{L^\infty}$. By \eqref{h:eq:sq}, Hardy's inequality and
\eqref{h:eq:dilpoly}, $\|\Phi_2*|\delta|\|_{L^\infty}\le C(1+s)^{-5/4}$.
Along the characteristics, as in Lemma~\ref{h:lem:Y},
\[
 \frac{\rd^+Y}{\rd s}\le C\big((1+s)^{-5(3-a)/4}+\mathsf e(s)\big)Y^{a-1}.
\]
Take first $2\le a\le 21/10$. The coefficient has bounded integral independently of $a$
and of a lower bound for $\varrho_0$. As in the proof of Theorem~\ref{h:thm:main},
integration against $Y^{1-a}$ gives a uniform bound of $Y$ for $2\le a<|\gamma_0|$ with
$\gamma_0<-2$ close enough to $-2$. Thus $t_*=\infty$.

For the Gaussian bound put
$\alpha(s)=\alpha_0\exp(-2\int_0^s\mathsf e\rd\tau)$ and
$w=\exp(\min\{\alpha(s)|v|^2,j\})$. This is nonincreasing along the characteristics.
By \eqref{h:eq:dilroot}, for $s\ge1$ the weighted $L^1$ distance to $M$ with a fixed
exponent is at most $C(e^{-cs^{\beta_\gamma}}+s^{-6})$. In fact for $a\le21/10$,
$s(t)\le C\varrho_0\mathcal T(t_h)$,
$\mathcal T(t_h)\le C(1+t_h)^{1/6}$ and $\varrho_0\le K$, whence
\[
 \frac{s(t)^6}{\varrho_0(1+t_h)^{a-1}}\le C\varrho_0^5(1+t_h)^{2-a}\le C .
\]
Taking $p=4>3/(3-a)$ and $\alpha_0$ small, interpolation as in \eqref{h:eq:phiw} gives
$\|\Phi*(w|\delta|)\|_{L^\infty}\le C(1+s)^{-3/2}$. The extra terms in the equation of
$w\delta$ contribute at most $C\mathsf e(1+\|w\delta\|_{L^\infty})$ to the upper bound along
characteristics. Apply Gronwall's inequality as in Proposition~\ref{h:prop:gauss} and let
$j\to\infty$. This gives a fixed positive Gaussian exponent, since $\int\mathsf e$ is bounded.
Undoing the normalizations gives the bound in (ii) and the integral equation along
$\dot w=-L(t)w$. Uniqueness follows from the equation of $\mathcal H$ on each bounded
interval. This completes the proof.
\end{proof}

\subsubsection{The first correction for a homogeneous dilatation}\label{h:sec:correction}
The second term of the rate in Theorem~\ref{h:thm:dil}(i) comes from the symmetric trace-free
part of the dilatation. To state the result let
\[
 B_0=A^{-1},\qquad \mathcal S(B)=\tfrac12(B+B^T)-\tfrac13\operatorname{tr}(B)I,\qquad
 T_1=\mathcal S(B_0),\qquad T_2=-\mathcal S(B_0^2).
\]
If $T_1\ne0$, take $d=1$. If $T_1=0$ and $B_0$ is not scalar, take $d=2$. In the second
case $B_0=b_0I+K_0$, where $K_0v=\omega\times v$ with $\omega\ne0$, so that
$T_2=-\mathcal S(\omega\otimes\omega)\ne0$. For scalar $B_0$ take $d=\infty$.
Write $\|g\|_{p,\lambda}=\|e^{\lambda|\cdot|^2}g\|_{L^p}$ in the rest of this subsection.

\begin{cor}\label{h:cor:micro}
For $d<\infty$ the exponent $a-1$ of $1+t_h$ in Theorem~\ref{h:thm:dil}(i) can be replaced
by $\eta=a+d-2$. For $d=\infty$ the second term may be omitted.

Fix $2<a<3$, $d<\infty$, one datum and a solution constructed in
Theorem~\ref{h:thm:dil}(i). Put
$P_d=\theta_\infty^{a/2}T_d/\varrho_\infty$ and $\mathcal L_M h=Q(M,h)+Q(h,M)$.
There is a unique $\chi_d$ satisfying
\[
 \chi_d/\sqrt M\in L^2,\qquad \int (1,v,|v|^2)\chi_d\rd v=0,\qquad
 \mathcal L_M\chi_d=-M(v)\,v\cdot P_dv .
\]
For a sufficiently small $\lambda>0$, in both norms $\|\cdot\|_{1,\lambda}$ and
$\|\cdot\|_{3,\lambda}$,
\begin{equation}\label{h:eq:dilprofile}
 t^\eta(H_t-\varrho_t M_{u_t,\theta_t})
 \longrightarrow
 \varrho_\infty\theta_\infty^{-3/2}
 \chi_d\left(\frac{z-u_\infty}{\sqrt{\theta_\infty}}\right)\ne0 .
\end{equation}
\end{cor}
\begin{proof}
\emph{The symmetric part.} Write $\mathsf E=\mathsf E_b+\Omega$ for the symmetric and
skew-symmetric parts. The terms of $\Omega$ vanish in \eqref{h:eq:dfun} for radial weights.
Since $\operatorname{tr}\mathsf T=3$ we have
\[
 \mathsf E_b=\frac{\mathcal S(S_1)-(\mathcal S(S_1):\mathsf T)I/3}{s'(t)},\qquad
 \mathcal S(S_1)=t^{-2}T_1+t^{-3}T_2+O(t^{-4}).
\]
Thus we can use $|\mathsf E_b|$ in place of $\mathsf e$ in \eqref{h:eq:dilY} and in the
choice of $\lambda'$. For finite $d$,
$|\mathsf E_b|\le C/(\varrho_0(1+t)^\eta)$, and for $d=\infty$ it vanishes. The proof of
\eqref{h:eq:dilroot} gives the stated improvement, also for the square roots there.

\emph{A limit in translated time.} Let $2<a<3$ and $d<\infty$. Use the normalized density
$G$ of \eqref{h:eq:drift}. Since $s(t)$ is comparable to $t^{a-2}$ and $t_h$ to $t$ at
large times, the improved right side of \eqref{h:eq:dilroot} is $O(t^{-\eta})$. In particular
$\mathsf T\to I$, so $t^\eta\mathsf E_b(s(t))\to P_d$. For any $t_i\to\infty$ set $s_i=s(t_i)$
and $\epsilon_i=t_i^{-\eta}$. On bounded intervals in $\tau$,
$s^{-1}(s_i+\tau)/t_i\to1$ uniformly, by the bounds on $s'$ and $a>2$. Evaluate $G$ at
$s_i+\tau$ and put
\[
 p_i=\frac{\sqrt G-\sqrt M}{\epsilon_i},\qquad
 h_i=\frac{G-M}{\epsilon_i}=2\sqrt M\,p_i+\epsilon_i p_i^2 .
\]
By \eqref{h:eq:dilroot} the functions $e^{\lambda_*|v|^2}p_i$ are bounded in $H^1$, with the
same bound on every fixed time interval for all sufficiently large $i$. Decrease the Gaussian
exponent. By local compactness of $H^1$ in $L^3$ and the tail bound, the first summand of $h_i$
has relatively compact range in the two norms of the statement. The second tends uniformly
to zero there by Sobolev's inequality.

The normalized equation gives in distributions
\[
 \partial_\tau h_i=\mathcal L_M h_i+\epsilon_i Q(h_i,h_i)
 -\nabla_v\cdot\big((\mathsf E_b/\epsilon_i)vG\big)-\nabla_v\cdot(\Omega v h_i).
\]
Indeed $\nabla_v\cdot(\Omega v M)=0$. Both collision terms are bounded in $L^1$, since
$\|Q(f,g)\|_{L^1}\le C_a\|f\|_{L^1\cap L^2}\|g\|_{L^1\cap L^2}$. The drift terms are bounded
there as well. Use $\int |v||\nabla G|\rd v\le\sqrt{3i(G)}$ and, for $h_i$, the decomposition
in terms of $p_i$ to get $\int |v||\nabla h_i|\rd v\le C$. Since $\Omega\to0$, its term tends
to zero. This proves equicontinuity in $L^1$. A diagonal subsequence converges to $h$ in
$L^1$ locally uniformly on the entire real time axis. The convergence holds in the two weighted
norms also. In fact for every $\tau_i\to\tau$ the compactness just proved for $h_i(\tau_i)$
and its unique possible $L^1$ limit give convergence to $h(\tau)$ in these norms. This argument
also gives continuity of $h$ in the two norms.

By weak compactness of $p_i$ at each time, $h/\sqrt M$ is bounded in $L^2$ on the whole
time axis. The five invariant moments of $h$ vanish, and the limiting equation is
\[
 \partial_\tau h=\mathcal L_M h+M v\cdot P_d v ,
\]
where $\operatorname{tr}P_d=0$.

\emph{Uniqueness of the limit.} On $L^2$ put
$\mathcal Lp=M^{-1/2}\mathcal L_M(\sqrt M p)$. By detailed balance and the bounded frequency
of $M$,
\[
 -\langle p,\mathcal Lp\rangle=
 \tfrac14\iiint b r^{-a}MM_*|\Delta(p/\sqrt M)|^2\rd\mu\le C_a\|p\|_{L^2}^2 .
\]
Polarization gives a bounded self-adjoint nonpositive operator. Its null space is $\sqrt M$
times the span of $1,v_i,|v|^2$. To see this for $b$ which may vanish, the kernel
$\int b(x\cdot y)b(y\cdot z)\rd y$ is continuous by continuity of rotations in $L^2(S^2)$
and is positive on the diagonal. The squared triangle inequality through $y$ shows that zero
integral of squared differences for $b$ implies zero for this kernel. On almost every
collision sphere the sum of the two values of $p/\sqrt M$ is thus equal almost everywhere
on each sufficiently small cap. Overlapping caps give constancy on the sphere. Mollify the
identity by common translations. For the smooth function the identity holds everywhere and
the Taylor expansion at $r=0$ makes its Hessian a scalar matrix. Commutation of third
derivatives makes the scalar constant. Passing to the limit proves the assertion.

Dividing the limiting equation by $\sqrt M$ gives an ordinary differential equation in
$L^2$. Indeed it holds first on compactly supported smooth tests, and its right side is
locally bounded in $L^2$. Time integration gives the strong representative, which agrees
with the continuous limit already obtained. For the difference $p$ of two bounded solutions
after division by $\sqrt M$,
\[
 \frac{\rd^2}{\rd\tau^2}\|p\|_{L^2}^2=4\|\mathcal Lp\|_{L^2}^2\ge0 .
\]
A bounded convex function on $\R$ is constant. Thus $p$ lies in the null space, and the
moment conditions force $p=0$. Comparing time translates shows that $h$ is stationary, and
comparing subsequences gives the same limit $\chi_d$ for every sequence. This proves existence
and uniqueness in the linear equation. Its right side is nonzero since $P_d$ is symmetric and
nonzero. Returning to $H_t$ and using strong continuity of translations and dilations after a
decrease of the Gaussian exponent proves \eqref{h:eq:dilprofile}.
\end{proof}

In fact the temperature in \eqref{h:eq:dilprofile} can be replaced by the explicit function
$\bar\theta_t=\theta_\infty(\varrho_t/\varrho_\infty)^{2/3}$. Indeed
\[
 \frac{\rd}{\rd t}\log(\theta_t/\bar\theta_t)
 =\tfrac23\mathcal S(S_1):(\mathsf T-I)
\]
by Lemma~\ref{h:lem:drift}. For $2<a<3$ and $d<\infty$ the proof gives
$\mathsf T-I=t^{-\eta}\Pi_d+o(t^{-\eta})$, where $\Pi_d=\int v\otimes v\,\chi_d\rd v$.
Testing the linear equation against $\chi_d/M$ shows that
$P_d:\Pi_d=-\langle \chi_d/\sqrt M,\mathcal L(\chi_d/\sqrt M)\rangle>0$.
Integration from $t$ to infinity gives
\[
 \log(\theta_t/\bar\theta_t)=
 -\frac{2(T_d:\Pi_d)}{3(\eta+d)}t^{-\eta-d}+o(t^{-\eta-d}) .
\]
For $d=\infty$ we have $\theta_t=\bar\theta_t$.

\emph{Sharpness of the power of the clock.} Fix $A$ and $2\le a<3$. The constants in
this lower bound may depend on $a$. There are $K,q>0$ and data as in
Theorem~\ref{h:thm:dil} for which, for all large $t$,
\[
 \min\big\{\|H_t-\varrho_t M_{u_t,\theta_t}\|_{L^1},
 \|H_t-\varrho_\infty M_{u_\infty,\theta_\infty}\|_{L^1}\big\}
 \ge c e^{-C\mathcal T(t)^{\beta_\gamma}} .
\]
Take a mixture of two centered Maxwellians with total mass one and temperature one. Give the
hotter component temperature $\Theta>1$ and mass $1/(2\Theta)$, and the other temperature
$\Theta/(2\Theta-1)$. For any $0<q<1/(2\Theta)$ the bound \eqref{h:eq:dildata} holds for
$K$ large enough. Lemma~\ref{h:lem:drift}(i) bounds $\theta_t,\theta_\infty$ above and below
for $t\ge1$ independently of $\Theta$, since the initial temperature is one. Along the
characteristic $w(\tau)=(I+\tau A)^{-1}x$ ending at $w(t)=z/t$ we have
$x=(A+t^{-1}I)z$. In the variables of \eqref{h:eq:G1} the accumulated loss is
\[
 \mathcal N_t(z)=b_1\int_0^t(1+\tau)^{a-3}
 \int |R(\tau)(A+t^{-1}I)z-y|^{-a}G(\tau,y)\rd y\rd\tau .
\]
Uniform bounds on the matrices and their inverses, and the bound of the mass, give
$\int_{D<|z|<2D}\mathcal N_t(z)\rd z\le C_a\mathcal T(t)D^{3-a}$. In fact after a change of
variables the integral of $|z-y|^{-a}$ over a set of volume at most $CD^3$ is at most
$C_aD^{3-a}$ by splitting at $|z-y|=D$. Since gain and loss separately are locally
integrable, the equation along characteristics gives for almost every endpoint on at least
half the volume of this shell
\[
 H_t(z)\ge \mathsf g_0((A+t^{-1}I)z)e^{-\mathcal N_t(z)}
 \ge c_\Theta\exp(-C_A D^2/\Theta-C\mathcal T(t)D^{-a}).
\]
Choose first $\Theta$ sufficiently large and then $D=L\mathcal T(t)^{1/(2+a)}$ with $L$
sufficiently large. The lower bound exceeds twice both Maxwellians for large $t$. Integrating
on this set proves the claim. In particular for $a=2$ the power $1/2$ of $\log(1+t)$ is
attained for every $A$. For $A=I$ the density in \eqref{h:eq:G1} solves the homogeneous
equation in the clock $\mathcal T(t)$ and its normalized parameters are constant. The change
from $G(t,\cdot)$ to $H_t$ multiplies the $L^1$ distance to the instantaneous Maxwellian by
$c_t^3$. This proves the sharpness assertion after Theorem~\ref{h:thm:fixed}, with
the constants $K,q$ of the mixture.

\subsection{Single solutions and uniformity}\label{sec:single}
In this subsection we prove Theorem~\ref{h:thm:single}. We use the notation of
Subsection~\ref{sec:gamma2} and of Theorem~\ref{h:thm:single}. The function $b$ is bounded and
positive almost everywhere, $-3<\gamma\le-2$, and there is no condition on derivatives or on the
Fisher information. The norm $\|f\|_q$ is the norm of $\mathcal X_q$.

\subsubsection{The gain term and positivity}
\begin{lem}[Compactness of the gain term]\label{h:lem:gain}
(i) Let $|f_n|,|g_n|\le A\br v^{-4}$ and $f_n\to f$, $g_n\to g$ weakly-$*$ in $L^\infty$. Then
$Q^+(f_n,g_n)\to Q^+(f,g)$ uniformly on compact sets. If $f_n$, $g_n$ are bounded in $\mathcal X_q$,
then the convergence holds in $\mathcal X_{q'}$ for every $q'<q$. In particular $Q^+(f,g)$ is
continuous.

(ii) Let $\mathcal F$ be a set of functions $f\ge0$ which is bounded in $L^1\cap L^p$ for some
$p>p_c$ and satisfies $\sup_{\mathcal F}\int_{|v|>R}f\to0$ as $R\to\infty$. Then
$\{Q^+(f,f):f\in\mathcal F\}$ is relatively compact in $L^1$.
\end{lem}
\begin{proof}
(i) For the first claim it is sufficient to show $Q^+(f_n,g_n)(v_n)\to Q^+(f,g)(v)$ if $v_n\to v$.
Replacing $f_n$ by $f_n(v_n+\cdot)$, which converges weakly-$*$ to $f(v+\cdot)$, and similarly for
$g_n$, we may take $v_n=v=0$ and assume $|f_n|,|g_n|\le C\br v^{-4}$. By Carleman's representation
\[
Q^+(f,g)(0)=4\int\!\!\int_{z\perp y}\frac{b(\lambda)}{|y|\,(|y|^2+|z|^2)^{(a+1)/2}}\,g(y)f(z)\rd z
\rd y,\qquad\lambda=\frac{|z|^2-|y|^2}{|y|^2+|z|^2},
\]
up to the sign of $\lambda$. By \eqref{h:eq:covb} the parts with $|y|<\kappa$, $|y|>\kappa^{-1}$,
$|z|<\kappa$ or $|z|>\kappa^{-1}$ are at most
$C\int_{\{|y|<\kappa\}\cup\{|y|>1/\kappa\}}|y|^\gamma\br y^{-4}\rd y$, which tends to $0$ as
$\kappa\to0$, uniformly in $n$. On the remaining set we replace $b$ by a continuous function
$b_\epsilon$ with $\|b-b_\epsilon\|_{L^1(-1,1)}\le\epsilon$. For fixed $y$ the map
$|z|^2\mapsto\lambda$ is a change of variables with Jacobian bounded above and below on this set,
so the error is at most $C_\kappa\epsilon$. The new kernel is a continuous function of
$(|y|,|z|)\in[\kappa,\kappa^{-1}]^2$, and it is the uniform limit of finite sums
$\sum_i\pi_i(|y|)\chi_i(|z|)$ of continuous functions. So it suffices to consider
\[
\int\!\pi(|y|)g_n(y)\!\int_{z\perp y}\!\chi(|z|)f_n(z)\rd z\rd y=
\int \pi(|y|)g_n(y)\,(\mathsf F\bar f_n)\Big(\frac y{|y|}\Big)\rd y,\quad
\bar f_n(\omega)=\int_\kappa^{1/\kappa}\chi(\rho)f_n(\rho\omega)\rho\rd\rho ,
\]
where $\pi$ and $\chi$ vanish outside $[\kappa,\kappa^{-1}]$ and $\mathsf Fh(e)$ is the integral of
$h$ over the great circle orthogonal to $e$. The functions
$\bar f_n$ converge weakly in $L^2(S^2)$. By the Funk--Hecke formula $\mathsf F$ acts on spherical
harmonics of degree $k$ as the multiplication by $2\pi\mathsf P_k(0)$, where $\mathsf P_k$ is the
Legendre polynomial, and $\mathsf P_k(0)\to0$. So $\mathsf F$ is compact, $\mathsf F\bar f_n$
converges strongly, and the integral converges since $g_n$ converges weakly. The second claim
follows since $\br v^4e^{q|v|^2}|Q^+(f_n,g_n)|\le C$ by Lemma~\ref{lem:ptw},
and the weight with $q'$ is smaller by the factor $e^{-(q-q')R^2}$ on $|v|>R$. The last claim is
the case $f_n=f(\cdot+h_n)$, $g_n=g(\cdot+h_n)$, $h_n\to0$.

(ii) For $m\ge1$ let $f^m=f\ind_{\{f\le m\}}\ind_{B_m}$. We have
$\int f\ind_{\{f>m\}}\le m^{1-p}\|f\|_{L^p}^p$, so $\|f-f^m\|_{L^1}\to0$ uniformly in $\mathcal F$,
and, since $\Phi*f$ is bounded for $p>p_c$,
\[
\|Q^+(f,f)-Q^+(f^m,f^m)\|_{L^1}\le2b_1\int(f-f^m)\,\Phi*f\rd v\le C\|f-f^m\|_{L^1} .
\]
By (i) and the weak-$*$ compactness of balls in $L^\infty$, the set of the functions
$Q^+(f^m,f^m)$ is relatively compact in $L^\infty$ for every $m$, and these functions are
supported in $B_{\sqrt2m}$. So the set in (ii) is totally bounded.
\end{proof}

\begin{lem}[Spreading of positivity]\label{h:lem:spread}
Let $F\ge0$ satisfy \eqref{h:eq:B} in the integrated form on $[0,\tau_0]$, for almost every $v$,
with $\nu_F\le C_\nu$ and $F(0)\ne0$. For all $0<\tau_1\le\tau_0$ and $R$ there is $c>0$ with
$F(\tau)\ge c$ almost everywhere on $B_R$ for $\tau_1\le\tau\le\tau_0$.
\end{lem}
\begin{proof}
By Duhamel's formula $F(\tau)\ge e^{-C_\nu\tau}F(0)$ and, if $F(\tau')\ge f$ for
$\tau'\in[\tau'_1,\tau]$, then $F(\tau)\ge(\tau-\tau'_1)e^{-C_\nu\tau}Q^+(f,f)$. We take first
$f=e^{-C_\nu\tau_0}\min\{F(0),1\}\ind_{B_r}$ with $r$ so large that $f\ne0$. By
Lemma~\ref{h:lem:gain}(i) $Q^+(f,f)$ is continuous, and its integral is $b_1\int f\,\Phi*f>0$. So at
positive times $F$ is bounded below on a ball $B_{r_0}(v_0)$. We take $v_0=0$. If
$0<|v|<\sqrt2r_0$, let $e\perp v$, $|e|=1$ and $v',v'_*=\frac12v\pm\frac12|v|e$. Then
$|v'|=|v'_*|=|v|/\sqrt2<r_0$ and $(v'-v)\cdot(v'_*-v)=0$, so $v',v'_*$ are post-collisional
velocities of the pair $(v,0)$. The same holds near this configuration, and
$Q^+(\ind_{B_{r_0}},\ind_{B_{r_0}})(v)>0$ since $b>0$ almost everywhere. For $v=0$ we take small
orthogonal vectors $v'$, $v'_*$. By continuity this function is bounded below on
$B_{1.4r_0}$. After finitely many steps, with intermediate times in $(0,\tau_1)$, we reach
$B_R$.
\end{proof}

\begin{lem}\label{h:lem:inv}
Let $\phi\in L^1_{\rm loc}(\R^3)$ satisfy $\phi+\phi_*=\phi'+\phi'_*$ for almost all
$(v,v_*,\sigma')$. Then $\phi(v)=\alpha_0+\beta_0\cdot v+\kappa_0|v|^2$ almost everywhere, with
constants $\alpha_0$, $\beta_0$, $\kappa_0$.
\end{lem}
\begin{proof}
The relation is invariant under translations, so it holds for the mollified functions, for all
$(v,v_*,\sigma')$. Let $\phi$ be smooth. Then $\phi(V+r\sigma)+\phi(V-r\sigma)$ does not depend on
$\sigma\in S^2$. The second order in $r$ shows that $\sigma\cdot D^2\phi(V)\sigma$ does not
depend on $\sigma$, so $D^2\phi=\kappa(V)I$. For $i\ne j$,
$\partial_i\kappa=\partial_i\partial_j^2\phi=\partial_j(\partial_i\partial_j\phi)=0$. So $\kappa$
is constant. The space of these functions has finite dimension, so it is closed in
$L^1_{\rm loc}$, and we remove the mollification.
\end{proof}

\subsubsection{Relaxation of a single solution}
\begin{proof}[Proof of Theorem~\ref{h:thm:single}(i)]
If $G$ relaxes, then \eqref{h:eq:ab} holds for every $p\ge1$ and every $q_0<q_*$. Let
\eqref{h:eq:ab} hold with some $q_0>0$, $p>p_c$. Since the mass is conserved, we may assume
$p<\infty$ by interpolation. Since $\Phi_{\rm n}\in L^{p/(p-1)}$, $\Lambda$ is
bounded, so $T_*=\infty$ by Lemma~\ref{h:lem:cont}(i). The moments are conserved, since $G$ has
Gaussian bounds on bounded intervals by Lemma~\ref{h:lem:cont}(iii). Constants $C$ may now depend
on the bound in \eqref{h:eq:ab}. Half of the mass is in a fixed ball, so
\begin{equation}\label{h:eq:nulow}
c_\nu\br v^\gamma\le\nu_G(s,v)\le C .
\end{equation}

\emph{Step 1: compactness.} We show that $\{G(s):s\ge0\}$ is relatively compact in $L^1$. For
bounded $s$ this is clear by continuity. For $S>0$ and $s\ge S$
\[
G(s)=e^{-\int_{s-S}^s\nu_G}G(s-S)+\int_{s-S}^se^{-\int_\tau^s\nu_G}Q^+(G,G)(\tau)\rd\tau .
\]
By \eqref{h:eq:nulow} the first term is at most $\varrho e^{-c_RS}+Ce^{-q_0R^2}$ in $L^1$ for every
$R$, which is small if first $R$ and then $S$ are large. The functions $\Phi*G(s)$ are bounded and
equicontinuous, since $\Phi_{\rm n}\in L^{p/(p-1)}$. So the exponentials in the second term belong
to a set which is relatively compact for the uniform convergence on compact sets. By
Lemma~\ref{h:lem:gain}(ii) the integrands belong to a relatively compact set of $L^1$, and the
integral belongs to $S$ times its closed convex hull, which is compact. So $\{G(s)\}$ is totally
bounded.

\emph{Step 2: entropy.} Let $\mathcal H(G)=\int G\log G$ and
\[
D_H(G)=\tfrac14\iiint\frac b{|u|^a}(G'G'_*-GG_*)\log\frac{G'G'_*}{GG_*}
\rd\sigma'\rd v_*\rd v\in[0,\infty] .
\]
We claim $\int_0^\infty D_H(G(s))\rd s<\infty$. Let $G_\kappa=G+\kappa e^{-|v|^2}$, $\kappa>0$. On
bounded intervals $G$ has Gaussian bounds, and $|\log G_\kappa|\le C(1+\log\frac1\kappa+|v|^2)$ for
$\kappa\le1$. Hence
\[
\frac{\rd}{\rd s}\int G_\kappa\log G_\kappa=\int Q(G,G)\log G_\kappa\rd v=
-\frac14\iiint\frac b{|u|^a}(G'G'_*-GG_*)\log\frac{G_\kappa'G_{\kappa*}'}{G_\kappa G_{\kappa*}} .
\]
If we replace $G$ by $G_\kappa$ in the first bracket, the error is $O(\kappa(1+\log\frac1\kappa))$
on bounded intervals. So
$\int_0^{S}D_H(G_\kappa)\le\mathcal H(G_\kappa(0))-\mathcal H(G_\kappa(S))+o(1)$ as
$\kappa\to0$, and by Fatou's lemma $\int_0^SD_H(G)\le\mathcal H(G_0)-\mathcal H(G(S))$.
The entropy is bounded below by the bound of the energy.

\emph{Step 3: convergence.} Let $s_n\to\infty$. For a subsequence $G(s_n)\to H_0$ in $L^1$. The
functions $G(s_n+\cdot)$ are equi-Lipschitz with values in $L^1$, so for a further subsequence they
converge to $H$ in $C([0,1];L^1)$. Since
$\|Q^\pm(f,f)-Q^\pm(g,g)\|_{L^1}\le C\int|f-g|\,\Phi*(f+g)$, the limit solves \eqref{h:eq:B}, and
\eqref{h:eq:ab} holds for $H$. By Step 2 and Fatou's lemma $D_H(H(\tau))=0$ for almost every
$\tau$. We have $H_0\ne0$ by the conservation of mass, and by Lemma~\ref{h:lem:spread} $H(\tau)$
is locally bounded below for $\tau>0$. So $\log H(\tau)\in L^1_{\rm loc}$ satisfies the relation of
Lemma~\ref{h:lem:inv}, and $H(\tau)$ is a Maxwellian. By \eqref{h:eq:ab} the moments of order at
most two converge, so $H(\tau)=\mathcal M$ for almost every $\tau$, and $H_0=\mathcal M$ by
continuity. Since the sequence was arbitrary, $G(s)\to\mathcal M$ in $L^1$.

\emph{Step 4: the pointwise bound.} Let $\vartheta\in(0,1)$ be such that
$1-\frac{1-\vartheta}p-\vartheta>\frac a3$, let $q_2=\min\{q,\frac12\vartheta q_0\}$,
$\mathsf w=\exp(q_2\min\{|v|^2,m\})$ and $\omega=\mathsf wG$. By H\"older's inequality, for
$\rho_0\ge0$,
\begin{equation}\label{h:eq:fartail}
\Phi*\big(\omega\ind_{\{|v|\ge\rho_0\}}\big)\le Ce^{-c\rho_0^2},
\end{equation}
with constants independent of $m$ and $s$. Indeed
$\omega\le G^{1-\vartheta}(e^{\frac12q_0|v|^2}G)^\vartheta$, the norm of
$e^{\frac12q_0|v|^2}G\ind_{\{|v|\ge\rho_0\}}$ in $L^1$ is at most $Ce^{-\frac12q_0\rho_0^2}$, and
$\Phi_{\rm n}\in L^r$ for $\frac1r=1-\frac{1-\vartheta}p-\vartheta$. As in the proof of
Lemma~\ref{h:lem:cont}(iii), \eqref{h:eq:fartail} with $\rho_0=0$ implies
$\frac{\rd^+}{\rd s}\|\omega\|_{L^\infty}\le C\|\omega\|_{L^\infty}$, so
$\|\omega(s)\|_{L^\infty}\le\|G_0\|_qe^{Cs}$.

Let $s_1>0$ and $N(s)=\sup_{[s_1,s]}\|\omega\|_{L^\infty}$. In
$\mathsf wQ^+(G,G)\le\iint\frac b{|u|^a}\omega'\omega'_*$
at least one of $|v'|$, $|v'_*|$ is not smaller than $|v|/\sqrt2$. We bound the other factor by $N$
and use \eqref{h:eq:covb} and \eqref{h:eq:fartail}. So
\[
\mathsf wQ^+(G,G)(v)\le2c_\gamma N\,\Phi*\big(\omega\ind_{\{|\cdot|\ge|v|/\sqrt2\}}\big)(v)\le
CNe^{-c|v|^2/2}\le\tfrac12\nu_G(v)N\qquad(|v|\ge R),
\]
where $R$ depends on the constants above, and not on $s_1$, $m$. Let $|v|<R$ and
$h=G-\mathcal M$. By \eqref{h:eq:covb} and $\mathcal M\le C$
\[
Q^+(G,G)\le Q^+(\mathcal M,\mathcal M)+Q^+(\mathcal M,|h|)+Q^+(|h|,\mathcal M)+Q^+(|h|,|h|)\le
C+C\,(1+\|h\|_{L^\infty})\,\varpi_1(s),
\]
with $\varpi_1(s)=\|\Phi*|h(s)|\,\|_{L^\infty}$. By Step 3 and interpolation between $L^1$ and
$L^p$, $\varpi_1(s)\to0$. Since $\|h\|_{L^\infty}\le C+N$, $\mathsf w\le e^{q_2R^2}$ and
$\nu_G\ge c_R$, we can choose $s_1$ such that $\mathsf wQ^+(G,G)\le\nu_G(\frac12N+C_R)$ on $|v|<R$,
$s\ge s_1$. By Duhamel's formula and $\int_{s_1}^s e^{-\int_\tau^s\nu_G}\nu_G\rd\tau\le1$,
\[
N(s)\le\|\omega(s_1)\|_{L^\infty}+\tfrac12N(s)+C_R .
\]
So $N$ is bounded, uniformly in $m$ and $s$. We let $m\to\infty$ and take $q_*=q_2/2$.
\end{proof}

\subsubsection{Uniformity over classes of data}
\begin{lem}[Neighborhood of the Maxwellian]\label{h:lem:input}
Let $c_m,C_m,U>0$, $0<\theta_-<\theta_+$ and $0<q''<q_b<\frac1{4\theta_+}$. There are
$c_0,\mathsf m>0$ such that for every $A\ge1$ there are $A'$ and $\varpi_A(s)\to0$ with the
following property. Let $0\le G_1\in\mathcal X_{q_b}$ be continuous, with mass in $[c_m,C_m]$, mean
velocity in $B_U$, temperature in $[\theta_-,\theta_+]$ and Maxwellian $\mathcal M_1$. If
$\|G_1\|_{q_b}\le A$ and $\|e^{q_b|v|^2}(G_1-\mathcal M_1)\|_{L^2}\le c_0A^{-\mathsf m}$, then the
solution with $G(0)=G_1$ is global, $\|G(s)\|_{q''}\le A'$ and
$\|G(s)-\mathcal M_1\|_{L^1}\le\varpi_A(s)$.
\end{lem}
\begin{proof}
We consider $G_1$ as a leaf function which does not depend on $\xi$. Its mass is at least $c_m$,
and $\|\mathcal M_1\|_{q_b}\le C$. So it is well-prepared in $L^2$ with the exponent $q_b$, a bound
$CA$ and $\eta=c_m^{-1}c_0A^{-\mathsf m}$. We first replace $G_1$ by
$(1-\epsilon)G_1+\epsilon\mathcal M_1$ for $0<\epsilon<1$. This gives strictly
positive data with the same moments and the same bounds. Let $\mathsf m$ be as in
\eqref{eq:mgam}. If $c_0$ is small, independently of $A$, then Theorem~\ref{thm:mainA} applies with
every sufficiently large $T_0$, depending on $A$. By uniqueness the solution is
independent of $\xi$. Denote it by $G^\epsilon$ in the clock
$\int_{T_0}^t\tau^{|\gamma|-3}\rd\tau$, which is unbounded. For $T_0$ large the
exponent in Theorem~\ref{thm:mainA} is at least $q_b-C_\kappa/T_0\ge q''$.
The pointwise bound of the micro part gives $\|G^\epsilon(s)\|_{q''}\le A'$
uniformly in $\epsilon$. On every bounded clock
interval the bilinear estimate in $X_{q''}$ and Gronwall's inequality now give
convergence in this space as $\epsilon\to0$, since the initial values converge there.
The limit is the solution with datum $G_1$ and inherits both estimates. Fix $0<q'<q_b$.
For $T_0$ large we have $q_b-C_\kappa/T_0-q'\ge(q_b-q')/2$, so the constants in
\eqref{eq:relax} are uniform in $T_0$. Letting $T_0\to\infty$ at fixed clock, the last
term in \eqref{eq:relax} tends to zero and the first gives the asserted decay.
\end{proof}

\begin{prop}\label{h:prop:unif}
Let $q,K,c_m>0$, let $\mathcal K$ be a set of continuous functions $G_0\ge0$ with $\|G_0\|_q\le K$
and $\int G_0\ge c_m$, and let $\overline{\mathcal K}$ be its closure for the weak-$*$ convergence
in $L^\infty$. The following statements are equivalent.
\begin{itemize}
\item[(a)] For every $G_0\in\overline{\mathcal K}$ the solution with the initial value $G_0$
relaxes.
\item[(b)] There are $q_*>0$, $A_0$ and $\varpi(s)\to0$ such that for every $G_0\in\mathcal K$ the
solution is global with $\|G(s)\|_{q_*}\le A_0$ and $\|G(s)-\mathcal M\|_{L^1}\le\varpi(s)$ for
$s\ge0$.
\end{itemize}
\end{prop}
\begin{proof}
On $\overline{\mathcal K}$ the weak-$*$ topology is compact and metrizable, and mass, momentum and
energy are continuous. For $G_0\in\overline{\mathcal K}$ we have $\|G_0\|_q\le K$,
$\int G_0\ge c_m$, and the temperature is bounded below, since $G_0\le K$. We use the following
fact.

(W) \emph{Let $f_n\to f$ weakly-$*$, $f_n$ bounded in $\mathcal X_{q_1}$, $q_1>0$. Then
$\Phi*(e^{q'|v|^2}f_n)\to\Phi*(e^{q'|v|^2}f)$ uniformly for $0\le q'\le q_1$, and
$Q(f_n,f_n)\to Q(f,f)$ weakly-$*$.}
Indeed $|e^{q'|v|^2}f_n|\le C\br v^{-4}$, so the convolutions are equicontinuous, converge
pointwise and are uniformly small for large $|v|$. This implies the first claim and the
convergence of the loss term, and the gain term converges by Lemma~\ref{h:lem:gain}(i).

\emph{(b) implies (a).} Let $G_{0,n}\in\mathcal K$ converge to $G_0$. The solutions $G_n$ are
bounded in $\mathcal X_{q_*}$ and equi-Lipschitz in $s$. So a subsequence converges weakly-$*$,
uniformly on bounded intervals, to a function $H$ which is bounded in $\mathcal X_{q_*}$. By (W)
$H$ solves \eqref{h:eq:B} with the datum $G_0$, and by Theorem~\ref{h:thm:single}(i) it relaxes.

\emph{(a) implies (b).} By compactness it suffices to find for every $G_0\in\overline{\mathcal K}$
numbers $q''$, $A_0$ and a function $\varpi$ which depend only on $G_0$ (and on $q,K,c_m,\gamma,b$),
such that for every sequence $G_{0,n}\in\mathcal K$ with $G_{0,n}\to G_0$ the statement in (b) holds
with these quantities for $n$ large. For then $G_0$ has a neighborhood in which (b) holds with these
quantities, and finitely many neighborhoods cover $\overline{\mathcal K}$.

Let $G$ be the solution with the datum $G_0$. By (a), $\|G(s)\|_{q_*}\le A_*$ for
some $q_*\in(0,q)$ and $G(s)\to\mathcal M$ in $L^1$. We choose $0<\theta_-<\theta_+$ such
that the temperature of $G_0$ is in $(\theta_-,\theta_+)$, bounds $C_m$, $U$ of the mass and of the
mean velocity on $\overline{\mathcal K}$, and $0<q''<q_b<q_1<q_*$ with $q_b<1/(4\theta_+)$. Let
$c_0$, $\mathsf m$ be the numbers in Lemma~\ref{h:lem:input} for these constants. Let $G_n$ be the
solution with the datum $G_{0,n}$.

\emph{Step 1: bounded intervals.} Let $S>0$. We claim that for $n\ge n(S)$ the function $G_n$
exists on $[0,S]$ with $\|G_n(s)\|_{q_1}\le C(S)$, and $G_n\to G$ weakly-$*$, uniformly on
$[0,S]$. Let $\Lambda^1_n(s)=\|\Phi*(e^{q_1|v|^2}G_n(s))\|_{L^\infty}$ and let $L_1$ be the supremum
over $s\ge0$ of the same quantity for $G$, which is at most $CA_*$. Let $[0,S_n]$ be the largest
subinterval of $[0,S]$ on which $G_n$ exists in $\mathcal X_{q_1}$ and $\Lambda^1_n\le2L_1+1$. By
(W), $S_n>0$ for $n$ large. As in the proof of Lemma~\ref{lem:ptw}, where in the last step one
factor is estimated by the norm and the other one by \eqref{h:eq:covb},
\[
\br v^4e^{q_1|v|^2}Q^+(G_n,G_n)\le C\|G_n\|_{q_1}\Lambda^1_n .
\]
So $\|G_n\|_{q_1}\le K\exp(CS(2L_1+1))$ on $[0,S_n]$. For a subsequence $S_n\to S'$ and
$G_n\to H$ weakly-$*$, uniformly on $[0,S_n]$ after a constant extension. By (W) $H$ is the
solution with the datum $G_0$ on $[0,S']$, so $H=G$, and by (W)
$\limsup\Lambda^1_n(S_n)\le L_1<2L_1+1$. This implies $S_n=S$ for $n$ large. The limit does not
depend on the subsequence, and the claim follows.

\emph{Step 2: the structure of the difference.} Let $q_b<q_2<q_1$. We claim
\begin{equation}\label{h:eq:struct}
G_n(s)-G(s)=e^{-\int_0^s\nu_G}(G_{0,n}-G_0)+r_n(s),\qquad\sup_{s\le S}\|r_n(s)\|_{q_2}\to0
\quad(n\to\infty).
\end{equation}
By (W) $\nu_{G_n}\to\nu_G$ uniformly on $[0,S]\times\R^3$, and by
Lemma~\ref{h:lem:gain}(i) $Q^+(G_n,G_n)\to Q^+(G,G)$ in $\mathcal X_{q_2}$, uniformly in $s\le S$,
since $G_n(s_n)\to G(s)$ weakly-$*$ if $s_n\to s$. We insert this in Duhamel's formula.

\emph{Step 3: the neighborhood of the Maxwellian.} By \eqref{h:eq:struct}, for $n\ge n(S)$,
\[
\|G_n(S)\|_{q_b}\le A:=A_*+2K+1 ,
\]
and $A$ does not depend on $S$. Let $\mathcal M_n$ be the Maxwellian of $G_{0,n}$. By
\eqref{h:eq:struct}
\begin{multline*}
\|e^{q_b|v|^2}(G_n(S)-\mathcal M_n)\|_{L^2}\le\|e^{q_b|v|^2}(G(S)-\mathcal M)\|_{L^2}+
2K\big\|e^{-(q-q_b)|v|^2-c_\nu S\br v^\gamma}\big\|_{L^2}\\
+C\|r_n(S)\|_{q_2}+\|e^{q_b|v|^2}(\mathcal M-\mathcal M_n)\|_{L^2} ,
\end{multline*}
where we use \eqref{h:eq:nulow}. The first term tends to $0$ as $S\to\infty$, since
$G(S)-\mathcal M\to0$ in $L^1$ and is bounded by $C\br v^{-4}e^{-q_*|v|^2}$ with $q_*>q_b$. Here we
use that $\mathcal M\in\mathcal X_{q_*}$, as the limit of $G(s)$, and dominated convergence along
subsequences which converge almost everywhere. The second term tends to $0$ by dominated
convergence.
We fix $S$ such that these terms are at most $\frac14c_0A^{-\mathsf m}$ each. The last two terms
tend to $0$ as $n\to\infty$ at fixed $S$. So for $n$ large Lemma~\ref{h:lem:input} applies to
$G_n(S)$, which is continuous, and with Step 1 on $[0,S]$ we obtain
$\|G_n(s)\|_{q''}\le\max\{C(S),A'\}$ for $s\ge0$ and
$\|G_n(s)-\mathcal M_n\|_{L^1}\le\varpi_A(s-S)$ for $s\ge S$. For $s\le S$ the last norm is at most
$2C_m$. All quantities depend only on $G_0$. This completes the proof.
\end{proof}

\begin{proof}[Proof of Theorem~\ref{h:thm:single}(ii)]
By (B1) the set $\mathcal K=\{G_0(\cdot,v):v\in\R^3\}$ satisfies the hypotheses of
Proposition~\ref{h:prop:unif}, and (b) for this set is (B2). (If (b) holds with $q_*>q$, we decrease
$q_*$.)
\end{proof}

\begin{remark}\label{h:rem:unif}
(1) So (B2) cannot fail only by a lack of uniformity. If it fails for a family of profiles, then
there is one initial value in the weak closure for which the solution does not relax. In particular
neither parts of small mass at large velocities nor oscillating data destroy the uniformity. In
\eqref{h:eq:struct} the oscillating part is not small in $\mathcal X_{q_b}$. It is only bounded, and
it becomes small in $L^2$ with the clock. For this reason we need Theorem~\ref{thm:mainA}, in which
the leaves may be large in $L^\infty$.

(2) The compactness argument uses relaxation on the weak-$*$ closure. Pointwise
relaxation on $\mathcal K$ alone does not supply this hypothesis at a limit point
outside $\mathcal K$. Such a limit need not be continuous.
\end{remark}

\vspace{1.5em}
\noindent{\sc Xingyu Li}\\
Department of Mathematics and Geosciences, University of Trieste,
via Valerio 12/1, Trieste, 34127 Italy\\
{\it Email address:} \texttt{xingyuli92@gmail.com}

\end{document}